\documentclass[11pt]{article}
\usepackage[T1]{fontenc}
\usepackage{lmodern}
\usepackage[letterpaper,margin=1in]{geometry}
\usepackage{amsmath,amssymb,amsthm,mathtools}
\usepackage[authoryear,round]{natbib}
\usepackage{booktabs,enumitem,graphicx,longtable,caption,array}
\usepackage[colorlinks,citecolor=blue,linkcolor=blue,urlcolor=blue,hypertexnames=false]{hyperref}
\theoremstyle{plain}
\newtheorem{theorem}{Theorem}
\newtheorem{proposition}{Proposition}
\newtheorem{lemma}{Lemma}
\newtheorem{corollary}{Corollary}

\theoremstyle{definition}
\newtheorem{assumption}{Assumption}

\theoremstyle{remark}

\newcommand{\R}{\mathbb R}
\newcommand{\Z}{\mathbb Z}
\newcommand{\C}{\mathbb C}
\newcommand{\E}{\mathbb E}
\newcommand{\HS}{\mathrm{HS}}
\newcommand{\tr}{\operatorname{tr}}
\newcommand{\dist}{\operatorname{dist}}
\newcommand{\osc}{\operatorname{osc}}
\newcommand{\eff}{\mathrm{eff}}
\newcommand{\diag}{\operatorname{diag}}
\newcommand{\Lh}{\bar\Lambda_h}
\newcommand{\Lsc}{\Xi}

\newcommand{\Cov}{\operatorname{Cov}}
\newcommand{\Var}{\operatorname{Var}}
\newcommand{\tjet}{\theta_{\mathrm{jet}}}
\newcommand{\tjetz}{\theta_{\mathrm{jet},0}}
\newcommand{\tjets}[1]{\theta_{\mathrm{jet},#1}}
\newcommand{\tjetc}{\theta^{\mathrm c}_{\mathrm{jet}}}
\newcommand{\tjetcz}{\theta^{\mathrm c}_{\mathrm{jet},0}}
\newcommand{\tjetu}[1]{\theta^{#1}_{\mathrm{jet}}}
\newcommand{\tjetus}[2]{\theta^{#1}_{\mathrm{jet},#2}}
\newcommand{\htjet}{\hat\theta_{\mathrm{jet}}}
\newcommand{\htjets}[1]{\hat\theta_{\mathrm{jet},#1}}
\newcommand{\htjetc}{\hat\theta^{\mathrm c}_{\mathrm{jet}}}
\newcommand{\htjetu}[1]{\hat\theta^{#1}_{\mathrm{jet}}}
\newcommand{\htjetus}[2]{\hat\theta^{#1}_{\mathrm{jet},#2}}
\newcommand{\ttjet}{\tilde\theta_{\mathrm{jet}}}
\newcommand{\ttjets}[1]{\tilde\theta_{\mathrm{jet},#1}}
\newcommand{\trem}{\theta_{\mathrm{rem}}}
\newcommand{\tremz}{\theta_{\mathrm{rem},0}}
\newcommand{\trems}[1]{\theta_{\mathrm{rem},#1}}
\newcommand{\tremu}[1]{\theta^{#1}_{\mathrm{rem}}}

\newcommand{\tremp}{\theta'_{\mathrm{rem}}}
\newcommand{\htrem}{\hat\theta_{\mathrm{rem}}}
\newcommand{\htrems}[1]{\hat\theta_{\mathrm{rem},#1}}

\title{Efficient estimation for Gaussian fields under infill asymptotics:\\ a unified theory}
\author{Stefano Castruccio\thanks{Address for correspondence: Stefano Castruccio, Department of Applied and Computational Mathematics and
Statistics, University of Notre Dame, Notre Dame, IN 46556, USA. Email: \href{mailto:scastruc@nd.edu}{scastruc@nd.edu}}\\ \small Department of Applied and Computational Mathematics and Statistics, University of Notre Dame}
\date{}

\begin{document}
\sloppy
\maketitle
\begin{abstract}
Infill asymptotics, also called fixed-domain asymptotics, assumes that a random field is observed ever more densely in a fixed bounded domain, and is the most natural asymptotic regime for spatial data. Results on maximum likelihood have accumulated over more than four decades, one model at a time, each with its own argument. Building on a new representation of these models through a high-frequency expansion, we develop one coherent theory for all of them. Its central result is that maximum likelihood is asymptotically efficient: no estimator can do better, even though some
covariance parameters cannot be estimated consistently and those that can converge at different rates, some far slower than root-$n$. Four theorems make this explicit with and without measurement error, on regular grids and irregular designs: they identify which features of the
covariance can be learned, at what rate, and with what asymptotic variance. A large part of the results in the literature follow as corollaries, and we state explicitly the conditions under which the theory breaks down. An application to daily temperatures shows maximum likelihood outperforming a spectral moment estimator, by a margin that grows with the number of stations, as the theory predicts.
\end{abstract}
\section{Introduction}\label{sec:intro}

For stationary Gaussian random fields, the standard practice is to estimate the covariance parameters by maximum likelihood and to report their
uncertainty through the inverse Fisher information. Infill asymptotics \citep{Cressie1993}, also called fixed-domain asymptotics \citep{Stein1999}, where the field is observed ever
more densely in a fixed bounded region, is the most natural asymptotic regime for spatial data. The question of what can be learned about a covariance
function from a single realisation observed on a bounded region dates back at least to Matheron's notion of microergodicity \citep{Matheron1978,Matheron1989}
and to the theory of equivalent Gaussian measures \citep{IbragimovRozanov1978,Grenander1981}, and was developed as infill or fixed-domain asymptotics from the mid-1980s
\citep{YakowitzSzidarovszky1985,Stein1988,Stein1990a,Stein1990b,Cressie1993}. Denser sampling need not improve an estimate \citep{MorrisEbey1984}, and under infill some familiar estimators are inconsistent \citep{Lahiri1996}; least squares variogram estimators and weighted sums have been studied under designs with an infill component \citep{LahiriLeeCressie2002,Lahiri2003}, and infill and increasing-domain asymptotics are combined in mixed-domain asymptotics \citep{Lahiri1999,LahiriKaiserCressieHsu1999}. As in any inference problem, this regime poses two
fundamental questions. The first is \emph{identification}: which parameters can be estimated consistently; following \citet{Matheron1978,Matheron1989} and \citet{Stein1999}, these are called
\emph{microergodic}. The second is \emph{estimation}: how
precisely the microergodic parameters can be learned, and by which estimators.

Answers to both questions have been given sporadically over more than four decades, model by model, each with its own technique \citep[see][for a survey]{Bachoc2021}. On identification, \citet{Stein1987MINQ} found that, for quadratic estimators of the variogram in one dimension, only its behaviour at the origin can be estimated consistently, and \citet{Ying1991} showed for the Ornstein--Uhlenbeck process that the variance and
the range cannot both be estimated consistently, but their product can; \citet{Zhang2004} showed for the Mat\'ern model in $d\le3$ with known smoothness that only
$\phi=\sigma^2\alpha^{2\nu}$ can; the Mat\'ern range can be estimated consistently for $d>4$ \citep{Anderes2010}, and Mat\'ern fields with different ranges
are mutually singular in $d=4$ \citep{Pillai2026}. On estimation, \citet{Stein1989MINQ} derived the limiting distribution of minimum norm quadratic estimators, \citet{ZimmermanZimmerman1991} compared maximum likelihood, REML and least squares by simulation, and \citet{Ying1991} proved that the maximum likelihood estimator of the microergodic
parameter of the Ornstein--Uhlenbeck process is asymptotically normal at rate $n^{-1/2}$. For the Mat\'ern model with known smoothness,
\citet{DuZhangMandrekar2009} proved the same for $\phi$ with the range fixed in $d=1$, \citet{WangLoh2011} extended this to $d\le3$, and
\citet{KaufmanShaby2013} obtained the same limit with the range estimated over a bounded interval. With measurement error the rate drops, to $n^{-1/4}$
for the Ornstein--Uhlenbeck process \citep{ChenSimpsonYing2000} and to $n^{-1/(2+4\nu/d)}$ for the Mat\'ern model in $d\le3$, on regular grids with the
range fixed and under an assumption on the eigenvalues of the covariance matrix \citep{TangZhangBanerjee2021}; concurrently, \citet{QaqishBanerjeeLi2026b}
prove minimax rates for the Mat\'ern model with a nugget. \citet[p.~101]{Cressie1993} noted that no general results were available for maximum likelihood or REML under infill asymptotics, and none has appeared since: each of these results stands alone, for one model, with its own argument.

The identification problem has very recently been settled for a broad class of models in one framework \citep{Castruccio2026}: for any stationary model
whose spectral density has a power-law expansion at high frequencies, the microergodic parameters are exactly the functions of its \emph{$d$-jet}, the
expansion truncated at relative order $d/2$ (for the Mat\'ern model, $\phi$ when $d\le3$, and $\phi$ together with the range when $d\ge4$). The same work
gave a spectral moment estimator of the whole jet, a tapered quadratic form of the data in the spirit of
quadratic variations, with a central limit theorem for every coefficient at the rate set by its relative order. This was a first answer to the
estimation problem, but nothing guaranteed that it was optimal. Maximum likelihood, efficient in classical settings, was the natural
candidate; whether it remains so under infill asymptotics across this broad class of models was
unknown, with evidence only for a few specific models.

This paper develops one coherent theory for the same broad class of models. In particular, we provide a unifying efficiency result, Theorem~\ref{thm:efficiency}. It applies to every Gaussian model of this kind,
with or without measurement error and on any design, as long as the information about each estimable parameter grows with the sample size,
the parameters do not become confounded with one another, and mild regularity conditions hold. The theorem states that maximum likelihood is then asymptotically efficient:
no estimator has a smaller asymptotic variance.
For special cases of this class, efficiency was at best suggested before: for the leading term of the jet of the Ornstein--Uhlenbeck and
Mat\'ern models in $d\le3$ with known smoothness the published asymptotic variance is the inverse Fisher information \citep{Ying1991,DuZhangMandrekar2009,WangLoh2011,KaufmanShaby2013}, and, concurrently,
\citet{SimasWallin2026} prove local asymptotic normality on regular grids for the leading term and the smoothness jointly; with measurement error, \citet{QaqishBanerjeeLi2026b} give minimax rates.
Theorems~\ref{thm:main1}--\ref{thm:main4} give the rates and the asymptotic variances in four cases of practical interest: without and with measurement error, on any design and on a regular grid. Without measurement error, the
leading term of the jet ($\phi$ for the Mat\'ern model) is learned at the usual rate $n^{-1/2}$ on every design, while the coefficients that describe finer
features of the covariance are learned progressively more slowly, the last ones only at a logarithmic rate (Theorem~\ref{thm:main1}). On a regular grid the
asymptotic variances can be computed explicitly, which settles a question left open in \citet{Castruccio2026} (Theorem~\ref{thm:main2}). The parameters are learned from the small-scale variation of the field, and measurement error masks that variation once the field's fluctuations become smaller than the noise. Every rate therefore slows down, by an amount that depends on the smoothness (Theorem~\ref{thm:main3}); on grids they can again be computed explicitly (Theorem~\ref{thm:main4}). In the first three cases the smoothness can also be estimated jointly with the other coefficients.
A large part of the maximum likelihood results under infill asymptotics from the past four decades follow as corollaries of this theory, some entirely and others in part. Where an earlier result gives only a rate or a limiting distribution, the theory adds the exact asymptotic variance and shows that no estimator can do better.
Section~\ref{S-sec:coverage} lists each result with the one that contains it, or the hypothesis that fails. Maximum likelihood also improves on the quadratic-variation estimator of
\citet{Castruccio2026}: on grids both converge at the same rate, but maximum likelihood has a smaller variance, and on irregular designs it
converges faster. The theory applies to every stationary, possibly anisotropic,
Gaussian random field whose spectral density has a jet expansion of the kind assumed here; excluded are separable models, smoothness that depends on the direction, spectral densities that decay faster than any power,
and some oscillating remainders (Section~\ref{sec:discussion}).

Section~\ref{sec:setting} gives the setting, Section~\ref{sec:efficiency} the efficiency theorem, Sections~\ref{sec:partI} and~\ref{sec:part2} the four cases, Section~\ref{sec:application} an application to daily temperature, and Section~\ref{sec:discussion} the scope of the theory and where it breaks; proofs and simulations are in the Supplementary Material.
The results have been verified with the Lean proof assistant.
\section{Setting}\label{sec:setting}

Consider a real, mean-zero, stationary Gaussian random field $Y$ on $\R^d$ with spectral density $f_\theta$, so that
$\Cov\{Y(s),Y(t)\}=\int e^{i\omega\cdot(s-t)}f_\theta(\omega)\,d\omega$, observed at $n$ distinct points of a fixed bounded domain $D$, the \emph{design}, with a regular boundary (for example a
rectangle, a disc or a polygon; precisely, its boundary has Lebesgue measure zero and $D$ lies in the closure of its interior); in Part~II (Section~\ref{sec:part2}) the observations also carry independent Gaussian measurement errors. Asymptotics are as the observations get denser in $D$, that is, as $n\to\infty$ with $D$ fixed. We write $f$ for $f_\theta$ when the parameter is clear from the context, and $f_{\tjet,\trem}$ when its coordinates (defined below) matter. Throughout, $c$ and $C$ denote
positive constants, which may change from one occurrence to the next.

As in \citet{Castruccio2026}, the spectral densities have a power-law expansion at high frequencies, whose leading part is called the $d$-\emph{jet}, or simply the \emph{jet}: there are exponents
$0=\gamma_0<\gamma_1<\dots<\gamma_J\le d/2<\gamma_{J+1}$ such that, for $|\omega|\ge1$,
\begin{equation}\label{eq:jet}
f_\theta(\omega)=\sum_{j=0}^{J}c_j(\theta,\omega/|\omega|)\,|\omega|^{-2\beta-\gamma_j}+R_\theta(\omega),\qquad|R_\theta(\omega)|\le C|\omega|^{-2\beta-\gamma_{J+1}},
\end{equation}
with $c_0>0$ and coefficients that may depend on the direction $\omega/|\omega|$. Precisely, the $d$-jet is the vector of coefficients $(c_0,\dots,c_J)$, the expansion
truncated at relative order $d/2$; a function of $\theta$ can be estimated consistently if and only if it is a function of the $d$-jet \citep[Theorem~1]{Castruccio2026}.
For the Mat\'ern model, $f_\theta(\omega)=C_\nu\sigma^2\alpha^{2\nu}(\alpha^2+|\omega|^2)^{-\beta}$, with $\beta=\nu+d/2$ and $C_\nu$ a normalising constant;
expanding, $c_0=C_\nu\phi$ with $\phi=\sigma^2\alpha^{2\nu}$, $\gamma_1=2$ and $c_1=-\beta\alpha^2c_0$, so the jet amounts to $\phi$ for $d\le3$, and to $\phi$ and $\alpha$ for $d\ge4$.

At high frequencies $f_\theta(\omega)\approx c_0|\omega|^{-2\beta}$ by \eqref{eq:jet}: the coefficient $c_0$ sets how much
variation the field has at small scales, and we write $\tau=\log c_0$ (if $c_0$ depends on the direction, $\tau$ is the logarithm of its overall scale). For the Mat\'ern model, $\tau$ is $\log\phi$ up to a known constant. The parameter splits into three groups; the first two can be estimated consistently, the third cannot.
\begin{itemize}[itemsep=0pt,topsep=2pt]
\item The \emph{coordinates of the expansion}: $\tau$ and further coordinates $\theta_1,\dots,\theta_p$, which determine the coefficients $c_0,\dots,c_J$. A coordinate $\theta_j$ has \emph{order}
$\gamma_j\in[0,d/2]$ if the first coefficient of \eqref{eq:jet} that it changes has relative order $\gamma_j$, so that it changes $\log f_\theta(\omega)$ by an amount decaying like $|\omega|^{-\gamma_j}$; coordinates of higher order are estimated more slowly. We call $\tau$ the \emph{leading term} of the jet and $\theta_1,\dots,\theta_p$ its \emph{higher-order terms}. The coordinate $\tau$ has order $0$; if $c_0$ depends on the direction, $\tau$ is the logarithm of a scale factor of $c_0$, and its dependence on the direction is described by other coordinates of order $0$.
\item The \emph{smoothness} $\beta$, which sets the power in \eqref{eq:jet}, when it is unknown.
\item The \emph{nuisance coordinates} $\trem$, which change only the remainder $R_\theta$, of order $\gamma'>d/2$.
\end{itemize}
We call the first two groups together the \emph{jet terms} and write $\tjet=(\tau,\theta_1,\dots,\theta_p,\beta)$, with $\beta$ omitted when the smoothness is known (when it is unknown, $\tau$ is replaced by a centred version $\tau^{\mathrm c}$,
defined in Section~\ref{sec:partI}), and $\tjetz,\tremz$ for the true values. For the Mat\'ern model, the coordinates are obtained by reparametrising $(\sigma^2,\alpha)$ as $(\log\phi,\alpha)$, with $\phi=\sigma^2\alpha^{2\nu}$. When $d\le3$, $\log\phi$ is the only jet term and the range $\alpha$ is a nuisance: changing $\alpha$ with $\phi$ held fixed affects only the remainder. When $d\ge4$, both are jet terms.

Our results hold under five conditions, stated precisely as Assumptions~\ref{S-ass:ellip}--\ref{S-ass:ident} in Section~\ref{S-sec:mainass} of the Supplementary Material. First, the spectral density decays like the same power $|\omega|^{-2\beta}$ in every direction, with $\beta>d/2$. Second, at high frequencies each jet term changes the spectral density by at most the amount its order allows, and the nuisance coordinates by less than any jet term. Third, the design has no large gaps: every point of the domain is within distance about $n^{-1/d}$ of an observation, which holds for grids, jittered grids and, almost surely, independent uniform points. Fourth, each jet term is learned at the fastest possible rate, which can fail if the observations are clustered, and no term is asymptotically a combination of the others. Fifth, the likelihood has no distant near-maximisers: parameter values many standard errors from the truth are clearly distinguishable from it. The first two conditions concern the model, the third the design, and the last two the model and the design together. For the Mat\'ern model, all five hold on grids; with the smoothness known they also hold on jittered grids and, for $d\le4$, on independent uniform points (Supplementary Material). A few parts of the theorems use further conditions, stated where they are used.
\section{Efficiency of maximum likelihood}\label{sec:efficiency}
Theorem~\ref{thm:efficiency} below gives, for the setting of Section~\ref{sec:setting}, the smallest asymptotic variance that any estimator can achieve, which estimators can achieve it, and shows that maximum likelihood is one of them. The Fisher information $I_n$ about $\tjet$ at the truth measures how much the data tell us about each jet term. If the other coordinates were known, the smallest asymptotic variance for a coordinate $a$ would be $1/(I_n)_{aa}$. For example, information $n/2$ about $\tau$ means a standard error of $(2/n)^{1/2}$. When the other coordinates are estimated too, it is the larger $(I_n^{-1})_{aa}$: the more one estimates, the less precise each estimate. Because the jet terms are learned at different rates, the theorem rescales each one by its own scale:
$\Delta_n=\diag(I_n)^{-1/2}$ holds these scales, and $\Gamma_n=\Delta_nI_n\Delta_n$, a matrix with unit diagonal, is the \emph{normalised Fisher information}. Its off-diagonal entries are the asymptotic correlations between the scores of the jet terms, which determine the correlations between their estimates.

With measurement error, the noise variance is added to $\tjet$ (Section~\ref{sec:part2}). The nuisance is restricted to a closed and bounded set of values that contains its true value. The theorem holds under regularity conditions on the model, stated precisely in Section~\ref{S-sec:lk-mainthm} of the Supplementary Material: \emph{local} conditions, on the behaviour of the likelihood within a few standard errors of the truth, and \emph{global} ones, requiring that parameter values far from the truth fit the data clearly worse. Parts~(a) and~(b) of the theorem use only the local conditions, and part~(c) the global ones as well. They are weaker than the conditions of Section~\ref{sec:setting}: Sections~\ref{sec:partI} and~\ref{sec:part2} show that Theorem~\ref{thm:efficiency} applies under the conditions of Section~\ref{sec:setting}.

\begin{theorem}[Efficiency]\label{thm:efficiency}
Recall that $\Gamma_n$ is the normalised Fisher information, and suppose that it converges to a nonsingular matrix $\Gamma$.
\begin{enumerate}[label=(\alph*),ref=\thetheorem(\alph*),itemsep=0pt]
\item \emph{The Fisher information sets the limit.} Over true values within a few standard errors of $\tjetz$, the worst-case mean squared error (or any similar risk) of any combination of jet-term estimators is asymptotically at least that given by the inverse Fisher information $I_n^{-1}$.
\item \emph{A pilot estimate plus one scoring step attains it.} Let the pilot estimate $\ttjet$ be any estimator that falls within a few standard errors of the truth in each jet term, and fix the nuisance at any value $\tremu{*}$, not necessarily the true one. Then the
one-step estimator $\htjet=\ttjet+I_n(\ttjet,\tremu{*})^{-1}\nabla_{\tjet}\ell_n(\ttjet,\tremu{*})$, with $\ell_n$ the log-likelihood, is \emph{efficient}:
\begin{equation}\label{eq:clt}
\Delta_n^{-1}(\htjet-\tjetz)\to\mathcal N(0,\Gamma^{-1})\ \text{in distribution}\quad\Longrightarrow\quad\htjet\approx\mathcal N(\tjetz,I_n^{-1}),
\end{equation}
which attains the bound of~(a). Standard errors from the Fisher information at the estimate are asymptotically correct, so the confidence intervals have the nominal coverage.
\item \emph{Maximum likelihood attains it.} Maximum likelihood is efficient, that is, satisfies~\eqref{eq:clt}, with the nuisance fixed or estimated jointly.
Efficiency is retained also in the case of an unknown mean that is linear in known covariates, by the restricted (REML) and profile maximum likelihood estimators of $\tjet$.
\end{enumerate}
\end{theorem}
\noindent\emph{Proof.} Sections~\ref{S-sec:outline-thm1} and~\ref{S-sec:toollik} of the Supplementary Material.

\paragraph{Which estimator to use} Part~(b) gives a cheap efficient estimator from any pilot estimate at the optimal rate. Without
measurement error and on a regular grid, the spectral moment estimator of \citet{Castruccio2026} is one of them, and one scoring step from it
is efficient (Theorem~\ref{thm:main2}); off the grid its quadrature version converges more slowly in general (Corollary~\ref{S-cor:quad}). With measurement
error no spectral moment estimator of this kind is available, and one has to use maximum likelihood (part~(c)), which is more costly to compute for many observations.

\noindent With the smoothness unknown, parts~(a) and~(b) still apply. Part~(c) needs an extra step: a wrong smoothness changes the spectral density at every frequency, by a factor that grows without bound, so one must first show that the maximiser lands near the true smoothness. Sections~\ref{sec:partI} and~\ref{sec:part2} show this on grids and on designs whose points are evenly spread. The same conclusions hold for Bayesian inference: with any reasonable prior, the posterior is asymptotically normal, centred at an efficient estimator (Section~\ref{S-sec:toollik}).
\section{Part I: without measurement error}\label{sec:partI}\label{sec:part1}\label{sec:part3}
This part treats data observed without error: Theorem~\ref{thm:main1} for any design, Theorem~\ref{thm:main2} for regular grids, their consequences (Section~\ref{sec:part1cons}) and the
comparison with the spectral moment estimator of \citet{Castruccio2026} (Section~\ref{sec:closedformgrid}).
By Theorem~\ref{thm:efficiency}, efficient estimators have asymptotic variance equal to the inverse of the Fisher information, so our aim is to characterize it: its order gives the convergence rate of each
coordinate, and its value the asymptotic variance.
Throughout, the notation is that of Section~\ref{sec:efficiency}.

\paragraph{Summary of Theorem~\ref{thm:main1} (any design)} The theorem answers three questions in turn. Part~(a): how much can any design of $n$ points
tell us about each jet term? About the leading term $\tau$ every design carries the same information, $n/2$; about a term of
higher order $\gamma$ no design carries more than order $n^{1-2\gamma/d}$, or $\log n$ at the boundary order $d/2$, and designs without large gaps reach
these bounds, exactly at the boundary order and below it up to a factor that grows more slowly than any power of $n$. The asymptotic variance is therefore explicit for the leading term, $2/n$ on every
design, and at the boundary order, $1/(\kappa_j\log n)$; for the other terms only a bound on the information is explicit, and the variance is the inverse of the exact information of the design at hand,
computed numerically. Part~(b): when the information has these orders, Theorem~\ref{thm:efficiency} applies, so the one-step estimator and
maximum likelihood are efficient. Part~(c): the same holds when the smoothness is estimated as well. In that case $\tau$ and $\beta$ are almost
indistinguishable at the frequencies the data see, and the theorem is stated for the level of the spectral density at the sampling frequency,
$\tau^{\mathrm c}=\tau-2(\beta-\beta_0)\frac1d\log n$, instead of $\tau$ (Section~\ref{S-sec:outline-thm2}).

\begin{theorem}[Any design]\label{thm:main1}
Let the conditions of Section~\ref{sec:setting} hold, and consider any design of $n$ points in $D$.
\begin{enumerate}[label=(\alph*),ref=\thetheorem(\alph*)]
\item\label{thm:designs} \emph{Information.}
\begin{enumerate}[label=(\roman*)]
\item every design gives the same information about the leading term of the jet, $(I_n)_{\tau\tau}=n/2$;
\item for a jet term $\theta_j$ of order $\gamma_j$, no design gives information of more than order $n^{1-2\gamma_j/d}$ if $\gamma_j<d/2$, or more than $\kappa_j\log n\{1+o(1)\}$ at the boundary order $\gamma_j=d/2$, with explicit constants $\kappa_j$. Designs without large gaps come close to these bounds: below the boundary order they reach them up to a factor that grows more slowly than any power of $n$, and at the boundary order they reach them exactly. At the boundary order this remains true when the other terms are estimated too, provided they are of lower order and cannot be confused with it asymptotically;
\item since information limits precision, no estimator of a term $\theta_J$ of the boundary order, on any design, can have mean squared error below $1/(\kappa_J\log n)$, the inverse of this bound, uniformly near the truth, whether or not the other terms are known.
\end{enumerate}
\item\label{thm:genlan}\label{thm:genmle} \emph{Efficiency: known smoothness.} Let the smoothness be known, and suppose that the information about each jet term grows as fast as~(a) allows and that no term is asymptotically a combination of the others. Then no estimator does better than the bound of Theorem~\ref{thm:efficiency}, whatever the value of the nuisance,
and the one-step estimator attains it. So does maximum likelihood, with the nuisance fixed or maximised jointly, when the likelihood has no distant near-maximisers.
\item \emph{Efficiency: unknown smoothness.} With the smoothness unknown and $\tau$ replaced by its centred version $\tau^{\mathrm c}$, the conclusions of~(b) for the one-step estimator hold under the same conditions. On designs whose points are evenly spread, maximum likelihood, with the nuisance fixed or maximised jointly, is efficient too, provided a change of the smoothness changes the shape of the
spectral density in every band of frequencies.
\end{enumerate}
\end{theorem}

\noindent\emph{Precise conditions and proof.} Section~\ref{S-sec:outline-thm2} of the Supplementary Material.

\noindent For the leading term and the boundary coefficients the information therefore depends, to first order and for designs without
large gaps, only on $n$ and $|D|$; for coefficients of intermediate order it also depends on the design (Section~\ref{S-sec:gdperiodic}).

\paragraph{Summary of Theorem~\ref{thm:main2} (regular grids)} The theorem answers three questions in turn: (a) what the information is on a grid: to first order it has an explicit form, given below; (b) how to attain the bound without maximising the likelihood: one scoring step from the spectral moment estimator of \citet{Castruccio2026}; (c) the same when the smoothness is estimated.
The grid has spacing $h$, so it has $n\asymp h^{-d}$ points in $D$. Grid data cannot distinguish frequencies that differ by a multiple of $2\pi/h$, so the relevant spectral density is the \emph{folded} one, $f_h(\omega)=\sum_{q\in\Z^d}f(\omega+2\pi q/h)$, on the cell $C_h=[-\pi/h,\pi/h)^d$.
On a grid the Fisher information is approximated by the \emph{Whittle information}
\[
\tilde I_h(\theta)=\frac{|D|}{2(2\pi)^d}\int_{C_h}s_{\theta,h}(\omega)s_{\theta,h}(\omega)^\top d\omega,\qquad s_{\theta,h}=\nabla_\theta\log f_{\theta,h},
\]
where $f_{\theta,h}$ is the folded density with parameter $\theta$. It is the Fisher information the data would have if their Fourier coefficients were independent with variances $f_{\theta,h}$. Theorem~\ref{thm:main2}(a) shows that, as $n\to\infty$, the Fisher information equals the Whittle information to first order.
The theorem asks that $\tilde I_h$ grow as fast as the second condition of Section~\ref{sec:setting} allows and be nondegenerate once normalised: with $\Delta_h=\diag(\tilde I_h)^{-1/2}$ for the jet terms, $\Delta_h\tilde I_h\Delta_h$ tends to a
positive definite limit $\Gamma$.

\begin{theorem}[Regular grids]\label{thm:main2}\label{thm:grid}
Let the conditions of Section~\ref{sec:setting} hold, with the Whittle information nondegenerate and $\log f$ varying slowly in frequency for every $\trem$, and let $I_h(\trem)$ be the
Fisher information at $(\tjetz,\trem)$, in centred coordinates if the smoothness is unknown. Theorems~\ref{thm:efficiency} and~\ref{thm:main1} apply. In addition:
\begin{enumerate}[label=(\alph*)]
\item \emph{Information.} As $h\to0$, the Whittle information at the truth approximates the Fisher information for every $\trem$:
$\Delta_h\{I_h(\trem)-\tilde I_h(\tjetz,\tremz)\}\Delta_h\to0$. Therefore the asymptotic variances of Theorems~\ref{thm:efficiency} and~\ref{thm:main1} can be computed explicitly.
\item \emph{An efficient estimator without maximising the likelihood.} One scoring step from the spectral moment estimator of \citet[Theorem~5]{Castruccio2026}, with the Whittle information in place of the Fisher information, is efficient under the conditions of that theorem.
\item \emph{Unknown smoothness.} Parts~(a) and~(b) hold with the smoothness unknown.
\end{enumerate}
\end{theorem}
\noindent\emph{Precise conditions and proof.} Section~\ref{S-sec:outline-thm3} of the Supplementary Material.

\noindent Further results are in Sections~\ref{S-sec:designs}, \ref{S-sec:pc-grids} and~\ref{S-sec:complements} of the Supplementary Material. Part~(a) extends to other lattices and, with the smoothness known, to periodic designs. With the smoothness unknown, maximum likelihood on grids is efficient under a weaker condition than in Theorem~\ref{thm:main1}(c): a change of the smoothness need only change the shape of the spectral density at the highest frequencies the grid sees (Theorem~\ref{S-thm:globalmle} of the Supplementary Material). When the smoothness is unknown, the error of $\hat\tau$ is of order $n^{-1/2}\log n$ and asymptotically perfectly correlated with that of $\hat\beta$, as found by \citet{SimasWallin2026}.

For the Mat\'ern range in $d=4$, the Whittle information about $\alpha^2$ is $\tilde I_h=|D|\beta^2\log n\{1+o(1)\}/(64\pi^2)$. This is the same as for every design without large gaps (Theorem~\ref{thm:designs}), so for this parameter the grid is as informative as any such design. This gives the asymptotic variance explicitly, as Corollary~\ref{cor:matern}(b) below states.

\subsection{Implications for the Mat\'ern model and beyond}\label{sec:part1cons}
Theorems~\ref{thm:main1}--\ref{thm:main2} have several consequences, stated in full in Sections~\ref{S-sec:remlbvm}--\ref{S-sec:coverage} of the Supplementary Material. Here we report only some of the most important. In particular, for the Mat\'ern model on grids, the case most used in practice, we have the following.

\begin{corollary}[Mat\'ern model on grids]\label{cor:matern}
Let $f=C_\nu\sigma^2\alpha^{2\nu}(\alpha^2+|\omega|^2)^{-\nu-d/2}$, with $\nu$ known or unknown, and $\phi=\sigma^2\alpha^{2\nu}$.
\begin{enumerate}[label=(\alph*)]
\item If $d\le3$, the range cannot be estimated consistently (it is a nuisance), but it does not affect the bounds below.
With $\nu$ known, the bound for $\log\phi$ is $2/n$ whatever the true range. It is attained by the one-step estimator and by maximum likelihood, whether the range is fixed at any value or, as is common in practice, the likelihood is also maximised over the range; in the latter case the fitted range converges to a random limit that depends on the particular realisation of the field, not to the true range.
With $\nu$ unknown, the estimates of $\log\phi$ and $\nu$ are almost perfectly correlated, so we use a reparametrisation of $\log\phi$ that removes this collinearity (Theorem~\ref{thm:main1}(c)). Both the reparametrised $\log\phi$ and $\nu$ are learned at rate $n^{-1/2}$; their bound is again the same for every range, and the same estimators attain it.
\item If $d=4$, the best possible variance of an estimator of $\alpha^2$ is $16\pi^2/\{|D|\beta^2\log(1/h)\}$, with $\nu$ known or unknown, and the
one-step estimator from the spectral moment estimator and maximum likelihood attain it.
\item If $d\ge5$, all parameters are jet terms, $\alpha^2$ is learned at rate $h^{d/2-2}$, and $\Gamma$ is the normalised Gram matrix of
explicit functions on $[-\pi,\pi)^d$.
\end{enumerate}
\end{corollary}
\noindent\emph{Proof.} Section~\ref{S-sec:outline-cor1} of the Supplementary Material.

\noindent For the Mat\'ern family, the spectral moment estimator is within a few standard errors of the truth, as the one-step estimator requires, in dimension $d\le6$.

\paragraph{Off the grid} For the Mat\'ern family with $\nu$ known, maximum likelihood of $\log\phi$ in $d\le3$ has variance $2/n$ whatever the range, fixed or estimated, for any design, which contains the results of
\citet{Ying1991}, \citet{Zhang2004}, \citet{DuZhangMandrekar2009}, \citet{WangLoh2011} and \citet{KaufmanShaby2013} and adds efficiency and the behaviour of the estimated range.

\paragraph{Beyond the Mat\'ern model} Some other important consequences are not specific to the Mat\'ern model: they hold for every model the theory covers. With an unknown mean, restricted (REML) and profile maximum likelihood have the same limit as maximum likelihood with a known mean, and the posterior distribution is asymptotically normal around the efficient estimator. Moreover, only the jet needs to be modelled correctly: if the model differs from the true spectral density only in terms beyond the jet, maximum likelihood and the one-step estimator behave as if the model were correct, and knowing those terms would not help; errors that reach into the jet do matter. The generalised Wendland covariance of \citet{BevilacquaFaouziFurrerPorcu2019} is covered in $d\le3$ when its shape parameter exceeds an explicit threshold, assuming that its spectral density is positive, which we checked numerically.

\subsection{Gain over the spectral moment estimator}\label{sec:closedformgrid}\label{sec:closedformquad}
On a grid, the spectral moment estimator of \citet{Castruccio2026}, a tapered quadratic form of the data, converges at the same rate as maximum likelihood but is suboptimal; the precise statements and the numerical illustrations are in Sections~\ref{S-sec:quad}, \ref{S-sec:numerics} and~\ref{S-sec:num:more} of the Supplementary Material. Corollary~\ref{cor:closedform} identifies the two sources of the loss: the taper and the frequencies it uses.

\begin{corollary}[Spectral moment estimator on grids]\label{cor:closedform}
On a grid, under the conditions of Theorem~\ref{thm:main2} and those under which the spectral moment estimator of \citet{Castruccio2026} has a central limit theorem, the spectral moment estimator converges at the same rate as maximum likelihood, but it is suboptimal: its efficiency (the bound divided by its asymptotic variance) is below one. The loss has two sources.
\begin{enumerate}[label=(\alph*)]
\item \emph{The taper.} The taper $\chi$ down-weights the data near the boundary of $D$ to avoid edge effects. For the Mat\'ern range in $d=4$, and for the coefficient of the boundary order whenever the spectral density depends linearly on its coefficients, the taper is the only loss, and the efficiency is the taper efficiency $\eff_{\mathrm{tap}}=(\int\chi^2)^2/(|D|\int\chi^4)\le1$, equal to one only for a flat taper.
\item \emph{The frequencies used.} The frequencies observed on a grid of spacing $h$ fill a cube of side $2\pi/h$. For the leading term, with the smoothness known and the estimator using only the frequencies in a ball of radius $c\pi/h$, $0<c<1$, a second factor enters, the frequency efficiency $\eff_{\mathrm{freq}}=|\{u\in\R^d:|u|\le c\pi\}|/(2\pi)^d<1$, the fraction of the cube covered by the ball, and the efficiency is $\eff_{\mathrm{tap}}\eff_{\mathrm{freq}}$.
\end{enumerate}
\end{corollary}
\noindent\emph{Proof.} Section~\ref{S-sec:outline-cor2} of the Supplementary Material.

\noindent The taper efficiency $\eff_{\mathrm{tap}}$ can be taken arbitrarily close to one \citep[Remark~4]{Castruccio2026}, but the frequency efficiency cannot: even as $c\to1$, $\eff_{\mathrm{freq}}$ tends to $|B_1|/2^d<1$ for $d\ge2$, with $|B_1|$ the volume of the unit ball. In the simulation of \citet[Section~4.3]{Castruccio2026}, in $d=2$ with frequencies used up to $80\%$ of the grid's highest frequency, the efficiency is $\eff_{\mathrm{tap}}\eff_{\mathrm{freq}}\approx0.36\times0.50\approx0.18$, which matches the observed loss: maximum likelihood was about $2.4\approx1/\sqrt{0.18}$ times more precise in standard deviation. One Fisher-scoring step from the spectral moment estimator recovers this loss, with known or unknown smoothness. 

\paragraph{Off the grid} On irregular designs the integrals in the spectral moment estimator cannot be computed exactly from the data and must be approximated by sums over the observation points. For random points this approximation adds noise, so the estimator can use only a narrower band of frequencies than on a grid, and it then converges more slowly than maximum likelihood: for the leading term the gap grows with $n$, and for a term of the boundary order the variance is larger by a constant factor that also reflects the narrower band.
\section{Part II: with measurement error}\label{sec:part2}\label{sec:part2gen}\label{sec:part2grid}
This part adds measurement error: Theorem~\ref{thm:main3} for any design and Theorem~\ref{thm:main4} for regular grids. As in Part~I, the aim is to find the Fisher information, which gives both the convergence
rate and the asymptotic variance.
The data are $Y(t)+\epsilon_t$ at $n$ locations $t$ in $D$,
not necessarily distinct, where the $\epsilon_t$ are independent $\mathcal N(0,\sigma_\epsilon^2)$ variables independent of $Y$, with $\sigma_\epsilon^2>0$ unknown.

\paragraph{Summary of Theorem~\ref{thm:main3} (any design, with measurement error)} The theorem answers the three questions of Theorem~\ref{thm:main1} again. Part~(a): how
much can a design tell us? The sampling frequency is still $n^{1/d}$, but above a lower frequency, the \emph{noise frequency}, the variation of the field is smaller than the measurement error, so the data carry information about the
field only up to it. Every rate of Theorem~\ref{thm:main1} therefore slows down: the standard error of the leading term is of order
$n^{-d/(4\beta)}$ instead of $n^{-1/2}$, that is $n^{-1/4}$ for the Ornstein--Uhlenbeck process, the rate of \citet{ChenSimpsonYing2000}, and $n^{-1/3}$ for the Mat\'ern model with $\nu=1/2$ in $d=2$; at the
boundary order the rate stays logarithmic and only the constant changes. The noise variance itself is learned at the usual rate $n^{-1/2}$, and does not interfere with the jet. Designs without large gaps attain these
orders. Apart from the noise variance and the boundary order, only these orders are explicit: the asymptotic variances are the inverse of the exact information of the design at hand, computed numerically,
and on grids the asymptotic variances can be computed explicitly (Theorem~\ref{thm:main4}). The slower rates are a limit of the data, which no estimator can beat, not a weakness of maximum likelihood. Part~(b): on designs without large gaps, Theorem~\ref{thm:efficiency} applies, so the one-step estimator and maximum likelihood are efficient.
Part~(c): the same holds when the smoothness is estimated as well; as in Part~I, the leading term is then taken at a reference frequency, now the noise frequency instead of the sampling frequency.

\noindent In the theorem, $N_n$ is the noise frequency, of order $n^{1/(2\beta)}$. We write $\tjetu{\epsilon}=(\tjet,\sigma_\epsilon^2)$ for the jet terms together with the noise variance. The fourth and fifth
conditions of Section~\ref{sec:setting} carry over (Assumptions~\ref{S-ass:infoeps} and~\ref{S-ass:identeps}): the information about each jet term and about the noise variance is as large as the model allows up to $N_n$, and the likelihood has no distant
near-maximisers.

\begin{theorem}[Any design, with measurement error]\label{thm:main3}\label{thm:part2}
Let the conditions of Section~\ref{sec:setting} hold, with $\log f$ varying slowly in frequency at the truth.
\begin{enumerate}[label=(\alph*)]
\item \emph{Information.}
\begin{enumerate}[label=(\roman*)]
\item \emph{Bounds for every design.} No set of $n$ locations gives more information than the frequencies up to $N_n$ carry: of order $N_n^d$ about the leading term of the jet, of order $N_n^{d-2\gamma_j}$ about a
term of order $\gamma_j<d/2$, at most $\kappa_J\frac d{2\beta}\log n\{1+o(1)\}$ about a term of the boundary order, with $\kappa_J$ as in Theorem~\ref{thm:main1}, and at most
$n/(2\sigma_\epsilon^4)$ about the noise variance. Since information limits precision, no estimator of a term of the boundary order, on any design, can have mean squared error below
$2\beta/(d\kappa_J\log n)$, the inverse of this bound, uniformly near the truth.
\item \emph{The noise variance.} On every design it is learned as well as if the measurement errors were observed directly, with information $n/(2\sigma_\epsilon^4)\{1+o(1)\}$. With the smoothness known, estimating
it does not affect the jet terms whose information is as large as the model allows, nor do they affect it.
\item \emph{Designs without large gaps.} With the smoothness known, on designs without large gaps the information about every jet term is as large as the model allows. At the boundary order this holds on a
wider class of designs, also when the other coordinates and the noise variance are estimated.
\end{enumerate}
\item \emph{Efficiency: known smoothness.} When the information is as large as the model allows, no estimator of the jet and the noise variance does better than the bound of Theorem~\ref{thm:efficiency}, whatever the value of the
nuisance, and the one-step estimator attains it. So does maximum likelihood, with the nuisance fixed or maximised jointly, when the likelihood has no distant near-maximisers.
\item \emph{Efficiency: unknown smoothness.} On designs without large gaps, and for models that include the Mat\'ern family in every dimension, (a)(iii) and~(b) hold with the smoothness estimated, for the leading term
taken at the noise frequency. In particular, maximum likelihood over all parameters jointly, the nuisance and the noise variance included, is efficient.
\end{enumerate}
\end{theorem}

\noindent\emph{Precise conditions and proof.} Section~\ref{S-sec:outline-thm4} of the Supplementary Material.

\noindent For the isotropic Mat\'ern model with a nugget, $\log\phi$ is therefore learned at rate $n^{-d/(4\beta)}$, the rate found by \citet{ChenSimpsonYing2000} for the Ornstein--Uhlenbeck process and by
\citet{TangZhangBanerjee2021} on grids in $d\le3$; in $d=4$ the bound for $\alpha^2$ is larger by the factor $\beta/2$ than without noise. On the designs of \citet{QaqishBanerjeeLi2026b}, with Gaussian errors, the
theorem adds local asymptotic normality, the efficiency bound and efficient estimators (Section~\ref{S-sec:complements}).

\paragraph{Summary of Theorem~\ref{thm:main4} (regular grids, with measurement error)} As is the case in Theorem~\ref{thm:main2}, we show that on a grid the information has an explicit form:
it is approximated by the Whittle information of the noisy data, whose folded spectral density is $f_h+\sigma_\epsilon^2(h/2\pi)^d$. With Theorems~\ref{thm:efficiency} and~\ref{thm:part2}, this gives the asymptotic variances explicitly. We write $\tilde I^\epsilon_h$ for this Whittle information, defined as in Section~\ref{sec:part1}
with the noisy folded density and the noise variance as a coordinate, and require it to satisfy the same growth and nondegeneracy condition, with the bound of the second condition of Section~\ref{sec:setting} multiplied by the fraction of signal in the noisy density.

\begin{theorem}[Regular grids, with measurement error]\label{thm:main4}\label{thm:gridnoise}
Let the data on the grid carry measurement error, with the smoothness known and no nuisance, under the conditions of Theorem~\ref{thm:main2} with $\tilde I^\epsilon_h$ in place of $\tilde I_h$.
Theorems~\ref{thm:efficiency} and~\ref{thm:part2} apply. In addition, as $h\to0$, the Whittle information $\tilde I^\epsilon_h$ approximates the Fisher information of the grid data. Therefore the asymptotic variances can be computed explicitly. The leading term of the jet has information of order $N_n^d\asymp n^{d/(2\beta)}$, a
coordinate of the boundary order of order $\log n$, and the noise variance $n/(2\sigma_\epsilon^4)\{1+o(1)\}$.
\end{theorem}
\noindent\emph{Precise conditions and proof.} Section~\ref{S-sec:outline-thm5} of the Supplementary Material.

\noindent For example, for the Ornstein--Uhlenbeck process with the range known, observed at $n$ equally spaced points of $[0,1]$, $n^{1/4}(\hat\phi-\phi)$ has
asymptotic variance $2^{5/2}\sigma_\epsilon\phi^{3/2}$, the constant of \citet{ChenSimpsonYing2000} (Section~\ref{S-sec:comp-part2}).
\section{Application to daily temperature}\label{sec:application}
We use a year of daily station temperatures to see which predictions of the theory are visible in real data. The analysis has three parts. First, we fit the Mat\'ern model with a nugget and, with the
parameters estimated, simulate Gaussian data from the fitted model on the same station layouts. We therefore have a simulation study with known truth at the sample sizes and designs of the data, which
shows what is learned and what is not, separately from the effects of the data. In the same part, we also analyse the real data as a diagnostic of the fitted model. Second, to compare maximum likelihood with the spectral moment
estimator in the setting where the theory covers both, we simulate from the fitted model with the nugget set to zero. Third, we fit to the observed temperatures other models with the same jet but different
lower-order terms: two mixtures of Mat\'ern covariances and, with the smoothness unknown, the Mat\'ern and the generalised Cauchy model. The aim is not to find the best-fitting model, but to check that what is
learned does not depend on the choice of model.
Controlled simulations on grids, without measurement error and with unknown smoothness, are in Section~\ref{S-sec:numerics} of the Supplementary Material.

\paragraph{Data and design} We use the daily maximum temperature in 2024 from the Global Historical Climatology Network-Daily database \citep{Menne2012}, at stations read in the
morning, so that all record the same 24-hour window, in a flat rectangle of $940\times1720$~km on the central plains of the United States, within one time zone. We subtract a station
climatology fitted to 2014--2023 and remove erroneous stations and $1.2\%$ of the remaining readings; about $587$ irregularly placed stations remain per day (between $550$ and $611$, as not every station reports every day). Each of the $366$ days is a replicate with its own parameters, and within a day a random
ordering of the stations gives nested designs with fractions $1/16$, $1/8$, $1/4$, $1/2$ and $1$ of them ($n\approx37$ to $587$): a fixed region observed ever more densely. On each design we fit by REML
a linear mean and a Mat\'ern covariance with a nugget, with $\nu$ fixed at $1$, close to its estimates on these data. The nugget ($\hat\sigma_\epsilon^2\approx0.5\,^\circ$C$^2$) hides the field at
the highest frequencies the stations sample. We are therefore in the setting of Theorem~\ref{thm:main3}, measurement error on an irregular design. The only jet term is $\log\phi$, the noise variance $\sigma_\epsilon^2$ is estimated with it, the range is a nuisance, and the variance of
$\log\hat\phi$ is asymptotically of order $n^{-d/(2\beta)}=n^{-1/2}$.

\begin{figure}[htbp]
\centering\includegraphics[width=\textwidth]{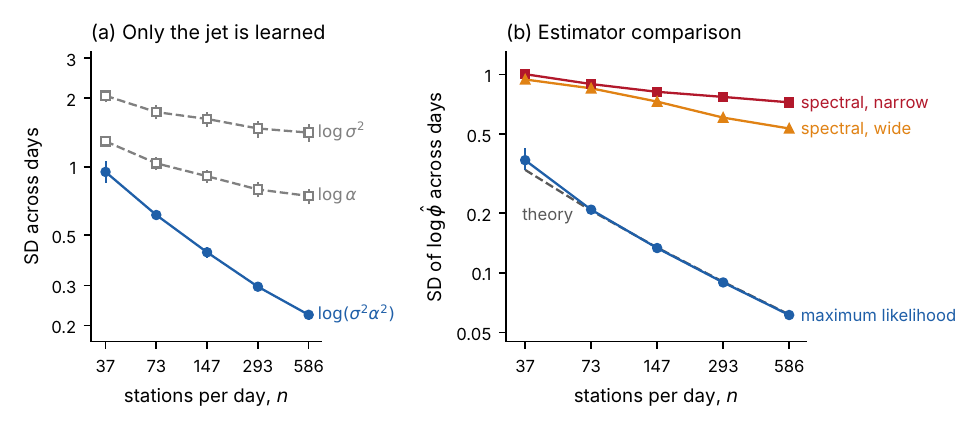}
\caption{Daily maximum temperature, 366 days of 2024; simulations are on the real station layouts; $\phi=\sigma^2\alpha^2$ ($\nu=1$). (a) SD across days of the error (estimate minus that day's true value) of the maximum likelihood
estimates of $\log\sigma^2$, $\log\alpha$ and $\log\phi$, pooling four simulated realisations per day. (b) SD across days of the error of $\log\hat\phi$ in the simulation without measurement error, for maximum likelihood, the spectral moment estimator on a narrow and on a wide band of frequencies (`spectral, narrow' and `spectral, wide'), and its exact standard error from the theory (dashed). Bars are $95\%$ bootstrap intervals over days.}\label{fig:temp}
\end{figure}

\paragraph{Part 1: infill asymptotics for the Mat\'ern model} For each day we estimate the parameters, simulate four independent realisations with these parameters, and analyse them exactly as the real data. In this setting the theory predicts that only $\log\phi=\log(\sigma^2\alpha^2)$ is learned, while estimating the range leads to a random limit, not to the
true value. Because the estimates of $\log\phi$ and of the range are asymptotically independent, and $\log\hat\sigma^2=\log\hat\phi-2\log\hat\alpha$, the errors of $\log\hat\sigma^2$ and $\log\hat\alpha$ must be negatively correlated, with a correlation
tending to $-1$ asymptotically. We observe this in the simulation: on every design, the correlation computed from the standard deviations of the errors of $\log\hat\phi$ and $\log\hat\alpha$,
treating these as independent, matches the observed one, from $-0.94$ with the fewest stations to $-0.99$ with all of them. The error of $\log\hat\phi$ keeps shrinking as stations are added, while those of $\log\hat\alpha$ and
$\log\hat\sigma^2$ level off (Figure~\ref{fig:temp}(a)), and the real data show the same pattern. In practice, this study implies that $\log\hat\phi$ should be
reported with its interval, and $\hat\sigma^2$ and $\hat\alpha$ not separately.

The analysis above used simulated data, where the truth is known. On the real data it is not, but the model still predicts how much the estimate of $\log\phi$ should change
when stations are removed, and if the model is correct the observed changes match this prediction, as they do in the simulation. A discrepancy indicates that the model is misspecified. On the real data the changes
are about $1.3$ times larger than predicted, so the assumption of a stationary Mat\'ern field is not quite supported by the data: as one would expect, stationarity is not tenable over so large a domain (details in Section~\ref{S-sec:comp-application} of the Supplementary Material).

\paragraph{Part 2: maximum likelihood against the spectral moment estimator} Corollary~\ref{cor:closedform}, with its extension to irregular designs in Section~\ref{sec:closedformgrid}, predicts that the spectral moment estimator of
\citet{Castruccio2026} is less efficient than maximum likelihood, and increasingly so as $n$ grows. The spectral moment estimator assumes no measurement error, so we verify the corollary on fields simulated as above but with the nugget set to zero, on the same
stations and designs, on two bands of frequencies: a narrow band, as close to that of the corollary as these sample sizes allow, and a wide band set by the station spacing. The prediction holds (Figure~\ref{fig:temp}(b)):
from about $70$ stations on, the standard deviation of maximum likelihood is very close to the standard error predicted by the theory, while the standard deviation of the spectral moment estimator decreases only slowly, so that the ratio of the two grows with $n$, as the corollary predicts. With measurement error, outside the corollary, the gap is smaller but also grows with $n$, in the simulation and
in the real data alike (Section~\ref{S-sec:comp-application} of the Supplementary Material).

\paragraph{Part 3: same jet, different models} The theory is not specific to the Mat\'ern model: asymptotically, models that share the jet learn it equally well, whatever their lower-order terms. To check this, on the same days and designs we also fit
other models with the same jet as the Mat\'ern model: two mixtures of Mat\'ern covariances and, with the smoothness unknown, the generalised Cauchy model \citep{GneitingSchlather2004}, compared with the Mat\'ern model with the smoothness unknown. The models fit the data equally well: their maximised log-likelihoods differ from the Mat\'ern by less than one unit on most days, and they predict left-out stations equally well (Table~\ref{S-tab:tempmodels} of the Supplementary Material). Their estimates agree where the theory says they should: the smoothness and the leading term of the jet agree across models, typically within one standard error, whereas the fitted ranges differ by a factor of up to four. On some days the models differ by more than their standard errors suggest, because with measurement error the leading term of the jet is learned slowly (Theorem~\ref{thm:main3}).

\paragraph{Practical recommendations} Fit all parameters jointly by maximum likelihood and report only the parameters that can be learned from the jet (for the Mat\'ern model in $d\le3$, $\log\phi$), with confidence intervals from the exact Fisher information, computed with the range estimated jointly: at these sample sizes this matches the observed variability, while the asymptotic variance and the information with the range fixed are too small (Section~\ref{S-sec:comp-application} of the Supplementary Material). The range, or the variance and the range separately, should not be reported with an interval. When maximum likelihood is too costly, one or two Fisher-scoring steps from the spectral moment estimator suffice on a grid without measurement error. The intervals rely on the model, so its fit should be checked on the data, as above.
\section{Discussion}\label{sec:discussion}
We have developed a unified theory of efficient estimation for stationary Gaussian random fields under infill asymptotics. Building on the representation of the estimable parameters through the jet, our framework shows that maximum likelihood is asymptotically efficient for every parameter that can be estimated, gives the rates on every design and the asymptotic variances explicitly on grids, with and without measurement error, and contains a large part of the earlier results as special cases. The theory has direct practical implications: fitting all parameters jointly by maximum likelihood, as is common in practice, is efficient, but only the microergodic parameters derived from the jet terms are learned. One should report these ($\log\phi$ for the Mat\'ern model in $d\le3$) with confidence intervals from the exact Fisher information, and not the variance and the range separately.

The theory covers stationary Gaussian fields whose spectral density has a power-law expansion at high frequencies. We therefore exclude three special kinds of models. For separable models, such as the product
of Ornstein--Uhlenbeck processes of \citet{Ying1993}, the spectral density decays like $|\omega|^{-2}$ along the axes and faster elsewhere, so it does not decay like the same power in every direction, as the theory requires. The same condition fails for spectral densities that decay faster than any power, such as that of the Gaussian covariance, and for smoothness
that depends on the direction. Spectral densities with oscillating terms in their high-frequency expansion, such as the generalised Wendland family, are covered only above an explicit threshold on the smoothness.

Outside stationary Gaussian fields a different theory is needed. Non-stationary fields, which are common in applications, call for a jet that varies with location, so that identification and information become local quantities. Non-Gaussian data call for a central limit theorem for the score that the Gaussian structure used here does not provide; with non-Gaussian errors from a class that contains the Gaussian law, such as the sub-Gaussian errors of \citet{QaqishBanerjeeLi2026b}, our lower bounds still apply, but the efficiency of the Gaussian quasi-likelihood is outside the theory.
\section*{Data Availability Statement}
The data analysed in Section~\ref{sec:application} are from the Global Historical Climatology Network-Daily database \citep{Menne2012} of the NOAA National Centers for Environmental Information,
which is in the public domain (\url{https://www.ncei.noaa.gov/pub/data/ghcn/daily/}, doi:10.7289/V5D21VHZ); we used version 3.35-upd-2026120918, downloaded on 10 December 2026. The database is updated daily,
including past values, so a later download can differ slightly. The script that downloads the data and records their version and checksums, the code of the analysis, the code of all simulations and
numerical checks, and the Lean verification of the results, with a table of what is verified and how, which any reader can rebuild and re-check, are in the public repository of the paper,
\url{https://github.com/stefanocastruccio/26.Castruccio.MLEjets}.
\section*{Acknowledgements}
I thank Noel Cressie and Michael Stein for helpful comments and pointers to the literature.

\paragraph{Use of artificial intelligence tools} This paper was prepared with the assistance of an artificial intelligence system (Claude, developed by
Anthropic), which was used in developing the proofs, the text and the code under the author's direction. The author posed the research questions, chose the structure
and scope of the results, and reviewed the work throughout; the results were checked independently and numerically. The proofs were also verified with the Lean proof assistant; the repository documents the extent of the formal verification. The author takes full responsibility for the content
of the paper.

\bibliographystyle{plainnat}
\bibliography{refs}

\clearpage
\begin{center}
{\Large\bfseries Supplementary Material}\\[6pt]
{\large Efficient estimation for Gaussian fields under infill asymptotics:  a unified theory}\\[6pt]
Stefano Castruccio
\end{center}
\label{arxiv:suppstart}
\noindent This supplement states the tools behind the proofs and the results of the main paper with their exact hypotheses, and proves the four
main theorems from the tools. Its sections,
results, equations and tables are numbered with the prefix S; references with the prefix F are to the complete supplement, with all proofs and
numerical checks, which is available at \url{https://github.com/stefanocastruccio/26.Castruccio.MLEjets}. The references are listed at the end of the main paper.

\setcounter{section}{0}\setcounter{equation}{0}\setcounter{table}{0}\setcounter{figure}{0}\setcounter{theorem}{0}\setcounter{proposition}{0}\setcounter{lemma}{0}\setcounter{corollary}{0}\setcounter{conjecture}{0}\setcounter{assumption}{0}\setcounter{remark}{0}\setcounter{example}{0}
\renewcommand{\thesection}{S\arabic{section}}
\renewcommand{\theequation}{S\arabic{equation}}
\renewcommand{\thetable}{S\arabic{table}}
\renewcommand{\thefigure}{S\arabic{figure}}
\renewcommand{\thetheorem}{S\arabic{theorem}}
\renewcommand{\theproposition}{S\arabic{proposition}}
\renewcommand{\thelemma}{S\arabic{lemma}}
\renewcommand{\thecorollary}{S\arabic{corollary}}
\renewcommand{\theconjecture}{S\arabic{conjecture}}
\renewcommand{\theassumption}{S\arabic{assumption}}
\renewcommand{\theremark}{S\arabic{remark}}
\renewcommand{\theexample}{S\arabic{example}}
\section{Guide to the supplementary material}\label{S-sec:guide}
\paragraph{Three levels} The main text states the results, explains why they matter and says where each is proved: after each theorem and corollary it points to Section~\ref{S-sec:outlines} of this supplement, which outlines the proof and says where the complete proof is. The journal supplement states, with their exact hypotheses, the
five tools on which all proofs rest and their application to general designs, regular grids, measurement error, an unknown mean, posterior distributions and
misspecification. It states the efficiency theorem of the main text (Theorem~\ref{thm:efficiency}) as the likelihood theorem of Section~\ref{S-sec:toollik}, and proves the four case theorems from the tools: Sections~\ref{S-sec:designs}, \ref{S-sec:pc-grids} and~\ref{S-sec:nugget} contain these proofs. The proofs of
the tools themselves (Sections~\ref{S-sec:tooltrace}--\ref{S-sec:toolfar}) and of the results on an unknown mean, posterior distributions and misspecification (Sections~\ref{S-sec:remlbvm}--\ref{S-sec:semipar}) are replaced by
pointers to the sections of the complete supplement that contain them, and remarks, examples and numerical discussion are left to the complete supplement. The \emph{complete supplement} (\texttt{supplement\_full.pdf}, available in the public repository of the paper,
\url{https://github.com/stefanocastruccio/26.Castruccio.MLEjets}) contains, in addition, these proofs, the remarks and examples, and all numerical checks;
its sections, results and equations are numbered with the prefix F, and references to it carry that prefix.

\paragraph{The five tools} The same arguments recur for grids, for general designs and with measurement error. Each is stated once, with its
hypotheses listed, and proved once.
\begin{enumerate}
\item \emph{The trace representation} (Section~\ref{S-sec:tooltrace}). The observations span an $n$-dimensional subspace $V$ of a Hilbert space
$\mathcal H$ ($L^2(f_0)$, or $L^2(f_0)\oplus\ell^2$ with measurement error); covariances become compressions $\Pi G\Pi$ of multiplication operators, the
Fisher information a trace, and the likelihood ratio a Gaussian quadratic form. The spectral measure $\mu$ of the design, with density the
Christoffel function times $f_0$, controls every trace; a Landau-type bound shows that this density is at most $(1+\varepsilon)|D|(2\pi)^{-d}$ at high
frequencies, for every design.
\item \emph{Test vectors} (Section~\ref{S-sec:tooltest}). A single lemma turns approximately orthonormal vectors in $V$, concentrated near
frequencies $k$, into a lower bound on the information. Four constructions supply such vectors: tapered exponentials on grids, local polynomial
reproduction on designs without large gaps, a band-$L^2$ estimate on quasi-uniform designs, and small-weight reproduction on locally regular and
random designs.
\item \emph{Identifiability} (Section~\ref{S-sec:toolkl}). A lower bound on the Kullback--Leibler divergence, from test vectors in signal directions and
from the noise directions of $V$; one proposition reduces every identifiability bound to a band lower bound and a test-vector inequality.
\item \emph{The likelihood theorem} (Section~\ref{S-sec:toollik}). From a short list of facts about $\Pi$ and the multiplication operators (two-sided
bounds, small operator norms on the local scale, Hilbert--Schmidt bounds through $\mu$, normalisation, low frequencies) and an identifiability
bound, it proves local asymptotic normality, the minimax bound, stability in the nuisance and contiguity, the one-step estimator, maximum
likelihood with the nuisance fixed or maximised, REML and profile likelihood, and the Bernstein--von Mises theorem; and, for designs dense in $D$,
the statements about the field on $D$. Theorem~\ref{thm:efficiency} of the main text is this theorem with the norming $\diag(I_n)^{-1/2}$ (Section~\ref{S-sec:lk-mainthm} gives the correspondence of its conditions and parts). One verification theorem derives these facts from pointwise bounds on the symbols and the norming, in every setting.
\item \emph{The far region} (Section~\ref{S-sec:toolfar}). With the smoothness unknown, the likelihood ratio is unbounded far from the true smoothness;
brackets, a sparse statistic and a Hellinger affinity bound show that the likelihood there is smaller than at the truth, on grids, on quasi-uniform
designs and with measurement error. One theorem combines this with the likelihood theorem on the near region, for maximum likelihood, REML and profile
likelihood and the posterior.
\end{enumerate}

\paragraph{Applications} Each application states its results with their exact assumptions, verifies the hypotheses of the tools, and plugs in.
They follow the order of the main text, first without and then with measurement error. The main text is organised around one efficiency theorem, Theorem~\ref{thm:efficiency}, and four case theorems, each of which verifies its conditions and computes the limit information: Theorem~\ref{thm:main1} (any design) and Theorem~\ref{thm:main2} (regular grids) without measurement error, Theorem~\ref{thm:main3} (any design) and Theorem~\ref{thm:main4} (regular grids) with it; every other result is a corollary of one of them. The main text states two corollaries, on the Mat\'ern model and the spectral moment estimator on grids (Corollaries~\ref{cor:matern} and~\ref{cor:closedform}); the others, which it describes in words, are stated here with their exact hypotheses (Corollaries~\ref{S-cor:verify}, \ref{S-cor:field}, \ref{S-cor:reml}, \ref{S-thm:bvm}, \ref{S-thm:semipar} and~\ref{S-cor:quad}), as are the global conditions for maximum likelihood on grids (Section~\ref{S-sec:gridglobal}). Without measurement error, Section~\ref{S-sec:designs} proves Theorem~\ref{thm:main1}: information bounds (part~(a)), the conditions of Theorem~\ref{thm:efficiency} for general designs (part~(b)), the statements about the field on $D$ (Corollary~\ref{S-cor:field}), the designs and models covered (Corollary~\ref{S-cor:verify}), periodic
designs, quasi-uniform designs (part~(c) and Corollary~\ref{S-cor:verify}(d)), and the comparison with the quadrature version of the spectral moment estimator on random designs (Corollary~\ref{S-cor:quad}); Section~\ref{S-sec:pc-grids} proves
Theorem~\ref{thm:main2} and the comparison with the spectral moment estimator on grids (Corollary~\ref{cor:closedform}). With measurement error, Section~\ref{S-sec:nugget} proves Theorems~\ref{thm:main3} and~\ref{thm:main4}, and bounds the constants off the grid by the local density of the design (Proposition~\ref{S-prop:density}).
For both, Section~\ref{S-sec:remlbvm} treats an unknown mean and posterior distributions, and Section~\ref{S-sec:semipar} misspecification beyond the jet. Section~\ref{S-sec:coverage} lists earlier results, with the theorem of this paper that contains each of them or the hypothesis that fails. Section~\ref{S-sec:numerics} contains the simulation study (without measurement error, with unknown smoothness and with the range estimated) and the practical guidance that the main text shortens, Section~\ref{S-sec:num:more} two further numerical studies that it summarises in one sentence each, and Section~\ref{S-sec:complements} gives in full the passages that the main text shortens (explanations of the conditions, comments on the results, practical meaning and the discussion of the scope of the theory). Section~F18 contains exact information computations and simulation tables.

\paragraph{How the paper was prepared} The use of artificial intelligence tools is described in the Acknowledgements of the main text.

\section{Notation and detailed setting}\label{S-sec:setting}
\subsection{Data and notation}
Let $D\subset\R^d$ be bounded, with nonempty interior and $|\partial D|=0$. For $h\in(0,1]$ the data are $Y(t)$, $t\in G_h=h\Z^d\cap D$,
where $Y$ is a real stationary Gaussian field with mean zero and covariance $K_\theta(x)=\int e^{i\omega\cdot x}f_\theta(\omega)\,d\omega$,
$\theta\in\Theta\subset\R^p$. Write $n=\#G_h$, so $nh^d\to|D|$. Let $\Sigma_\theta=(K_\theta(t-s))_{t,s\in G_h}$ and, for an integrable even
function $g$, $\Sigma[g]=(K_g(t-s))_{t,s}$ with $K_g(x)=\int e^{i\omega\cdot x}g(\omega)\,d\omega$.

Let $C_h=[-\pi/h,\pi/h)^d$ and $\Lambda_h^*=(2\pi/h)\Z^d$. The \emph{folding} of $g$ is $g_h(\omega)=\sum_{q\in\Z^d}g(\omega+2\pi q/h)$; it
is $\Lambda_h^*$-periodic. For $a\in\C^{G_h}$ put $\hat a(\omega)=\sum_ta_te^{-i\omega\cdot t}$. Then, for $a,b\in\C^{G_h}$,
\begin{equation}\label{S-eq:form}
b^*\Sigma[g]a=\sum_{s,t}\bar b_sa_t\int e^{i\omega\cdot(s-t)}g(\omega)\,d\omega=\int_{\R^d}g\,\hat a\,\overline{\hat b}\,d\omega=\int_{C_h}g_h\,\hat a\,\overline{\hat b}\,d\omega .
\end{equation}
Since $C_h$ is the Voronoi cell of $0$ in $\Lambda_h^*$, $\dist(\omega,\Lambda_h^*)=|[\omega]|$, where $[\omega]$ is the representative of
$\omega$ in $C_h$. For $\gamma\ge0$ we use the periodic envelopes
\[
m_\gamma(\omega)=(1+\dist(\omega,\Lambda_h^*))^{-\gamma},\qquad\text{so }m_\gamma(\omega)=(1+|\omega|)^{-\gamma}\text{ on }C_h .
\]
Since $\dist(\cdot,\Lambda_h^*)$ is $1$-Lipschitz, $m_\gamma(\omega+\xi)\le(1+|\xi|)^\gamma m_\gamma(\omega)$ for all $\omega,\xi$. We also
write $w_\gamma(\omega)=(1+|\omega|)^{-\gamma}$ for the non-periodic envelope on $\R^d$; $w_\gamma=m_\gamma$ on $C_h$. As in the main text, $c$ and $C$ denote positive constants that may change from one occurrence to the next; $|B_1|$ and $|S^{d-1}|$ are the volume of the unit ball and the area of the unit sphere of $\R^d$. For operators on a
Hilbert space, $\langle A,B\rangle_\HS=\tr(B^*A)$.
Throughout, $D$ is also assumed to be contained in the closure of its interior; this is used in the statements about the field on $D$ (Sections~\ref{S-sec:lk-field}, \ref{S-sec:gdconditional} and~\ref{S-sec:nuisance}).

\subsection{The assumptions of the main text}\label{S-sec:mainass}
Section~\ref{sec:setting} of the main text summarises these assumptions in words. We write $T_n\subset D$ for the design, the set of the $n$ observation points. Assumptions~\ref{S-ass:ellip} and~\ref{S-ass:score} concern the model, Assumption~\ref{S-ass:design} the design, and Assumptions~\ref{S-ass:info} and~\ref{S-ass:ident} the model and the design together, through the information and the likelihood of the data; Assumptions~\ref{S-ass:infoeps} and~\ref{S-ass:identeps} are the versions of the last two with measurement error (Part~II of the main text).

\begin{assumption}[Power-law decay]\label{S-ass:ellip}
$\beta_0>d/2$, the spectral densities are even and continuous, and $c(1+|\omega|)^{-2\beta_0}\le f_{\tjetz,\tremz}(\omega)\le C(1+|\omega|)^{-2\beta_0}$.
\end{assumption}
\noindent The spectral density decays like the same power of $|\omega|$ in every direction.

\begin{assumption}[Score bounds]\label{S-ass:score}
\begin{enumerate}[label=(\alph*),ref=\theassumption(\alph*)]
\item\label{S-ass:scorebounds} On $U\times H'$, where $U$ is a convex neighbourhood of $\tjetz$ and $H'$ an open convex set containing the set $H$ of nuisance values considered,
$\log f$ is twice continuously differentiable in the parameters, with
$|\partial_{\theta_j}\log f|\le Cw_{\gamma_j}$, $|\partial_\beta\log f+\log(1+|\omega|^2)|\le C$, $|\partial_{\trem}\log f|\le Cw_{\gamma'}$, and second derivatives bounded by
$C w_aw_b$, where $w_a=w_{\gamma_j}$ for $a=\theta_j$ and $w_a=1$ for $\tau$ and $\beta$ (by $Cw_{\gamma'}$ for $\partial_{\trem}^2$). At $\tjetz$ and every $\trem\in H$, these functions are also differentiable in $\omega$, with gradients smaller by the factor
$w_1$. At every $\trem\in H$, Assumption~\ref{S-ass:ellip} holds with constants not depending on $\trem$.
\item\label{S-ass:regjet} The smoothness is known, there are no nuisance coordinates, $\log f$ varies slowly in frequency at the truth (its derivatives with respect to each coordinate of the frequency $\omega$ are at most $C/(1+|\omega|)$), and each jet coordinate $\theta_j$, of order $\gamma_j$, has score
symbol $s_j=\partial_{\theta_j}\log f$ with $s_j(\omega)^2\sim A_j|\omega|^{-2\gamma_j}$ as $|\omega|\to\infty$, where $A_j>0$. For the minimax bound of Theorem~\ref{thm:designs}, the gradient bound and the bounds
of~(a) hold with the same constants at every parameter value in a neighbourhood of the truth, not only at the truth.
\end{enumerate}
\end{assumption}
\noindent (a) Each coordinate changes $\log f$ at high frequencies by at most the amount its order allows; (b) for the information constants, by exactly that amount.

\begin{assumption}[Design]\label{S-ass:design}
For every compact set $K$ in the interior of $D$, $\sup_{x\in K}\min_{t\in T_n}|x-t|\le n^{-1/d+o(1)}$.
\end{assumption}
\noindent The design has no large gaps: grids, jittered grids and, almost surely, independent uniform points qualify (Section~\ref{S-sec:quad}). Let $m_a$ be the envelope of the \emph{score symbol} $\partial_a\log f_\theta$ of
the coordinate $a$ ($m_a=w_{\gamma_j}$ for $\theta_j$, $1$ for $\tau$, and $1+|\log\{(1+|\omega|)n^{-1/d}\}|$ for $\beta$), and $\mu_T$ the measure on frequencies, of total mass $n$, defined in Section~\ref{S-sec:tooltrace}.

\begin{assumption}[Information of the right order]\label{S-ass:info}
For all large $n$ and every jet coordinate $a$, $I_{n,aa}\ge c\int_{|\omega|\le n^{1/d}}m_a^2\,d\omega$, and the smallest eigenvalue of $\Gamma_n=\Delta_nI_n\Delta_n$, where $I_n$ is the Fisher information about $\tjet$ and $\Delta_n=\diag(I_n)^{-1/2}$, is at least $c$. If the smoothness is unknown, moreover
$\int m_\beta^4\,d\mu_T\le Cn$ and the points of $T_n$ are at least $n^{-C}$ apart.
\end{assumption}
\noindent The information about each coordinate has the order allowed by the upper bound of Theorem~\ref{thm:designs} (for $\beta$, order $n$), and no coordinate is asymptotically a combination of the others;
the cases in which this is proved are listed in Corollary~\ref{S-cor:verify}; on grids it follows from Theorem~\ref{thm:main2}(a).

\begin{assumption}[Global identifiability]\label{S-ass:ident}
The parameter set is $\Theta\times H$, with $\Theta$ a compact box containing $\tjetz$ in its interior and $H$ a compact convex set with nonempty interior (or a single point). Assumptions~\ref{S-ass:ellip} and~\ref{S-ass:scorebounds}
hold uniformly on a neighbourhood of it, and the Kullback--Leibler divergence of the law of the data at $(\tjet,\tremz)$ from that at $(\tjetz,\tremz)$ is at least
$c|\Delta_n^{-1}(\tjet-\tjetz)|^2-C$ for $\tjet\in\Theta$ and all large $n$.
\end{assumption}
\noindent The likelihood has no distant near-maximisers.

With measurement error (Part~II of the main text), $N_n\asymp n^{1/(2\beta)}$ is the frequency at which the spectral density of the field falls to the level of the noise (Section~\ref{sec:part2}), $\tjetu{\epsilon}=(\tjet,\sigma_\epsilon^2)$, $I_n$ is the Fisher information about $\tjetu{\epsilon}$, and $m_a$ are the envelopes above, with $n^{1/d}$ replaced by $N_n$ in that of $\beta$.

\begin{assumption}[Growth and nondegeneracy on grids]\label{S-ass:nondeg}
Let $\tilde I_h$ be the Whittle information of Section~\ref{sec:part1}. Each diagonal entry of $\tilde I_h$ at the truth is at least a constant times the integral over $C_h$ of the square of the corresponding bound in
Assumption~\ref{S-ass:scorebounds}, and, with $\Delta_h=\diag(\tilde I_h)^{-1/2}$ for the jet coordinates, $\Delta_h\tilde I_h\Delta_h\to\Gamma$, positive definite.
\end{assumption}

\begin{assumption}[Information of the right order, with noise]\label{S-ass:infoeps}
For all large $n$ and every jet coordinate $a$, $I_{n,aa}\ge c\int_{|\omega|\le N_n}m_a^2\,d\omega$; $I_{n,\epsilon\epsilon}\ge cn$; and the smallest eigenvalue of $\Gamma_n=\Delta_nI_n\Delta_n$, $\Delta_n=\diag(I_n)^{-1/2}$, is at least
$c$.
\end{assumption}

\begin{assumption}[Global identifiability, with noise]\label{S-ass:identeps}
Assumption~\ref{S-ass:ident} holds for the law of the noisy data, with $\tjetu{\epsilon}$ in place of $\tjet$ and $\sigma_\epsilon^2$ in a compact subset of $(0,\infty)$.
\end{assumption}

\subsection{Coordinates}\label{S-sec:coords}
The submitted paper \citep{Castruccio2026} shows that the laws of the field on $D$ for two parameter values are equivalent when their
$d$-jets agree and mutually singular otherwise, and that the Fisher information of the field observed on $D$ is infinite exactly along
directions that move the jet. Accordingly, we write the parameter as $(\tjet,\trem)$, where $\tjet$ collects \emph{jet coordinates},
whose score symbols decay no faster than $|\omega|^{-d/2}$, and $\trem$ collects \emph{nuisance} coordinates, whose score symbols decay faster.
Section~\ref{S-sec:known} treats $\tjet$ with the smoothness known and no nuisance, Section~\ref{S-sec:unknown} adds the smoothness to
$\tjet$, and Section~\ref{S-sec:nuisance} adds $\trem$.

\subsection{Three assumption schemas}\label{S-sec:schemas}
The assumptions of the different settings are instances of three schemas, with the frequency scale $K$ of the setting ($K\asymp1/h$ on grids, with folded symbols on $C_h$; $K\asymp n^{1/d}$ on general and
quasi-uniform designs; $K\asymp N_n$ with measurement error) and, with the smoothness unknown, in coordinates centred at $K$. The centring point matters only up to a bounded factor: changing $\Lsc=\log K$ by a bounded amount (for example $\frac1d\log n$, $\log(1/h)$ on a grid, or $\log N_n$ with measurement error) is a bounded linear change of coordinates, which leaves the rates and the efficiency statements unchanged.
\begin{itemize}
\item[$\mathrm{REG}$] (\emph{Regularity}) On a neighbourhood of the parameter set, $c(1+|\omega|)^{-2\beta}\le f\le C(1+|\omega|)^{-2\beta}$ with $2\beta>d$, $\beta$ the smoothness of the parameter, and the
(log-)score bounds with envelopes $w_{\gamma_a}$ ($1+\log(1+|\omega|)$ for the smoothness) and their $\omega$-gradients with an extra factor $w_1$: Assumptions~\ref{S-ass:ellip} and~\ref{S-ass:scorebounds},
\ref{S-ass:A}--\ref{S-ass:B}, \ref{S-ass:E}--\ref{S-ass:F}, \ref{S-ass:H}, \ref{S-ass:L}(i)--(ii), \ref{S-ass:J}(i)--(ii), \ref{S-ass:K}(i), \ref{S-ass:nlbeta}(i), and, at the level of the trace framework, \ref{S-ass:tr-density}.
\item[$\mathrm{ND}_K$] (\emph{Nondegeneracy at scale $K$}) The score symbols are not much smaller than their envelopes up to $K$, and their normalised Gram matrix on $\{1\le|\omega|\le K\}$ (on grids, the
normalised Whittle information) has eigenvalues bounded away from zero: Assumptions~\ref{S-ass:nondeg}, \ref{S-ass:C}, \ref{S-ass:G}, \ref{S-gd-ass:boundary}, \ref{S-ass:L}(iii), \ref{S-ass:nlnondeg}, \ref{S-ass:nlbeta}(ii).
\item[$\mathrm{ID}_K$] (\emph{Identifiability at scale $K$}) $\int(f_{\tjet}/f_{\tjetz}-1)^2\ge cQ_K(\tjet)-C$ over the frequencies up to $K$ (on grids, of the folded ratio over $C_h$), $Q_K$ the squared
local parameter at scale $K$: Assumptions~\ref{S-ass:global}, \ref{S-ass:D}, \ref{S-ass:J}(iii), \ref{S-ass:L}(iv), \ref{S-ass:nlglobal}, and, near the true smoothness, \ref{S-ass:K}(iii), \ref{S-ass:nlbeta}(iv) and the last
sentence of \ref{S-ass:globalbeta}. With the smoothness unknown it comes with the separation on the band $\{K/2\le|\omega|\le K\}$ of Section~\ref{S-sec:far-settings} (Assumptions~\ref{S-ass:K}(ii), \ref{S-ass:nlbeta}(iii)).
\end{itemize}
$\mathrm{ND}_K$ gives the lower bounds on the information through Section~\ref{S-sec:tooltest}; $\mathrm{ID}_K$ gives the band part $B_n\ge c_1Q_n-C_1$ of hypothesis (ID1) of Proposition~\ref{S-prop:kl-ID},
while the test-vector inequality of (ID1) comes from $\mathrm{REG}$ and the constructions (Proposition~\ref{S-prop:kl-ID}(c), or Lemma~\ref{S-lem:pc-lower} on grids); and $\mathrm{REG}$ gives the remaining hypotheses of
Theorems~\ref{S-thm:lk-main} and~\ref{S-thm:far-U}.
\section{Proof outlines}\label{S-sec:outlines}
This section gives, in the order of the main text, the outline of the proof of each theorem and corollary of the main text; each outline says where the complete proof is.

\subsection{\texorpdfstring{Theorem~\ref{thm:efficiency} (efficiency)}{Theorem 1 (efficiency)}}\label{S-sec:outline-thm1}
Under (R2)--(R4) the log-likelihood is locally quadratic in the rescaled parameter $\Delta_n^{-1}(\tjet-\tjetz)$, with linear term given by the rescaled score
$Z_n$, approximately $\mathcal N(0,\Gamma_n)$, and quadratic term given by $\Gamma_n$ (local asymptotic normality). The H\'ajek--Le~Cam theory then gives the bound of~(a), and the estimators of~(b) and~(c) are
asymptotically equivalent to the efficient one, whose rescaled error is $\Gamma_n^{-1}Z_n$. The precise statements are Theorem~\ref{S-thm:lk-main}(a)--(e) with $\Delta=\Delta_n$, and Section~\ref{S-sec:lk-mainthm}
matches them with the parts of the theorem. If $\Gamma_n$ does not converge, its eigenvalues stay in a compact subset of $(0,\infty)$ by (R4), and the theorem holds along every subsequence on which it converges.

\subsection{\texorpdfstring{Theorem~\ref{thm:main1} (any design)}{Theorem 2 (any design)}}\label{S-sec:outline-thm2}
\emph{Centring.} At high frequencies $\log f_\theta(\omega)\approx\tau-2\beta\log|\omega|$, and the data carry information mainly at frequencies near the sampling rate
$n^{1/d}$, where $\log|\omega|$ is close to $\Lsc=\frac1d\log n$. Raising $\beta$ therefore lowers the spectral density by almost the same amount at every frequency the data see,
as lowering $\tau$ does, so the estimates of $\tau$ and $\beta$ are almost perfectly correlated. The centred coordinate $\tau^{\mathrm c}=\tau-2(\beta-\beta_0)\Lsc$, the level of the
spectral density at the sampling rate, is not confounded with $\beta$ (with measurement error, $\Lsc=\log N_n$; on a grid, $\Lsc=\log(1/h)$; Section~\ref{S-sec:setting}).

The information is a trace of products of multiplication operators by the score symbols, compressed to the span of the data (Section~\ref{S-sec:tooltrace}). In~(a) it is bounded above
by Bessel's inequality and a Christoffel-function bound on the spectral measure of the design (Theorem~\ref{S-gd-thm:bound} and Corollaries~\ref{S-gd-cor:rates} and~\ref{S-gd-cor:minimax}), with
$\kappa_j=|D|A_j|S^{d-1}|\{(2\pi)^d/(|D||B_1|)\}^{1-2\gamma_j/d}/\{2(2\pi)^d(d-2\gamma_j)\}$ if $\gamma_j<d/2$ and $\kappa_J=|D|A_J|S^{d-1}|/\{2d(2\pi)^d\}$ if $\gamma_J=d/2$, and below by tapered test vectors on designs without large gaps (Theorem~\ref{S-gd-thm:lower} and
Corollary~\ref{S-gd-cor:intermediate}); the condition of~(ii) at the boundary order is that each other jet coordinate $\theta_k$ has order $\gamma_k<d/2$ with $\int_{|\omega|\le K}s_k^2\ge cK^{d-2\gamma_k}$, and that the normalised Gram matrix of
the constant $1$ and these score symbols in $L^2(\{1\le|\omega|\le K\})$ has eigenvalues bounded away from zero, and the resulting constant is the same for every such design (Corollary~\ref{S-gd-cor:universal}); (iii) is a van Trees argument on that upper bound. Parts~(b) and~(c) verify (R1)--(R6) of
Theorem~\ref{thm:efficiency} with $\Delta_n=\diag(I_n)^{-1/2}$ (Lemma~\ref{S-pa-lem:verify}, Section~\ref{S-sec:gdconditional}); with the smoothness unknown, $\Lsc=\frac1d\log n$, they hold on the near region
$|\beta-\beta_0|<C_0/\Lsc$, and on quasi-uniform designs the far region is excluded (Proposition~\ref{S-prop:qumle} and Corollary~\ref{S-cor:verify}(d); Section~\ref{S-sec:quasi}).
For designs dense in $D$, the score is asymptotically independent of the field on $D$, and the estimated nuisance converges to the maximisers of the field likelihood ratio (Corollary~\ref{S-cor:field}).

\subsection{\texorpdfstring{Theorem~\ref{thm:main2} (regular grids)}{Theorem 3 (regular grids)}}\label{S-sec:outline-thm3}
\emph{Setting.} On the grid we centre the leading coefficient at $\Lsc=\log(1/h)$. Under Assumption~\ref{S-ass:nondeg}, $\Delta_h$ is of
order $h^{d/2-\gamma_j}$ for $\theta_j$, $(\log(1/h))^{-1/2}$ if $\gamma_j=d/2$, and $h^{d/2}$ for $\tau$, $\tau^{\mathrm c}$ and $\beta$.
Maximum likelihood on grids (Theorem~\ref{thm:main1}(b) with the smoothness known; with it unknown, the paragraph after the theorem) needs a global condition: Assumption~\ref{S-ass:global} (the grid form of Assumption~\ref{S-ass:ident}) with the smoothness known, and
Assumption~\ref{S-ass:globalbeta} with it unknown, which adds a \emph{band condition}: at frequencies of order $1/h$ a change of the smoothness changes the shape of the spectral density, not only its level.

Section~\ref{S-sec:pc-grids} proves the theorem from the tools of Sections~\ref{S-sec:tooltrace}--\ref{S-sec:toolfar}, and Section~F10.7 checks the hypotheses and assembles
it. Part~(a) compares the trace form of the information with its Whittle approximation (Sections~F10.2.2, F10.3.1 and~\ref{S-sec:nuisance}). In~(b) the step with the Whittle information rests on the uniformity of Proposition~\ref{S-prop:uniform}, and for the spectral moment pilot the conditions are those of
\citet[Theorem~5(a)]{Castruccio2026} with known smoothness and of its Theorem~5(b) with unknown smoothness, and the pilot condition of Section~\ref{S-sec:onestep}, on the map from the basis coordinates
estimated in closed form to the jet coordinates. Maximum likelihood with the smoothness known, which is Theorem~\ref{thm:main1}(b) on grids, is proved in Sections~\ref{S-sec:known} and~\ref{S-sec:jointmle}, where Assumption~\ref{S-ass:global} gives Assumption~\ref{S-ass:ident} and the conditions of
Theorem~\ref{thm:efficiency}(c); maximum likelihood with the smoothness unknown, stated after the theorem, is proved in Section~\ref{S-sec:globalmle}, the maximisation being over $\Theta\times\{\tremu{*}\}$ or $\Theta\times H$ and the band condition excluding the region far from $\beta_0$.

\subsection{\texorpdfstring{Corollary~\ref{cor:matern} (Mat\'ern model on grids)}{Corollary 1 (Matern model on grids)}}\label{S-sec:outline-cor1}
Part~(a) is Theorem~\ref{thm:main2} with the range as a nuisance, (b) the Whittle information of the folded score symbol of $\alpha^2$, and~(c) Theorem~\ref{thm:main2}(a) with the
limit of Theorem~\ref{S-thm:gammaS}. The assumptions and constants are verified in Examples~F4, F5 and~F6 and Theorem~\ref{S-thm:gammaS}; the band condition in Lemma~\ref{S-lem:bandmatern}, for every $d$ and $\nu$. The one-step estimators of~(a) with $\nu$ unknown and of~(b) are Corollaries~\ref{S-cor:onestepdle3} and~\ref{S-cor:onestepmatern}.

\subsection{\texorpdfstring{Corollary~\ref{cor:closedform} (spectral moment estimator on grids)}{Corollary 2 (spectral moment estimator on grids)}}\label{S-sec:outline-cor2}
Part~(a) is proved for the linear jet model $f=\sum_j\mu_jb_j$ (Example~F3) and extends to the Mat\'ern range in $d=4$ by the delta method.
The spectral moment estimator and the hypotheses of its central limit theorem are those of \citet[Theorem~5]{Castruccio2026} (Theorem~5(b) if the smoothness is unknown); part~(a) also holds with $b_j=b_j(\cdot\,;\beta)$ when the smoothness is unknown.
Both variances are computed from the Whittle information $\tilde I_h$: in~(a) the variance of the spectral moment estimator is $1/\{\eff(\chi)\tilde I_{h,JJ}\}$ to first order and $\mu_J$ decouples from
the other coordinates (the corresponding entries of $\Gamma$ vanish), so the bound is $1/\tilde I_{h,JJ}$; in~(b) the estimator uses only the frequencies in the ball, a fraction of the cell $C_h$ (Section~F10.8).

\subsection{\texorpdfstring{Theorem~\ref{thm:main3} (any design, with measurement error)}{Theorem 4 (any design, with measurement error)}}\label{S-sec:outline-thm4}
Each noisy observation is represented in $L^2(f)\oplus\R^n$, where the tools of Part~I apply (Sections~\ref{S-sec:nuggetgeneral}--\ref{S-sec:nuggetbeta}). The bounds of~(a)(i)
come from the design-free bound $I_{n,aa}\le C\int_{|\omega|<R}s_a^2+\frac12\int_{|\omega|\ge R}s_a^2\min\{(1+\varepsilon)|D|/(2\pi)^d,\,nf/\sigma_\epsilon^2\}$, for every $\varepsilon>0$ and $R$ depending on $\varepsilon$ but
not on the design, and a van Trees argument (Section~\ref{S-sec:nuggetgeneral}); (a)(ii)--(iii) use tapered test vectors with noise components (Section~\ref{S-sec:nuggetlower}): designs with fill distance at most $Cn^{-1/d}$ on a
compact subset of $D^\circ$ with nonempty interior, locally regular designs (Proposition~\ref{S-prop:nlregular}), for which the conclusions hold conditionally on $T_n$ for almost every sequence of designs, and, for the boundary constant, designs
satisfying Assumption~\ref{S-ass:design}. Part~(b) verifies (R1)--(R6) with norming $\Delta_n=\diag(I_n)^{-1/2}$ and maximisation over $\Theta\times\{\tremu{*}\}$ or $\Theta\times H$ (Section~\ref{S-sec:nuggetlan}).
In~(c) the locally regular designs have degree $m$ with $2m+2+d>2(\beta_++1)$, $\beta_+$ the largest smoothness in the parameter set; the statements are those of Theorem~\ref{thm:efficiency}(a), of its part~(b) on the
one-step estimator, and, under Assumption~\ref{S-ass:design} with one boundary coordinate, of the sharp boundary constant (Proposition~\ref{S-prop:qucommute}); a bound far from $\beta_0$ replaces Assumption~\ref{S-ass:identeps}
(Section~\ref{S-sec:nuggetbeta}).

\subsection{\texorpdfstring{Theorem~\ref{thm:main4} (regular grids, with measurement error)}{Theorem 5 (regular grids, with measurement error)}}\label{S-sec:outline-thm5}
Section~\ref{S-sec:pb-grid}: the noisy grid data have the folded density $f_h+\sigma_\epsilon^2(h/2\pi)^d$, and the proof of Theorem~\ref{thm:main2}(a) applies to it. In
Assumption~\ref{S-ass:nondeg} for $\tilde I^\epsilon_h$ the envelopes of the jet coordinates are $w_{\gamma_a}\varphi_h$, where $\varphi_h=f_h/\{f_h+\sigma_\epsilon^2(h/2\pi)^d\}$ is the signal fraction of the noisy folded density, and
that of $\sigma_\epsilon^2$ is constant. Off the grid the constants for the leading coefficient and for intermediate orders are bracketed by Proposition~\ref{S-prop:density}, and exact for a uniform design density.
\section{The trace framework}\label{S-sec:tooltrace}
The likelihood depends on the parameter only through compressions $\Pi G\Pi$ of multiplication operators to the $n$-dimensional span $V$ of the observations
(Section~\ref{S-sec:tr-rep}), and information, likelihood ratio and divergence are traces of such compressions (Section~\ref{S-sec:tr-kl}). Bessel's inequality bounds these traces by
integrals against the spectral measure $\mu$ of the design, whose density is bounded by a quantitative Landau theorem for every design and every grid (Section~\ref{S-sec:christoffel});
Sections~\ref{S-sec:tr-compress}--\ref{S-sec:tr-fold} collect the resulting upper bounds. Lower bounds are in Section~\ref{S-sec:tooltest}.

\subsection{Representation}\label{S-sec:tr-rep}
\paragraph{General designs} Let $T=T_n=\{t_1,\dots,t_n\}\subset D$ be the locations and $f_0$ the true spectral density (positive, even, integrable). Without measurement error the locations are
distinct, $\mathcal H=L^2(f_0)$ (complex, $\langle\varphi,\psi\rangle=\int\varphi\bar\psi f_0$) and $v_k=e^{i\langle t_k,\cdot\rangle}$. With noise of (true) variance $\sigma_\epsilon^2>0$ the locations may repeat,
$\mathcal H=L^2(f_0)\oplus\ell^2(T_n)$, $\ell^2(T_n)=\C^n$, and $v_k=(e^{i\langle t_k,\cdot\rangle},\sigma_\epsilon e_k)$. Then $\langle v_k,v_l\rangle=K_0(t_k-t_l)+\sigma_\epsilon^2\delta_{kl}$ ($\sigma_\epsilon=0$ without noise), so the
Gram matrix of the $v_k$ is the covariance matrix $\Sigma_0$; the $v_k$ are independent (without noise, a nonzero trigonometric polynomial with distinct frequencies cannot vanish on a set of
positive measure). Let $V=\mathrm{span}\{v_k\}$, $\Pi$ the projection onto $V$, $\phi_i=\sum_k(\Sigma_0^{-1/2})_{ik}v_k$, and identify $Z=\Sigma_0^{-1/2}Y\sim\mathcal N(0,I_n)$ with $\sum_iZ_i\phi_i$.
For real, even $g$ with $\int g^2f_0<\infty$ and $c\in\R$, $G=g\oplus cI$ ($G=g$ without noise) acts by multiplication and $M[G]_{kl}=\langle Gv_k,v_l\rangle=\int e^{i\langle t_k-t_l,\omega\rangle}gf_0+c\sigma_\epsilon^2\delta_{kl}$
(real symmetric). At a parameter value $p$ (density $f_p$, noise variance $\sigma_\epsilon^2(p)$) the covariance matrix is $\Sigma_p=M[1+R_p]$, with
\[
R_p=r_p\oplus r_{\mathrm n},\qquad r_p=f_p/f_0-1,\qquad r_{\mathrm n}=\sigma_\epsilon^2(p)/\sigma_\epsilon^2-1
\]
(no $\oplus$ part without noise), and $E_p=\Pi R_p\Pi$. Multiplication operators commute.

\begin{lemma}[Representation]\label{S-lem:tr-rep}
\begin{enumerate}[label=(\alph*)]
\item $\Sigma_0^{-1/2}M[G]\Sigma_0^{-1/2}$ is the matrix of $\Pi G\Pi$ in the orthonormal basis $\phi$ of $V$; hence $\tr(\Sigma_0^{-1}M[G])=\tr(\Pi G\Pi)$,
$\tr(\Sigma_0^{-1}M[G]\Sigma_0^{-1}M[G'])=\tr(\Pi G\Pi G')$, and $\Sigma_p=\Sigma_0^{1/2}(I+E_p)\Sigma_0^{1/2}$ ($E_p$ also denoting its matrix).
\item If the $f_p$ near the truth are even, $p\mapsto f_p(\omega)$ is differentiable with $|\nabla_pf_p|\le F$ integrable, and $\int s_a^2f_0<\infty$ for $s_a=\partial_a\log f_p$ at the truth, the
Fisher information is
\begin{equation}\label{S-eq:infotrace}
I_{n,ab}=\tfrac12\tr(\Pi S_a\Pi S_b),
\end{equation}
with $S_a=s_a\oplus0$ for a coordinate of the spectral density and $S_\epsilon=0\oplus\sigma_\epsilon^{-2}I$ for the noise variance.
\end{enumerate}
\end{lemma}
\noindent\emph{Proof.} In Section~F4.1 of the complete supplement.

\paragraph{Grids}\label{S-sec:operator} For $T=G_h$, $V$ consists of $\Lambda_h^*$-periodic functions and $\int_{\R^d}g\varphi\bar\psi f_0=\int_{C_h}(gf_0)_h\varphi\bar\psi$ for periodic $\varphi,\psi$, so grid proofs
work on $C_h$ with folded symbols. Equivalently, let $F=f_{\theta,h}$ (or any positive even periodic $F$, e.g.\ $g_h=f_h+\sigma_\epsilon^2(h/2\pi)^d$ with noise), $\mathcal H=L^2(C_h,d\omega)$ and
$\Phi a=F^{1/2}\hat a$, $a\in\C^{G_h}$. By \eqref{S-eq:form}, $\Phi^*\Phi=\Sigma_\theta$, and $\Sigma[g]=\Phi^*S\Phi$ if $g_h=sF$ with $s$ real, bounded, periodic, $S$ multiplication by $s$.
$\Pi=\Phi\Sigma_\theta^{-1}\Phi^*$ projects onto $V=\{F^{1/2}\hat a\}$; its kernel is continuous, with diagonal the weighted Christoffel function
\begin{equation}\label{S-eq:christoffel}
\Pi(\omega,\omega)=\sup_{a\ne0}\frac{F(\omega)|\hat a(\omega)|^2}{\int_{C_h}F|\hat a|^2},\qquad \int_{C_h}\Pi(\omega,\omega)\,d\omega=n .
\end{equation}

\begin{lemma}\label{S-lem:trace}
For real, bounded, periodic $s,s'$ with $g_h=sF$, $g'_h=s'F$: $\tr(\Sigma_\theta^{-1}\Sigma[g]\Sigma_\theta^{-1}\Sigma[g'])=\tr(S\Pi S'\Pi)$ and $\tr(S\Pi S\Pi)=\|\Pi S\Pi\|_\HS^2\le\int_{C_h}s^2\Pi(\omega,\omega)\,d\omega$.
If $\partial_j\Sigma_\theta=\Sigma[\partial_jf_\theta]$ and $S_j$ is multiplication by $s_{\theta,j}=(\partial_jf_\theta)_h/f_{\theta,h}$, then $I_h(\theta)_{jk}=\frac12\tr(S_j\Pi S_k\Pi)$: \eqref{S-eq:infotrace} for grids.
\end{lemma}
\noindent\emph{Proof.} In Section~F4.1 of the complete supplement.

\subsection{Likelihood ratio and Kullback--Leibler divergence}\label{S-sec:tr-kl}
\begin{lemma}[Likelihood ratio and divergences]\label{S-lem:tr-kl}
Assume $\int f_p^2/f_0<\infty$ (for instance, $f_p/f_0$ bounded). Let $\lambda_1,\dots,\lambda_n>0$ be the eigenvalues of $I+E_p$, $N_p=E_p(I+E_p)^{-1}$, $\psi(x)=\log(1+x)-x/(1+x)$. Then
$\log(dP_p/dP_0)=\frac12\{Z^\top N_pZ-\tr N_p\}-\frac12\sum_i\psi(\lambda_i-1)$; the divergence of $P_0$ from $P_p$ is $\mathcal K(p)=\frac12\sum_i\psi(\lambda_i-1)=\frac12\sum_i(\log\lambda_i-1+\lambda_i^{-1})$, and
that of $P_p$ from $P_0$ is $\frac12\sum_i(\lambda_i-1-\log\lambda_i)$. If all $\lambda_i\in[c_0,C_0]$, both lie between $c\|E_p\|_\HS^2$ and $C\|E_p\|_\HS^2$, $c,C$ depending only on $c_0,C_0$, where
$\|E_p\|_\HS^2=\sum_i(\lambda_i-1)^2=\tr(\Pi R_p\Pi R_p)$. For real symmetric $N$, $\E(Z^\top NZ-\tr N)^2=2\|N\|_\HS^2$.
\end{lemma}
\noindent\emph{Proof.} In Section~F4.2 of the complete supplement.

\subsection{Christoffel functions and the spectral measure}\label{S-sec:christoffel}
With $(\phi_i)$ an orthonormal basis of $V$, the \emph{Christoffel function} and the \emph{spectral measure} of the design are $k(\omega)=\sup\{|w_1(\omega)|^2:w\in V,\|w\|\le1\}=\sum_i|\phi_{i,1}(\omega)|^2$
(by Cauchy--Schwarz, with equality for $c_i=\overline{\phi_{i,1}(\omega)}$) and $d\mu=kf_0\,d\omega$. Without noise we write $k_T,\mu_T$, and $k_T(\omega)=\sup_{p\ne0}|p(\omega)|^2/\int|p|^2f_0=e(\omega)^*\Sigma_0^{-1}e(\omega)$ over
$p=\sum_ta_te^{i\langle t,\cdot\rangle}$, $e(\omega)=(e^{i\langle t,\omega\rangle})_{t\in T}$. With noise we write $k^\epsilon_T,\mu^\epsilon_T$, and
$k^\epsilon_T(\omega)=\sup\{|\sum_kc_ke^{i\langle t_k,\omega\rangle}|^2:c^*\Sigma_fc+\sigma_\epsilon^2|c|^2\le1\}$, $\Sigma_f=\Sigma_0-\sigma_\epsilon^2I$.

\begin{assumption}[Spectral density]\label{S-ass:tr-density}
\begin{enumerate}[label=(\roman*)]
\item $f$ is positive, even and integrable, and $f(\omega)/f(\eta)\le C_f(1+|\omega-\eta|)^{M_f}$ for all $\omega,\eta$.
\item For every $R>0$, $\delta_R(\rho):=\sup\{f(\omega)/f(\omega+\zeta):|\omega|\ge\rho,|\zeta|\le R\}\to1$ as $\rho\to\infty$.
\item The $f_{\theta'}$, $\theta'$ near $\theta$, are even, $\theta\mapsto f_\theta(\omega)$ is differentiable near $\theta$ with $|\nabla_\theta f_{\theta'}|\le F$ integrable, and $\int s_v^2f<\infty$ for every direction $v$, $s_v=\partial_v\log f_\theta$.
\end{enumerate}
\end{assumption}
\noindent (i) holds if $c(1+|\omega|)^{-2\beta}\le f\le C(1+|\omega|)^{-2\beta}$, $2\beta>d$ ($M_f=2\beta$, Peetre's inequality), also with a bounded direction-dependent factor; (ii) holds if
$|\nabla\log f(\omega)|\to0$ as $|\omega|\to\infty$, e.g.\ if $|\nabla_\omega\log f|\le Cw_1$.

\begin{lemma}[Trace and Bessel]\label{S-gd-lem:bessel}
Let $\phi_i=(\phi_{i,1},\phi_{i,2})$ be an orthonormal basis of $V$ ($\phi_{i,2}=0$ without noise), and $G=g\oplus cI$ with $g$ real, even, $\int g^2f_0<\infty$.
\begin{enumerate}[label=(\alph*)]
\item $\mu(\R^d)=\sum_i\|\phi_{i,1}\|^2$ and $\sum_i\|\phi_{i,2}\|^2=\sigma_\epsilon^2\tr(\Sigma_0^{-1})\le n$; so $\mu_T(\R^d)=n$ and $\mu^\epsilon_T(\R^d)=n-\sigma_\epsilon^2\tr(\Sigma_0^{-1})=\tr(\Sigma_f\Sigma_0^{-1})$.
\item $\tr(\Pi G\Pi G)=\|\Pi G\Pi\|_\HS^2=\sum_{i,j}|\langle G\phi_i,\phi_j\rangle|^2\le\|G\Pi\|_\HS^2=\int g^2\,d\mu+c^2\sigma_\epsilon^2\tr(\Sigma_0^{-1})$, and $\tr(\Pi G\Pi)=\int g\,d\mu+c\sigma_\epsilon^2\tr(\Sigma_0^{-1})$.
\item Under Lemma~\ref{S-lem:tr-rep}(b) (e.g.\ Assumption~\ref{S-ass:tr-density}(iii)), $v^\top I_nv\le\frac12\int s_v^2\,d\mu$ for every direction $v$ of the spectral density coordinates, with equality if
$s_v$ is constant and there is no noise; and $I_{n,\epsilon\epsilon}=\frac12\tr(\Sigma_0^{-2})\le n/(2\sigma_\epsilon^4)$.
\end{enumerate}
\end{lemma}
\noindent\emph{Proof.} In Section~F4.3 of the complete supplement.

The next lemma is a quantitative Landau density theorem \citep{Landau1967}: for any locations in $D$, the density of $\mu$ is at most $(1+\varepsilon)|D|(2\pi)^{-d}$ at high frequencies.

\begin{lemma}[Christoffel function of the domain]\label{S-gd-lem:christ}
Let $F>0$ be measurable with $F(\omega)/F(\eta)\le C_F(1+|\omega-\eta|)^{M_F}$, and either (a) $T\subset D$ finite and $\|p\|_F^2=\int_{\R^d}|p|^2F$, or (b) $h\le1$, $T\subset G_h$, $F$
$\Lambda_h^*$-periodic and $\|p\|_F^2=\int_{C_h}|p|^2F$. Let $k_F(\omega)=\sup|p(\omega)|^2/\|p\|_F^2$ over $p=\sum_{t\in T}a_te^{i\langle t,\cdot\rangle}\ne0$, and $\kappa_R(\omega)=\sup_{|\zeta|\le R}F(\omega)/F(\omega-\zeta)$. Then
(1) $k_FF\le C_0$, with $C_0$ depending only on $C_F$, $M_F$, $d$, $D$; (2) for every $\varepsilon>0$ there are $R$, $\eta>0$, depending only on $\varepsilon$, $C_F$, $M_F$, $d$, $D$, with
$k_F(\omega)F(\omega)\le(1+\varepsilon)|D|(2\pi)^{-d}$ wherever $\kappa_R(\omega)\le1+\eta$ (in case (b) if also $R<\pi/h$). No constant depends on $T$. In particular, under
Assumption~\ref{S-ass:tr-density}(i)--(ii), $k_Tf_0\le C_0$, and for every $\varepsilon>0$ there is $\rho=\rho(f_0,D,\varepsilon)$ with $k_Tf_0\le(1+\varepsilon)|D|/(2\pi)^d$ for $|\omega|\ge\rho$, for every finite $T\subset D$.
\end{lemma}
\noindent\emph{Proof.} In Section~F4.3 of the complete supplement.

\begin{lemma}[Christoffel function on grids]\label{S-lem:christoffel}
Under Assumptions~\ref{S-ass:A}--\ref{S-ass:B}, $\Pi(\omega,\omega)\le C_0$ for all $\omega$, $h\le1$, $\theta\in\Theta'$; and for every $\varepsilon>0$ there are $\rho_0,h_0$ with $\Pi(\omega,\omega)\le(1+\varepsilon)|D|(2\pi)^{-d}$
for $\omega\in C_h$, $|\omega|\ge\rho_0$, $h\le h_0$, $\theta\in\Theta'$. The same holds for every even periodic $F>0$ with $F(\omega+\xi)\le C(1+|\xi|)^{2\beta}F(\omega)$ and $|\nabla\log F|\le Cm_1$, with
constants depending only on these and $D$; e.g.\ for $g_h=f_{\theta,h}+\sigma_\epsilon^2(h/2\pi)^d$.
\end{lemma}
\noindent\emph{Proof.} In Section~F4.3 of the complete supplement.

\paragraph{With measurement error} Dropping either term of the constraint $c^*\Sigma_fc+\sigma_\epsilon^2|c|^2\le1$ bounds $k^\epsilon_T$ by $k_T$ (coefficients at a repeated location add) or, by
Cauchy--Schwarz, by $n/\sigma_\epsilon^2$. So by Lemma~\ref{S-gd-lem:christ}, under Assumption~\ref{S-ass:tr-density}(i), resp.\ (i)--(ii) for the last bound,
\begin{equation}\label{S-eq:tr-noisyk}
k^\epsilon_T\le\min\{k_T,n/\sigma_\epsilon^2\},\quad k^\epsilon_Tf_0\le\min\{C_0,nf_0/\sigma_\epsilon^2\},\quad k^\epsilon_Tf_0\le\min\Big\{(1+\varepsilon)\frac{|D|}{(2\pi)^d},\frac{nf_0}{\sigma_\epsilon^2}\Big\}\text{ for }|\omega|\ge\rho,
\end{equation}
with the same constants for all densities with the same $C_f$, $M_f$ (and $\delta_R$). If $f_0\le C(1+|\omega|)^{-2\beta}$, $k^\epsilon_Tf_0\le C\min\{1,n(1+|\omega|)^{-2\beta}\}$. Let $nN_n^{-2\beta}=1$.

\begin{lemma}[Mass of the noisy spectral measure]\label{S-lem:nlmass}
Let $c(1+|\omega|)^{-2\beta}\le f_0\le C(1+|\omega|)^{-2\beta}$, $2\beta>d$, and Assumption~\ref{S-ass:tr-density}(i). For any $n$ locations in $D$, $\mu^\epsilon_T(\R^d)=\tr\{\Sigma_f\Sigma_0^{-1}\}\le CN_n^d$, and
$\int|s_a|\,d\mu^\epsilon_T\le C\int_{|\omega|\le N_n}(1+|\omega|)^{-\gamma_a}d\omega$ if $|s_a|\le C(1+|\omega|)^{-\gamma_a}$, $\gamma_a\ge0$.
\end{lemma}
\noindent\emph{Proof.} In Section~F4.3 of the complete supplement.

\subsection{Compressions}\label{S-sec:tr-compress}
\begin{lemma}[Bathtub]\label{S-gd-lem:bathtub}
Let $d\ge1$, $0<c_0<\infty$, $0\le m<\infty$, $a\ge0$, and $g$ be measurable on $B\subset\R^d$ with $0\le g\le c_0$, $\int_Bg\le m$. Then $\int_Bag\le c_0\sup\{\int_Ea:E\subset B,|E|\le m/c_0\}$; if $B=\R^d$ and $a$ is radial nonincreasing, the
supremum is attained at the centred ball of volume $m/c_0$.
\end{lemma}
\noindent\emph{Proof.} In Section~F4.4 of the complete supplement.

The facts (F3) and (F5) of Section~\ref{S-sec:toollik} hold for every design, with and without noise:

\begin{lemma}[Bounds for compressions]\label{S-lem:gdhs}
Let $\mu$ be the spectral measure of $n$ locations in $D$ (with or without noise), and $G=g\oplus cI$, $g$ real and even.
\begin{enumerate}[label=(\alph*)]
\item $\|\Pi G\Pi\|_{\mathrm{op}}\le\max\{\|g\|_\infty,|c|\}$; $\|\Pi G\Pi\|_\HS^2\le\|G\Pi\|_\HS^2=\int g^2\,d\mu+c^2\sigma_\epsilon^2\tr(\Sigma_0^{-1})\le\int g^2\,d\mu+c^2n$; $\tr(\Pi|G|\Pi)=\int|g|\,d\mu+|c|\sigma_\epsilon^2\tr(\Sigma_0^{-1})$; without noise
$\tr(\Pi g\Pi)=\int g\,d\mu_T$.
\item Under Assumption~\ref{S-ass:tr-density}(i), $\mu$ has density at most $C_0$, so $\int_{|\omega|\le A}|g|\,d\mu\le C_0|B_1|A^d\sup_{|\omega|\le A}|g|$ and $\int_{|\omega|>A}g^2\,d\mu\le C_0\int_{|\omega|>A}g^2\,d\omega$.
\item Under Assumption~\ref{S-ass:tr-density}(i)--(ii), without noise, with $\rho$ the radius of Lemma~\ref{S-gd-lem:christ} for $\varepsilon=1$ and $V_n=(2\pi)^dn/|D|$,
$\int|g|\,d\mu_T\le C_0\int_{|\omega|<\rho}|g|+2\frac{|D|}{(2\pi)^d}\sup\{\int_E|g|:E\subset\{|\omega|\ge\rho\},|E|\le V_n\}$, and the same with $g^2$.
\item Let $a\ge0$ be radial nonincreasing. Under Assumption~\ref{S-ass:tr-density}(i), $\int a\,d\mu_T\le C\int_{|\omega|\le n^{1/d}}a$; with noise and $f_0\le C(1+|\omega|)^{-2\beta}$,
$\int a\,d\mu^\epsilon_T\le C\int a\min\{1,n(1+|\omega|)^{-2\beta}\}$, and $\int w_\gamma^2\,d\mu^\epsilon_T\le C\int_{|\omega|\le N_n}w_\gamma^2$ for $0\le\gamma\le d/2$. So if $|g|\le Bw_\gamma$, then
$\int|g|\,d\mu_T\le CB(1+n^{1-\gamma/d})$ for $0\le\gamma<d$, and $\int g^2\,d\mu_T\le CB^2(1+\log n)$ for $\gamma=d/2$, $\le CB^2$ for $\gamma>d/2$.
\end{enumerate}
\end{lemma}
\noindent\emph{Proof.} In Section~F4.4 of the complete supplement.

\subsection{Restricted norms}\label{S-sec:tr-sigma}
For an operator $G$ let $\sigma(G)=\sup\{\|Gw\|:w\in V,\|w\|=1\}$; for self-adjoint $G$, $\sigma(G)=\|G\Pi\|_{\mathrm{op}}\ge\|\Pi G\Pi\|_{\mathrm{op}}$. Restricted norms replace sup norms for unbounded
symbols (the score of the smoothness), and are controlled by $\varkappa=\sup\{|w_1(\omega)|^2:w\in V,\|w\|=1,\omega\in\R^d\}=\sup k$.

\begin{lemma}[Restricted norms and truncation]\label{S-lem:tr-sigma}
Let $G=g\oplus cI$ and $A\ge0$.
\begin{enumerate}[label=(\alph*)]
\item $\sigma(G)^2\le\sup_{|\omega|\le A}g^2+c^2+\varkappa\int_{|\omega|>A}g^2f_0$, and $\int_{|\omega|>A}g^2\,d\mu\le\varkappa\int_{|\omega|>A}g^2f_0$.
\item (Truncation) Let $f_0\le C(1+|\omega|)^{-2\beta_0}$, $2\beta_0>d$, $\varkappa\le n^{C_1}$, and $|g|\le n^{C_4}(1+|\omega|)^{\kappa}$ with $2\beta_0-d-2\kappa\ge\delta>0$. For every $C_3$ there is $C_2$, depending only on
$C_1,C_3,C_4,\delta$ and the constants of $f_0$, with $\varkappa\int_{|\omega|>n^{C_2}}g^2f_0\le n^{-C_3}$ for all $n\ge2$; so $\int_{|\omega|>n^{C_2}}g^2\,d\mu\le n^{-C_3}$, and $\sigma(g\oplus0)\le C(\log n)^k$ for $n\ge2$ if
$|g|\le C(1+\log(1+|\omega|))^k$, $k\ge0$.
\item (Noise) With measurement error, $\varkappa\le n/\sigma_\epsilon^2$.
\item (Separated points) Without noise, let $c(1+|\omega|)^{-2\beta_0}\le f_0\le C(1+|\omega|)^{-2\beta_0}$, $2\beta_0>d$, and the points of $T_n$ be at least $\varrho\le1$ apart. Then $\lambda_{\min}(\Sigma_0)\ge c\varrho^{2\beta_0-d}$
and $\varkappa=\sup k_T\le n\lambda_{\min}(\Sigma_0)^{-1}\le Cn\varrho^{d-2\beta_0}$; if $\varrho\ge n^{-C_0}$, then $\lambda_{\min}(\Sigma_0)\ge n^{-C}$ and $\varkappa\le n^{C_1}$.
\end{enumerate}
\end{lemma}
\noindent\emph{Proof.} In Section~F4.5 of the complete supplement.

\subsection{Folded densities}\label{S-sec:tr-fold}
On grids symbols are folded; these estimates transfer pointwise bounds to foldings ($m_\gamma$ the periodic envelopes of Section~\ref{S-sec:setting}). They are instances of one lemma, for a class of
envelopes closed under products. For $h\le1$ call a pair $(W,W^h)$, $W\ge0$ and $W^h\ge0$ $\Lambda_h^*$-periodic, \emph{admissible with exponent $a\ge0$} if, for $\omega\in C_h$ and $q\in\Z^d\setminus\{0\}$,
$W(\omega)\le C_WW^h(\omega)$ and $W(\omega+2\pi q/h)\le C_W(2+|q|)^aW^h(\omega)$. Products of admissible pairs are admissible (constants multiply, exponents add).

\begin{lemma}[Folding]\label{S-lem:foldgen}
Let $f$ be even with $c(1+|\omega|)^{-2b}\le f\le C(1+|\omega|)^{-2b}$, $2b>d$, and $h\le1$. Then $(w_\gamma,m_\gamma)$, $\gamma\ge0$, is admissible with exponent $0$ and a constant depending only on $\gamma$, $d$; and if $(W,W^h)$
is admissible with exponent $a<2b-d$ and $|g|\le Wf$, then $|g_h|\le C'W^hf_h$ on $\R^d$, with $C'$ depending only on $c$, $C$, $b$, $d$, $a$, $C_W$.
\end{lemma}
\noindent\emph{Proof.} In Section~F4.6 of the complete supplement.

\begin{lemma}[Folded densities]\label{S-lem:fold}
Under Assumptions~\ref{S-ass:A}--\ref{S-ass:B}, uniformly in $\theta\in\Theta'$ and $h\le1$:
\begin{enumerate}
\item $c\,m_{2\beta}\le f_{\theta,h}\le C\,m_{2\beta}$; hence $c(1+|\xi|)^{-2\beta}f_{\theta,h}(\omega)\le f_{\theta,h}(\omega+\xi)\le C(1+|\xi|)^{2\beta}f_{\theta,h}(\omega)$;
\item if $|g|\le Cw_\gamma f_\theta$, $\gamma\ge0$, then $|g_h|\le C'm_\gamma f_{\theta,h}$; if moreover $|\nabla g|\le Cw_\gamma w_1f_\theta$, then $|\nabla g_h|\le C'm_\gamma m_1f_{\theta,h}$;
\item $|s_{\theta,j}|\le Cm_j$, $|\nabla s_{\theta,j}|\le Cm_jm_1$ ($m_j=m_{\gamma_j}$), and $|\nabla\log f_{\theta,h}|\le Cm_1$.
\end{enumerate}
(1)--(2) use only that $f_\theta$ is even with $c(1+|\omega|)^{-2\beta}\le f_\theta\le C(1+|\omega|)^{-2\beta}$, $2\beta>d$, and $|\nabla_\omega\log f_\theta|\le Cw_1$ gives $|\nabla\log f_{\theta,h}|\le Cm_1$; so they
hold for any single such density, with constants depending only on $c$, $C$, $\beta$.
\end{lemma}
\noindent\emph{Proof.} In Section~F4.6 of the complete supplement.

For unknown smoothness (Section~\ref{S-sec:unknown}): $F^{\mathrm c}(\omega;\tjetc)=f_{\tjet}(\omega)$ is the centred density, $\kappa_h=\partial_\beta\log f+2\log(1/h)$ the centred score, $|\kappa_h|\le C\Lambda_h$
(Assumption~\ref{S-ass:F}(i)), $\Lambda_h(\omega)=1+|\log\{h(1+|\omega|)\}|$ and $\Lh(\omega)=1+|\log\{h(1+\dist(\omega,\Lambda_h^*))\}|$; $\Lh=\Lambda_h$ on $C_h$ and $1\le\Lh\le C\log(1/h)$ for $h\le\frac12$.

\begin{lemma}[Folded envelopes]\label{S-lem:foldS}
Let $\tjetc$ range over $N_h$ with $|\beta-\beta_0|\le\varepsilon_h$, $\varepsilon_h\to0$, $\varepsilon_h\log(1/h)\le C$, image in raw coordinates in $U$, and
$|\log\{F^{\mathrm c}(\omega;\tjetc)/F^{\mathrm c}(\omega;\tjetcz)\}|\le C+C\varepsilon_h\Lambda_h(\omega)$. Let $M\in\{1,w_j,w_jw_k,w_{\gamma'},w_jw_{\gamma'},\Lambda_h,w_j\Lambda_h,w_{\gamma'}\Lambda_h,\Lambda_h^2\}$ and $M^h$
its periodic counterpart ($w_j\to m_{\gamma_j}$, $w_{\gamma'}\to m_{\gamma'}$, $\Lambda_h\to\Lh$). If $|g|\le CMF^{\mathrm c}(\cdot;\tjetc)$, then $|g_h|\le C'M^hf_h$, $C'$ uniform in small $h$ and
$\tjetc\in N_h$; the same for $\omega$-gradients with an extra factor $w_1$, resp.\ $m_1$.
\end{lemma}
\noindent\emph{Proof.} In Section~F4.6 of the complete supplement.

\begin{lemma}[Score symbols in centred coordinates]\label{S-lem:symS}
Under Assumptions~\ref{S-ass:E}--\ref{S-ass:F}: $|s_j|\le Cm_{\gamma_j}$, $|\nabla s_j|\le Cm_{\gamma_j}m_1$, $|s_\beta|\le C\Lh$, $|\nabla s_\beta|\le C\Lh m_1$, $|\nabla\log f_h|\le Cm_1$, and
$\Lh(\omega+\xi)\le\{1+\log(1+|\xi|)\}\Lh(\omega)\le2(1+|\xi|)^{1/2}\Lh(\omega)$.
\end{lemma}
\noindent\emph{Proof.} In Section~F4.6 of the complete supplement.

\begin{lemma}[Integrals]\label{S-lem:intS}
As $h\to0$: $\int_{C_h}\Lh^2\asymp h^{-d}$; $h^d\int_{C_h}\Lh^2m_1^2\to0$; $h^d\int_{B(0,\rho)}\Lh^2\to0$ for fixed $\rho$; and $\Lh\le C_0$ on $C_h\setminus C_h^\delta$, $C_h^\delta=[-(1-\delta)\pi/h,(1-\delta)\pi/h]^d$,
with $C_0$ independent of $\delta\in(0,\frac12]$.
\end{lemma}
\noindent\emph{Proof.} In Section~F4.6 of the complete supplement.

\section{Test vectors}\label{S-sec:tooltest}
This section proves, once, the lower bound on $\tr(\Pi S\Pi S)$ behind all lower bounds on the information and all identifiability bounds. It is $\sum_k\langle SU_k,U_k\rangle^2/\|G_U\|_{\mathrm{op}}$
for unit vectors $U_k\in V$ (Lemma~\ref{S-lem:lower}); for $U_k$ close to tapered exponentials at lattice frequencies $k$, $\langle SU_k,U_k\rangle\approx s(k)$ and the sum is a Riemann sum for $\int s^2$
(Lemmas~\ref{S-lem:tv-generic}, \ref{S-lem:tv-sum}). Sections~\ref{S-sec:taper}--\ref{S-sec:tv-small} give four constructions, each accurate up to a stated cutoff.

\subsection{The generic lower bound}\label{S-sec:tv-generic}
$\mathcal H=\mathcal H_1\oplus\mathcal H_2$ and $V$ are as in Section~\ref{S-sec:tr-rep}: $\mathcal H_1=L^2(f_0)$ (on grids, $L^2(C_h)$ as in Section~\ref{S-sec:operator}), on which symbols act by multiplication,
and $\mathcal H_2=\ell^2(T_n)$ with noise, $\{0\}$ without; $w=(w_1,w_2)$. For vectors $x_k$, $k\in\mathcal K$ finite, $X:c\mapsto\sum_kc_kx_k$ and $G_X=X^*X$ is their Gram matrix.

\begin{lemma}[Hilbert--Schmidt test]\label{S-lem:lower}
Let $U_k\in V$, $k\in\mathcal K$, be unit vectors, $S$ a self-adjoint multiplication operator with $SV\subset\mathcal H$, $\sigma_k=\langle SU_k,U_k\rangle$ and
$g\ge\min\{\|G_U\|_{\mathrm{op}},\max_k\sum_l|\langle U_k,U_l\rangle|^2\}$. Then $\tr(\Pi S\Pi S)=\|\Pi S\Pi\|_\HS^2\ge g^{-1}\sum_{k\in\mathcal K}\sigma_k^2$.
\end{lemma}
\noindent\emph{Proof.} In Section~F5.1 of the complete supplement.

The test vectors below have a first component close to a \emph{model vector} $\tilde u_k$ (a tapered exponential at $k$) and a small noise component.

\begin{lemma}[Test vectors with a model]\label{S-lem:tv-generic}
Let $\mathcal K$ be finite, and assume:
\begin{enumerate}
\item (Structure) $U_k=(r_k^{1/2}u_k,w_k)\in V$ are unit vectors with $u_k\in\mathcal H_1$ unit, $r_k\in(0,1]$, and $|\sum_kc_kr_k^{-1/2}w_k|\le\varepsilon_W|c|$ for all $c\in\ell^2(\mathcal K)$
(without noise, $w_k=0$, $r_k=1$, $\varepsilon_W=0$).
\item (Model) $\tilde u_k\in\mathcal H_1$ are unit vectors with Gram matrix $\tilde G$, $\varepsilon_U=\|U-\tilde U\|_{\mathrm{op}}$ for the maps $U:c\mapsto\sum c_ku_k$, $\tilde U:c\mapsto\sum c_k\tilde u_k$, and $\delta_k=u_k-\tilde u_k$.
\item (Symbol) $g$ is real and measurable with $\int g^2f_0<\infty$, $gu_k,g\tilde u_k\in\mathcal H_1$, $g(k)$ its value at $k$, and
$e_k(g)=|\langle(g-g(k))\tilde u_k,\tilde u_k\rangle|$, $d_k(g)=\|(g-g(k))\delta_k\|+\|(g-g(k))\tilde u_k\|\,\|\delta_k\|$ (subadditive, absolutely homogeneous, zero for constant $g$).
\end{enumerate}
Then:
\begin{enumerate}[label=(\alph*)]
\item $r_k\ge(1+\varepsilon_W^2)^{-1}$ and $\|G_U\|_{\mathrm{op}}\le(\|\tilde G\|_{\mathrm{op}}^{1/2}+\varepsilon_U+\varepsilon_W)^2$;
\item for $G=g\oplus cI$, $\langle GU_k,U_k\rangle=r_k\sigma_k(g)+c(1-r_k)$ with $\sigma_k(g)=\langle gu_k,u_k\rangle$, $1-r_k\le\varepsilon_W^2$, and $|\sigma_k(g)-g(k)|\le e_k(g)+d_k(g)$;
\item for every $\eta\in(0,1]$, with $\kappa_U=(1+\varepsilon_W^2)^{-2}(\|\tilde G\|_{\mathrm{op}}^{1/2}+\varepsilon_U+\varepsilon_W)^{-2}$,
\[
\tr\{\Pi(g\oplus0)\Pi(g\oplus0)\}\ge\kappa_U\Big\{(1-\eta)\sum_{k\in\mathcal K}g(k)^2-\eta^{-1}\sum_{k\in\mathcal K}\big(\sigma_k(g)-g(k)\big)^2\Big\},\qquad|\sigma_k(g)-g(k)|\le e_k(g)+d_k(g).
\]
\end{enumerate}
\end{lemma}
\noindent\emph{Proof.} In Section~F5.1 of the complete supplement.

\subsection{Tapered exponentials}\label{S-sec:tv-taper}
Fix a real $\chi\in C_c^\infty(D^\circ)$, $\chi\not\equiv0$, supported in a cube $Q_L$ of side $L$; let $\Lambda=(2\pi/L)\Z^d$, $\varpi=(2\pi/L)^d$, $r_L=\sqrt d\,2\pi/L$, and $\hat c(m)=\int\chi^2e^{-i\langle m,x\rangle}dx$.
With $\mathcal Fg(\omega)=\int g(x)e^{i\langle\omega,x\rangle}dx$ and $\check\chi=\mathcal F\chi$, let $q_k=\mathcal F(\chi e^{-i\langle k,\cdot\rangle})=\check\chi(\cdot-k)$ and $\tilde u_k=q_k/\|q_k\|$ in $L^2(f)$. By Parseval
$\int q_l\overline{q_k}\,d\omega=(2\pi)^d\hat c(l-k)$. Let $\tau_R=(\int_{|\zeta|>R}(1+|\zeta|)^{2M_f+2d}|\check\chi(\zeta)|^2d\zeta)^{1/2}$, which decays faster than any power of $R$.

\begin{lemma}[Tapered exponentials]\label{S-gd-lem:taperc}
Let $f$ satisfy Assumption~\ref{S-ass:tr-density}(i). Then, for all $k,l\in\R^d$, $\|q_k\|^2\ge cf(k)$, the first bound of~(2) holds, and~(4) holds. Under Assumption~\ref{S-ass:tr-density}(ii)
as well, (1), the second claim of~(2) and~(3) hold uniformly in $k,l$ in $\mathcal K\subset\Lambda\cap\{|k|\ge\rho\}$ as $\rho\to\infty$:
\begin{enumerate}
\item $\|q_k\|^2=(2\pi)^d\|\chi\|_2^2f(k)\{1+o(1)\}$;
\item $|\langle\tilde u_l,\tilde u_k\rangle|\le C_M(1+|k-l|)^{-M}$ for every $M$, and $\langle\tilde u_l,\tilde u_k\rangle=\hat c(l-k)/\hat c(0)+o(1)$ for $|k-l|\le R'$, each fixed $R'$;
\item $\|\tilde G\|_{\mathrm{op}}\le L^d\sup\chi^2/\int\chi^2+o(1)$ for the Gram matrix $\tilde G$ of $(\tilde u_k)_{k\in\mathcal K}$;
\item if $W\ge0$, $W(\omega)\le C_W(1+|\omega-k|)^AW(k)$ with $A\le d$, then $\int Wf|\tilde u_k|^2\le CW(k)$; in particular $\|g\tilde u_k\|\le CBw_\gamma(k)$ if $|g|\le Bw_\gamma$, $\gamma\in[0,d/2]$.
\end{enumerate}
Under the gradient bound $|\nabla\log f|\le C_gw_1$, the $o(1)$ in (1) is at most $C(R/|k|+\tau_R)$ for every $R\le|k|/2$, and that in (2) at most $C((R+|k-l|)/|k|+\tau_R)$ for $R+|k-l|\le|k|/2$;
the constants depend only on $C_f$, $M_f$, $C_g$, $d$, $\chi$, and in~(4) also on $C_W$.
\end{lemma}
\noindent\emph{Proof.} In Section~F5.2 of the complete supplement.

\paragraph{Envelope systems} Let $\mathcal K=\Lambda\cap\{\rho\le|k|\le K\}$ with $\rho\ge\max\{2R,2r_L,1\}$. An \emph{envelope system} for $g=c+g'$ ($c$ constant) on $\mathcal K$ is a pair of measurable
$m,o\ge0$ such that, for all $\omega,k\in\R^d$ with $|\omega-k|\le|k|/2$, $C_*^{-1}m(k)\le m(\omega)\le C_*m(k)$ and $C_*^{-1}o(k)\le o(\omega)\le C_*o(k)$, and, for $k\in\mathcal K$:
\begin{enumerate}[label=(S\arabic*)]
\item $|g'(\omega)|\le m(\omega)$ for $|\omega|\ge1$, and $|g'(\omega)-g'(k)|\le(1+|\omega-k|)^{d/2}m(k)$ for all $\omega$;
\item $|g'(\omega)-g'(k)|\le|\omega-k|\,o(k)$ for $|\omega-k|\le|k|/2$.
\end{enumerate}
\emph{Power envelopes}: if $|g'|\le\sum_aB_aw_{\gamma_a}$ and $|\nabla g'|\le\sum_aB_aw_{\gamma_a}w_1$, $\gamma_a\in[0,d/2]$, take $m=C\sum_aB_aw_{\gamma_a}$, $o=C\sum_aB_aw_{\gamma_a}w_1$. \emph{Logarithmic envelope}: if
$|\nabla g'|\le Bw_1$ and $|g'(\omega)-2b\log\{K/(1+|\omega|)\}|\le B$ with $|b|\le B$ (the score of the smoothness centred at $K$, times $B$), take $m=CB(1+|\log\{(1+|\omega|)/K\}|)$, $o=CBw_1$, as
$|g'(\omega)-g'(k)|\le2B+2B\log(1+|\omega-k|)$. Sums of envelope systems are envelope systems.

\begin{lemma}[Integral form]\label{S-lem:tv-sum}
Let $f$ satisfy Assumption~\ref{S-ass:tr-density}(i), $\mathcal K=\Lambda\cap\{\rho\le|k|\le K\}$, $(m,o)$ an envelope system for $g=c+g'$ on $\mathcal K$, where $g$ satisfies hypothesis~(3) of Lemma~\ref{S-lem:tv-generic}, $U_k$, $u_k$, $\tilde u_k=q_k/\|q_k\|$ as in
Lemma~\ref{S-lem:tv-generic}, and $d_k(g)\le\varepsilon'm(k)$ for $k\in\mathcal K$. Then:
\begin{enumerate}[label=(\alph*)]
\item $|\sigma_k(g)-g(k)|\le C(R\,o(k)+\tau_Rm(k))+\varepsilon'm(k)$ for $k\in\mathcal K$;
\item $\varpi\sum_{k\in\mathcal K}(\sigma_k(g)-g(k))^2\le E_{\mathrm{diag}}:=C\int_{\rho/2\le|\omega|\le2K}\{R^2o^2+(\tau_R^2+\varepsilon'^2)m^2\}$;
\item $\varpi\sum_{k\in\mathcal K}g(k)^2\ge\int_{\rho\le|\omega|\le K}g^2-E_{\mathrm{lat}}$, $E_{\mathrm{lat}}=C\int_{\rho/2\le|\omega|\le2K}o\,(|c|+m)+C\int_{N}(c^2+m^2)$, where $N=\{\omega:||\omega|-\rho|\le r_L\text{ or }||\omega|-K|\le r_L\}$;
\item for every $\eta\in(0,1]$, with $\kappa_U$ as in Lemma~\ref{S-lem:tv-generic},
\[
\tr\{\Pi(g\oplus0)\Pi(g\oplus0)\}\ge\kappa_U\varpi^{-1}\Big\{(1-\eta)\Big(\int_{\rho\le|\omega|\le K}g^2-E_{\mathrm{lat}}\Big)-\eta^{-1}E_{\mathrm{diag}}\Big\},
\]
and $\kappa_U\varpi^{-1}\ge\frac{\int\chi^2}{(2\pi)^d\sup\chi^2}\{1-C(\varepsilon_U+\varepsilon_W)-o(1)\}$ as $\rho\to\infty$ under Assumption~\ref{S-ass:tr-density}(ii).
\end{enumerate}
The constants depend only on $C_f$, $M_f$, $C_*$, $d$, $\chi$. For power envelopes and $K\ge2$, with $b_a(K)^2=\int_{1\le|\omega|\le K}w_{\gamma_a}^2$ and $\vartheta_a(K)=\int_{1\le|\omega|\le2K}w_{\gamma_a}^2w_1^2$ (bounded if
$\gamma_a=d/2$, $o(b_a(K)^2)$ if $\gamma_a<d/2$), $E_{\mathrm{diag}}\le Cq\sum_aB_a^2\{R^2\vartheta_a(K)+(\tau_R^2+\varepsilon'^2)b_a(K)^2\}$, $q$ the number of terms.
\end{lemma}
\noindent\emph{Proof.} In Section~F5.2 of the complete supplement.

\subsection{Construction 1: tapered exponentials on grids}\label{S-sec:taper}
On a grid the tapered exponentials lie in $V$, so there is no model error. We use the folded representation of Section~\ref{S-sec:operator} with an even periodic $F>0$ such that
(i) $F(\omega+\xi)\le C(1+|\xi|)^{2\beta}F(\omega)$; (ii) $|\nabla\log F|\le Cm_1$; (iii) $F\ge ch^{2\beta}$ on $C_h$; (iv) $\int_{C_h}F\le C$. These hold for $F=f_{\theta,h}$ uniformly in $\theta\in\Theta'$
under Assumptions~\ref{S-ass:A}--\ref{S-ass:B}, for a single density with the two-sided and gradient bounds (Lemma~\ref{S-lem:fold}), and for $F=g_h=f_h+\sigma_\epsilon^2(h/2\pi)^d$ (adding a constant
decreases $|\nabla\log|$, keeps the ratio bound, and $\int_{C_h}g_h=\int f+\sigma_\epsilon^2$).

For $k\in\R^d$ let $a^k_t=h^d\chi(t)e^{ik\cdot t}$, $t\in G_h$; by Poisson summation $\widehat{a^k}(\omega)=\sum_{q\in\Z^d}\hat\chi(\omega-k+2\pi q/h)$, $\hat\chi(\xi)=\int\chi e^{-i\xi\cdot x}dx$. Let
$C_h^\delta=[-(1-\delta)\pi/h,(1-\delta)\pi/h]^d$, $u_k=\Phi a^k/\|\Phi a^k\|\in V$ for $k\in C_h^\delta$, $K=K(h,\delta,\rho)=\{k\in\Lambda\cap C_h^\delta:|k|\ge\rho\}$ and $\nu=\varpi$.

\begin{lemma}\label{S-lem:taper}
Let $F$ satisfy (i)--(iv) and fix $\delta$. Let $o(1)$ denote a quantity whose $\lim_{\rho\to\infty}\limsup_{h\to0}$ of the supremum over $k,\ell\in K$ (and $\theta\in\Theta'$ for $F=f_{\theta,h}$) is zero;
$M$ is arbitrary and $C_M$ may change between lines (absorbing powers $h^{-2\beta}$ from (iii)). Then $\|\Phi a^k\|>0$ for $h\le h_0(\delta,\chi)$, and:
\begin{enumerate}
\item $\|\Phi a^k\|^2=(2\pi)^d\|\chi\|_2^2F(k)\{1+o(1)\}$;
\item $|\langle u_k,u_\ell\rangle|\le C_M(1+|k-\ell|)^{-M}+C_Mh^M$, and $\langle u_k,u_\ell\rangle=\hat c(\ell-k)/\hat c(0)+o(1)$ for $|k-\ell|\le R'$, any fixed $R'$;
\item $\sum_{\ell\in K}|\langle u_k,u_\ell\rangle|^2\le L^d\int\chi^4/(\int\chi^2)^2+o(1)$;
\item if $s$ is real, periodic, bounded, $|s|\le\bar m$ with $\bar m$ periodic and $\bar m(\omega+\xi)\le C_*(1+|\xi|)^{A}\bar m(\omega)$ for a fixed $A$, then for $R\le\delta\pi/h$ and $k\in K$,
\[
|\langle Su_k,u_k\rangle-s(k)|\le\osc_R(s)(k)+C\tau'_{R,A}\bar m(k)+C_M\|s\|_\infty h^M,\qquad\osc_R(s)(k)=\sup_{|\xi|\le R}|s(k+\xi)-s(k)|,
\]
with $\tau'_{R,A}=\int_{|\xi|>R}(1+|\xi|)^{A+2\beta}|\hat\chi(\xi)|^2d\xi\to0$ as $R\to\infty$, and $C$ depending only on $C_*$, $\chi$, $\delta$, $\beta$ and (i)--(iv).
\end{enumerate}
\end{lemma}
\noindent\emph{Proof.} In Section~F5.3 of the complete supplement.

Here $U_k=u_k=\tilde u_k$ ($\varepsilon_W=\varepsilon_U=0$, $d_k=0$), the Gram bound is $\max_k\sum_\ell|\langle u_k,u_\ell\rangle|^2$, and the accuracy is (4). Lattice sums are compared with integrals over
$C_h^\delta\setminus B(0,\rho)$ as follows.

\begin{lemma}[Integral form on grids]\label{S-lem:tv-gridsum}
Let $F$ satisfy (i)--(iv), $\delta\in(0,\frac12]$, $s$ real periodic bounded, and $\bar m,\bar o\ge0$ periodic with $|s|\le\bar m$, $\bar m(\omega+\xi)\le C_*(1+|\xi|)^A\bar m(\omega)$, $C_*^{-1}\bar o(k)\le\bar o(\omega)\le C_*\bar o(k)$
for all $\omega,k$ with $|\omega-k|\le r_L$, and, for every $R$, $\osc_R(s)(k)\le C_R\,\bar o(k)$ for $k\in C_h^\delta$, $|k|\ge2R$. Let $\rho\ge\max\{2R,2r_L\}$, $\sigma_k=\langle Su_k,u_k\rangle$. Then, for $h$ small,
\begin{enumerate}[label=(\alph*)]
\item $\nu\sum_{k\in K}(\sigma_k-s(k))^2\le C\big(C_R^2\int_{C_h}\bar o^2+\tau'^2_{R,A}\int_{C_h}\bar m^2+C_Mh^{2M-d}\|s\|_\infty^2\big)$;
\item $\nu\sum_{k\in K}s(k)^2\ge\int_{C_h^\delta\setminus B(0,\rho)}s^2-CC_{r_L}(\int_{C_h}\bar o^2)^{1/2}(\int_{C_h}\bar m^2)^{1/2}-C\int_{N}\bar m^2$, $N$ the union of the lattice cells meeting
$\partial(C_h^\delta\setminus B(0,\rho))$;
\item $\tr(S\Pi S\Pi)\ge\frac{|D|\eff(\chi)}{(2\pi)^d}\{1+o(1)\}\{(1-\eta)\nu\sum_{k\in K}s(k)^2-\eta^{-1}\nu\sum_{k\in K}(\sigma_k-s(k))^2\}$ for $\eta\in(0,1]$, $\eff(\chi)=(\int\chi^2)^2/(|D|\int\chi^4)$, $o(1)$ as
in Lemma~\ref{S-lem:taper}.
\end{enumerate}
\end{lemma}
\noindent\emph{Proof.} In Section~F5.3 of the complete supplement.

\noindent As $|\partial D|=0$, $0\le\chi\le1$ with $\chi=1$ on a compact $K'\subset D^\circ$ gives $\eff(\chi)\ge|K'|^2/|D|^2$, arbitrarily close to $1$.

\subsection{Construction 2: local polynomial reproduction}\label{S-sec:tv-lpr}
For an arbitrary design, observations are combined with weights that reproduce polynomials locally: weights $u_j$, $j=1,\dots,n$ (locations $t_j$, possibly repeated), such that, for a
compact $K_1\subset D^\circ$, a scale $h\in(0,1]$, a degree $m$ and every $x\in K_1$:
\begin{enumerate}[label=(W\arabic*)]
\item $x\mapsto u_j(x)$ is Borel, and $u_j(x)=0$ if $|t_j-x|>C_Wh$;
\item $\sum_j|u_j(x)|\le C_W$;
\item $\sum_ju_j(x)P(t_j)=P(x)$ for every polynomial $P$ of degree at most $m$;
\item for $g\in L^2$ supported in $K_1$, $a_j(g)=\int u_j(x)g(x)\,dx$ satisfies $\sum_j|a_j(g)|^2\le\kappa\|g\|_2^2$, and
$\kappa\cdot\max\#\{j':u_{j'}\not\equiv0,\ |t_{j'}-t_j|\le\varrho\}\le C_W(h^d+\varrho^d)$ for every $\varrho>0$, the maximum over $j$ with $u_j\not\equiv0$.
\end{enumerate}
Lemmas~\ref{S-gd-lem:lpr} ($\kappa=Ch^d$) and~\ref{S-lem:nllpr} ($\kappa=C/n$) give such weights. For $g\in L^2$ supported in $K_1$ let $\mathcal Mg=\sum_ja_j(g)e^{i\langle t_j,\cdot\rangle}$ and
$P(g)=\sum_ja_j(g)v_j=(\mathcal Mg,\sigma_\epsilon a(g))\in V$ ($=\mathcal Mg$ without noise).

\paragraph{Weights on a separated subset} Fix compacts $K_1\subset K_2\subset D^\circ$ with $\dist(K_1,\partial K_2)>0$, let $h=h_n(K_2)=\sup_{x\in K_2}\min_j|x-t_j|$, and let $T'\subset T_n\cap K_2^+$ ($K_2^+$ the
$h$-neighbourhood of $K_2$) be a maximal set of distinct locations with $|t-t'|\ge h$, with one observation assigned to each $t\in T'$. Then $T'$ has fill distance at most $2h$ on $K_2$ and separation
at least $h$, so $N(x,\varrho)=\#\{t\in T':|t-x|\le\varrho\}\le(1+2\varrho/h)^d$.

\begin{lemma}[Local polynomial reproduction]\label{S-gd-lem:lpr}
For every integer $m\ge0$ there are $c_m>0$, $C_m$ such that, with $r=2h/c_m$ and $h$ small, every $x\in K_1$ has weights $u_t(x)$, $t\in T'$, Borel in $x$, with $u_t(x)=0$ if $|t-x|>r$,
$\sum_t|u_t(x)|\le C_m$, and $\sum_tu_t(x)P(t)=P(x)$ for every polynomial $P$ of degree at most $m$. They satisfy (W1)--(W4) with $\kappa=Ch^d$; in particular $\sum_t|a_t(g)|^2\le Ch^d\|g\|_2^2$.
\end{lemma}
\noindent\emph{Proof.} In Section~F5.4 of the complete supplement.

\paragraph{Low and high frequencies} (W3) applied to the Taylor polynomial of degree $m$ of $t\mapsto e^{i\langle\omega,t\rangle}$ at $x$ (remainder at most $(C_Wh|\omega|)^{m+1}/(m+1)!$ on $B(x,C_Wh)$) and
(W1)--(W2) give $|\sum_ju_j(x)e^{i\langle\omega,t_j\rangle}-e^{i\langle\omega,x\rangle}|\le C\min\{1,(h|\omega|)^{m+1}\}$; integrating against $g$,
\begin{equation}\label{S-gd-eq:low}
|\mathcal Mg(\omega)-\mathcal Fg(\omega)|\le C\|g\|_1\min\{1,(h|\omega|)^{m+1}\}.
\end{equation}

\begin{lemma}[High frequencies]\label{S-gd-lem:high}
Under (W1)--(W4): (a) $\int_{|\omega|\le\varrho}|\mathcal Mg|^2\le C(1+\varrho h)^d\|g\|_2^2$ for $\varrho\ge1$. (b) Let $f\le C(1+|\omega|)^{-2\beta}$, $2\beta>d$, $\Omega\ge1$. Then
$\int_{|\omega|\ge\Omega}Wf|\mathcal Mg|^2\le C\,\Psi\,\|g\|_2^2$ in the cases
\begin{enumerate}[label=(\roman*)]
\item $W=(1+|\omega|)^{-2\gamma}$, $0\le\gamma\le d/2$, $\Omega\le1/h$: $\Psi=W(\Omega)\Omega^{-2\beta}$;
\item $W=\log^2(2+|\omega|)$, $\Omega\le1/h$: $\Psi=\log^2(2+\Omega)\Omega^{-2\beta}$;
\item $W=(1+|\omega|)^{2\epsilon}$, $2\beta-2\epsilon-d\ge\epsilon_0>0$, any $\Omega\ge1$: $\Psi=(1+\Omega h)^d\Omega^{2\epsilon-2\beta}$, $C$ depending on $\epsilon_0$;
\item $W\ge0$ with $\sup_{2^i\Omega\le|\omega|\le2^{i+1}\Omega}W\le(i+1)^2W_*$ for all $i\ge0$, $\Omega\le1/h$: $\Psi=W_*\Omega^{-2\beta}$.
\end{enumerate}
\end{lemma}
\noindent\emph{Proof.} In Section~F5.4 of the complete supplement.

\paragraph{Test vectors} With $\chi\in C_c^\infty(K_1^\circ)$, $0\le\chi\le1$, and $k\in\R^d$, let $g_k=\chi e^{-i\langle k,\cdot\rangle}$, $p_k=\mathcal Mg_k$, $q_k=\mathcal Fg_k=\check\chi(\cdot-k)$, $P_k=P(g_k)$ and
$U_k=P_k/\|P_k\|=(r_k^{1/2}u_k,w_k)$ with $u_k=p_k/\|p_k\|$, $r_k=\|p_k\|^2/\|P_k\|^2$, $r_k^{-1/2}w_k=\sigma_\epsilon a(g_k)/\|p_k\|$.

\begin{lemma}[The test vectors are close to tapered exponentials]\label{S-gd-lem:close}
Let $c(1+|\omega|)^{-2\beta}\le f\le C(1+|\omega|)^{-2\beta}$, $2\beta>d$, the weights satisfy (W1)--(W4) with $2m+2+d>2\beta$, and $K\ge1$, $\lambda\ge2$, $\Omega=\lambda K\le1/h$. Let
$\epsilon^2=C\{(hK)^{2m+2}\lambda^{2m+2+d}K^{2d}+\lambda^{-2\beta}\}$. Then, for $|k|\le K$:
\begin{enumerate}[label=(\alph*)]
\item $\int Wf|p_k-q_k|^2\le\epsilon^2W(k)f(k)$ for $W=(1+|\omega|)^{-2\gamma}$, $0\le\gamma\le d/2$, and $\le C\log^2(2+\Omega)\epsilon^2f(k)$ for $W=\log^2(2+|\omega|)$;
\item $\|\sum_kc_k(p_k-q_k)/\|q_k\|\|\le\epsilon|c|$ for $c\in\ell^2(\mathcal K)$, $\mathcal K\subset\Lambda\cap\{|k|\le K\}$.
\end{enumerate}
The three contributions to the ratios are at most $C(hK)^{2m+2}\lambda^{2m+2+d}K^{2d}$ (frequencies below $\Omega$), $C\lambda^{-2\beta}$ ($p_k$ above $\Omega$) and $C_M\lambda^{-M}$ ($q_k$ above $\Omega$), with
constants depending only on $c$, $C$, $\beta$, $d$, $m$, $\chi$ and (W1)--(W4). If $m\ge d$ (so that $a<1$), with $K=h^{-1+a}$, $a=2d/(m+1+d)$, $\lambda=\log(1/h)$: $\epsilon^2\le C\lambda^{2m+2+d}h^{2d}+C\lambda^{-2\beta}\to0$.
\end{lemma}
\noindent\emph{Proof.} In Section~F5.4 of the complete supplement.

\begin{lemma}[From closeness to the hypotheses of Lemma~\ref{S-lem:tv-generic}]\label{S-lem:tv-close}
Let $f$ satisfy Assumption~\ref{S-ass:tr-density}(i), $\mathcal K\subset\Lambda$, and for some $\epsilon\le\frac14$: $\|p_k-q_k\|\le\epsilon\|q_k\|$ and $\|\sum_kc_k(p_k-q_k)/\|q_k\|\|\le\epsilon|c|$. Then, with
$u_k=p_k/\|p_k\|$, $\tilde u_k=q_k/\|q_k\|$: $\|\delta_k\|\le3\epsilon$ and $\varepsilon_U\le2(1+\|\tilde G\|_{\mathrm{op}}^{1/2})\epsilon$. If moreover $\int Wf|p_k-q_k|^2\le\epsilon_W'^2W_*(k)f(k)$ for a weight $W$ with
$\int Wf|\tilde u_k|^2\le CW_*(k)$, then $\int Wf|\delta_k|^2\le C(\epsilon_W'^2+\epsilon^2)W_*(k)$. Consequently:
\begin{enumerate}[label=(\alph*)]
\item if $|g|\le Bw_\gamma$, $\gamma\in[0,d/2]$, and Lemma~\ref{S-gd-lem:close}(a) holds for $W=w_\gamma^2$, then $d_k(g)\le CB\epsilon w_\gamma(k)$; for a power envelope system, $d_k(g')\le C\epsilon\,m(k)$;
\item if $|g(\omega)-g(k)|\le B(1+|\log\{(1+|\omega|)/(1+|k|)\}|)$, $|k|\le\Omega$, and $\int\log^2(2+|\omega|)f|p_k-q_k|^2\le C\log^2(2+\Omega)\epsilon^2f(k)$, then $d_k(g)\le CB\epsilon\log(2+\Omega)$.
\end{enumerate}
\end{lemma}
\noindent\emph{Proof.} In Section~F5.4 of the complete supplement.

\begin{lemma}[Noise components]\label{S-lem:tv-noise}
Under (W4) and $\|p_k\|^2\ge cf(k)$ for $k\in\mathcal K\subset\Lambda$, $|\sum_kc_kr_k^{-1/2}w_k|^2\le\varepsilon_W^2|c|^2$ with $\varepsilon_W^2=C\sigma_\epsilon^2\kappa\max_{k\in\mathcal K}f(k)^{-1}$. If $f\ge c(1+|\omega|)^{-2\beta}$
and $\mathcal K\subset\{|k|\le K'\}$, then $\varepsilon_W^2\le C\sigma_\epsilon^2M^{-2\beta}$ in each case $\kappa=Ch^d$, $K'=M^{-1}h^{-d/(2\beta)}$ and $\kappa=C/n$, $K'=M^{-1}n^{1/(2\beta)}$ ($K'\ge1$).
\end{lemma}
\noindent\emph{Proof.} In Section~F5.4 of the complete supplement.

\noindent Thus, under (W1)--(W4) and the hypotheses of Lemma~\ref{S-gd-lem:close}, the $U_k$, $k\in\Lambda\cap\{\rho\le|k|\le K\}$, satisfy Lemmas~\ref{S-lem:tv-generic} and~\ref{S-lem:tv-sum} with the model
of Lemma~\ref{S-gd-lem:taperc}, $\varepsilon_U\le C\epsilon$, $d_k\le C\epsilon\,m(k)$ for power envelopes ($\le CB\epsilon\log(2+\Omega)$ for a logarithmic one), and $\varepsilon_W$ of Lemma~\ref{S-lem:tv-noise} ($0$ without noise). With the default $\lambda=\log(1/h)$ of Lemma~\ref{S-gd-lem:close},
$\epsilon$ is of order $\lambda^{-\beta}$, so the logarithmic bound tends to zero only if $\beta>1$; its only use, the proof of Proposition~\ref{S-prop:nlbeta}(a), takes $\lambda=n^c$, so that $\epsilon\le n^{-c'}$.

\subsection{Construction 3: band-$L^2$ accuracy up to a fraction of the sampling rate}\label{S-sec:tv-band}
The pointwise bound \eqref{S-gd-eq:low} limits Construction~2 to frequencies a power below $1/h$. An $L^2$ bound over bands makes the same vectors accurate, with small relative error, up to a fixed
fraction of $1/h$. The weights are those of Lemma~\ref{S-gd-lem:lpr}, with support radius $r=2h/c_m$.

\begin{lemma}[Error in $L^2$ over a band]\label{S-lem:quL2}
For $1\le\Omega\le1/h$ and $g\in L^2$ supported in $K_1$, $\int_{|\omega|\le\Omega}|\mathcal Mg-\mathcal Fg|^2d\omega\le C(h\Omega)^{2m+2}\|g\|_2^2$.
\end{lemma}
\noindent\emph{Proof.} In Section~F5.5 of the complete supplement.

\begin{lemma}[Test vectors up to a fraction of the sampling rate]\label{S-lem:quclose}
Let $g$ be a spectral density with $c(1+|\omega|)^{-2b}\le g\le C(1+|\omega|)^{-2b}$, $b\in[b_-,b_+]$, $b_->d/2$, $2m+2>2b_++d$; let $\varepsilon\in(0,\frac12]$, $h\le\varepsilon$, and $k\in\Lambda$, $|k|\le\varepsilon/h$.
Let $W=(1+|\omega|)^{-2\gamma}$, $0\le\gamma\le d/2$, or $W=W_k:=(1+|\log\{(1+|\omega|)/(1+|k|)\}|)^2$; constants depend only on $b_\pm$, $\gamma$ and the constants of $g$, and $\|q\|_g^2=\int g|q|^2$.
\begin{enumerate}[label=(\alph*)]
\item $\int Wg|p_k-q_k|^2\le C\varepsilon^{2b}\log^2(e/\varepsilon)\,W(k)g(k)$, uniformly in such $g$.
\item For $c\in\ell^2$ indexed by such $k$, $\int g|\sum_kc_k(p_k-q_k)/\|q_k\|_g|^2\le C\varepsilon^{2b}|c|^2$.
\item (Consequence for Construction~3) Let $\epsilon=C\varepsilon^{\beta_0}\log(e/\varepsilon)$, $\mathcal K\subset\Lambda\cap\{|k|\le K\}$, $K=\varepsilon/h$, and $f=f_0$ ($b=\beta_0$), with $\varepsilon$ so small that
$\epsilon\le\frac14$. Then $u_k=p_k/\|p_k\|$ satisfy Lemma~\ref{S-lem:tv-close} with this $\epsilon$: $\varepsilon_U\le C\epsilon$; $d_k(g')\le C\epsilon\,m(k)$ for a power envelope system; and, for the logarithmic
envelope, $d_k(g')\le CB\epsilon\le C\epsilon\,m(k)$ for $k\in\mathcal K$ (with the weight $W_k$ in place of $\log^2(2+|\omega|)$).
\end{enumerate}
\end{lemma}
\noindent\emph{Proof.} In Section~F5.5 of the complete supplement.

\subsection{Construction 4: small weights for locally regular and random designs}\label{S-sec:tv-small}
With noise, a separated subset of independent uniform points holds only a fraction of order $1/\log n$ of the observations, too few to average the noise. Using all observations in a ball containing
many of them gives weights of size $O(1/n)$ per unit volume and $\kappa=C/n$ in (W4).

\begin{lemma}[Local polynomial reproduction with small weights]\label{S-lem:nllpr}
Under Assumption~\ref{S-ass:nlregular} there are weights $u_t(x)$, $t\in T_n$, $x\in K_1$, Borel in $x$, with $u_t(x)=0$ unless $|t-x|\le r_n$, $\sum_tu_t(x)Q(t)=Q(x)$ for every polynomial $Q$ of degree at most $m$,
$|u_t(x)|\le C/(nr_n^d)$ and $\sum_t|u_t(x)|\le C$. So $\sum_t|a_t(g)|^2\le Cn^{-1}\|g\|_2^2$, the weights satisfy (W1)--(W4) with $h=r_n$, $\kappa=C/n$, and \eqref{S-gd-eq:low} and Lemma~\ref{S-gd-lem:high}
hold with $h=r_n$ (for $1\le\Omega\le1/r_n$).
\end{lemma}
\noindent\emph{Proof.} In Section~F5.6 of the complete supplement.

\begin{lemma}[Random designs]\label{S-lem:nliid}
Let $T_n$ be $n$ independent points with a density $\rho$ on $D$, $c\le\rho\le C$. For every $m$ there is $L$ such that, with $r_n=(L\log n/n)^{1/d}$, Assumption~\ref{S-ass:nlregular} holds almost surely, that is, (i)--(ii)
hold for all large $n$ with probability one; in particular they hold at $n$ with probability tending to one.
\end{lemma}
\noindent\emph{Proof.} In Section~F5.6 of the complete supplement.

\noindent Under Assumption~\ref{S-ass:nlregular}, $2d/(m+1+d)<1-d/(2\beta)$ and $r_n\le n^{-1/d+o(1)}$ give $K'=M^{-1}n^{1/(2\beta)}\le r_n^{-1+a}$, $a=2d/(m+1+d)$; so Lemma~\ref{S-gd-lem:close} applies up to
$K'$ with $h=r_n$, $\lambda=\log(1/r_n)$, and Lemma~\ref{S-lem:tv-noise} gives $\varepsilon_W^2\le C\sigma_\epsilon^2M^{-2\beta}$.

\noindent In all uses, limits are taken in the order $n\to\infty$, then $\rho\to\infty$ (or $\rho=\rho_n\to\infty$ slowly), $R\to\infty$, $\eta\to0$, $\chi\uparrow1_D$.
\section{Identifiability from test vectors}\label{S-sec:toolkl}
Maximum likelihood needs the bound $\mathcal K\ge c|u|^2-C$ on the Kullback--Leibler divergence (hypothesis (K) of Section~\ref{S-sec:toollik}). When the spectral ratio is bounded, the
divergence is comparable to $\tr(E_p^2)=\|\Pi R_p\Pi\|_\HS^2$ (Lemma~\ref{S-lem:tr-kl}), and this section bounds $\tr(E_p^2)$ below once, for all designs, with and without noise: the
signal part of $R_p$ is tested against the vectors of Section~\ref{S-sec:tooltest}, the noise part against the spectral subspace of $\Pi(1\oplus0)\Pi$ for small eigenvalues, which has
dimension close to $n$ because $\mu(\R^d)$ is of lower order. Notation is that of Section~\ref{S-sec:tr-rep}: $R_p=r_p\oplus r_{\mathrm n}$ ($r_{\mathrm n}=0$ without noise), $E_p=\Pi R_p\Pi$, $\mu$ the spectral measure of the design.

\begin{lemma}[Identifiability]\label{S-lem:kl-main}
Let $p$ be a parameter value with $\int f_p^2/f_0<\infty$ (for instance, $f_p/f_0$ bounded), and write $r_p=c_p+g_p$ with $c_p$ a constant.
\begin{enumerate}[label=(\alph*)]
\item (Two-sided bound) If the spectrum of $I+E_p$ on $V$ lies in $[c_0,C_0]$ (for instance, if $1+R_p$ takes values in $[c_0,C_0]$), both Kullback--Leibler divergences between $P_p$
and $P_0$ lie between $c\tr(E_p^2)$ and $C\tr(E_p^2)$, with $c,C$ depending only on $c_0,C_0$.
\item (Signal directions) Let $U_k=(r_k^{1/2}u_k,w_k)\in V$, $k\in\mathcal K$, be unit vectors with the structure of Lemma~\ref{S-lem:tv-generic}, with constant $\varepsilon_W$, and let
$g\ge\min\{\|G_U\|_{\mathrm{op}},\max_k\sum_l|\langle U_k,U_l\rangle|^2\}$ (the second only when $\varepsilon_W=0$). Then, with $\sigma_k(g_p)=\langle g_pu_k,u_k\rangle$ and every $\eta\in(0,1]$,
\[
\tr(E_p^2)\ge\frac1g\Big\{\frac{1-\eta}{(1+\varepsilon_W^2)^2}\sum_{k\in\mathcal K}r_p(k)^2-\frac2\eta\sum_{k\in\mathcal K}\big(\sigma_k(g_p)-g_p(k)\big)^2-\frac2\eta\,\varepsilon_W^4\,\#\mathcal K\,r_{\mathrm n}^2\Big\}.
\]
\item (Noise directions) With noise, let $N=\mu(\R^d)=\tr\{\Pi(1\oplus0)\Pi\}$. For every $\delta\in(0,\frac14]$, $\tr(E_p^2)\ge\frac14r_{\mathrm n}^2(n-N/\delta)-\delta\int r_p^2\,d\mu$.
\item (Combination) Suppose that (b) yields $\tr(E_p^2)\ge c_1Q-C_1N'r_{\mathrm n}^2-C_1$ for some $Q\ge0$ and some number $N'$ (for instance $N'=N$), and that $\int r_p^2\,d\mu\le C_2(Q+1)$. Let
$\delta=\min\{\frac14,c_1/(2C_2)\}$. If $N\le\delta n/2$ and $C_1N'\le n/32$, then $\tr(E_p^2)\ge\frac{c_1}4Q+\frac1{32}nr_{\mathrm n}^2-C$, with $C$ depending only on $c_1,C_1,C_2$. In particular
this holds for any $N'\ge\mu(\R^d)$ with $N'\le\delta n/2$ and $C_1N'\le n/32$.
\item (Constant part without noise) Without noise, $\tr(E_p^2)=nc_p^2+2c_p\int g_p\,d\mu_T+\tr\{(\Pi g_p\Pi)^2\}\ge\frac12nc_p^2+\tr\{(\Pi g_p\Pi)^2\}-2n^{-1}(\int g_p\,d\mu_T)^2$.
\end{enumerate}
\end{lemma}
\noindent\emph{Proof.} In Section~F6 of the complete supplement.

\begin{corollary}[Integral form]\label{S-cor:kl-int}
Let $f_0$ satisfy Assumption~\ref{S-ass:tr-density}(i), let $U_k$, $k\in\mathcal K=\Lambda\cap\{\rho\le|k|\le K\}$, be test vectors of Construction~2, 3 or~4 (Section~\ref{S-sec:tooltest}) with model
$\tilde u_k=q_k/\|q_k\|$ and constants $\varepsilon_U$, $\varepsilon_W$, and let $(m,o)$ be an envelope system for $r_p=c_p+g_p$ on $\mathcal K$ with $d_k(g_p)\le\varepsilon'm(k)$, where $r_p$ satisfies hypothesis~(3) of Lemma~\ref{S-lem:tv-generic}. Then, with $\kappa_U$,
$E_{\mathrm{diag}}$, $E_{\mathrm{lat}}$ as in Lemmas~\ref{S-lem:tv-generic} and~\ref{S-lem:tv-sum}, for every $\eta\in(0,1]$,
\[
\tr(E_p^2)\ge(1+\varepsilon_W^2)^2\kappa_U\varpi^{-1}\Big\{\frac{1-\eta}{(1+\varepsilon_W^2)^2}\Big(\int_{\rho\le|\omega|\le K}r_p^2-E_{\mathrm{lat}}\Big)-\frac2\eta E_{\mathrm{diag}}-\frac2\eta\varepsilon_W^4\varpi\#\mathcal K\,r_{\mathrm n}^2\Big\},
\]
where, if $f_0$ also satisfies Assumption~\ref{S-ass:tr-density}(ii), $(1+\varepsilon_W^2)^2\kappa_U\varpi^{-1}\ge\frac{\int\chi^2}{(2\pi)^d\sup\chi^2}\{1-C(\varepsilon_U+\varepsilon_W)-o(1)\}$ as $\rho\to\infty$ (and in any case $\kappa_U\ge(1+\varepsilon_W^2)^{-2}(\|\tilde G\|^{1/2}+\varepsilon_U+\varepsilon_W)^{-2}$ by Lemma~\ref{S-lem:tv-generic}(c)), and $\varpi\#\mathcal K\le CK^d$.
\end{corollary}
\noindent\emph{Proof.} In Section~F6 of the complete supplement.

The applications need the same bookkeeping: a lower bound on a band integral of $r_p^2$ (from an identifiability assumption), a test-vector lower bound whose error terms are small multiples of
the squared local parameter, possibly a truncation at a polynomial frequency, and, with noise, parts (c)--(d). Proposition~\ref{S-prop:kl-ID} does this once.

\begin{proposition}[Identifiability at a scale]\label{S-prop:kl-ID}
Let $P_n$ be sets of parameter values $p$ with $\int f_p^2/f_0<\infty$ and $Q_n\ge0$ a function on $P_n$; constants do not depend on $n$ or $p\in P_n$, and $r_{\mathrm n}=0$ without noise.
\begin{enumerate}[label=(\alph*)]
\item Assume:
\begin{enumerate}[label=(ID\arabic*)]
\item (Test vectors and band) there are $\kappa_0,c_1,C_1,C_2>0$ such that, for large $n$, there are test vectors, a functional $B_n\ge0$ on $P_n$ (the \emph{band integral}: $\int_{\rho\le|\omega|\le K}r_p^2$
in~(c), an integral over a fundamental cell on grids) and numbers $N'_n=o(n)$ such that, for $p\in P_n$, $B_n(p)\ge c_1Q_n(p)-C_1$ and
\[
\tr(E_p^2)\ge\kappa\{B_n(p)-\tfrac12c_1Q_n(p)-C_1\}-C_2N'_nr_{\mathrm n}^2\qquad\text{for some }\kappa=\kappa_{n,p}\ge\kappa_0;
\]
\item (Noise) with noise, $\mu(\R^d)=o(n)$ and $\int r_p^2\,d\mu\le C(Q_n(p)+1)$ on $P_n$.
\end{enumerate}
Then $\tr(E_p^2)\ge cQ_n(p)+cnr_{\mathrm n}^2-C$ for large $n$ and $p\in P_n$. If moreover the spectrum of $I+E_p$ on $V$ lies in $[c_0,C_0]$, both Kullback--Leibler divergences between $P_p$ and $P_0$
are at least $c'\{Q_n(p)+nr_{\mathrm n}^2\}-C'$.
\item (Truncation) Let $r^{\le}_p$ be real even symbols with $\int(r_p-r^{\le}_p)^2\,d\mu\le C$ on $P_n$ (for instance $r^{\le}_p=r_p1_{\{|\omega|\le A_n\}}$ when $\int_{|\omega|>A_n}r_p^2\,d\mu\le C$, or
$r^{\le}_p=c_p+g_p1_{\{|\omega|\le A_n\}}$ when $\int_{|\omega|>A_n}(r_p-c_p)^2\,d\mu\le C$). Then the bound on $\tr(E_p^2)$ in~(a) holds when (ID1)--(ID2) hold for $r^{\le}_p$ in place of $r_p$, that is, for
$E^{\le}_p=\Pi(r^{\le}_p\oplus r_{\mathrm n})\Pi$ in place of $E_p$.
\item (Tapered test vectors) Let $B_n(p)=\int_{\rho\le|\omega|\le K}r_p^2$, and let $U_k$, $\mathcal K$, $(m,o)$ and $r_p=c_p+g_p$ be as in Corollary~\ref{S-cor:kl-int}, with $E_{\mathrm{diag}}$ and $E_{\mathrm{lat}}$ those of
Lemma~\ref{S-lem:tv-sum} for the envelope system of $r_p$ (constant $c_p$). If, for large $n$ and $p\in P_n$, $\kappa_U\varpi^{-1}\ge2\kappa_0$, $\varepsilon_W\le C_W$, $E_{\mathrm{lat}}+8(1+C_W^2)^2E_{\mathrm{diag}}\le\frac12c_1Q_n(p)+C_1$ and, with noise,
$\varpi\#\mathcal K=o(n)$, then the inequality of (ID1) holds with $\kappa=\frac12\kappa_U\varpi^{-1}$, $N'_n=\varpi\#\mathcal K$ and $C_2=4(1+C_W^2)^2C_W^4/\varpi$.
\end{enumerate}
\end{proposition}
\noindent\emph{Proof.} In Section~F6 of the complete supplement.

\noindent It is applied in Lemmas~\ref{S-lem:gdkl} and~\ref{S-lem:pc-K}, Theorem~\ref{S-thm:gdperiodic} and Propositions~\ref{S-prop:quident}, \ref{S-prop:nlkl}, \ref{S-prop:qumle} and~\ref{S-prop:nlbeta}.
\section{The likelihood theorem}\label{S-sec:toollik}
Theorem~\ref{S-thm:lk-main} proves once the likelihood theory used throughout: local asymptotic normality and efficiency, the one-step estimator, nuisance parameters and contiguity, maximum
likelihood, REML and profile likelihood, and Bernstein--von Mises. The proofs are computations with Gaussian quadratic forms in the representation of Section~\ref{S-sec:tooltrace}; the design enters only
through the hypotheses of Section~\ref{S-sec:lk-hyp}, which the applications verify. Section~\ref{S-sec:lk-field} treats the field on $D$.

\subsection{Setting and notation}\label{S-sec:lk-setting}
The parameter is $p=(\tjet,\trem)$. The vector $\tjet\in\R^q$ collects the coordinates learned at a rate: the jet coordinates (centred if the smoothness is unknown) and, with measurement
error, $\sigma_\epsilon^2$, whose index we write $\epsilon$; the other indices $a$ are \emph{jet coordinates}. The nuisance is $\trem\in\R^r$. The truth is $p_0=(\tjetz,\tremz)$, $P_p$ is the law of the $n$
observations, $P_0=P_{p_0}$, and $\Sigma_p$ is their covariance matrix.

\emph{Representation} (Section~\ref{S-sec:tooltrace}). Let $\mathcal H=L^2(f_0)$ without noise and $\mathcal H=L^2(f_0)\oplus\ell^2(T_n)$ with noise, $f_0=f_{p_0}$, $V\subset\mathcal H$ the span of the observation vectors,
$\Pi$ the orthogonal projection onto $V$, and $Z=\Sigma_0^{-1/2}Y\sim\mathcal N(0,I_n)$, identified with a standard Gaussian vector on $V$. Frequencies range over $\R^d$, or, for grids in the folded representation,
over the cell $C_h$, with $|\omega|$ the distance to the dual lattice. A \emph{symbol} is an operator $G=g\oplus c$ on $\mathcal H$, multiplication by a real even function $g$ on the first summand and by a constant $c$ on the
second (absent without noise); symbols commute, and $\Pi G\Pi$ is a real symmetric matrix in the coordinates of $Z$. For every $p$,
\[
\Sigma_0^{-1/2}\Sigma_p\Sigma_0^{-1/2}=I+E_p,\qquad E_p=\Pi R_p\Pi|_V,\qquad R_p=r_p\oplus r_{\mathrm n},\quad r_p=\frac{f_p}{f_0}-1,\quad r_{\mathrm n}=\frac{\sigma_\epsilon^2}{\sigma_{\epsilon,0}^2}-1,
\]
and the derivatives of $\Sigma_0^{-1/2}\Sigma_p\Sigma_0^{-1/2}$ are represented by $\Pi(\partial R_p)\Pi$ wherever the bounds (E), (N) below hold (differentiation under the integral). The noise part $r_{\mathrm n}$ is affine
in $\sigma_\epsilon^2$ and does not depend on the other coordinates; $r_p$ does not depend on $\sigma_\epsilon^2$.

\emph{Local coordinates.} Fix a diagonal norming matrix $\Delta=\Delta_n$ with positive entries (in the applications $\Delta_n=\diag(I_n)^{-1/2}$ at $p_0$), let $u=\Delta^{-1}(\tjet-\tjetz)$, write $R_{u,\trem}$, $E_{u,\trem}$,
$P_{u,\trem}$ for the quantities at $(\tjetz+\Delta u,\trem)$, and $\partial_{u_a}=\Delta_{aa}\partial_{\tjets{a}}$. Let $L_n(u,\trem)=\log(dP_{u,\trem}/dP_0)$, $L_n(\trem)=L_n(0,\trem)$, $I_n(\trem)$ the Fisher information for $\tjet$
at $(\tjetz,\trem)$, $\Gamma_n(\trem)=\Delta I_n(\trem)\Delta$ and $\Gamma_n=\Gamma_n(\tremz)$. With $B_a=\Pi(\partial_{u_a}R_{0,\tremz})\Pi$ and $B_u=\sum_au_aB_a$, the normalised score $Z_n=\Delta\nabla_{\tjet}\log p_{\tjet,\tremz}|_{\tjetz}$ satisfies
\begin{equation}\label{S-eq:lk-score}
u^\top Z_n=\tfrac12\big\{Z^\top B_uZ-\tr B_u\big\},\qquad u^\top\Gamma_nu=\tfrac12\|B_u\|_\HS^2=\tfrac12\tr(\Pi S_v\Pi S_v),\quad v=\Delta u,
\end{equation}
where $S_v=\sum_av_a\partial_aR_{p_0}$ (Lemma~\ref{S-lem:lk-quad}). $Z_n(\trem)$ is the normalised score at $(\tjetz,\trem)$, with the same $\Delta$.

\emph{Norms.} For a symbol $G=g\oplus c$, $\sigma(G)=\sup\{\|Gw\|:w\in V,\|w\|=1\}=\|G\Pi\|_{\mathrm{op}}$ and $\|G\|_\mu^2=\int g^2\,d\mu+c^2n$, with $\mu$ the measure of (F3). We use: $\|\Pi G\Pi\|_{\mathrm{op}}\le\sigma(G)\le\max\{\sup|g|,|c|\}$;
$\sigma$ is a seminorm and $\sigma(\int_0^1G_t\,dt)\le\int_0^1\sigma(G_t)\,dt$; $\|\Pi G\Pi\|_\HS\le\|G\Pi\|_\HS$; for self-adjoint $X,Y$ on $V$, $|\tr(XY)|\le\|X\|_\HS\|Y\|_\HS$ and $|\tr(XY)|\le\|X\|_{\mathrm{op}}\|Y\|_1$; and
$\|\Pi G\Pi\|_1\le\tr(\Pi|G|\Pi)$, since $\Pi G\Pi=\Pi G_+\Pi-\Pi G_-\Pi$.

\begin{lemma}[Likelihood algebra]\label{S-lem:lk-quad}
Let $I+E=I+E_p$ be invertible on $V$, with eigenvalues $1+\lambda_i$, $N=E(I+E)^{-1}$ and $\psi(\lambda)=\log(1+\lambda)-\lambda/(1+\lambda)$. Then
\[
\log\frac{dP_p}{dP_0}=\mathcal V(p)-\mathcal K(p),\qquad\mathcal V(p)=\tfrac12\{Z^\top NZ-\tr N\},\qquad\mathcal K(p)=\tfrac12\sum_i\psi(\lambda_i)=\E_0\log\frac{dP_0}{dP_p},
\]
and $\E_p\log(dP_p/dP_0)=\frac12\sum_i\{\lambda_i-\log(1+\lambda_i)\}$. If the $1+\lambda_i$ lie in $[c,C]$, both divergences lie between $c'\|E\|_\HS^2$ and $C'\|E\|_\HS^2$; for $\mathcal K=\frac12\sum_i\psi(\lambda_i)$, $c'=c_\psi/2$ and $C'=C_\psi/2$, where
$c_\psi\lambda^2\le\psi(\lambda)\le C_\psi\lambda^2$ on $[c-1,C-1]$. With $B_a(p)=\Pi(\partial_{u_a}R_p)\Pi$ and $W_a=(I+E)^{-1}B_a(p)(I+E)^{-1}$,
\begin{equation}\label{S-eq:lk-scorep}
\partial_{u_a}\log p_p=\tfrac12\{Z^\top W_aZ-\tr W_a\}-\tfrac12\tr(W_aE),\qquad(\Delta I_n(p)\Delta)_{ab}=\tfrac12\tr\big((I+E)^{-1}B_a(p)(I+E)^{-1}B_b(p)\big).
\end{equation}
For real symmetric $N$, $\E(Z^\top NZ-\tr N)=0$ and $\E(Z^\top NZ-\tr N)^2=2\|N\|_\HS^2$; for $X$ in the second Wiener chaos of $Z$ and $s\ge2$, $\E|X|^s\le C_s(\E X^2)^{s/2}$ \citep[Theorem~5.10]{Janson1997}.
\end{lemma}
\noindent\emph{Proof.} In Section~F7.1 of the complete supplement.

\subsection{Hypotheses}\label{S-sec:lk-hyp}
Constants $c,C,C_0$ do not depend on $n$ or on the parameter. ``For $|u|\le T$'' means for every fixed $T$ and all large $n$.
\begin{enumerate}[leftmargin=2.2em]
\item[(P)] \emph{Sets.} $\mathcal U_n\subset\R^q$ is convex and contains $\{|u|\le T\}$. $U_n\subset\R^q$, the set over which the likelihood is maximised, contains $\{|u|\le T\}$, and $U_n^+\subset\mathcal U_n$, where $U_n^+$ is the union of the
closed unit cubes $k+[0,1]^q$, $k\in\Z^q$, that meet $U_n$. $H\subset\R^r$ is compact, convex and contains $\tremz$; it has nonempty interior in its affine hull, of dimension $r_H$ (it may be a point), and derivatives in $\trem$
are taken in that affine hull. $H_1\subset H$ is closed and nonempty, the set over which the nuisance is maximised ($H_1=H=\{\tremz\}$ without nuisance).
\item[(F1)] \emph{Two-sided bounds.} For $(u,\trem)\in\mathcal U_n\times H$, the spectrum of $I+E_{u,\trem}$ on $V$ lies in $[c_1,C_1]$, and $\sigma(R_{u,\trem})\le C_1$.
\item[(F2)] \emph{Restricted norms.} For every $T$ and every coordinate $a$, $\sup\{\sigma(\partial_{u_a}R_{u,\trem}):|u|\le T,\ \trem\in H\}\to0$.
\item[(F3)] \emph{Bessel bounds.} There is a measure $\mu$ on the frequency space with $\|G\Pi\|_\HS\le\|G\|_\mu$ and $\tr(\Pi|G|\Pi)\le\int|g|\,d\mu+|c|n$ for every symbol $G=g\oplus c$.
\item[(F4)] \emph{Normalisation.} The eigenvalues of $\Gamma_n$ lie in $[c,C]$. There are nonnegative functions $M_a$ (\emph{normalised envelopes}) for the jet coordinates with
$\int M_a^2\,d\mu\le C$, $\int M_a^4\,d\mu\to0$ and $\sup_{|\omega|\le A}M_a\to0$ for every $A$; with noise, $\Delta_{\epsilon\epsilon}^2n\le C$ and $\Delta_{\epsilon\epsilon}\to0$.
\item[(F5)] \emph{Low frequencies.} For every $A\ge1$ and measurable $g$: $\int_{|\omega|\le A}|g|\,d\mu\le C_0A^d\sup_{|\omega|\le A}|g|$ and $\int_{|\omega|>A}g^2\,d\mu\le C_0\int_{|\omega|>A}g^2\,d\omega$.
\item[(E)] \emph{Envelopes.} On $\mathcal U_n\times H$, $r_{u,\trem}(\omega)$ is twice continuously differentiable in $(u,\trem)$, with $|\partial_{u_a}r|\le M_a$ and $|\partial_{u_a}\partial_{u_b}r|\le M_aM_b$ for jet coordinates $a,b$;
the noise part is $r_{\mathrm n}=\Delta_{\epsilon\epsilon}u_\epsilon/\sigma_{\epsilon,0}^2$.
\item[(N)] \emph{Nuisance.} With $w'=w_{\gamma'}$ (on grids $m_{\gamma'}$) and $2\gamma'>d$, on $\mathcal U_n\times H$: the \emph{first-order bounds} $|\partial_{\trem} r|\le Cw'$ and $|\partial_{u_a}\partial_{\trem} r|\le M_aw'$, and $|\partial_{\trem}^2r|\le Cw'$.
The nuisance does not act on the noise part.
\item[(K)] \emph{Identifiability.} For $u\in U_n$, the Kullback--Leibler divergence between $P_{u,\tremz}$ and $P_0$, in either direction, is at least $c|u|^2-C$.
\item[(B)] \emph{Base point $\trem$.} For the representation at the base point $(\tjetz,\trem)$ (with $f_0$, $\Pi$, $Z$, $\mu$, $R$ those of $P_{\tjetz,\trem}$), (F2)--(F4) except the eigenvalue condition of (F4), and (E),
hold with $H=\{\trem\}$, $\mathcal U_n=\{|u|\le T\}$, the same constants and the same $\Delta$.
\end{enumerate}
The \emph{local hypotheses} are (F2)--(F4) and (E) with $H=\{\tremz\}$ and $\mathcal U_n=\{|u|\le T\}$. \emph{All the hypotheses} are (P), (F1)--(F5), (E), (N), (K) and (B) at every $\trem\in H$; they imply the hypotheses of
Theorem~\ref{S-thm:lk-main}(c) at every $\trem\in H$, since $H$ is convex and $0\in\mathcal U_n$.

\begin{theorem}[Verification]\label{S-thm:lk-verify}
Let $\mathcal U_n$ be convex and $H$ compact and convex, $\partial_a=\partial_{\tjets{a}}$, and, with constants independent of $n$:
\begin{enumerate}[label=(V\arabic*),leftmargin=2.6em]
\item $\mu$ satisfies (F3) and $d\mu/d\omega\le C_0$ (so (F5) holds); e.g.\ $\mu_T$, $\mu^\epsilon_T$ (Lemma~\ref{S-lem:gdhs}(a)--(b), the base density satisfying Assumption~\ref{S-ass:tr-density}(i)) or
$\Pi(\omega,\omega)\,d\omega$ on $C_h$ (Lemma~\ref{S-lem:pc-facts}).
\item On $\mathcal U_n\times H$, $r$ is $C^2$ in $(\tjet,\trem)$, does not depend on $\sigma_\epsilon^2$ (or $\sigma_\epsilon^2$ is a jet coordinate of $r$ and there is no second summand), and, for envelopes $m_a\ge0$, $w'=w_{\gamma'}$ ($m_{\gamma'}$ on grids) with $2\gamma'>d$, and a weight $e_n\ge1$,
$|\partial_ar|\le Cm_ae_n$, $|\partial_a\partial_br|\le Cm_am_be_n$, $|\partial_{\trem} r|,|\partial_{\trem}^2r|\le Cw'e_n$, $|\partial_a\partial_{\trem} r|\le Cm_aw'e_n$. Either \emph{(bounded case)} $e_n=1$ and $1+r\in[c,C]$, or
\emph{(truncated case)} $e_n=(1+|\omega|)^{\kappa_n}$, $\kappa_n\to0$, $\kappa_n\log n\le C$, $1+r\le Ce_n$, $1+r\in[c_A,C_A]$ for $|\omega|\le n^A$ (every $A$), $f_0\le C(1+|\omega|)^{-2\beta_0}$ with $2\beta_0>d$,
$\varkappa\le n^C$ (Lemma~\ref{S-lem:tr-sigma}(c)--(d)) and $m_a\le C\log n+C\log(1+|\omega|)$.
\item The eigenvalues of $\Gamma_n$ lie in $[c,C]$; for every jet coordinate $\Delta_{aa}^2\int m_a^2\,d\mu\le C$, and $\Delta_{aa}\sup m_a\to0$ or (truncated case) $\Delta_{aa}^4\int m_a^4\,d\mu\to0$ and
$\Delta_{aa}\sup_{|\omega|\le n^A}m_a\to0$ for every $A$. With noise, $r_{\mathrm n}=\Delta_{\epsilon\epsilon}u_\epsilon/\sigma_{\epsilon,0}^2$, $1+r_{\mathrm n}\in[c,C]$ on $\mathcal U_n$, $\Delta_{\epsilon\epsilon}^2n\le C$, $\Delta_{\epsilon\epsilon}\to0$.
\end{enumerate}
Then (F1)--(F5), (E) and (N) hold on $\mathcal U_n\times H$ with $M_a=C_*\Delta_{aa}m_ae_n$ and $w'e_n$ for $w'$ (at most $w_{\gamma''}$, resp.\ $m_{\gamma''}$, for any $\gamma''\in(d/2,\gamma')$). (B) holds at $\trem$ if
(V1)--(V3), except the eigenvalue bound, hold at the base point $(\tjetz,\trem)$ with the same constants and $\Delta$; in the bounded case, if $f_{\tjetz,\trem}/f_0\in[c,C]$ (folded on grids) and the base density
at $\trem$ satisfies the hypotheses of (V1).
\end{theorem}
\noindent\emph{Proof.} In Section~F7.2 of the complete supplement.

\noindent \emph{Log-score form.} $|\partial_a\log f|\le Cm_a$, $|\partial_a\partial_b\log f|\le Cm_am_b$ and the analogues in $\trem$ give (V2) with any weight satisfying $1+r\le Ce_n$, as $\partial_ar=(1+r)\partial_a\log f$ and
$\partial_a\partial_br=(1+r)(\partial_a\partial_b\log f+\partial_a\log f\,\partial_b\log f)$. (K) comes from Section~\ref{S-sec:toolkl}; with noise, Proposition~\ref{S-prop:kl-ID} gives divergences at least
$c'\{Q_n+nr_{\mathrm n}^2\}-C'$ with $r_{\mathrm n}=\Delta_{\epsilon\epsilon}u_\epsilon/\sigma_{\epsilon,0}^2$, and for $\Delta=\operatorname{diag}(I_n)^{-1/2}$, $I_{n,\epsilon\epsilon}\le n/(2\sigma_{\epsilon,0}^4)$
(Lemma~\ref{S-gd-lem:bessel}(c)) gives $n\Delta_{\epsilon\epsilon}^2\ge2\sigma_{\epsilon,0}^4$, so $nr_{\mathrm n}^2\ge2u_\epsilon^2$ (for a general diagonal $\Delta$ this lower bound on $n\Delta_{\epsilon\epsilon}^2$, which (F4) does not give, is needed); the eigenvalue bound from Section~\ref{S-sec:tooltest}, by assumption, or, at other base points,
from Theorem~\ref{S-thm:lk-main}(c1).

\begin{lemma}[Consequences of the hypotheses]\label{S-lem:lk-bounds}
\begin{enumerate}[label=(\roman*)]
\item Under the local hypotheses, for $|u|\le T$, $R_u=R_{u,\tremz}=\sum_au_a\partial_{u_a}R_{0,\tremz}+\varrho_u$, where $\varrho_u$ has no noise part and $\|\varrho_u\|_\mu^2\le\frac14q|u|^4\sum_a\int M_a^4\,d\mu\to0$, and
$\sigma(R_u)\to0$ uniformly.
\item Under (F4) and (E), at every point where (E) holds: $\|\partial_{u_a}R\|_\mu\le C$ and $\|\partial_{u_a}\partial_{u_b}R\|_\mu\le(\int M_a^4\,d\mu\int M_b^4\,d\mu)^{1/4}\to0$, the second derivatives involving $\epsilon$ being zero.
\item Under (P), (F4), (F5), (E) and (N), on $\mathcal U_n\times H$: $\|R_{u,\trem}\|_\mu^2\le C(1+|u|^2)$ and $\|\partial_{\trem} R\|_\mu,\|\partial_{u_a}\partial_{\trem} R\|_\mu,\|\partial_{\trem}^2R\|_\mu\le C$.
\item Under (F4) and (F5), if the first-order bounds of (N) hold on $\{u\}\times[\tremz,\trem]$: $\|R_{u,\trem}-R_{u,\tremz}\|_\mu^2\le C\int w'^2\,d\mu\le C$ (the constant uses $w'\le1$ and the boundedness of $H$). If they hold on $\{0\}\times[\tremz,\trem]$, then, with $r^{\trem}=r_{0,\trem}$,
$\|\partial_{u_a}R_{0,\trem}-\partial_{u_a}R_{0,\tremz}\|_\mu\to0$, $\int_{|\omega|>A}(r^{\trem})^2\,d\mu\le C\int_{|\omega|>A}w'^2\,d\omega$ and $\int_{|\omega|\le A}|r^{\trem}|\,d\mu\le CA^d$ for $A\ge1$.
\end{enumerate}
\end{lemma}
\noindent\emph{Proof.} In Section~F7.2 of the complete supplement.

\begin{lemma}[Suprema of chaos fields]\label{S-lem:lk-sup}
Let $K$ be a compact convex set with nonempty interior in its affine hull, of dimension $k$, $\nabla$ the gradient along that hull, $s>k$, and $X$ a random field on $K$ with almost surely $C^1$ paths. For $0<\delta\le1$,
\[
\E\sup_K|X|^s\le C\delta^{-k}\sup_K\E|X|^s+C\delta^{s-k}\sup_K\E|\nabla X|^s,
\]
with $C$ depending on $k$, $s$ and $K$ only, and unchanged when $K$ is translated.
\end{lemma}
\noindent\emph{Proof.} In Section~F7.2 of the complete supplement.

\subsection{The theorem}\label{S-sec:lk-thm}
\begin{theorem}[Likelihood theorem]\label{S-thm:lk-main}
All limits are as $n\to\infty$; probabilities of events involving maximisers are outer probabilities.
\begin{enumerate}[label=(\alph*)]
\item \emph{Local asymptotic normality.} Under the local hypotheses, for every bounded sequence $u_n$, under $P_0$, $L_n(u_n,\tremz)=u_n^\top Z_n-\tfrac12u_n^\top\Gamma_nu_n+o_P(1)$;
$\E Z_n=0$, $\Cov Z_n=\Gamma_n$ and $\Gamma_n^{-1/2}Z_n\Rightarrow\mathcal N(0,I_q)$. Along every subsequence on which $\Gamma_n\to\Gamma$ the model is locally asymptotically normal with norming $\Delta$ and matrix $\Gamma$, so the local
asymptotic minimax and convolution theorems hold with the bound $\mathcal N(0,\Gamma^{-1})$ for $\Delta^{-1}(T_n-\tjetz)$ (that is, $\mathcal N(0,I_q)$ for $\Gamma^{1/2}\Delta^{-1}(T_n-\tjetz)$).
\item \emph{Uniform local expansion; one-step estimator.} Under the local hypotheses, for every $T$, under $P_0$,
\[
\sup_{|u|\le T}\big|\Delta\nabla_{\tjet}\ell_n(\tjetz+\Delta u,\tremz)-Z_n+\Gamma_nu\big|\to0\ \text{in probability},\qquad\sup_{|u|\le T}\big\|\Delta I_n(\tjetz+\Delta u,\tremz)\Delta-\Gamma_n\big\|\to0,
\]
where $\ell_n$ is the log-likelihood and $I_n(p)$ the Fisher information for $\tjet$ at $p$. Let the hypotheses of~(c) hold at $\tremu{*}$, let $\Delta^{-1}(\ttjet-\tjetz)=O_P(1)$ under $P_0$, and
$\htjet=\ttjet+\hat I^{-1}\nabla_{\tjet}\ell_n(\ttjet,\tremu{*})$, with $\hat I=I_n(\ttjet,\tremu{*})$ or any $\hat I$ with $\Delta\{\hat I-I_n(\ttjet,\tremu{*})\}\Delta\to0$ in $P_0$-probability ($\htjet=\ttjet$ if
$\ell_n(\cdot,\tremu{*})$ is not differentiable at $\ttjet$ or $\hat I$ is singular). Then $\Delta^{-1}(\htjet-\tjetz)=\Gamma_n^{-1}Z_n(\trem)+o_P(1)$
under $P_{\tjetz,\trem}$, for every $\trem$ at which the hypotheses of~(c) hold.
\item \emph{Nuisance.} Let $\trem\in\R^r$, and assume: the local hypotheses and (F5); the spectrum of $I+E_{0,\trem}$ on $V$ lies in $[c_1,C_1]$; on the segment $[\tremz,\trem]$, $r_{0,\tremp}$ and $\partial_{u_a}r_{0,\tremp}$ are
continuously differentiable in $\tremp$ along the segment with the first-order bounds of (N), $|\partial_{\trem} r_{0,\tremp}|\le Cw'$ and $|\partial_{\trem}\partial_{u_a}r_{0,\tremp}|\le M_aw'$, the nuisance not acting on the noise part; and
(B) at $\trem$. (No bound on $\partial_{\trem}^2r$ and no convexity of $H$ are needed; (B) is used in (c4)--(c5), and in (c1)--(c2) only to justify the representation of the score and information at $(\tjetz,\trem)$.) Then:
\begin{enumerate}[label=(c\arabic*)]
\item $\Gamma_n(\trem)-\Gamma_n\to0$; in particular the eigenvalues of $\Gamma_n(\trem)$ lie in $[c/2,2C]$ for large $n$;
\item $Z_n(\trem)-Z_n\to0$ in $P_0$-probability;
\item $P_{\tjetz,\trem}$ and $P_0$ are mutually contiguous; more precisely $\sup_n\E_0e^{(1+\delta)L_n(\trem)}<\infty$ for some $\delta>0$;
\item (a) and (b) hold at the base point $(\tjetz,\trem)$: $\log(dP_{u_n,\trem}/dP_{\tjetz,\trem})=u_n^\top Z_n(\trem)-\frac12u_n^\top\Gamma_n(\trem)u_n+o_{P_{\tjetz,\trem}}(1)$ for bounded $u_n$, and $Z_n(\trem)-Z_n\to0$ in
$P_{\tjetz,\trem}$-probability;
\item if the same hypotheses hold at $\tremu{*}$ and $\Delta^{-1}(T_n-\tjetz)=\Gamma_n^{-1}Z_n(\tremu{*})+o_{P_{\tjetz,\tremu{*}}}(1)$, then $\Delta^{-1}(T_n-\tjetz)=\Gamma_n^{-1}Z_n(\trem)+o_{P_{\tjetz,\trem}}(1)$; such a $T_n$ is regular
and attains the bound of~(a) at $(\tjetz,\trem)$, along every subsequence on which $\Gamma_n$ converges.
\end{enumerate}
\item \emph{Maximum likelihood.} Under all the hypotheses, let $D_n:U_n\times H\to\R$ be deterministic with $\sup|D_n|\le C$ and $\sup_{|u|\le T,\trem\in H}|\nabla_uD_n|\to0$ for every $T$ ($D_n=0$ for the likelihood). Then:
\begin{enumerate}[label=(d\arabic*)]
\item every maximiser $(\hat u,\htrem)$ of $L_n+D_n$ over $U_n\times H_1$ satisfies $\hat u=\Gamma_n^{-1}Z_n+o_P(1)$ under $P_0$; the same holds for any $(\hat u,\htrem)$ that is such a maximiser on events of probability tending to one;
\item (tails) there is $c'>0$ such that for every $\varepsilon>0$ there is $T$ with $P_0\big(L_n(u,\trem)\le-c'|u|^2$ for all $u\in U_n$ with $|u|\ge T$ and all $\trem\in H\big)\ge1-\varepsilon$ for large $n$;
\item (expansion on compacts) $\sup_{|u|\le T,\trem\in H}\big|L_n(u,\trem)-u^\top Z_n+\frac12u^\top\Gamma_nu-L_n(\trem)\big|\to0$ in $P_0$-probability for every $T$; $\trem\mapsto L_n(\trem)$ is Lipschitz on $H$ with an
$O_P(1)$ constant, and $\sup_H|L_n(\trem)|=O_P(1)$.
\end{enumerate}
\item \emph{Unknown mean: REML and profile likelihood.} Let the data be $M\xi+(\text{data})$, with $M$ a known $n\times r_0$ matrix of rank $r_0$, $r_0$ fixed, and $\xi$ unknown. Under all the hypotheses, every maximiser over
$U_n\times H_1$ of the restricted (REML) likelihood, and of the profile likelihood (maximised over $\xi$ as well), satisfies $\hat u=\Gamma_n^{-1}Z_n+o_P(1)$ under every $\xi$, where $Z_n$ is the score of the model with the mean
known (not a statistic, but with the same law for every $\xi$).
\item \emph{Bernstein--von Mises.} Under all the hypotheses, with $U_n=\Delta^{-1}(\Theta-\tjetz)$ for a compact $\Theta$, let the prior be $\pi(d\tjet)\,\pi_H(d\trem)$, where $\pi$ has a bounded density on $\Theta$, continuous and
positive at $\tjetz$, and $\pi_H$ is a probability measure on $H_1$. Then $\|\Pi_n(u\in\cdot\mid\text{data})-\mathcal N(\Gamma_n^{-1}Z_n,\Gamma_n^{-1})\|_{\mathrm{TV}}\to0$ in $P_0$-probability, and the posterior mean of $u$ is
$\Gamma_n^{-1}Z_n+o_P(1)$. The same holds for the posterior based on the restricted likelihood, which is also the marginal posterior under a flat prior on $\xi$. If the hypotheses hold only with
$U_n=\Delta^{-1}(\Theta_{\mathrm{near}}-\tjetz)$, $\Theta_{\mathrm{near}}\subset\Theta$, and $P_0(\sup\{L_n(\tjet,\trem):\tjet\in\Theta\setminus\Theta_{\mathrm{near}},\trem\in H_1\}\ge-t_n)\to0$ with $t_n+\log\det\Delta\to\infty$,
the total variation statement still holds for the posterior on $\Theta$.
\end{enumerate}
\end{theorem}

\begin{corollary}[Near region]\label{S-cor:lk-near}
Let $\Theta_{\mathrm{near}}=\Theta_{\mathrm{near},n}$ be a set of parameter values whose image $U_n=\Delta^{-1}(\Theta_{\mathrm{near}}-\tjetz)$, in centred coordinates, satisfies (P) with a convex $\mathcal U_n\supset U_n^+$ (for unknown
smoothness, the near region $\{|\beta-\beta_0|<C_0/\Lsc \}$, with $\mathcal U_n$ the image of $\{|\beta-\beta_0|<2C_0/\Lsc \}\cap\Theta'$), and let all the hypotheses hold on it. Then (d1)--(d3), (e) and (f) hold with the maximisation
(and the posterior) restricted to $\Theta_{\mathrm{near}}\times H_1$. Consequently, if every maximiser over $\Theta\times H_1$ lies in $\Theta_{\mathrm{near}}\times H_1$ with probability tending to one (for unknown
smoothness: Proposition~\ref{S-prop:far} with $\mathcal P\supset\Theta\times H$, its bound $P(\sup_{\mathcal P_{\rm far}}L_n\ge-M)\to0$ for every $M$, and $L_n(\tjetz,\trems{1})=O_P(1)$ for some $\trems{1}\in H_1$ by (c3)), every maximiser over $\Theta\times H_1$ satisfies $\hat u=\Gamma_n^{-1}Z_n+o_P(1)$.
\end{corollary}
\noindent\emph{Proof.} In Section~F7.3 of the complete supplement.

\subsection{Theorem~\ref{thm:efficiency} of the main text}\label{S-sec:lk-mainthm}
The regularity conditions of Theorem~\ref{thm:efficiency}, in words, are:
\textbf{(R1)} at every parameter value considered, every linear combination of the observations has a variance between fixed multiples $c$ and $C$ of its variance under the true parameter;
\textbf{(R2)} it changes little when the parameter moves by a multiple of its standard error;
\textbf{(R3)} the design spreads the information over frequencies in a controlled way;
\textbf{(R4)} the rescaled information $\Gamma_n=\Delta_nI_n\Delta_n$ stays away from singularity, and the spectral density changes smoothly with the parameter;
\textbf{(R5)} the nuisance changes the spectral density only beyond the jet, and (R2)--(R4) hold at every nuisance value;
\textbf{(R6)} the model is identifiable globally: parameter values far from the truth fit the data clearly worse.
The \emph{local} conditions of the main text are (R2)--(R5), the \emph{global} ones (R1) and (R6). Precisely, part~(a) uses (R2)--(R4), and the fact that the bound does not depend on the true value of the nuisance, used in Theorems~\ref{thm:main1} and~\ref{thm:main3}, also (R5) and (R1) at $(\tjetz,\trem)$ for every $\trem\in H$; part~(b) uses the conditions of~(a) at every $\trem\in H$; part~(c) uses (R1)--(R6). The conditions of Section~\ref{sec:setting} imply them (Theorems~\ref{thm:main1} and~\ref{thm:main3}), but they can also be checked directly.

Theorem~\ref{thm:efficiency} restates Theorem~\ref{S-thm:lk-main} with $\Delta=\Delta_n=\diag(I_n)^{-1/2}$. Its conditions are those of Section~\ref{S-sec:lk-hyp}: (R1) is (F1), (R2) is (F2), (R3) is (F3) and (F5), (R4) is (F4) and (E), (R5) is (N) and
(B), and (R6) is (P) and (K); Theorem~\ref{S-thm:lk-verify} derives all but (P) and (K) from pointwise bounds on the symbols, and (K) comes from Section~\ref{S-sec:toolkl}. Part~(a) is Theorem~\ref{S-thm:lk-main}(a) (the bound ``less spread out in the worst case over a few standard errors'' is the local asymptotic minimax theorem for bowl-shaped losses, and the convolution theorem holds
too) and, for the independence of the bound from the nuisance, (c1)--(c3) at each $\trem\in H$, whose hypotheses are the local hypotheses, (F5), the spectral bound of (F1) at $(\tjetz,\trem)$, the first-order bounds of (N) and (B) at $\trem$ (these are
the hypotheses of Theorem~\ref{S-thm:lk-main}(c); ``all the conditions of~(a)'' means that they hold at every $\trem\in H$). In part~(b), ``error of the order of the standard error'' means $\Delta_n^{-1}(\ttjet-\tjetz)=O_P(1)$ under
$P_0$; the one-step statement is Theorem~\ref{S-thm:lk-main}(b) with $\hat I=I_n(\ttjet,\tremu{*})$, and its efficiency (regularity and attainment of the bound at $(\tjetz,\trem)$) is (c5); the information at the
estimate, $\Delta_nI_n(\htjet,\tremu{*})\Delta_n-\Gamma_n\to0$ in probability whenever $\Delta_n^{-1}(\htjet-\tjetz)=O_P(1)$, and the Wald intervals are proved below. In part~(c), the expansion is (d1) with $D_n=0$, $U_n=\Delta_n^{-1}(\Theta-\tjetz)$, $\Theta$ a compact box containing $\tjetz$ in its interior, and $H_1=\{\tremu{*}\}$ (nuisance fixed) or $H$ (nuisance maximised), efficiency is (c5) with $\tremu{*}=\tremz$, the Wald
intervals are proved below, and the unknown mean is~(e), which gives the expansion $\hat u=\Gamma_n^{-1}Z_n+o_P(1)$, hence the limit $\mathcal N(0,\Gamma^{-1})$ along subsequences on which $\Gamma_n\to\Gamma$, under every $\xi$
(regularity is not claimed there). If $\Gamma_n$ does not converge, its eigenvalues lie in a fixed compact subset of $(0,\infty)$ by (F4), so every subsequence has a further subsequence on which $\Gamma_n$ converges to a nonsingular $\Gamma$, and the statements involving $\Gamma$ hold along it. The posterior statement after the theorem is~(f); the statement on unknown smoothness is Corollary~\ref{S-cor:lk-near} and Section~\ref{S-sec:lk-scope}(1).
\noindent\emph{Proof of the information at the estimate and the Wald intervals.} In Section~F7.4 of the complete supplement.

\noindent\emph{Proof of (a) and (b).} In Section~F7.5 of the complete supplement.

\noindent\emph{Proof of (c).} In Section~F7.6 of the complete supplement.

\noindent\emph{Proof of (d).} In Section~F7.7 of the complete supplement.

\noindent\emph{Proof of (e).} In Section~F7.8 of the complete supplement.

\noindent\emph{Proof of (f).} In Section~F7.9 of the complete supplement.

\subsection{The field on $D$}\label{S-sec:lk-field}
For designs dense in $D$, without measurement error, the score is asymptotically independent of the field on $D$, the experiments converge to a product, and $\htrem$ converges to maximisers of the
likelihood of the field. Theorem~\ref{S-thm:indep} is the case $T_n=G_h$.

\emph{Setting.} The data are $Y(t)$, $t\in T_n$, $T_n\subset D$ finite. Let $H_D$ be the closed span in $L^2(P_0)$ of $\{Y(t):t\in D\}$, $\mathcal F_D=\sigma(H_D)$, $H_T=\mathrm{span}\{Y(t):t\in T\}$ with orthogonal
projection $P_T$ in $H_D$, and $\mathcal F_n=\sigma(H_{T_n})$.

\begin{lemma}[Projections]\label{S-lem:proj}
If every $t\in D$ is a limit of points $t_n\in T_n$, then $P_{T_n}\to I$ strongly on $H_D$.
\end{lemma}
\noindent\emph{Proof.} In Section~F7.10 of the complete supplement.

\noindent The lemma holds verbatim with $P_0$ replaced by any $P_\theta$ with $f_\theta$ integrable ($H_D$, $P_{T_n}$ and $K=K_\theta$ in $L^2(P_\theta)$); it is used so for Proposition~\ref{S-prop:infolimit}. Its hypothesis
holds when $\sup_{x\in D}\dist(x,T_n)\to0$, and for grids, since $D$ lies in the closure of its interior.

\begin{lemma}[Conditional expectations]\label{S-lem:condexp}
Under the hypothesis of Lemma~\ref{S-lem:proj}, $\E_0[V\mid\mathcal F_n]\to V$ in $L^1(P_0)$ for every $V\in L^1(\mathcal F_D)$.
\end{lemma}
\noindent\emph{Proof.} In Section~F7.10 of the complete supplement.

\begin{lemma}[Mixing for the second chaos]\label{S-lem:mixing}
Let $X_n$ be in the second Wiener chaos of $H_D$, with $\Var X_n\to\sigma^2$ and $X_n\Rightarrow\mathcal N(0,\sigma^2)$. Then $\E_0[e^{itX_n}V]\to e^{-\sigma^2t^2/2}\E_0[V]$ for every $t\in\R$ and bounded $\mathcal F_D$-measurable $V$.
\end{lemma}
\noindent\emph{Proof.} In Section~F7.10 of the complete supplement.

\begin{theorem}[The field on $D$]\label{S-thm:lk-field}
In the setting above, let every point of $D$ be a limit of points of $T_n$, and let the laws of $\{Y(t):t\in D\}$ at $(\tjetz,\trem)$ and $(\tjetz,\tremz)$ be equivalent for every $\trem\in H$ (by the spectral
Feldman--H\'ajek theorem \citep[Theorem~4]{SkorokhodYadrenko1973} this holds when $f_0$ satisfies Assumption~\ref{S-ass:ellip} and $\int(f_{\tjetz,\trem}/f_0-1)^2\,d\omega<\infty$, e.g.\ when $|\log(f_{\tjetz,\trem}/f_0)|\le Cw_{\gamma'}$
with $2\gamma'>d$; see also \citealp{Castruccio2026}, proof of Theorem~1). Let $L(\trem)=\log(dP_{\tjetz,\trem}|_{\mathcal F_D}/dP_0|_{\mathcal F_D})$.
\begin{enumerate}[label=(\roman*)]
\item $L_n(\trem)\to L(\trem)$ in $P_0$-probability, and $P_{\tjetz,\trem}$ and $P_0$ are mutually contiguous.
\item Under the hypotheses of Theorem~\ref{S-thm:lk-main}(a): $\E_0[e^{itu_n^\top Z_n}V]-e^{-t^2u_n^\top\Gamma_nu_n/2}\E_0[V]\to0$ for every bounded $u_n$, $t\in\R$ and bounded $\mathcal F_D$-measurable $V$. Along every subsequence with
$\Gamma_n\to\Gamma$, $(Z_n,L_n(\trems{1}),\dots,L_n(\trems{k}))\Rightarrow(Z,L(\trems{1}),\dots,L(\trems{k}))$ under $P_0$ for $\trems{j}\in H$, with $Z\sim\mathcal N(0,\Gamma)$ independent of $\mathcal F_D$.
\item Under the hypotheses of Theorem~\ref{S-thm:lk-main}(c) at every $\trem\in H$, along every subsequence with $\Gamma_n\to\Gamma$, the experiments $(P_{u,\trem}:u\in\R^q,\trem\in H)$ converge to
$(\mathcal N(u,\Gamma^{-1})\otimes P_{\tjetz,\trem}|_{\mathcal F_D}:u\in\R^q,\trem\in H)$.
\item Under the hypotheses of Theorem~\ref{S-thm:lk-main}(d), with $D_n=0$: $\Gamma_n^{-1}Z_n$, hence the limit of $\hat u$, is asymptotically independent of the field on $D$ in the sense of~(ii); $L$ has a version with
continuous paths on $H$ and $\sup_H|L_n-L|\to0$ in probability; every maximiser satisfies $L(\htrem)\ge\sup_{H_1}L-o_P(1)$; and, with $M\subset H_1$ the (random, nonempty, compact) set of maximisers of $L$ on $H_1$,
$\dist(\htrem,M)\to0$ in probability, so $\htrem\to\htrems{\infty}$ if $M=\{\htrems{\infty}\}$ almost surely. The proof uses Theorem~\ref{S-thm:lk-main}(d) only through (d1) and (d3) at the maximisers; so (iv) holds for
maximisers over $\Theta\times H_1$ when Corollary~\ref{S-cor:lk-near} supplies (d1) and (d3) on a near region in which every maximiser lies with probability tending to one.
\end{enumerate}
\end{theorem}
\noindent\emph{Proof.} In Section~F7.10 of the complete supplement.

\subsection{What the theorem does not give}\label{S-sec:lk-scope}
(1) With unknown smoothness (F1) and (K) fail on the whole parameter set (the spectral ratio behaves like $|\omega|^{-2(\beta-\beta_0)}$); the theorem applies on the near region
$\{|\beta-\beta_0|<C_0/\Lsc \}$ in centred coordinates (Corollary~\ref{S-cor:lk-near}, (f)), and the far region is Section~\ref{S-sec:toolfar}. (2) Theorem~\ref{S-thm:lk-field} assumes no measurement error; Theorem~\ref{S-thm:lk-main},
contiguity included, holds with noise. (3) The eigenvalue bound of (F4) and (K) are inputs; grid comparisons such as the Whittle information enter (b) through $\hat I$. (4) Nothing is uniform in $\trem$, and no rates are given.
\section{Far from the true smoothness}\label{S-sec:toolfar}
Far from the true smoothness, $|\beta-\beta_0|\ge C_0/\Lsc $ ($\Lsc $ the logarithm of the highest informative frequency), $f_p/f_0$ behaves like $|\omega|^{-2(\beta-\beta_0)}$ and the likelihood has
no useful expansion; we show that it is there exponentially smaller than at the truth, uniformly. On each small cube of parameters the covariances are bracketed at a cost $e^{n\delta/2}$, and the
Hellinger affinity between the truth and the upper bracket is bounded by that of sparse, nearly uncorrelated Fourier-type coefficients in a band (Ostrowski's theorem). The hypotheses of the abstract
bound (Section~\ref{S-sec:far-abstract}) are verified for grids, quasi-uniform designs and measurement error in Sections~\ref{S-sec:far-brackets}--\ref{S-sec:far-settings}. Matrix norms are operator norms.

\subsection{The abstract bound}\label{S-sec:far-abstract}
\emph{Setting.} $Y\in\R^n$ has law $P_p=\mathcal N(0,\Sigma_p)$, $p\in\mathcal P\subset\R^q$ compact, containing the truth $p_0$, inside an open convex $\mathcal P'$. For a design $T_n$, an even
integrable spectral density $g$ and $s^2\ge0$, let $\Sigma[g]=(K_g(t-u))_{t,u\in T_n}$, $K_g(x)=\int e^{i\omega\cdot x}g(\omega)\,d\omega$, and $\Sigma[g,s^2]=\Sigma[g]+s^2I$; so
$\Sigma_p=\Sigma[f_p,\sigma_\epsilon^2]$, with $\sigma_\epsilon^2$ a coordinate of $p$ under measurement error and $0$ otherwise. Let $L_n(p)=\log(dP_p/dP_{p_0})(Y)$, $\beta$ the smoothness coordinate,
$\Lsc\to\infty$ the logarithmic scale of the setting (Section~\ref{sec:setting}), $C_0\ge1$, and $\mathcal P_{\rm far}=\{p\in\mathcal P:|\beta-\beta_0|\ge C_0/L\}$, the other coordinates (jet, nuisance, noise variance) being arbitrary.

\emph{The statistic.} Let $\mathcal K\subset\R^d$ be finite, $w_k\in\C^n$, $X_k=\sum_jw_{k,j}Y_j=U_k+iV_k$, and $\mathbf X=(U_k,V_k)_{k\in\mathcal K}\in\R^m$, $m=2\#\mathcal K$. Under
$\mathcal N(0,\Sigma[g,s^2])$ its covariance is $A[g]+s^2A^\epsilon$, with $A[g]$ computed from $\Sigma[g]$ and $A^\epsilon$ from $I$. Each $g$ has nominal values $\varphi_g(k)>0$ ($g_h(k)$ on grids, $g(k)$
otherwise); $D_g$ is diagonal with entries $\kappa\varphi_g(k)$, each repeated for $U_k,V_k$, $\kappa>0$ not depending on $g$; $x_k(g)=\log\{\varphi_g(k)/\varphi_{f_0}(k)\}$ and $x_k(p)=x_k(f_p)$. With
$C_{kl}=\E X_k\overline{X_l}$ and $P_{kl}=\E X_kX_l$, $\E U_kU_l,\E V_kV_l=\frac12\mathrm{Re}(C_{kl}\pm P_{kl})$ and $\E U_kV_l,\E V_kU_l=\frac12\mathrm{Im}(P_{kl}\mp C_{kl})$. Real and imaginary parts of a
complex matrix have norm at most its own, so, with $\hat C,\hat P$ the matrices $C,P$ divided by $2\kappa\{\varphi_g(k)\varphi_g(l)\}^{1/2}$,
\begin{equation}\label{S-eq:far-real}
\|D_g^{-1/2}A[g]D_g^{-1/2}-I\|\le2(\|\hat C-I\|+\|\hat P\|),
\end{equation}
and the same without the two $I$'s for $A^\epsilon$ normalised by $D_{f_0}$.

\emph{Hypotheses.} There are $\rho_n,\delta_n,\delta'_n,\varepsilon_n,\varepsilon'_n\ge0$, $\mathcal N_n\ge1$, $c_0>0$ with:
\begin{enumerate}[label=(FR\arabic*)]
\item\label{S-far-H1} \emph{Brackets.} $\mathcal P_{\rm far}$ is covered by $\mathcal N_n$ cubes $Q\subset\mathcal P'$ of side $\rho_n$ with centres $p_Q\in\mathcal P_{\rm far}$, each with spectral densities $f^\pm_Q$ and $s^2_\pm\ge0$
($=0$ without noise) such that $\Sigma^\pm_Q=\Sigma[f^\pm_Q,s^2_\pm]$ satisfy $0<\Sigma^-_Q\le\Sigma_p\le\Sigma^+_Q$ ($p\in Q$) and $\Sigma^+_Q\le e^{\delta_n}\Sigma^-_Q$, and $|x_k(f^+_Q)-x_k(p_Q)|\le\delta'_n$
for $k\in\mathcal K$.
\item\label{S-far-H2} \emph{Statistic.} $\|D_g^{-1/2}A[g]D_g^{-1/2}-I\|\le\varepsilon_n$ for $g=f_0$ and $g=f^+_Q$ (every $Q$); $A^\epsilon\ge0$ and $s^2\|D_{f_0}^{-1/2}A^\epsilon D_{f_0}^{-1/2}\|\le\varepsilon'_n$
for $s^2\in\{\sigma_{\epsilon,0}^2\}\cup\{s^2_+\}$; $\varepsilon'_n=0$ without noise.
\item\label{S-far-H3} \emph{Separation.} $\sum_{k\in\mathcal K}\min\{x_k(p_Q)^2,1\}\ge c_0m\Lsc ^{-2}$ for every centre $p_Q$.
\end{enumerate}
Let $\bar\varepsilon_n=\varepsilon_n+\varepsilon'_n$, $\zeta(x)=\log\cosh(x/2)$, $\bar\zeta=\min\{\zeta,1\}$, $c_\zeta>0$ with $\bar\zeta(x)\ge c_\zeta\min\{x^2,1\}$, and, for positive definite $A_1,A_2$,
$\Phi(A_1,A_2)=\frac12\sum_i\bar\zeta(\log\mu_i)$, $\mu_i$ the eigenvalues of $A_1^{-1}A_2$. The Hellinger affinity of $\mathcal N(0,A_1)$ and $\mathcal N(0,A_2)$ is $\prod_i\{2\mu_i^{1/2}/(1+\mu_i)\}^{1/2}$ and
$(1+\mu)/(2\mu^{1/2})=\cosh(\frac12\log\mu)$, so its $-\log$ is $\frac12\sum_i\zeta(\log\mu_i)\ge\Phi(A_1,A_2)$.

\begin{lemma}[Affinity and Ostrowski's theorem]\label{S-lem:far-affinity}
Let $A_1,A_2$ be positive definite $m\times m$ and $D_1,D_2$ positive diagonal with $\|D_j^{-1/2}A_jD_j^{-1/2}-I\|\le\varepsilon\le\frac13$, and $a_1\le\dots\le a_m$ the sorted $\log(D_2/D_1)_{ii}$. Then
$\Phi(A_1,A_2)\ge\frac14\sum_i\bar\zeta(a_i)-m\varepsilon^2$; for $\mathbf X$ without noise, $D_1=D_{f_0}$, $D_2=D_g$, this is $\Phi\ge\frac12\sum_{k}\bar\zeta(x_k(g))-m\varepsilon^2$.
\end{lemma}
\noindent\emph{Proof.} In Section~F8.1 of the complete supplement.

\begin{lemma}[Affinity with noise]\label{S-lem:nlaffinity}
Let \ref{S-far-H2} hold with $\bar\varepsilon_n\le\frac1{20}$, $g=f^+_Q$, $s^2=s^2_+$, $\mathcal A$ the affinity of the laws of $\mathbf X$ under $(f_0,\sigma_{\epsilon,0}^2)$ and $(g,s^2)$, $x_k=x_k(g)$,
$\mathcal K_\pm=\{k:x_k\ge-1\}$, $\{k:x_k<-1\}$, $m_\pm=2\#\mathcal K_\pm$, $A_0=A[f_0]+\sigma_{\epsilon,0}^2A^\epsilon$, $A_g=A[g]+s^2A^\epsilon$, and $\Phi_\pm=\Phi(A_0^\pm,A_g^\pm)$ for the principal
blocks $A^\pm$ indexed by $\mathcal K_\pm$. Then, with absolute constants $c_A>0$, $C_A$,
$-\log\mathcal A\ge\frac12(\Phi_++\Phi_-)\ge c_A\sum_{k\in\mathcal K}\min\{x_k^2,1\}-C_Am\bar\varepsilon_n^2$.
\end{lemma}
\noindent\emph{Proof.} In Section~F8.1 of the complete supplement.

\begin{proposition}[Far-region bound]\label{S-prop:far}
Let \ref{S-far-H1}--\ref{S-far-H3} hold with $\bar\varepsilon_n\le\frac1{20}$. Then, for every $t\ge0$,
\begin{equation}\label{S-eq:far-main}
P_{p_0}\Big(\sup_{p\in\mathcal P_{\rm far}}L_n(p)\ge-t\Big)\le\mathcal N_n\exp\Big\{\frac t2+\frac{n\delta_n}4+c_Am\delta'_n+C_Am\bar\varepsilon_n^2-c_Ac_0\frac m{L^2}\Big\}.
\end{equation}
Let $\kappa_n=c_Ac_0m\Lsc ^{-2}$. If $\frac14n\delta_n+c_Am\delta'_n+C_Am\bar\varepsilon_n^2\le\frac12\kappa_n$, the right side is at most $\mathcal N_ne^{t/2-\kappa_n/2}$; if also $\kappa_n\to\infty$ and
$\log\mathcal N_n=o(\kappa_n)$, then $P_{p_0}(\sup_{\mathcal P_{\rm far}}L_n\ge-\frac12\kappa_n)\le\mathcal N_ne^{-\kappa_n/4}\to0$, so, as $L_n(p_0)=0$, with probability tending to one every maximiser over $\mathcal P$ lies outside $\mathcal P_{\rm far}$, and
$P_{p_0}(\sup_{\mathcal P_{\rm far}}L_n\ge-M)\to0$ for every $M$.
\end{proposition}
\noindent\emph{Proof.} In Section~F8.1 of the complete supplement.

\begin{lemma}[Separation from a band condition]\label{S-lem:far-lattice}
Let $K\ge1$, $B=\{K/2\le|\omega|\le K\}$, $H$ an open half-space through $0$ or the lexicographically positive half-space (so $H\cap(-H)=\emptyset$ and $\R^d\setminus(H\cup-H)$ lies in a hyperplane),
$s\le K/C$, $\mathcal K=s\Z^d\cap B\cap H$, so $m=2\#\mathcal K\in[cs^{-d}K^d,Cs^{-d}K^d]$, and $x$ real and even, $C^1$ on the $\sqrt d\,s$-neighbourhood of $B$ with $|\nabla x|\le G$ there. Then
$\sum_{k\in\mathcal K}\min\{x(k)^2,1\}\ge cm\{K^{-d}\int_B\min\{x^2,1\}\,d\omega-C(s/K+Gs)\}$.
\end{lemma}
\noindent\emph{Proof.} In Section~F8.1 of the complete supplement.

\begin{lemma}[Contrasts]\label{S-lem:far-contrast}
Let $M$ be a known $n\times r_0$ matrix of rank $r_0$ and $A$ an $n\times(n-r_0)$ matrix of rank $n-r_0$ with $A^\top M=0$. Under the hypotheses of Proposition~\ref{S-prop:far}, \eqref{S-eq:far-main} holds for
the log-likelihood ratio of the contrasts $A^\top Y$ (REML) with an extra factor $e^{Cr_0}$.
\end{lemma}
\noindent\emph{Proof.} In Section~F8.1 of the complete supplement.

\subsection{Brackets}\label{S-sec:far-brackets}
Throughout, on $\mathcal P'$, where $p$ has dimension $q$ and smoothness $\beta\in[\beta_-,\beta_+]$, $\beta_->d/2$: each $f_p$ is even and continuous with
$c(1+|\omega|)^{-2\beta}\le f_p\le C(1+|\omega|)^{-2\beta}$, $C^1$ on $\R^d\setminus\{0\}$ with $|\nabla_\omega\log f_p|\le Cw_1$ there, and satisfies the \emph{log-score bounds}
$|\partial_{p_a}\log f_p|\le C(1+\log(1+|\omega|))$ for every coordinate $a$ but the noise variance. For the parameters of Section~\ref{S-sec:unknown} these follow from Assumption~\ref{S-ass:F}(i):
$|\partial_\tau\log f|=1$, $|\partial_{\theta_j}\log f|\le C$, $|\partial_\beta\log f|\le C+2\log(1+|\omega|)$. Every $p$ in a cube $Q\subset\mathcal P'$ of side $\rho$ is within $\sqrt q\rho/2$ of its centre
$p_Q$, so, integrating along the segment, $|\log f_p-\log f_{p_Q}|\le C_4\rho(1+\log(1+|\omega|))$, $C_4$ the constant of the log-score bounds times $q/2$ (the $\ell^1$ distance to $p_Q$ is at most $q\rho/2$). Let
\begin{equation}\label{S-eq:far-brackets}
f^\pm_Q=f_{p_Q}\exp\{\pm C_4\rho(1+\log(1+|\omega|))\},\qquad s^2_\pm=\sigma^2_Q\pm\rho\ \ (\text{with noise}).
\end{equation}

\begin{lemma}[Brackets]\label{S-lem:far-brackets}
Let $\rho\le1/\Lsc $ be small.
\begin{enumerate}[label=(\roman*)]
\item For $p\in Q$, $f^-_Q\le f_p\le f^+_Q$, hence $\Sigma^-_Q\le\Sigma_p\le\Sigma^+_Q$ for every design. The brackets are even and continuous, satisfy the two-sided bound with smoothness
$\beta_Q\mp C_4\rho/2$, and are $C^1$ off the origin with $|\nabla_\omega\log f^\pm_Q|\le Cw_1$ there, with constants independent of $Q$.
\item \emph{Grids} ($\Lsc =\log(1/h)$). $f^+_{Q,h}\le e^{C'\rho \Lsc }f^-_{Q,h}$ and $|\log f^+_{Q,h}-\log f_{p_Q,h}|\le C'\rho \Lsc $ on $\R^d$; hence $\Sigma[f^+_Q]\le e^{C'\rho \Lsc }\Sigma[f^-_Q]$,
$\log\det(\Sigma[f^-_Q]^{-1}\Sigma[f^+_Q])\le C'n\rho \Lsc $, and~\ref{S-far-H1} holds with $\delta_n=\delta'_n=C'\rho \Lsc $.
\item \emph{Other designs.} Let $\rho\ge n^{-C_\rho}$ and $\lambda_{\min}(\Sigma^-_Q)\ge n^{-C_\lambda}$ for every cube; this holds if the points of $T_n$ are at least $n^{-C_s}$ apart (without noise), or with noise whose
variance ranges over a compact subset of $(0,\infty)$. Then for large $n$, $\Sigma^+_Q\le e^\delta\Sigma^-_Q$ with $\delta=C'\rho\log n$; so~\ref{S-far-H1} holds with $\delta_n=C'\rho\log n$ and, if $\varphi_g=g$ and
$\mathcal K\subset\{|\omega|\le n\}$, $\delta'_n=C\rho\log n$.
\end{enumerate}
\end{lemma}
\noindent\emph{Proof.} In Section~F8.2 of the complete supplement.

\begin{lemma}[Brackets with noise]\label{S-lem:nlbrackets}
Let $\sigma_\epsilon^2$ range over a compact subset of $(0,\infty)$ and $Q\subset\mathcal P'$ be a cube of side $\rho\ge n^{-C_\rho}$ with brackets~\eqref{S-eq:far-brackets}. For some $C'$ and large $n$,
\ref{S-far-H1} holds with $\delta_n=C'\rho\log n$, and $\delta'_n=C\rho\log n$ for $\mathcal K\subset\{|\omega|\le n\}$.
\end{lemma}
\noindent This is Lemma~\ref{S-lem:far-brackets}(i),~(iii).

\subsection{Sparse statistics}\label{S-sec:far-sparse}
\emph{Grids.} Fix a real $\chi\in C_c^\infty(D^\circ)$, $\chi\not\equiv0$, supported in a cube of side $L_\chi$; let $B_h=\{\pi/(4h)\le|\omega|\le\pi/(2h)\}$, for an integer $R\ge1$ let $\mathcal K_R$ be the
points of $(2\pi R/L_\chi)\Z^d\cap B_h$ in the lexicographically positive half-space, $X_k=h^d\sum_{t\in G_h}\chi(t)e^{-ik\cdot t}Y(t)$, $m=2\#\mathcal K_R\asymp(Rh)^{-d}$, and $\mathcal G_h$ the class of even
continuous $g$ with $c(1+|\omega|)^{-2b}\le g\le C(1+|\omega|)^{-2b}$ for some $b\in[(\beta_-+d/2)/2,\beta_+]$, $C^1$ off the origin with $|\nabla_\omega\log g|\le Cw_1$; by
Lemma~\ref{S-lem:far-brackets}(i) it contains $f_p$, $p\in\mathcal P'$, and the upper brackets.

\begin{lemma}[Tapered coefficients on grids]\label{S-lem:far-sparse}
For every $M$, uniformly in $g\in\mathcal G_h$, with $\varphi_g=g_h$ and $\kappa=\frac12(2\pi)^d\|\chi\|_2^2$: the variances of $\mathrm{Re}\,X_k$, $\mathrm{Im}\,X_k$ are $\kappa g_h(k)\{1+O(h)\}$, and
\ref{S-far-H2} holds with $\varepsilon_n=C_M(R^{-M}+h^M)+Ch$, $\varepsilon'_n=0$. Moreover $|\nabla\log g_h|\le Ch$ on $B'_h=\{\pi/(8h)\le|\omega|\le3\pi/(4h)\}$.
\end{lemma}
\noindent\emph{Proof.} In Section~F8.3 of the complete supplement.

\emph{Designs with local polynomial reproduction.} Let $T'$, $h$, $u_t$, $a_t(g)=\int u_tg$, $\chi$, $L_\chi$, $\Lambda=(2\pi/L_\chi)\Z^d$, $g_k=\chi e^{-ik\cdot x}$, $p_k=\sum_ta_t(g_k)e^{i\omega\cdot t}$ and
$q_k=\check\chi(\cdot-k)$ be as in Section~\ref{S-sec:tooltest} (Lemmas~\ref{S-gd-lem:lpr}, \ref{S-gd-lem:close}, \ref{S-gd-lem:taperc}); under Assumption~\ref{S-ass:nlregular}, use the whole design, the weights of
Lemma~\ref{S-lem:nllpr} and $r_n$ in place of $h$. For a band $B=\{K/2\le|\omega|\le K\}$ and $R=\lceil \Lsc^2\rceil$, let $\mathcal K_R$ be the points of $R\Lambda\cap B$ in a fixed open half-space,
$X_k=\sum_ta_t(g_k)\{Y(t)+\epsilon_t\}$ ($\epsilon_t=0$ without noise), $m=2\#\mathcal K_R\asymp(K/R)^d$. Under $(g,s^2)$, with $\langle gp,p'\rangle=\int gp\bar p'$ and $a(g)=(a_t(g))_t$,
$\E X_k\overline{X_l}=\langle gp_k,p_l\rangle+s^2\langle a(g_k),a(g_l)\rangle$ and $\E X_kX_l=\langle gp_k,p_{-l}\rangle+s^2\langle a(g_k),a(g_{-l})\rangle$. Let $\mathcal G$ be the class of densities with
the bounds at the beginning of Section~\ref{S-sec:far-brackets}, some smoothness in $[(\beta_-+d/2)/2,\beta_++1]$ and fixed constants; it contains $f_0$ and the upper brackets.

\begin{lemma}[Sparse coefficients]\label{S-lem:nlsparse}
Take $\varphi_g=g$, $\kappa=\frac12(2\pi)^d\|\chi\|_2^2$, $b_-=(\beta_-+d/2)/2$.
\begin{enumerate}[label=(\alph*)]
\item \emph{With noise.} Let $N_n=n^{1/(2\beta_0)}$, $\Lsc =\log N_n$, $M_n=\Lsc ^{\kappa_1}$, $K=N_n/M_n$; let the design satisfy the fill-distance hypothesis of Proposition~\ref{S-prop:nlorders} or
Assumption~\ref{S-ass:nlregular}, and the degree $m$ of reproduction satisfy $(m+1)(1/d-1/(2\beta_0))>d/(2\beta_0)$ (true under Assumption~\ref{S-ass:nlregular}, see the proof of
Proposition~\ref{S-prop:nlbeta}(a); otherwise take $m$ large), and also $2m+2+d>2(\beta_++1)$ (under the fill-distance hypothesis take $m$ large; under Assumption~\ref{S-ass:nlregular} this is an additional condition on its degree $m$). For every $\kappa_2$ there is a choice of the auxiliary $\lambda$ of Lemma~\ref{S-gd-lem:close}, a power of $\Lsc $, such that, uniformly in
$g\in\mathcal G$, \ref{S-far-H2} holds with $\varepsilon_n=C\Lsc ^{-\kappa_2}$, $\varepsilon'_n=CM_n^{-2\beta_0}$.
\item \emph{Quasi-uniform designs without noise.} Let $T_n$ satisfy Assumption~\ref{S-ass:quasi}, $\Lsc =\frac1d\log n$, $K=n^{1/d}\Lsc ^{-\kappa_1}$, $m\ge\beta_++d+1$. Uniformly in $g\in\mathcal G$,
\ref{S-far-H2} holds with $\varepsilon_n=C(\Lsc ^{-\kappa_1b_-}\log\Lsc +\tau_{\Lsc}+\Lsc ^{-2M+2d})$ for every $M$, $\varepsilon'_n=0$, where $\tau_{\Lsc}\le C_M\Lsc ^{-M}$.
\end{enumerate}
\end{lemma}
\noindent\emph{Proof.} In Section~F8.3 of the complete supplement.

\subsection{The three settings}\label{S-sec:far-settings}
In each setting the hypotheses are the bounds at the beginning of Section~\ref{S-sec:far-brackets} on $\mathcal P'$ (nuisance and noise variance being coordinates of $p$) and a band condition: on grids,
for $p\in\mathcal P$ with $|\beta-\beta_0|\ge1/\Lsc $ and $h\le h_0$,
\begin{equation}\label{S-eq:far-bandgrid}
\inf_{a\in\R}h^d\int_{B_h}\min\Big\{\Big(\log\frac{f_{p,h}}{f_{0,h}}-a\Big)^2,1\Big\}\,d\omega\ge c\min\{(\beta-\beta_0)^2,1\}
\end{equation}
(Assumption~\ref{S-ass:K}(ii)); for other designs, for $p\in\mathcal P$, $K\ge K_0$ and $|\beta-\beta_0|\ge1/\log K$,
\begin{equation}\label{S-eq:far-bandK}
\inf_{a\in\R}K^{-d}\int_{K/2\le|\omega|\le K}\min\Big\{\Big(\log\frac{f_p}{f_0}-a\Big)^2,1\Big\}\,d\omega\ge c\min\{(\beta-\beta_0)^2,1\}
\end{equation}
(Assumption~\ref{S-ass:nlbeta}(iii)). Under Assumption~\ref{S-ass:K} the bounds of Section~\ref{S-sec:far-brackets} are its part~(i) with Assumption~\ref{S-ass:F}(i),(iii) on $\Theta'$; under
Assumption~\ref{S-ass:nlbeta}, its part~(i). Constants below may depend on $C_0$.

\begin{corollary}[Far region in the three settings]\label{S-cor:far}
Assume the bounds of Section~\ref{S-sec:far-brackets}, let $\mathcal P_{\rm far}=\{p\in\mathcal P:|\beta-\beta_0|\ge C_0/\Lsc \}$, and assume one of:
\begin{enumerate}[label=(\alph*)]
\item \emph{grids}, $\Lsc =\log(1/h)$, \eqref{S-eq:far-bandgrid}, $C_0\ge1$; let $N=C\Lsc ^{(2d+3)q}$, $\kappa=n\Lsc ^{-2d-2}$;
\item \emph{quasi-uniform designs}, $\Lsc =\frac1d\log n$: Assumption~\ref{S-ass:quasi} (no noise), \eqref{S-eq:far-bandK}, $C_0\ge2$; let $N=C\Lsc ^{\kappa_3q}$, $\kappa=n\Lsc ^{-(\kappa_1+2)d-2}$;
\item \emph{measurement error}, $\Lsc =\log N_n$, $N_n=n^{1/(2\beta_0)}$: data $Y(t)+\epsilon_t$, noise variance in a compact subset of $(0,\infty)$, the fill-distance hypothesis of
Proposition~\ref{S-prop:nlorders} or Assumption~\ref{S-ass:nlregular} (in the latter case with $2m+2+d>2(\beta_++1)$ for its degree $m$, as Lemma~\ref{S-lem:nlsparse}(a) requires), \eqref{S-eq:far-bandK}, $C_0\ge2$; let $N=n^C$, $\kappa=N_n^dL^{-(\kappa_1+2)d-2}$.
\end{enumerate}
Then, for suitable $\kappa_1,\kappa_3$ (depending on $d$, $\beta_\pm$) in (b),(c), there is $c>0$ with $P_{p_0}(\sup_{\mathcal P_{\rm far}}L_n\ge-t)\le Ne^{t/2-c\kappa}$ for all $t\ge0$ and small $h$ (large
$n$). Consequently, with probability tending to one, $L_n\le-\frac c2\kappa$ on $\mathcal P_{\rm far}$ ($\kappa=n(\log n)^{-C}$ in~(b), $N_n^d(\log n)^{-C}$ in~(c)), every maximiser lies outside
$\mathcal P_{\rm far}$, and $P_{p_0}(\sup_{\mathcal P_{\rm far}}L_n\ge-M)\to0$ for every $M$.
\end{corollary}
\noindent\emph{Proof.} In Section~F8.4 of the complete supplement.

\noindent With nuisance coordinates on grids (Theorem~\ref{S-thm:jointbeta}), the log-score bound in $\trem$ holds as $|\partial_{\trem}\log f|\le C$, and~\eqref{S-eq:far-bandgrid} at $(\tjet,\trem)$ follows from
the condition at $(\tjet,\tremz)$ whenever $|\log f_{\tjet,\trem,h}-\log f_{\tjet,\tremz,h}|\le Ch^{\gamma'}$ on $B_h$, since $|\min\{x^2,1\}-\min\{y^2,1\}|\le2|x-y|$ for every level $a$.

\subsection{Unknown smoothness: near and far regions combined}\label{S-sec:far-U}
Every result with the smoothness unknown has the same proof: the likelihood theorem on the near region $\{|\beta-\beta_0|<C_0/\Lsc\}$ in centred coordinates (Corollary~\ref{S-cor:lk-near}), and Corollary~\ref{S-cor:far}
on the far region. Theorem~\ref{S-thm:far-U} does this once, for maximum likelihood with the nuisance fixed or maximised, REML and profile likelihood, and the posterior.

\emph{Setting.} $\tjet$ includes the smoothness $\beta$; $\Theta$ is a compact box containing $\tjetz$ in its interior and $\Theta'$ an open convex neighbourhood; with noise, $\tjet$ includes the noise variance and
$\Theta$ is replaced by $\Theta\times S$, $S$ a compact subset of $(0,\infty)$. $H$ is a compact convex nuisance set containing $\tremz$ ($H=\{\tremz\}$ without nuisance), $\Lsc$ the logarithmic scale of one of the
settings of Corollary~\ref{S-cor:far}, $C_{\min}=1$ on grids and $2$ otherwise, $\Theta_{\mathrm{near}}=\Theta\cap\{|\beta-\beta_0|<C_0/\Lsc\}$, and $u=\Delta_n^{-1}(\tjetc-\tjetcz)$ in centred coordinates.

\begin{theorem}[Unknown smoothness]\label{S-thm:far-U}
Assume:
\begin{enumerate}[label=(U\arabic*)]
\item (near region) for some $C_0\ge C_{\min}$, all the hypotheses of Section~\ref{S-sec:lk-hyp} hold with $U_n$ the image of $\Theta_{\mathrm{near}}$, $\mathcal U_n$ that of $\Theta'\cap\{|\beta-\beta_0|<2C_0/\Lsc\}$, and the
nuisance set $H$;
\item (far region) the bounds of Section~\ref{S-sec:far-brackets} hold on an open convex $\mathcal P'\supset\Theta\times H$, and the remaining hypotheses of Corollary~\ref{S-cor:far} in one of the settings (a)--(c), the band
condition holding at every $(\tjet,\trem)\in\Theta\times H$.
\end{enumerate}
Let $H_1\subset H$ be closed and nonempty, and $\kappa$ as in Corollary~\ref{S-cor:far}. Then, under $P_0$:
\begin{enumerate}[label=(\alph*)]
\item (far region) with probability tending to one, $L_n\le-c\kappa$ on $\{|\beta-\beta_0|\ge C_{\min}/\Lsc\}\times H$, and every maximiser of the likelihood over $\Theta\times H_1$ lies in $\Theta_{\mathrm{near}}\times H_1$;
\item (maximum likelihood) every maximiser over $\Theta\times H_1$ satisfies $\hat u=\Gamma_n^{-1}Z_n+o_P(1)$;
\item (unknown mean) if the eigenvalues of $\Sigma_p$, $p\in\Theta\times H$, lie in $[n^{-C},n^C]$, then, with a mean as in Theorem~\ref{S-thm:lk-main}(e), every maximiser over $\Theta\times H_1$ of the restricted and of
the profile likelihood satisfies $\hat u=\Gamma_n^{-1}Z_n+o_P(1)$ under every value of the mean;
\item (posterior) if $\Delta_{n,\beta\beta}\Lsc\to0$ and $\Delta_{n,aa}\ge n^{-C}$ for every coordinate (for instance, if $\Delta_n\asymp\diag(I_n)^{-1/2}$ and the diagonal entries of $I_n$ are at most $n^C$), then, with the mean known and a prior $\pi(d\tjet)\,\pi_H(d\trem)$ on $\Theta\times H_1$ as in Theorem~\ref{S-thm:lk-main}(f) (the density of $\pi$ bounded,
and continuous and positive at $\tjetz$, in raw coordinates), the conclusions of Theorem~\ref{S-thm:lk-main}(f) hold for the posterior on $\Theta\times H_1$.
\end{enumerate}
\end{theorem}
\noindent\emph{Proof.} In Section~F8.5 of the complete supplement.

\noindent \emph{Applications.} Theorems~\ref{S-thm:globalmle} and~\ref{S-thm:jointbeta} (grids), Proposition~\ref{S-prop:qumle} (quasi-uniform designs) and Proposition~\ref{S-prop:nlbeta}(c) (measurement error) verify (U1)--(U2);
Proposition~\ref{S-prop:qureml} and Remark~F10 read off~(c) and~(d), and Section~\ref{S-sec:semipar} applies the theorem to an augmented family. The lower bound $\Delta_{n,aa}\ge n^{-C}$ of~(d) holds on grids, where $\Delta_h$ is comparable to the Whittle norming ($\Delta_{h,aa}^{-2}\asymp\int_{C_h}m_a^2\le h^{-C}$), and for the general-design
norming $\Delta_n=\diag(I_n)^{-1/2}$, whose diagonal entries of $I_n$ are at most $n^C$.
\section{General designs}\label{S-sec:designs}
This section proves the results of Section~\ref{sec:part1} of the main text for a design $T_n\subset D$ of $n$ distinct points without noise: information bounds (Section~\ref{S-pa-sec:info}; Bessel's inequality, the Landau bound of
Section~\ref{S-sec:christoffel} and Construction~2), the conditional likelihood theory (Section~\ref{S-sec:gdconditional}; Theorem~\ref{S-thm:lk-main}, its hypotheses verified once in Lemma~\ref{S-pa-lem:verify}),
and designs on which it applies (Sections~\ref{S-sec:designslik}--\ref{S-sec:quasi}), including quasi-uniform designs with unknown smoothness (Construction~3 and Section~\ref{S-sec:toolfar}); Section~\ref{S-sec:quad} compares maximum likelihood with the quadrature version of the
spectral moment estimator of \citet{Castruccio2026} on independent and stratified random points. The representation is
that of Section~\ref{S-sec:tr-rep} without noise: $\mathcal H=L^2(f_0)$, $V$ spanned by $e^{i\langle t,\cdot\rangle}$, $t\in T_n$, $\mu_T=k_Tf_0\,d\omega$; $s_v=\partial_v\log f$ is the unfolded score symbol in direction $v$.

\subsection{Information bounds}\label{S-pa-sec:info}
Let $f=f_\theta$, $\theta\in\Theta\subset\R^p$, satisfy Assumption~\ref{S-ass:tr-density}, let $I_T(\theta)$ be the Fisher information of $(Y(t))_{t\in T}$, and compute $\mu_T$, $k_T$ with $f_0=f$.

\begin{theorem}[Design-free upper bound]\label{S-gd-thm:bound}
Under Assumption~\ref{S-ass:tr-density}:
\begin{enumerate}[label=(\alph*)]
\item for every finite $T\subset D$, $\mu_T(\R^d)=n$ and, in the order of positive semidefinite matrices,
$I_T(\theta)\le\frac12\int ss^\top d\mu_T$, where $s=\nabla_\theta\log f_\theta$; equality holds in direction $v$ when $s_v$ is constant;
\item there is $C$, depending only on $f$ and $D$, such that $k_Tf\le C$ on $\R^d$ for every finite $T\subset D$; and for every $\varepsilon>0$ there is
$\rho$, depending only on $f$, $D$ and $\varepsilon$, such that $k_T(\omega)f(\omega)\le(1+\varepsilon)|D|/(2\pi)^d$ for $|\omega|\ge\rho$ and every finite $T\subset D$;
\item consequently, with $V_n=(2\pi)^dn/|D|$ and $\Phi_v(V)=\sup\{\int_Es_v^2:E\subset\{|\omega|\ge\rho\},|E|\le V\}$, for every finite $T\subset D$ with $n$ points,
\[
v^\top I_T(\theta)v\le\frac C2\int_{|\omega|<\rho}s_v^2\,d\omega+\frac{1+\varepsilon}2\,\frac{|D|}{(2\pi)^d}\,\Phi_v(V_n).
\]
\end{enumerate}
\end{theorem}
\noindent\emph{Proof.} In Section~F9.1 of the complete supplement.

\begin{corollary}[Rates]\label{S-gd-cor:rates}
Under Assumption~\ref{S-ass:tr-density}, suppose $s_v^2\le A|\omega|^{-2\gamma}$ for $|\omega|\ge\rho_0$, for some $\rho_0\ge1$ and $\gamma\ge0$ (then $\int_{|\omega|<\rho_0}s_v^2<\infty$ by Assumption~\ref{S-ass:tr-density}(i) and~(iii)). Then,
uniformly over all sets $T\subset D$ of $n$ points:
\begin{enumerate}[label=(\alph*)]
\item if $\gamma>d/2$, $v^\top I_Tv\le C$: no design learns such a direction consistently, locally uniformly, if these bounds hold uniformly on a neighbourhood of $\theta$ (by the argument of Corollary~\ref{S-gd-cor:minimax});
\item if $0\le\gamma<d/2$, $v^\top I_Tv\le Cn^{1-2\gamma/d}$; if moreover $|\omega|^{2\gamma}s_v^2\to A$, then
\[
\limsup_{n\to\infty}\ \sup_{T}\ \frac{v^\top I_Tv}{n^{1-2\gamma/d}}\le\frac{|D|\,A\,|S^{d-1}|}{2(2\pi)^d(d-2\gamma)}\Big(\frac{(2\pi)^d}{|D|\,|B_1|}\Big)^{1-2\gamma/d};
\]
\item if $\gamma=d/2$, $\limsup_{n\to\infty}\sup_{T}v^\top I_Tv/\log n\le|D|\,A\,|S^{d-1}|/\{2d(2\pi)^d\}$.
\end{enumerate}
Here $|B_1|$ and $|S^{d-1}|$ are the volume of the unit ball and the area of the unit sphere.
\end{corollary}
\noindent\emph{Proof.} In Section~F9.1 of the complete supplement.

\noindent A regular grid attains~(c) (Theorem~\ref{S-thm:info}, Section~\ref{S-sec:examples}); for $\gamma<d/2$ a cubic grid fills a cube rather than a ball of frequencies and averages the score over the folds,
so it falls below~(b).

\begin{corollary}[Lower bound for every design and every estimator]\label{S-gd-cor:minimax}
Let $j$ be a coordinate, and suppose that Assumption~\ref{S-ass:tr-density} holds at every $\theta$ in a neighbourhood $U$ of $\theta_0$, with constants $C_f,M_f$, functions $\delta_R$ and bounds
on $\int_{|\omega|<\rho_0}s^2$ not depending on $\theta$, and that $s_{\theta,j}^2\le A(\theta)|\omega|^{-d}$ for $|\omega|\ge\rho_0$, with $A$ continuous at $\theta_0$. Let $T_n\subset D$ be any sets of $n$ points and
$\hat\theta_{j,n}$ any estimators based on $(Y(t))_{t\in T_n}$. Then
\[
\lim_{M\to\infty}\ \liminf_{n\to\infty}\ \log n\ \sup_{\theta\in U,\,|\theta-\theta_0|\le M(\log n)^{-1/2}}\E_\theta(\hat\theta_{j,n}-\theta_j)^2\ \ge\ \frac{2d(2\pi)^d}{|D|\,A(\theta_0)\,|S^{d-1}|}.
\]
The same argument with Corollary~\ref{S-gd-cor:rates}(b) gives, for $s_{\theta,j}^2\le A|\omega|^{-2\gamma}$ with $0\le\gamma<d/2$, a lower bound $cn^{-(1-2\gamma/d)}$ on the local minimax risk over balls of
radius $Mn^{-(1/2-\gamma/d)}$.
\end{corollary}
\noindent\emph{Proof.} In Section~F9.1 of the complete supplement.

\subsubsection{The lower bound for designs without large gaps}\label{S-gd-sec:lower}
The upper bound is attained under Assumption~\ref{S-ass:design}: the local fill distance $h_n(K)=\sup_{x\in K}\min_{t\in T_n}|x-t|$ has $\log\{1/h_n(K)\}\ge(\frac1d-o(1))\log n$ for every compact
$K\subset D^\circ$. A boundary coefficient is informed equally, on a logarithmic scale, by all frequencies up to the sampling rate, and Construction~2 isolates all but the last few scales.

\begin{assumption}\label{S-gd-ass:boundary}
$c(1+|\omega|)^{-2\beta}\le f\le C(1+|\omega|)^{-2\beta}$ with $2\beta>d$, and Assumption~\ref{S-ass:tr-density}(ii)--(iii) hold. The coordinate $\theta_J$ has a bounded score symbol with
$|\nabla s_J(\omega)|\le C(1+|\omega|)^{-d/2-1}$ and $|\omega|^ds_J(\omega)^2\to A$ as $|\omega|\to\infty$. Every other coordinate $\theta_j$ has a bounded score symbol with $|s_j|\le C(1+|\omega|)^{-\gamma_j}$ and
$|\nabla s_j|\le C(1+|\omega|)^{-\gamma_j-1}$ for some $\gamma_j\in[0,d/2)$; with $b_j(K)=(\int_{|\omega|\le K}s_j^2)^{1/2}$, $b_j(K)\ge cK^{d/2-\gamma_j}$, and the Gram matrix of $(s_j/b_j(K))_{j\ne J}$ in
$L^2(\{1\le|\omega|\le K\})$ has eigenvalues bounded away from zero as $K\to\infty$.
\end{assumption}
\noindent The two-sided bound gives Assumption~\ref{S-ass:tr-density}(i) (Peetre's inequality). For the Mat\'ern family in $d=4$ with $\nu$ known, $\theta_J=a$, $A=\beta^2$, and the only other coordinate
is $\tau$ ($s_\tau=1$, $\gamma=0$). Write $I_T^{\mathrm{eff}}(\theta_J)=\{(I_T^{-1})_{JJ}\}^{-1}$.

\begin{theorem}[Lower bound]\label{S-gd-thm:lower}
Under Assumptions~\ref{S-ass:design} and~\ref{S-gd-ass:boundary},
$\liminf_{n\to\infty}I_{T_n}^{\mathrm{eff}}(\theta_J)/\log n\ge|D|\,A\,|S^{d-1}|/\{2d(2\pi)^d\}$.
\end{theorem}

\begin{corollary}[Universality for boundary coefficients]\label{S-gd-cor:universal}
Under Assumptions~\ref{S-ass:design} and~\ref{S-gd-ass:boundary},
\[
\lim_{n\to\infty}\frac{(I_{T_n})_{JJ}}{\log n}=\lim_{n\to\infty}\frac{I_{T_n}^{\mathrm{eff}}(\theta_J)}{\log n}=\frac{|D|\,A\,|S^{d-1}|}{2d(2\pi)^d}.
\]
To first order, the information about a boundary coefficient depends on the design only through $n$ and $|D|$, and estimating the other coordinates costs nothing; for the Mat\'ern range in $d=4$
it is $|D|\beta^2\log n/(64\pi^2)\{1+o(1)\}$ for every design satisfying Assumption~\ref{S-ass:design}.
\end{corollary}
\noindent\emph{Proof.} In Section~F9.1.1 of the complete supplement.

\begin{corollary}[Rates for intermediate orders]\label{S-gd-cor:intermediate}
Let $f$ satisfy the first part of Assumption~\ref{S-gd-ass:boundary} and Assumption~\ref{S-ass:tr-density}(ii)--(iii), and let $\theta_j$ have a bounded score symbol with $|s_j|\le C(1+|\omega|)^{-\gamma_j}$,
$|\nabla s_j|\le C(1+|\omega|)^{-\gamma_j-1}$ and $b_j(K)\ge cK^{d/2-\gamma_j}$, for some $\gamma_j\in[0,d/2)$. Under Assumption~\ref{S-ass:design}, $\log(I_{T_n})_{jj}/\log n\to1-2\gamma_j/d$.
\end{corollary}

\noindent\emph{Proof of Theorem~\ref{S-gd-thm:lower}.} In Section~F9.1.1 of the complete supplement.

\noindent\emph{Proof of Corollary~\ref{S-gd-cor:intermediate}.} In Section~F9.1.1 of the complete supplement.

\noindent\emph{Proof of Theorem~\ref{thm:designs}.} In Section~F9.1.1 of the complete supplement.

\subsection{Likelihood theory: the conditional form}\label{S-sec:gdconditional}
Theorem~\ref{thm:main1}(b), and part~(c) for the one-step estimator, rest on the conditions of Theorem~\ref{thm:efficiency}, that is the hypotheses of Theorem~\ref{S-thm:lk-main}; these hypotheses (Section~\ref{S-sec:lk-hyp}) hold with $\mu=\mu_T$; Lemma~\ref{S-pa-lem:verify} verifies them for a
general norming. Let $m_a=w_{\gamma_j}$ for $a=\theta_j$, $m_\tau=1$, and, with the smoothness unknown, $m_\beta=1+|\log\{(1+|\omega|)n^{-1/d}\}|$, $\Lsc =\frac1d\log n$ and $\tau^{\mathrm c}=\tau-2(\beta-\beta_0)\Lsc $.
Since $\log f=\tau+\log g_{\theta'}$, $\partial_\tau\log f=1$ and second derivatives involving $\tau$ vanish; in centred coordinates the score of $\beta$ is $s_\beta^{\mathrm c}=\partial_\beta\log f+2\Lsc $, the second
derivatives are unchanged, and $|s^{\mathrm c}_\beta|\le Cm_\beta$ because $|\partial_\beta\log f+\log(1+|\omega|^2)|\le C$ and $(1+|\omega|)^2\le2(1+|\omega|^2)$. So Assumption~\ref{S-ass:scorebounds} gives, in raw (known
smoothness) or centred coordinates, on $U\times H'$,
\begin{equation}\label{S-pa-eq:scores}
|\partial_a\log f|\le Cm_a,\quad|\partial_a\partial_b\log f|\le Cm_am_b,\quad|\partial_{\trem}\log f|,|\partial_{\trem}^2\log f|\le Cw_{\gamma'},\quad|\partial_a\partial_{\trem}\log f|\le Cm_aw_{\gamma'} .
\end{equation}

\begin{lemma}[Verification]\label{S-pa-lem:verify}
Let Assumptions~\ref{S-ass:ellip} and~\ref{S-ass:scorebounds} hold, with $U$ and $H'$ bounded (replace them by bounded open convex subsets containing $\tjetz$ and the convex hull of $H$), let $H_\circ\subset H'$ be compact
and convex with $\tremz\in H_\circ$, and let $\Delta$ be diagonal with
\begin{enumerate}[label=(\roman*)]
\item the eigenvalues of $\Delta I_n\Delta$ in $[c,C]$;
\item $\Delta_{aa}\to0$ and $\Delta_{aa}^2\int_{|\omega|\le n^{1/d}}m_a^2\le C$ for every jet coordinate $a$;
\item if the smoothness is unknown: $\Delta_{\beta\beta}\le Cn^{-1/2}$, $\int m_\beta^4\,d\mu_T\le Cn$, and the points of $T_n$ are at least $n^{-C}$ apart.
\end{enumerate}
Let $\mathcal U_n=\Delta^{-1}(U-\tjetz)$ with the smoothness known; with the smoothness unknown, fix $C_0$ and let $\mathcal U_n$ be the image, in local centred coordinates, of the convex set
$\mathcal N=\{\tjet\in U:|\beta-\beta_0|<C_0/\Lsc \}$. Then (F1)--(F5), (E), (N) and (B) of Section~\ref{S-sec:lk-hyp} hold on $\mathcal U_n\times H_\circ$, with $\mu=\mu_T$,
\[
M_a=C_*\Delta_{aa}m_a(1+|\omega|)^{\kappa_n},\qquad w'=w_{\gamma''},
\]
where $\kappa_n=0$ and $\gamma''=\gamma'$ with the smoothness known, and $\kappa_n=C_*C_0/\Lsc $ and $\gamma''\in(d/2,\gamma')$ fixed otherwise. If moreover Assumption~\ref{S-ass:ident} holds (smoothness known) for the norming $\Delta$,
then (P) and (K) hold with $U_n=\Delta^{-1}(\Theta-\tjetz)$, $\mathcal U_n=\Delta^{-1}(\Theta_1-\tjetz)$ for a compact convex neighbourhood $\Theta_1$ of $\Theta$ on which Assumptions~\ref{S-ass:ellip} and~\ref{S-ass:scorebounds}
hold, and $H_\circ=H$. Under Assumption~\ref{S-ass:info}, (i)--(iii) hold for $\Delta=\diag(I_n)^{-1/2}$.
\end{lemma}
\noindent\emph{Proof.} In Section~F9.2 of the complete supplement.

\noindent\emph{Proof of Theorem~\ref{thm:main1}(b) and~(c), the conditions of Theorem~\ref{thm:efficiency}(a).} In Section~F9.2 of the complete supplement.

\noindent\emph{Proof of Theorem~\ref{thm:main1}(b) and~(c), the conditions of Theorem~\ref{thm:efficiency}(b)--(c).} In Section~F9.2 of the complete supplement.

\begin{corollary}[The field on $D$ and the estimated nuisance]\label{S-cor:field}
Under the hypotheses of Theorem~\ref{thm:main1}(b), if, moreover, the points of $T_n$ become dense in $D$, then $Z_n(\tremz)$ is asymptotically independent of every fixed functional of the field on $D$, and,
along every subsequence on which $\Gamma_n$ converges to $\Gamma$, the experiments converge to the product of $\mathcal N(u,\Gamma^{-1})$ and the experiment given by the field on $D$. Under the hypotheses of
Theorem~\ref{thm:main1}(b) with Assumption~\ref{S-ass:ident}, in the joint case (maximisation over $\Theta\times H$), if the points of $T_n$ become dense in $D$, $\htrem$ converges in probability to the set of
maximisers over $H$ of the log-likelihood ratio of the field on $D$, and hence to the maximiser when it is almost surely unique.
\end{corollary}
\noindent\emph{Proof.} In the two proofs above.

\noindent In Theorem~\ref{thm:efficiency}(b), with the nuisance estimated jointly, the information at $(\htjet,\htrem)$ is covered only when $\tau$ is the only jet
coordinate, where $I_n(\tjet,\trem)=n/2$ at every parameter value; in general it would need uniformity in $\trem$, which is not proved.
\noindent With unknown smoothness, Theorem~\ref{S-thm:lk-main}(d) does not cover the whole parameter set (Section~\ref{S-sec:lk-scope}); maximum likelihood is proved on grids (Theorem~\ref{S-thm:globalmle}),
on quasi-uniform designs (Proposition~\ref{S-prop:qumle}) and with measurement error (Theorem~\ref{thm:part2}(c)).

\subsection{Designs and models covered}\label{S-sec:verify}
The main text summarises the following corollary in words (Section~\ref{sec:part1cons}); it lists the cases in which the hypotheses of Theorem~\ref{thm:main1}(b) are proved.

\begin{corollary}[Designs and models covered]\label{S-cor:verify}
Assumptions~\ref{S-ass:info} and~\ref{S-ass:ident} hold, and Theorem~\ref{thm:main1}(b) applies, in the following cases.
\begin{enumerate}[label=(\alph*)]
\item \emph{Leading and boundary coefficients.} The smoothness is known, and every jet coordinate other than $\tau$ has the boundary order, with
$s_j(\omega)=\sigma_j(\omega/|\omega|)|\omega|^{-d/2}+o(|\omega|^{-d/2})$ and $\mathcal A_{jk}=\int_{S^{d-1}}\sigma_j\sigma_k$ positive definite. A change of these coordinates is visible at high frequencies
(Assumption~\ref{S-ass:L}(iv)), and Assumption~\ref{S-ass:L}(i)--(ii) holds on a neighbourhood $\Theta'$ of $\Theta$ (bounds on the $\omega$-gradients at every parameter); with a nuisance, on a neighbourhood $\Theta'\times H'$ of $\Theta\times H$, with constants uniform in $\trem$, together with the bounds of Assumption~\ref{S-ass:scorebounds} for $\trem$ there and $H\subset H'$ compact and convex with nonempty interior (as in Theorem~\ref{S-thm:gdmle}(b)). The design $T_n$ satisfies Assumption~\ref{S-ass:design}. Then $\Gamma_n\to\Gamma$, block diagonal with $1$ for $\tau$ and the normalised Gram matrix of $(\sigma_j)$, the same for
every design, with $\Delta_n=\diag((n/2)^{-1/2},(\kappa_j\log n)^{-1/2})$ and $\kappa_j=|D|\mathcal A_{jj}/\{2d(2\pi)^d\}$ ($\kappa_J$ of Theorem~\ref{thm:designs}(ii) if $\sigma_j$ is constant, as then $\mathcal A_{jj}=A_j|S^{d-1}|$). If $\tau$ is the only jet coordinate, no condition on the design is needed:
$I_n=n/2$, and the divergence of Assumption~\ref{S-ass:ident} is $n$ times a function of $\tau-\tau_0$.
\item \emph{Periodic designs}, under the nondegeneracy and identifiability conditions of Theorem~\ref{S-thm:gdperiodic}, with $\Gamma_n$ converging to the normalised
multivariate Whittle information.
\item \emph{Grids}, under the conditions of Theorem~\ref{thm:main2} (for Assumption~\ref{S-ass:ident}, together with Assumption~\ref{S-ass:global}), with $\Gamma_n$ converging to the normalised Whittle information.
\item \emph{Quasi-uniform designs}, whose fill distance is at most $Cn^{-1/d}$, under Assumptions~\ref{S-ass:ellip} and~\ref{S-ass:scorebounds}, for every jet satisfying the nondegeneracy condition of Assumption~\ref{S-ass:nlnondeg} (Proposition~\ref{S-prop:quorders}),
including coefficients of intermediate order, Assumption~\ref{S-ass:info} holds, and Assumption~\ref{S-ass:ident} holds under the high-frequency identifiability condition of
Assumption~\ref{S-ass:nlglobal} (Proposition~\ref{S-prop:quident}). With unknown smoothness, Assumption~\ref{S-ass:info} holds if moreover the points are at least $cn^{-1/d}$ apart and
Assumption~\ref{S-ass:nlbeta}(i)--(ii) holds. Maximum likelihood, which is not covered by Theorem~\ref{thm:main1}(b) but by its part~(c), is then efficient in centred coordinates under the conditions of Assumption~\ref{S-ass:nlbeta} on how a change of smoothness changes the spectral density (Proposition~\ref{S-prop:qumle}). The constants
depend on the design.
\end{enumerate}
\end{corollary}
\noindent\emph{Proof.} Sections~\ref{S-sec:designslik}, \ref{S-sec:gdperiodic} and~\ref{S-sec:quasi}.

\noindent For the Mat\'ern family with $\nu$ known and $d\le4$, case~(a) applies: in $d\le3$, maximum likelihood of $\log\phi$ has variance $2/n$ whatever the range, fixed
or estimated, for any design (density of the points is needed only for the limit of the estimated range); in $d=4$, maximum likelihood of $(\log\phi,\alpha^2)$ has asymptotic variances $2/n$ and
$64\pi^2/\{|D|\beta^2\log n\}$ for every design without large gaps, and the two are asymptotically uncorrelated,
although only slowly. This contains the results of \citet{Ying1991}, \citet{Zhang2004}, \citet{DuZhangMandrekar2009}, \citet{WangLoh2011} and \citet{KaufmanShaby2013}
on the microergodic parameter of the Mat\'ern model in $d\le3$, and adds efficiency, the limit experiment and the behaviour of the estimated range.
For the generalised Wendland covariance of \citet{BevilacquaFaouziFurrerPorcu2019} with support $b$, smoothness parameter $\kappa\ge0$ and shape $\mu$, and with $\lambda=(d+1)/2+\kappa$, the spectral density has a jet expansion in powers of $|\omega|^{-2}$ with leading coefficient
proportional to $\sigma^2b^{-(1+2\kappa)}$, plus an oscillating term of relative order $\mu-\lambda$. In $d\le3$, if this spectral density is positive (which holds numerically for $\mu>\lambda$), our conditions hold, and maximum likelihood of $\log(\sigma^2b^{-(1+2\kappa)})$ has variance $2/n$
for every design whose points become dense in $D$, with the support fixed at any value when $\mu>\lambda+1+d/2$ (Corollary~\ref{S-thm:semipar}) and with it estimated when $\mu>\lambda+2+d/2$ (Example~F2; the comparison with their range is in Section~\ref{S-sec:coverage}).
For jets with coefficients of intermediate order, or with the smoothness unknown, the conditions are proved for grids, periodic designs and quasi-uniform designs; for
independent random points without noise, only the orders of the information are proved, up to logarithmic factors. On grids, the Mat\'ern consequences are explicit (Corollary~\ref{cor:matern}).

\subsection{Leading and boundary coefficients on designs without large gaps}\label{S-sec:designslik}
This subsection proves Corollary~\ref{S-cor:verify}(a): when the jet coordinates other than the leading coefficient have the boundary order $d/2$ (e.g.\ Mat\'ern with $\nu$ known, $d\le4$), the normalised
information has a design-free limit (Theorem~\ref{S-thm:gdlan}(a)) and the divergence grows quadratically (Lemma~\ref{S-lem:gdkl}).

\begin{assumption}[Boundary jets]\label{S-ass:L}
The smoothness is known and $f_{\tjet}=e^\tau g_\theta$, $\tjet=(\tau,\theta)$, $\theta\in\R^q$ ($q\ge0$). $\Theta$ is a compact box containing $\tjetz$ in its interior and $\Theta'$ an open convex neighbourhood of
$\Theta$. For $\tjet\in\Theta'$ and all $\omega$:
\begin{enumerate}[label=(\roman*)]
\item $c(1+|\omega|)^{-2\beta}\le f_{\tjet}(\omega)\le C(1+|\omega|)^{-2\beta}$ with $2\beta>d$, $f_{\tjet}$ is even, and $|\nabla_\omega\log f_{\tjet}|\le C(1+|\omega|)^{-1}$;
\item $\log g_\theta$ is $C^2$ in $\theta$, with $|\partial_j\log g_\theta|\le C(1+|\omega|)^{-d/2}$, $|\nabla_\omega\partial_j\log g_\theta|\le C(1+|\omega|)^{-d/2-1}$ and $|\partial_j\partial_k\log g_\theta|\le C(1+|\omega|)^{-d}$;
\item at $\tjetz$, $s_j=\partial_j\log g_{\theta_0}$ satisfies $s_j(\omega)=\sigma_j(\omega/|\omega|)|\omega|^{-d/2}+o(|\omega|^{-d/2})$ with $\sigma_j$ continuous on $S^{d-1}$, and the matrix
$\mathcal A_{jk}=\int_{S^{d-1}}\sigma_j\sigma_k$ is positive definite;
\item (identifiability at high frequencies) there are $\rho_0$ and $C$ such that, for $\theta$ in the projection of $\Theta$ and all $K\ge K_0$, with $K_0$ not depending on $\theta$,
$\int_{\rho_0\le|\omega|\le K}(g_\theta/g_{\theta_0}-1)^2\,d\omega\ge c|\theta-\theta_0|^2\log K-C$.
\end{enumerate}
\end{assumption}
\noindent Parts (i)--(ii) are Assumptions~\ref{S-ass:A}--\ref{S-ass:B} for these jets, with unfolded symbols; (iii) and (iv) replace Assumptions~\ref{S-ass:C} and~\ref{S-ass:D}. Let
$\kappa_j=|D|\mathcal A_{jj}/\{2d(2\pi)^d\}$,
\[
\Delta_n=\diag\big((n/2)^{-1/2},(\kappa_j\log n)^{-1/2}\big),\qquad\Gamma=\begin{pmatrix}1&0\\0&\Gamma_{\mathcal A}\end{pmatrix},\quad(\Gamma_{\mathcal A})_{jk}=\frac{\mathcal A_{jk}}{(\mathcal A_{jj}\mathcal A_{kk})^{1/2}},
\]
and $Z_n(\trem)=\Delta_n\nabla_{\tjet}\ell_n(\tjetz,\trem)$.

\begin{theorem}[Universal local asymptotic normality]\label{S-thm:gdlan}
Under Assumption~\ref{S-ass:design}, Assumption~\ref{S-ass:L}(i)--(ii) on a neighbourhood of $\tjetz$ and Assumption~\ref{S-ass:L}(iii):
\begin{enumerate}[label=(\alph*)]
\item $\Delta_nI_n\Delta_n\to\Gamma$, where $I_n$ is the Fisher information of $(Y(t))_{t\in T_n}$ at $\tjetz$;
\item $\log\{dP_{\tjetz+\Delta_nu}/dP_{\tjetz}\}=u^\top Z_n-\frac12u^\top\Gamma u+o_P(1)$ and $Z_n\Rightarrow\mathcal N(0,\Gamma)$;
\item if a nuisance $\trem$ satisfies Assumption~\ref{S-ass:H}(i), with $U$ a neighbourhood of $\tjetz$, and Assumption~\ref{S-ass:L}(i)--(ii) holds for the models $\tjet\mapsto f_{\tjet,\trem}$, $\trem\in H$, with constants not
depending on $\trem$, then the conclusions of Theorems~\ref{S-thm:nuislan} and~\ref{S-thm:indep} and of Corollary~\ref{S-cor:adaptive}(a)--(b) hold for the data $(Y(t))_{t\in T_n}$, with $\Delta_n$ and $\Gamma$ above.
\end{enumerate}
\end{theorem}

\begin{theorem}[Maximum likelihood under general designs]\label{S-thm:gdmle}
Let Assumptions~\ref{S-ass:design} and~\ref{S-ass:L} hold.
\begin{enumerate}[label=(\alph*)]
\item Every maximiser $\htjet$ of the likelihood of $(Y(t))_{t\in T_n}$ over $\Theta$ satisfies $\Delta_n^{-1}(\htjet-\tjetz)=\Gamma^{-1}Z_n+o_P(1)\Rightarrow\mathcal N(0,\Gamma^{-1})$.
\item If, in addition, a nuisance satisfies the bounds of Assumption~\ref{S-ass:H}(i) and $|\partial_{\trem}^2\log f_{\tjet,\trem}|\le Cw_{\gamma'}$ on $\Theta'\times H'$, with $H\subset H'$ compact and convex with nonempty interior, and Assumption~\ref{S-ass:L}(i)--(ii) holds on $\Theta'\times H'$, then the conclusions of Theorem~\ref{S-thm:jointmle} hold for the data
$(Y(t))_{t\in T_n}$, and so does (a) with the nuisance held at any $\tremu{*}\in H$, under every $P_{\tjetz,\trem}$.
\end{enumerate}
\end{theorem}

\noindent\emph{Proof of Theorem~\ref{S-thm:gdlan}(a).} In Section~F9.4 of the complete supplement.

\begin{lemma}[Kullback--Leibler divergence under general designs]\label{S-lem:gdkl}
Under Assumptions~\ref{S-ass:design} and~\ref{S-ass:L}, with $r_{\tjet}=f_{\tjet}/f_{\tjetz}-1$ and $u=\Delta_n^{-1}(\tjet-\tjetz)$, $\tr\{(\Pi r_{\tjet}\Pi)^2\}\ge c|u|^2-C$ for all $\tjet\in\Theta$ and large $n$.
\end{lemma}
\noindent Assumption~\ref{S-ass:L}(i)--(ii) is used here on all of $\Theta'$ (Assumption~\ref{S-ass:scorebounds} gives $\omega$-gradients only at $\tjetz$), which is why Corollary~\ref{S-cor:verify}(a) assumes it.
\noindent\emph{Proof.} In Section~F9.4 of the complete supplement.

\noindent\emph{Proof of Theorems~\ref{S-thm:gdlan}(b)--(c) and~\ref{S-thm:gdmle}.} In Section~F9.4 of the complete supplement.

\noindent\emph{Proof of Corollary~\ref{S-cor:verify}.} In Section~F9.4 of the complete supplement.

\subsubsection{Lattice designs}\label{S-sec:gdlattice}
For $hA\Z^d\cap D$ with $A$ invertible, $\tilde Y(s)=Y(As)$ is stationary with spectral density $\tilde f(\omega)=f(A^{-\top}\omega)/|\det A|$, observed on the grid $h\Z^d\cap A^{-1}D$. The pointwise
Assumptions~\ref{S-ass:A}, \ref{S-ass:B}, \ref{S-ass:E}, \ref{S-ass:F} and~\ref{S-ass:H}(i) pass from $f$ to $\tilde f$ ($|A^{-\top}\omega|\asymp|\omega|$, and the score symbols are composed with a fixed linear map); the others
(Assumptions~\ref{S-ass:C}, \ref{S-ass:D}, \ref{S-ass:G}, \ref{S-ass:H}(ii), \ref{S-ass:J}(iii), \ref{S-ass:K}) concern $\tilde f$ on its grid and are checked as for any model. The grid results of Section~\ref{sec:part3} then hold, with
\[
\tilde I_h=\frac{|D|}{2(2\pi)^d}\int_{A^{-\top}C_h}s_{h,A}s_{h,A}^\top\,d\xi,\qquad s_{h,A}=\frac{\sum_{q\in\Z^d}(\nabla f)(\xi+2\pi A^{-\top}q/h)}{\sum_{q\in\Z^d}f(\xi+2\pi A^{-\top}q/h)}
\]
($\xi=A^{-\top}\omega$: folding over the dual lattice, with fundamental domain $A^{-\top}C_h$); for the cubic grid this is Theorem~\ref{thm:grid}(a).

\subsection{Periodic designs, random designs and the choice of design}\label{S-sec:gdperiodic}
For coefficients of intermediate order the constant in Theorem~\ref{thm:designs}(ii) depends on the design; for periodic designs it is the multivariate Whittle information of the observed vector process
(Theorem~\ref{S-thm:gdperiodic}). A \emph{periodic pattern} is a lattice $\Lambda=B\Z^d$, $|\det B|=p$, with points $x_1,\dots,x_p$ in a fundamental cell; the design is
$T_h=\{h(x_r+\lambda):r\le p,\lambda\in\Lambda\}\cap D$, $n\sim|D|h^{-d}$ ($p=1$: Section~\ref{S-sec:gdlattice}). The observations form a $p$-variate stationary process on $h\Lambda$, with dual lattice
$(2\pi/h)\Lambda^*$, $\Lambda^*=B^{-\top}\Z^d$, whose Voronoi cell $C_{h,\Lambda}$ has volume $(2\pi)^d/(ph^d)$, and matrix spectral density
\[
G_h(\omega)_{rs}=\sum_{q\in\Lambda^*}f(\omega_q)e^{i\omega_q\cdot h(x_r-x_s)},\qquad\omega_q=\omega+2\pi q/h .
\]
Let $\partial_aG_h$ be defined with $\partial_af$ in place of $f$, and $\tilde I^{\mathrm{per}}_{h,ab}=\frac{|D|}{2(2\pi)^d}\int_{C_{h,\Lambda}}\tr(G_h^{-1}\partial_aG_hG_h^{-1}\partial_bG_h)\,d\omega$ ($=\tilde I_h$ for $p=1$).

\begin{theorem}[Periodic designs]\label{S-thm:gdperiodic}
Let Assumptions~\ref{S-ass:A}--\ref{S-ass:B} hold, and let Assumption~\ref{S-ass:C} hold with $\tilde I^{\mathrm{per}}_h$ in place of $\tilde I_h$, with limit $\Gamma^{\mathrm{per}}$: $\tilde I^{\mathrm{per}}_{h,jj}\ge c\int_{C_{h,\Lambda}}m_j^2$ and
$\Delta_h\tilde I^{\mathrm{per}}_h\Delta_h\to\Gamma^{\mathrm{per}}$, positive definite, with $\Delta_h=\diag(\tilde I^{\mathrm{per}}_h)^{-1/2}$. Then for the periodic design $T_h$, $\Delta_h(I_h-\tilde I^{\mathrm{per}}_h)\Delta_h\to0$, and the model is locally asymptotically
normal with limit $\Gamma^{\mathrm{per}}$. If moreover $\int_{C_{h,\Lambda}}\tr\{(G_{h,\theta_0}^{-1}G_{h,\theta}-I)^2\}\ge c|\Delta_h^{-1}(\theta-\theta_0)|^2-C$ on $\Theta$ (the analogue of Assumption~\ref{S-ass:D}), the conclusion of
Theorem~\ref{S-thm:mle} holds; and under Assumption~\ref{S-ass:H}(i), with Assumption~\ref{S-ass:H}(ii) for $\tilde I^{\mathrm{per}}_h$, so do those of Theorems~\ref{S-thm:nuislan} and~\ref{S-thm:indep}, all with $\Gamma^{\mathrm{per}}$.
\end{theorem}

\noindent\emph{Proof of the information part.} In Section~F9.5 of the complete supplement.

\noindent\emph{Proof of the remaining parts of Theorem~\ref{S-thm:gdperiodic}.} In Section~F9.5 of the complete supplement.

\begin{proposition}[The constant of a periodic pattern]\label{S-prop:gdpattern}
Let Assumptions~\ref{S-ass:A}--\ref{S-ass:B} hold, with $|s_j|\le C(1+|\omega|)^{-\gamma_j}$, $\gamma_j\ge0$, and let $f(\omega)=c_f|\omega|^{-2\beta}\{1+o(1)\}$ and
$s_j(\omega)=|\omega|^{-\gamma_j}\{\sigma_j(\omega/|\omega|)+o(1)\}$ as $|\omega|\to\infty$, with $\sigma_j$ continuous and $\gamma_j+\gamma_k<d$. Let $C_\Lambda$ be the Voronoi cell of $2\pi\Lambda^*$, $w_q=w+2\pi q$, and
\[
G_\infty(w)_{rs}=\sum_{q\in\Lambda^*}|w_q|^{-2\beta}e^{iw_q\cdot(x_r-x_s)},\qquad M_{\infty,j}(w)_{rs}=\sum_{q\in\Lambda^*}\sigma_j(w_q/|w_q|)|w_q|^{-2\beta-\gamma_j}e^{iw_q\cdot(x_r-x_s)} .
\]
Then, for every periodic pattern, $n^{-(1-(\gamma_j+\gamma_k)/d)}\tilde I^{\mathrm{per}}_{h,jk}\to\kappa_{jk}=\frac{|D|^{(\gamma_j+\gamma_k)/d}}{2(2\pi)^d}\int_{C_\Lambda}\tr(G_\infty^{-1}M_{\infty,j}G_\infty^{-1}M_{\infty,k})\,dw$, and if, in addition,
$\gamma_j,\gamma_k<d/2$ and the assumptions of Theorem~\ref{S-thm:gdperiodic} hold, so does $n^{-(1-(\gamma_j+\gamma_k)/d)}I_{h,jk}$. (If one index has the boundary order, Theorem~\ref{S-thm:gdperiodic} controls $I-\tilde I^{\mathrm{per}}$ only up
to $o((\tilde I_{jj}\tilde I_{kk})^{1/2})$, which is larger than this normalisation.)
\end{proposition}
\noindent\emph{Proof.} In Section~F9.5 of the complete supplement.

\noindent For the grid in $d=1$ with $\beta=1$, $\gamma=1/4$, $\sigma=1$: $\kappa=0.5256$ (raw), $0.0693$ (efficient). For patterns with a fixed lattice and random offsets the dominating function does not depend on the pattern, so
$\lim_{h\to0}\E\,n^{-(1-2\gamma_j/d)}\tilde I^{\mathrm{per}}_{h,jj}=\E\kappa_{jj}(P)$ for random patterns $P$.

\begin{proposition}[Concentration for random designs]\label{S-prop:gdconc}
Let $T_n$ consist of $n$ independent uniform points in $D$ and let $|s_v|\le B$. Then $P(|v^\top I_nv-\E v^\top I_nv|\ge t)\le2\exp\{-8t^2/(9nB^4)\}$. Consequently, if $\theta_j$ has order $\gamma_j<d/4$, then
$n^{-(1-2\gamma_j/d)}\{(I_n)_{jj}-\E(I_n)_{jj}\}\to0$ almost surely, and the same holds for the efficient information about $\theta_j$ when $\tau$ is the only other coordinate estimated.
\end{proposition}
\noindent\emph{Proof.} In Section~F9.5 of the complete supplement.

\begin{proposition}[Random designs]\label{S-prop:random}
Let $D$ be bounded with $|D|>0$, let there be no measurement error, let Assumption~\ref{S-ass:tr-density} hold at $\theta$, let $|s_j|\le B(1+|\omega|)^{-\gamma_j}$ with $0\le\gamma_j<d/2$, and set
$\alpha=1-2\gamma_j/d$. Let $U_1,U_2,\dots$ be independent and uniform in $D$, $T_n=\{U_1,\dots,U_n\}$ (nested designs), and $a_n=n^{-\alpha}(I_{T_n})_{jj}$. When the model contains the scale
coordinate $\tau$ ($s_\tau\equiv1$), let $b_n=n^{-\alpha}I^{\mathrm{eff}}_{T_n}(\theta_j)$ be the efficient information with $\tau$ the only other coordinate estimated.
\begin{enumerate}[label=(\alph*)]
\item There is $M<\infty$, depending only on $B$, $\gamma_j$, $d$, $D$ and the constants of Assumption~\ref{S-ass:tr-density}(i), such that $0\le b_n\le a_n\le M$ for every $n$ and every realisation
with distinct points.
\item Almost surely, $\limsup_na_n=\limsup_n\E a_n$ and $\liminf_na_n=\liminf_n\E a_n$, and the same holds for $b_n$.
\item Consequently, $a_n$ (resp.\ $b_n$) converges almost surely if and only if $\E a_n$ (resp.\ $\E b_n$) converges, with the same limit; then, for every sequence of designs $T'_n$ each consisting of
$n$ independent uniform points (jointly distributed in any way), the corresponding quantity converges in probability to that limit.
\item For every set $N$ of other coordinates estimated, $\liminf_n$ and $\limsup_n$ of $n^{-\alpha}I^{\mathrm{eff}}_{T_n}(\theta_j)$ are almost surely deterministic constants in $[0,M]$.
\end{enumerate}
\end{proposition}
\noindent\emph{Proof.} In Section~F9.5 of the complete supplement.

\noindent Proposition~\ref{S-prop:random} extends the almost sure statement of Proposition~\ref{S-prop:gdconc} from $\gamma_j<d/4$ to $\gamma_j<d/2$ and reduces almost sure convergence of the normalised
(raw, or $\tau$-efficient) information on uniform random designs to convergence of its mean. Its value and positivity are not asserted; Section~F18.8 reports simulated values.

\noindent\emph{Choice of design.} In Section~F9.5 of the complete supplement.

\subsection{Quasi-uniform designs up to the sampling rate}\label{S-sec:quasi}
On designs with fill distance of order $n^{-1/d}$, Construction~3 (Section~\ref{S-sec:tv-band}) is accurate up to a fixed fraction of the sampling rate. This gives the exact order of the information about every
jet coordinate and the smoothness (Proposition~\ref{S-prop:quorders}) and identifiability (Proposition~\ref{S-prop:quident}); with Corollaries~\ref{S-cor:lk-near} and~\ref{S-cor:far}(b) and Lemma~\ref{S-lem:far-contrast},
maximum likelihood and REML with unknown smoothness (Propositions~\ref{S-prop:qumle}, \ref{S-prop:qureml}); and the sharp boundary constant with unknown smoothness (Proposition~\ref{S-prop:qucommute}).

\begin{assumption}[Quasi-uniform design]\label{S-ass:quasi}
For some compact $K_2\subset D^\circ$ with nonempty interior, the fill distance of $T_n$ on $K_2$ is at most $C_{\mathrm f}n^{-1/d}$. For the statements involving the smoothness, moreover, every two points of $T_n$
are at least $c_{\mathrm s}n^{-1/d}$ apart.
\end{assumption}

\paragraph{Construction~3 on quasi-uniform designs} Let $T'\subset T_n$, $h=h_n(K_2)$, the weights of Lemma~\ref{S-gd-lem:lpr} of degree $m\ge\beta_++d+1$ ($\beta_+=\beta_0$ with the smoothness known),
$\chi$, $\Lambda$, $p_k$, $q_k$ be as in Section~\ref{S-sec:tv-lpr}; $c\le n^{1/d}h\le C_{\mathrm f}$, as the $n$ balls of radius $h$ around the points cover $K_2$. Fix $\varepsilon\in(0,\frac12]$, $K=\varepsilon/h$, $\rho=\rho_n\to\infty$
slowly, $\mathcal K=\Lambda\cap\{\rho\le|k|\le K\}$, $U_k=u_k=p_k/\|p_k\|$. By Lemma~\ref{S-lem:quclose}(c), $\varepsilon_U\le C\epsilon$ and $d_k(g)\le C\epsilon\,m(k)$ for power envelope
systems and the logarithmic one, $\epsilon=C\varepsilon^{\beta_0}\log(e/\varepsilon)\le\frac14$; so Lemma~\ref{S-lem:tv-sum}(d) holds with $\varepsilon'=C\epsilon$ and $\kappa_U\varpi^{-1}\ge c_\chi\{1-C\epsilon-o(1)\}$,
$c_\chi=\int\chi^2/\{(2\pi)^d\sup\chi^2\}$.

\begin{proposition}[Exact orders on quasi-uniform designs]\label{S-prop:quorders}
Let $T_n$ satisfy the first part of Assumption~\ref{S-ass:quasi}, and let the score symbols satisfy Assumption~\ref{S-ass:nlnondeg}, or, with the smoothness unknown, Assumption~\ref{S-ass:nlbeta}(i)--(ii) in the
coordinates centred at $\Lsc =\frac1d\log n$. Then $v^\top I_nv\ge c\sum_av_a^2\int_{|\omega|\le n^{1/d}}m_a^2$ for all $v$, with $m_\beta=1+|\log\{(1+|\omega|)n^{-1/d}\}|$. If $T_n$ satisfies the whole of Assumption~\ref{S-ass:quasi},
then $\mu_T(\{|\omega|>Mn^{1/d}\})\le CM^{d-2\beta_0}n$ for $M\ge1$; consequently $\int m_\beta^k\,d\mu_T\le C_kn$ for every $k$, the points are at least $n^{-C}$ apart, and Assumption~\ref{S-ass:info} holds, with the smoothness
known or unknown. With the smoothness known, the first part of Assumption~\ref{S-ass:quasi} suffices for Assumption~\ref{S-ass:info}.
\end{proposition}
\noindent\emph{Proof.} In Section~F9.6 of the complete supplement.

\begin{proposition}[Identifiability on quasi-uniform designs, known smoothness]\label{S-prop:quident}
Let $T_n$ satisfy the first part of Assumption~\ref{S-ass:quasi}, the score symbols Assumption~\ref{S-ass:nlnondeg}, and the family Assumption~\ref{S-ass:nlglobal} (with the noise absent). Then Assumption~\ref{S-ass:ident}
holds.
\end{proposition}
\noindent\emph{Proof.} In Section~F9.6 of the complete supplement.

\noindent Hence, on quasi-uniform designs, Theorem~\ref{thm:efficiency}(a) and its statement on the one-step estimator hold, under Assumptions~\ref{S-ass:ellip} and~\ref{S-ass:scorebounds}, for every jet satisfying the nondegeneracy condition, intermediate orders included, with the
smoothness known or unknown (then with the separation of Assumption~\ref{S-ass:quasi}), and Theorem~\ref{thm:efficiency}(c) under Assumption~\ref{S-ass:nlglobal}. For independent random points (fill distance
of order $(\log n/n)^{1/d}$) the same argument gives, with probability tending to one, the orders of the information up to a power of $\log n$, which does not give Assumption~\ref{S-ass:info}.

\begin{proposition}[Unknown smoothness on quasi-uniform designs]\label{S-prop:qumle}
Let $T_n$ satisfy Assumption~\ref{S-ass:quasi}, and let Assumption~\ref{S-ass:nlbeta} hold with the noise absent. Then every maximiser of the likelihood over $\Theta\times\{\tremu{*}\}$ or $\Theta\times H$ satisfies
$\Delta_n^{-1}(\htjetc-\tjetcz)=\Gamma_n^{-1}Z_n(\tremz)+o_P(1)$, in the coordinates centred at $\Lsc =\frac1d\log n$; and, with probability tending to one, the log-likelihood ratio is at most
$-cn(\log n)^{-C}$ at every parameter with $|\beta-\beta_0|\ge C_0/\Lsc $, $C_0\ge2$.
\end{proposition}
\noindent\emph{Proof.} In Section~F9.6 of the complete supplement.

\noindent Theorem~\ref{S-thm:far-U}(c)--(d) then give REML, profile likelihood and the Bernstein--von Mises theorem with unknown smoothness on quasi-uniform designs (Proposition~\ref{S-prop:qureml}, Remark~F10).

\begin{proposition}[REML and profile likelihood with unknown smoothness]\label{S-prop:qureml}
With an unknown mean as in Section~\ref{S-sec:remlbvm}, the REML and profile maximum likelihood estimators satisfy the expansion of Proposition~\ref{S-prop:qumle} on quasi-uniform designs, of
Proposition~\ref{S-prop:nlbeta}(c) with measurement error, and of Theorem~\ref{S-thm:globalmle} on grids.
\end{proposition}
\noindent\emph{Proof.} In Section~F9.6 of the complete supplement.

\begin{lemma}[Decoupling of a sharp coordinate]\label{S-lem:qucommute}
Let $\Pi$ be the projection onto the span of the observations in $\mathcal H$ (with or without noise), $\mu$ the spectral measure, and $S_J$, $S_b$ multiplication operators. If
$\|S_J\Pi\|_\HS^2=\|\Pi S_J\Pi\|_\HS^2\{1+o(1)\}$, then $|\tr(\Pi S_J\Pi S_b)-\tr(\Pi S_JS_b\Pi)|\le o(\|\Pi S_J\Pi\|_\HS)\|S_b\Pi\|_\HS$, and $\tr(\Pi S_JS_b\Pi)$ is the integral of the product of the symbols against
$\mu$ (with the noise parts added).
\end{lemma}
\noindent\emph{Proof.} In Section~F9.6 of the complete supplement.

\begin{proposition}[Boundary constant with unknown smoothness]\label{S-prop:qucommute}
Under the hypotheses of Proposition~\ref{S-prop:nlboundary} together with those of Proposition~\ref{S-prop:nlbeta} (with noise), or of Theorem~\ref{thm:designs}(ii) together with Proposition~\ref{S-prop:quorders} (without
noise), the efficient information about a coordinate $\theta_J$ of the boundary order, with all other jet coordinates, the smoothness and (with noise) the noise variance unknown and any nuisance fixed, and, without
noise, with the points of $T_n$ at least $cn^{-1/d}$ apart, is $I_{n,JJ}\{1+o(1)\}$, with the sharp constant of Theorem~\ref{thm:part2}(a)(i) or Theorem~\ref{thm:designs}(ii).
\end{proposition}
\noindent\emph{Proof.} In Section~F9.6 of the complete supplement.

\subsection{Maximum likelihood against the quadrature estimator on random designs}\label{S-sec:quad}
This subsection compares maximum likelihood with the spectral moment estimator of \citet{Castruccio2026} when the integrals that define it are replaced by sums over an irregular design. On
independent and on stratified random points the quadrature error is centred given the field, with second moments computed explicitly (Lemma~\ref{S-lem:quadleak}); a coupling with the continuous-path
estimator (Lemma~\ref{S-lem:quadcoup}) gives the limit of Theorem~3 of \citet{Castruccio2026} on frequency bands $N=h^{-a}$ with $a$ below an explicit threshold smaller than one; comparing this limit with
the information bounds of Section~\ref{S-pa-sec:info} and the efficiency results of Sections~\ref{S-sec:designslik} and~\ref{S-sec:quasi} gives the loss (Proposition~\ref{S-prop:quad}).

\paragraph{The estimator} Let the hypotheses of Theorem~3 of \citet{Castruccio2026} hold at the truth (its Assumptions~A--C, with a compatible basis $b_0,\dots,b_J$, direction functions $e_j$,
exponents $0=\gamma_0<\gamma_1<\dots<\gamma_J\le d/2$ and known smoothness $\beta>d/2$), and let $\chi\in C_c^\infty(D^\circ)$ be a fixed real taper supported in a cube of side $L$. With $\Lambda=(2\pi/L)\Z^d$, $\mathcal K_+$
its lexicographically positive half, $\mathcal K_N=\{k\in\mathcal K_+:K_0\le|k|\le N\}$, $B_j(k)=\int b_j(\omega)|\hat\chi(\omega-k)|^2d\omega$, $a_j=B_j/B_0$, $H_N=\sum_{k\in\mathcal K_N}a(k)a(k)^\top$ and $D_N=\diag H_N$, the
continuous-path estimator is $\hat\mu_N=H_N^{-1}\sum_{k\in\mathcal K_N}a(k)|X_k|^2/B_0(k)$, $X_k=\int\chi(t)e^{-ik\cdot t}Y(t)\,dt$. Theorem~3 of \citet{Castruccio2026} states that
$D_N^{1/2}(\hat\mu_N-\mu)\Rightarrow\mathcal N(0,\mu_0^2\kappa_\chi G^{-1})$, where $\kappa_\chi=L^d\int\chi^4/(\int\chi^2)^2=L^d/\{|D|\eff(\chi)\}$, $G$ is positive definite with $G_{jJ}=\mathbf 1\{j=J\}$ if $\gamma_J=d/2$, and, with
$\tilde e_j=e_j/e_0$ and $\|\cdot\|$ the norm of $L^2(S^{d-1})$,
\begin{equation}\label{S-quad-eq:DN}
D_{N,jj}\sim\tfrac12\|\tilde e_j\|^2(L/2\pi)^d\,\frac{N^{d-2\gamma_j}}{d-2\gamma_j}\quad(\gamma_j<d/2),\qquad D_{N,JJ}\sim\tfrac12\|\tilde e_J\|^2(L/2\pi)^d\log N\quad(\gamma_J=d/2).
\end{equation}
We use the coordinates $\tau=\log\mu_0$ and $\theta_j=\mu_j/\mu_0$ ($1\le j\le J$), $\tjet=(\tau,\theta)$; for Mat\'ern in $d=4$ with $\nu$ known, $\tau$ is the leading coefficient of Section~\ref{sec:setting} and
$\theta_1=\beta(\alpha_b^2-\alpha^2)$. A design $T\subset D$ with weights $(w_t)$ gives the quadrature coefficients and the \emph{quadrature estimator}
\[
X^T_k=\sum_{t\in T}w_t\chi(t)e^{-ik\cdot t}Y(t),\qquad\hat\mu^T_N=H_N^{-1}\sum_{k\in\mathcal K_N}a(k)\frac{|X^T_k|^2}{B_0(k)},\qquad\hat\tau^T=\log\hat\mu^T_{N,0},\quad\hat\theta^T_j=\hat\mu^T_{N,j}/\hat\mu^T_{N,0},
\]
with the continuous regressors ($\htjetu{T}$ is defined when $\hat\mu^T_{N,0}>0$, an event of probability tending to one under~(a) below). $Y$ is taken continuous (a version exists, as $\beta>d/2$). Two random designs,
independent of $Y$, are considered:
\begin{enumerate}[label=(\Roman*)]
\item \emph{independent points}: $t_1,\dots,t_n$ i.i.d.\ with a density $p\ge p_0>0$ on $D$, $w_{t_i}=1/\{np(t_i)\}$, and $h=n^{-1/d}$;
\item \emph{stratified points}: as $h\to0$, one point uniform in each cube $Q_j=h(j+[0,1)^d)$, $j\in\Z^d$, contained in $D$, independently, and $w_t=h^d$; then $n=|D|h^{-d}\{1+o(1)\}$, as $\partial D$ has volume zero.
\end{enumerate}
Let $s=\min(2\beta-d,2)$ and
\[
a_{\mathrm{iid}}=\frac d{2\beta+d/2},\qquad a_{\mathrm{strat}}=\min\Big\{\frac{d+2}{2\beta+2+d/2},\ \frac{d+s}{2\beta+d/2}\Big\};
\]
both are smaller than one, as $2\beta>d$. Write $v_k=\E|X_k|^2$, $E_k=X^T_k-X_k$, $e_k^2=\E|E_k|^2$ (over field and design), $\sigma_Y^2=\Var Y(0)$, and $\delta_Y(h)=\sup_{|x|\le\sqrt dh}\E\{Y(x)-Y(0)\}^2$. By Assumption~C,
Peetre's inequality \citep[Lemma~S1]{Castruccio2026} and the localisation lemma \citep[Lemma~S2]{Castruccio2026}, for $|k|\ge K_0$,
\begin{equation}\label{S-quad-eq:sizes}
v_k\le C|k|^{-2\beta},\qquad B_0(k)\ge c|k|^{-2\beta},\qquad|a_j(k)|\le C|k|^{-\gamma_j},
\end{equation}
and the matrix $\Gamma_{k\ell}=\E(X_k\overline{X_\ell})/(v_kv_\ell)^{1/2}$, $k,\ell\in\mathcal K_N$, has operator norm $\|\Gamma\|\le C$ uniformly in $N$, since $|\Gamma_{k\ell}|\le C_M(1+|k-\ell|)^{-M}$ there (Schur test).

\begin{lemma}[Quadrature error]\label{S-lem:quadleak}
For both designs and $h$ small, $\E(E_k\mid Y)=0$ for every $k$, and there are $\eta_N$ such that $\E|\sum_{k\in\mathcal K_N}c_k\overline{X_k}E_k|^2\le\eta_N\sum_k|c_k|^2v_k$ for all complex $(c_k)$, with:
\begin{enumerate}[label=(\Roman*)]
\item $e_k^2=n^{-1}(\sigma_Y^2\int\chi^2/p-v_k)$, and $\eta_N=3\sigma_Y^2\|\Gamma\|n^{-1}\int\chi^2/p$;
\item $e_k^2\le Ch^d\{\min(1,h^2|k|^2)+h^2+\delta_Y(h)\}$ and $\eta_N=Ch^d\{h^2N^2+h^2+\delta_Y(h)\}$, where $\delta_Y(h)\le Ch^s\{1+\log(1/h)\}^{\mathbf 1\{2\beta-d=2\}}$; and
$e_k^2\ge ch^d\{\min(1,h^2|k|^2)+h^{2\beta-d}\}$ for $2\le|k|\le1/(2h)$.
\end{enumerate}
\end{lemma}
\noindent\emph{Proof.} In Section~F9.7 of the complete supplement.

\begin{lemma}[Coupling]\label{S-lem:quadcoup}
Let $\E(E_k\mid Y)=0$ and the cross-term bound of Lemma~\ref{S-lem:quadleak} hold, and suppose that for every $i$
\[
\text{(i)}\ \ D_{N,ii}^{-1/2}\sum_{k\in\mathcal K_N}|k|^{2\beta-\gamma_i}e_k^2\to0,\qquad\text{(ii)}\ \ \eta_ND_{N,ii}^{-1}\sum_{k\in\mathcal K_N}|k|^{2\beta-2\gamma_i}\to0.
\]
Then $D_N^{1/2}(\hat\mu^T_N-\hat\mu_N)\to0$ in probability.
\end{lemma}
\noindent\emph{Proof.} In Section~F9.7 of the complete supplement.

\begin{proposition}[Quadrature estimator against maximum likelihood]\label{S-prop:quad}
Let $N=h^{-a}$ with $0<a<a_{\mathrm{iid}}$ for design~(I) and $0<a<a_{\mathrm{strat}}$ for design~(II), and let $V_j=\kappa_\chi(G^{-1})_{jj}/D_{N,jj}$ (index $0$ for $\tau$).
\begin{enumerate}[label=(\alph*)]
\item \emph{Limit.} $D_N^{1/2}(\htjetu{T}-\tjet)\Rightarrow\mathcal N(0,\kappa_\chi G^{-1})$, also conditionally on the design, in probability: the limit of Theorem~3 of \citet{Castruccio2026} with $N=h^{-a}$. Hence
the asymptotic variance $V_j$ of $\htjetus{T}{j}$ satisfies
\[
V_j\sim\frac{2(d-2\gamma_j)(2\pi)^d(G^{-1})_{jj}}{|D|\eff(\chi)\|\tilde e_j\|^2N^{d-2\gamma_j}}\quad(\gamma_j<d/2),\qquad V_J\sim\frac{2(2\pi)^d}{|D|\eff(\chi)\|\tilde e_J\|^2\,a\log(1/h)}\quad(\gamma_J=d/2).
\]
\item \emph{Leading and boundary coefficients.} Let there be no nuisance coordinates, let $J=0$, or $J=1$ with $\gamma_1=d/2$, and let Assumption~\ref{S-ass:L} hold for the family in the coordinates $\tjet$, with $\sigma_1=\tilde e_1$. Then, almost surely
for design~(I) and for every realisation of design~(II), the maximum likelihood estimator is efficient (Theorem~\ref{S-thm:gdmle}(a)), with efficient informations $I^{\mathrm{eff}}_n(\tau)=\frac n2\{1+o(1)\}$ and
$I^{\mathrm{eff}}_n(\theta_1)=\kappa_1\log n\{1+o(1)\}$, $\kappa_1=|D|\|\tilde e_1\|^2/\{2d(2\pi)^d\}$, and
\[
I^{\mathrm{eff}}_n(\tau)\,V_0=\frac{(2\pi)^d}{|D|\eff(\chi)|B_1|}\,\frac n{N^d}\{1+o(1)\},\qquad I^{\mathrm{eff}}_n(\theta_1)\,V_1\to\frac1{a\,\eff(\chi)},
\]
where $n/N^d=n^{1-a}$ for design~(I) and $n/N^d=|D|^an^{1-a}\{1+o(1)\}$ for design~(II).
\item \emph{Other jets.} Let the family, without nuisance coordinates and of the form $f=e^\tau g_\theta$, satisfy, in the coordinates $\tjet$, Assumptions~\ref{S-ass:ellip} and~\ref{S-ass:scorebounds} with the smoothness known, $|\nabla_\omega\log f|\le Cw_1$ at the truth, and
Assumption~\ref{S-ass:nlnondeg}. For $0\le\gamma_j<d/2$: $(I_n)_{jj}\le Cn^{1-2\gamma_j/d}$ for every design, so $(I_n)_{jj}V_j\le C(n/N^d)^{1-2\gamma_j/d}$ on designs~(I) and~(II); for design~(II), $I^{\mathrm{eff}}_n(\tjets{j})V_j\ge c(n/N^d)^{1-2\gamma_j/d}$, and the maximum likelihood
estimator attains $I^{\mathrm{eff}}_n$ under Assumption~\ref{S-ass:nlglobal} (Corollary~\ref{S-cor:verify}(d)); for design~(I), almost surely, $(I_n)_{jj}V_j=n^{(1-a)(1-2\gamma_j/d)+o(1)}$. If $\gamma_J=d/2$, the basis is isotropic and
$|\omega|^{d/2}s_J(\omega)\to1$, then $I^{\mathrm{eff}}_n(\theta_J)V_J\to1/\{a\,\eff(\chi)\}$ for design~(II) and, almost surely, for design~(I).
\item \emph{Sharpness in the mean.} If $J=0$ and $a_{\mathrm{iid}}<a<1$ (design~(I)) or $a_{\mathrm{strat}}<a<1$ (design~(II)), then
$(\#\mathcal K_N)^{1/2}(\E\hat\mu^T_{N,0}-\E\hat\mu_{N,0})\to\infty$.
\end{enumerate}
\end{proposition}
\noindent\emph{Proof.} In Section~F9.7 of the complete supplement.

\noindent\emph{Mat\'ern, $d=4$, $\nu$ known.} Assumption~\ref{S-ass:L} holds (Example~F1), the basis is isotropic, and the score of $\theta_1=\beta(\alpha_b^2-\alpha^2)$ is $(\alpha^2+|\omega|^2)^{-1}$, so
$\sigma_1=\tilde e_1=1$ and~(b) applies; $\hat\alpha^{2,T}=\alpha_b^2-\hat\theta_1^T/\beta$ is affine in $\hat\theta_1^T$, so its variance is larger than that of maximum likelihood, $64\pi^2/\{|D|\beta^2\log n\}$, by the factor
$1/\{a\,\eff(\chi)\}$, and $1/a>1/a_{\mathrm{iid}}=(\nu+3)/2$ for design~(I), $1/a>1/a_{\mathrm{strat}}=(\nu+4)/3$ for design~(II) when $\nu\ge(\sqrt{13}-3)/2\approx0.303$ (that is, $\nu^2+3\nu\ge1$; otherwise $1/a_{\mathrm{strat}}=(\nu+3)/(\nu+2)$); the values are computed in
\texttt{checks/irregular/matern\_d4\_thresholds.py} (output \texttt{out/matern\_d4\_thresholds.txt}).
For $\nu=\frac12,1,\frac32,\frac52$, $1/a_{\mathrm{iid}}=1.75,2,2.25,2.75$ and $1/a_{\mathrm{strat}}=1.5,1.67,1.83,2.17$. For the leading coefficient the loss in information is of order $n^{1-a}$.

\paragraph{The comparison in the notation of the main text} The main text summarises Proposition~\ref{S-prop:quad} in words (Section~\ref{sec:closedformgrid}); in the notation of the main text it reads as follows.
Off the grid, the gain is in the rate. Let the hypotheses of Theorem~3 of \citet{Castruccio2026}
hold with the smoothness known, write its jet in the coordinates $\tau=\log\mu_0$ and $\theta_j=\mu_j/\mu_0$, of orders $\gamma_j$, and replace the integrals $\int\chi(t)e^{-ik\cdot t}Y(t)\,dt$ of its estimator by the
sums $\sum_{t\in T_n}w_t\chi(t)e^{-ik\cdot t}Y(t)$, on (I) $n$ independent points with a density $p$ bounded below on $D$, $w_t=1/\{np(t)\}$, $h=n^{-1/d}$, or (II) stratified points, one independent uniform point in each cube of
side $h$ contained in $D$, $w_t=h^d$. Let $a_{\mathrm{iid}}=d/(2\beta+d/2)$ and $a_{\mathrm{strat}}=\min\{(d+2)/(2\beta+2+d/2),(d+\min(2\beta-d,2))/(2\beta+d/2)\}$; both are smaller than one.

\begin{corollary}[Maximum likelihood against the quadrature estimator]\label{S-cor:quad}
Use the frequencies $K_0\le|k|\le N=h^{-a}$, with $0<a<a_{\mathrm{iid}}$ on design~(I) and $0<a<a_{\mathrm{strat}}$ on design~(II). Then the quadrature estimator has the limit of Theorem~3 of \citet{Castruccio2026} with
this $N$, also conditionally on the design, and its asymptotic variance $V_j$ for a coordinate of order $\gamma_j$ is of order $N^{-(d-2\gamma_j)}$ ($1/\log N$ if $\gamma_j=d/2$), with an explicit constant. Compared with the efficient information:
\begin{enumerate}[label=(\alph*)]
\item if there are no nuisance coordinates, the jet consists of $\tau$ and at most one coefficient of the boundary order, and Assumption~\ref{S-ass:L} holds in the coordinates $\tau$, $\theta_1=\mu_1/\mu_0$, with $\sigma_1=\tilde e_1$ ($\tilde e_1=e_1/e_0$, from the direction functions of the basis), then maximum likelihood is efficient on both designs (almost surely on design~(I)). Moreover, $I_n^{\mathrm{eff}}(\tau)V_\tau$ is of exact order
$n/N^d\asymp n^{1-a}$, and $I_n^{\mathrm{eff}}(\theta_J)V_J\to1/\{a\,\eff(\chi)\}$ for the boundary coefficient;
\item if $f=e^\tau g_\theta$ without nuisance coordinates, Assumptions~\ref{S-ass:ellip} and~\ref{S-ass:scorebounds} hold with the smoothness known, $|\nabla_\omega\log f|\le Cw_1$ at the truth, and Assumption~\ref{S-ass:nlnondeg} holds, then for
a coordinate of order $\gamma_j<d/2$, $(I_n)_{jj}\le Cn^{1-2\gamma_j/d}$ for every design, so $(I_n)_{jj}V_j\le C(n/N^d)^{1-2\gamma_j/d}$ on designs~(I) and~(II). On design~(II), under the conditions of Corollary~\ref{S-cor:verify}(d),
$I_n^{\mathrm{eff}}(\theta_j)V_j$ is of exact order $(n/N^d)^{1-2\gamma_j/d}\asymp n^{(1-a)(1-2\gamma_j/d)}$ and maximum likelihood attains $I_n^{\mathrm{eff}}(\theta_j)$. On design~(I), almost surely, $(I_n)_{jj}V_j=n^{(1-a)(1-2\gamma_j/d)+o(1)}$.
\end{enumerate}
\end{corollary}
\noindent\emph{Proof.} Proposition~\ref{S-prop:quad}(a)--(c) and the designs step of its proof.

\noindent For the Mat\'ern family in $d=4$ with $\nu$ known, case~(a) applies: the quadrature estimator of $\alpha^2$ has a variance larger than the maximum likelihood variance $64\pi^2/\{|D|\beta^2\log n\}$
by the factor $1/\{a\,\eff(\chi)\}$, where $1/a>1/a_{\mathrm{iid}}=(\nu+3)/2$ on independent points and $1/a>1/a_{\mathrm{strat}}=(\nu+4)/3$ on stratified points ($\nu\ge(\sqrt{13}-3)/2\approx0.303$). The rate $(\log n)^{-1/2}$ is kept, but for the leading coefficient the information loss is of order $n^{1-a}$, whereas on a grid the spectral moment
estimator loses only a constant factor (scope: Remark~F3). Section~\ref{S-sec:num:quad} illustrates the loss in the rate, and the effect of one Fisher-scoring step, in $d=1$ (Figure~\ref{S-fig:quad}).

\section{Regular grids}\label{S-sec:pc-grids}
This section states the results for regular grids $G_h=h\Z^d\cap D$ (Section~\ref{sec:part3} of the main text, and Corollary~\ref{cor:closedform}; grids with measurement error are treated in Section~\ref{S-sec:pb-grid}) with their exact assumptions and proves them from the tools. The information is a trace (Lemma~\ref{S-lem:trace}),
bounded above by the Christoffel bound (Lemma~\ref{S-lem:christoffel}) and below by tapered exponentials (Lemmas~\ref{S-lem:taper}, \ref{S-lem:tv-gridsum}, \ref{S-lem:lower}); these computations and the limit $\Gamma$ are done here.
The likelihood statements follow from Theorem~\ref{S-thm:lk-main} once its hypotheses are verified on grids (Section~\ref{S-sec:pc-verify}), identifiability from Proposition~\ref{S-prop:kl-ID}, the statements about the field on $D$
from Theorem~\ref{S-thm:lk-field}, and the far region for unknown smoothness from Corollary~\ref{S-cor:far}(a). Throughout, $n=\#G_h$, limits are as $h\to0$, $c,C$ are positive constants that may change between
occurrences, and the notation is that of Sections~\ref{S-sec:setting} and~\ref{S-sec:operator}.

\subsection{Global conditions for maximum likelihood on grids}\label{S-sec:gridglobal}
Maximum likelihood on grids (Theorem~\ref{thm:main1}(b) applied on grids, and Theorem~\ref{S-thm:globalmle}) uses the following global conditions, in the notation of Section~\ref{sec:part1} ($\tilde I_h$, $f_h$, $C_h$ and $\Delta_h$ of
Assumption~\ref{S-ass:nondeg}); Section~F10.7 reduces them to Assumptions~\ref{S-ass:D}, \ref{S-ass:J} and~\ref{S-ass:K} below.

\begin{assumption}[Global identifiability]\label{S-ass:global}
The smoothness is known, and the parameter set is $\Theta\times H$, with $\Theta$ a compact box containing $\tjetz$ in its interior and $H$ a compact
convex set with nonempty interior (or a single point). Assumptions~\ref{S-ass:ellip} and~\ref{S-ass:scorebounds} hold uniformly on a neighbourhood of $\Theta\times H$, including the bounds on gradients in $\omega$ and $|\nabla_\omega\log f|\le Cw_1$ at every point of it, and
$\int_{C_h}(f_{\tjet,\tremz,h}/f_{\tjetz,\tremz,h}-1)^2\,d\omega\ge c|\Delta_h^{-1}(\tjet-\tjetz)|^2-C$ for $\tjet\in\Theta$.
\end{assumption}

\begin{assumption}[Global identifiability with unknown smoothness]\label{S-ass:globalbeta}
The smoothness is unknown. The set $\Theta$ is a compact box containing $\tjetz$ in its interior,
with smoothness in $[\beta_-,\beta_+]$, $\beta_->d/2$; if there is a nuisance, $H$ is as in Assumption~\ref{S-ass:global}. On a neighbourhood of $\Theta\times H$ (of $\Theta$ if there is no nuisance), each $f_{\tjet,\trem}$ satisfies Assumption~\ref{S-ass:ellip} with its own smoothness, and
Assumption~\ref{S-ass:scorebounds} holds there, including the bounds on gradients in $\omega$ and $|\nabla_\omega\log f|\le Cw_1$ at every point. At frequencies of order $1/h$, a change of the smoothness changes the shape of the spectral density, not only its
level (the \emph{band condition}): with $B_h=\{\pi/(4h)\le|\omega|\le\pi/(2h)\}$,
$\inf_{a\in\R}h^d\int_{B_h}\min\{(\log f_{\tjet,h}/f_{\tjetz,h}-a)^2,1\}\,d\omega\ge c\min\{(\beta-\beta_0)^2,1\}$ whenever $|\beta-\beta_0|\ge1/\log(1/h)$. Finally, the inequality of Assumption~\ref{S-ass:global}
holds in centred coordinates, $\tjetc$ in place of $\tjet$, for $|\beta-\beta_0|\le C_0/\log(1/h)$, with a constant depending on $C_0$.
\end{assumption}

\subsection{Known smoothness}\label{S-sec:known}
Here the smoothness is known and every coordinate is a jet coordinate: its score symbol decays no faster than $|\omega|^{-d/2}$. Theorem~\ref{S-thm:info} compares the exact and the Whittle information,
Theorem~\ref{S-thm:lan} gives local asymptotic normality and Theorem~\ref{S-thm:mle} the limit of the maximum likelihood and REML estimators. $\theta_0$ is the true parameter, $\Theta$ a compact box containing it
in its interior, and the assumptions are made on an open convex neighbourhood $\Theta'$ of $\Theta$.

\begin{assumption}[Power-law decay]\label{S-ass:A}
$f_\theta$ is even and continuous, $2\beta>d$, and $c(1+|\omega|)^{-2\beta}\le f_\theta(\omega)\le C(1+|\omega|)^{-2\beta}$ for all $\omega\in\R^d$, $\theta\in\Theta'$.
\end{assumption}

\begin{assumption}[Score symbols]\label{S-ass:B}
There are $\gamma_1,\dots,\gamma_p\in[0,d/2]$ such that, with $w_j=w_{\gamma_j}$, for all $\theta\in\Theta'$ and $\omega\in\R^d$: $\theta\mapsto f_\theta(\omega)$ is $C^2$, and
\begin{itemize}
\item[(B1)] $|\partial_jf_\theta|\le Cw_jf_\theta$ and $|\partial_j\partial_kf_\theta|\le Cw_jw_kf_\theta$;
\item[(B2)] $f_\theta$ and $\partial_jf_\theta$ are $C^1$ in $\omega$, with $|\nabla_\omega f_\theta|\le C(1+|\omega|)^{-1}f_\theta$ and $|\nabla_\omega\partial_jf_\theta|\le Cw_j(1+|\omega|)^{-1}f_\theta$.
\end{itemize}
\end{assumption}
\noindent Away from $\theta_0$, the gradient bounds (B2) are used only to verify (K): through the bound on $\nabla_\omega r_\theta$ in Lemma~\ref{S-lem:pc-K}, in the proofs of Theorems~\ref{S-thm:mle}
and~\ref{S-thm:jointmle} and of the likelihood part of Theorem~\ref{S-thm:gdperiodic}. Elsewhere they enter only through Lemma~\ref{S-lem:pc-facts} with $F=f_{\theta_0,h}$ (with a nuisance,
$F=f_{\tjetz,\trem,h}$, $\trem\in H$). So Theorems~\ref{S-thm:info}, \ref{S-thm:lan}, \ref{S-thm:nuislan}, \ref{S-thm:onestep} and~\ref{S-thm:nugget} hold with (B2) required only at $\theta_0$ (at
$(\tjetz,\trem)$, $\trem\in H$, with a nuisance), which is what Assumption~\ref{S-ass:scorebounds} provides.

\noindent Below, $m_j=m_{\gamma_j}$ is the periodic envelope ($=w_j$ on $C_h$). The \emph{score symbols} at $\theta$ are $s_{\theta,j}=(\partial_jf_\theta)_h/f_{\theta,h}$, and the \emph{Whittle information} is
\[
\tilde I_h(\theta)=\frac{|D|}{2(2\pi)^d}\int_{C_h}s_\theta s_\theta^\top\,d\omega,\qquad s_\theta=(s_{\theta,1},\dots,s_{\theta,p})^\top .
\]
Write $\tilde I_h=\tilde I_h(\theta_0)$, $s_j=s_{\theta_0,j}$ and $\Delta_h=\operatorname{diag}(\tilde I_h)^{-1/2}$.

\begin{assumption}[Growth and nondegeneracy at $\theta_0$]\label{S-ass:C}
$\int_{C_h}m_j^2\,d\omega\le C\tilde I_{h,jj}$ for each $j$; and $\Delta_h\tilde I_h\Delta_h\to\Gamma$, a positive definite matrix.
\end{assumption}

\begin{assumption}[Global identifiability]\label{S-ass:D}
For all $\theta\in\Theta$ and small $h$, $\int_{C_h}(f_{\theta,h}/f_{\theta_0,h}-1)^2\,d\omega\ge c|\Delta_h^{-1}(\theta-\theta_0)|^2-C$.
\end{assumption}

Since $\int_{C_h}m_j^2\asymp h^{2\gamma_j-d}$ for $\gamma_j<d/2$ and $\asymp\log(1/h)$ for $\gamma_j=d/2$, the first part of Assumption~\ref{S-ass:C} forces $\tilde I_{h,jj}\to\infty$ and
$\Delta_{h,jj}^2\le Ch^{d-2\gamma_j}$ (resp.\ $C/\log(1/h)$). Directions with $\gamma_j>d/2$, such as the Mat\'ern range in $d\le3$, have bounded information and are not microergodic; they are
treated as nuisance parameters in Section~\ref{S-sec:nuisance}. The smoothness is known: its score symbol grows like $\log|\omega|$ and violates (B1).
Let $I_h(\theta)$ be the Fisher information matrix of $(Y(t))_{t\in G_h}$, $I_h(\theta)_{jk}=\frac12\tr(\Sigma_\theta^{-1}\partial_j\Sigma_\theta\Sigma_\theta^{-1}\partial_k\Sigma_\theta)$, and $I_h=I_h(\theta_0)$.

\begin{theorem}[Information]\label{S-thm:info}
Under Assumptions~\ref{S-ass:A}--\ref{S-ass:B} and the first part of Assumption~\ref{S-ass:C}, $\Delta_h(I_h-\tilde I_h)\Delta_h\to0$ as $h\to0$.
\end{theorem}

\begin{theorem}[Local asymptotic normality]\label{S-thm:lan}
Under Assumptions~\ref{S-ass:A}--\ref{S-ass:C}, for every $u\in\R^p$,
\[
\log\frac{dP_{\theta_0+\Delta_hu}}{dP_{\theta_0}}(Y)=u^\top Z_h-\tfrac12u^\top\Gamma u+o_P(1),\qquad Z_h\Rightarrow\mathcal N(0,\Gamma),
\]
under $P_{\theta_0}$, where $Z_{h,j}=\frac12\Delta_{h,jj}\{Y^\top\Sigma_{\theta_0}^{-1}\partial_j\Sigma_{\theta_0}\Sigma_{\theta_0}^{-1}Y-\tr(\Sigma_{\theta_0}^{-1}\partial_j\Sigma_{\theta_0})\}$ is the normalised score.
\end{theorem}
\noindent Consequently \citep{Hajek1972,Hajek1970,LeCamYang2000}, no estimator sequence $T_h$ has local asymptotic minimax risk below that of $\mathcal N(0,\Gamma^{-1})$ for
$\Delta_h^{-1}(T_h-\theta)$, and regular estimators have limits that are convolutions of $\mathcal N(0,\Gamma^{-1})$ with another law.

\begin{theorem}[Maximum likelihood and REML]\label{S-thm:mle}
Under Assumptions~\ref{S-ass:A}--\ref{S-ass:D}, every measurable maximiser $\hat\theta_h$ of the likelihood over $\Theta$ satisfies $\Delta_h^{-1}(\hat\theta_h-\theta_0)\Rightarrow\mathcal N(0,\Gamma^{-1})$. The same holds for
the REML estimator based on the contrasts $A_h^\top Y$, where the columns of $A_h$ span the orthogonal complement in $\R^{G_h}$ of the span of a fixed number $r_0$ of linearly
independent regressors.
\end{theorem}
\noindent Equivalently, $\hat\theta_h\approx\mathcal N(\theta_0,\tilde I_h^{-1})$, in the sense that $\Delta_h^{-1}\tilde I_h^{-1}\Delta_h^{-1}\to\Gamma^{-1}$, and $\hat\theta_h$ is asymptotically efficient; for REML the central
sequence is the REML score, with the same limit.

\subsubsection{Verification of the tool hypotheses on grids}\label{S-sec:pc-verify}
All proofs use the folded representation of Section~\ref{S-sec:operator} at a \emph{base point} $p_{\mathrm b}$ (the truth, or $(\tjetz,\trem)$ in Section~\ref{S-sec:nuisance}): $\mathcal H=L^2(C_h)$,
$F=f_{p_{\mathrm b},h}$, $\Phi a=F^{1/2}\hat a$, $V$, $\Pi$ and $Q=\Phi\Sigma_{p_{\mathrm b}}^{-1/2}$. For a parameter value $p$, $r_p=f_{p,h}/F-1$ (real, even, periodic) and $R_p$ is multiplication by it. By~\eqref{S-eq:form},
$\Sigma_p=\Phi^*(I+R_p)\Phi$, so $\Sigma_{p_{\mathrm b}}^{-1/2}\Sigma_p\Sigma_{p_{\mathrm b}}^{-1/2}=I+Q^*R_pQ$, and derivatives in $p$ are represented by $Q^*(\partial r_p)Q$ whenever $\partial\Sigma_p=\Sigma[\partial f_p]$
(differentiation under the integral, justified below by dominating envelopes). This is the setting of Section~\ref{S-sec:lk-setting} without noise, with frequencies in $C_h$, $|\omega|=\dist(\omega,\Lambda_h^*)$,
periodic symbols, and $d\mu=\Pi(\omega,\omega)\,d\omega$ on $C_h$. Jet coordinates $a$ have periodic envelopes $M^h_a$, the norming is $\Delta=\Delta_h=\diag(\tilde I_h)^{-1/2}$, and the \emph{normalised envelopes} are
$M_a=C_1\Delta_{aa}M^h_a$, with $C_1$ fixed in each application. $(M^h_a,\Delta_{aa})_a$ is an \emph{envelope system} if, with constants independent of $h$:
\begin{enumerate}[label=(e\arabic*)]
\item $M^h_a(\omega+\xi)\le C(1+|\xi|)^{A}M^h_a(\omega)$ for all $\omega,\xi$, for a fixed exponent $A\ge d/2$ (the \emph{growth exponent}; $A=d/2$ unless stated otherwise);
\item $\Delta_{aa}^2\int_{C_h}(M^h_a)^2\le C$;
\item $\Delta_{aa}^2\int_{C_h}(M^h_a)^2m_1^2\to0$, $\Delta_{aa}\sup_{\R^d}M^h_a\to0$;
\item $\Delta_{aa}M^h_a\le Ch^{d/2}$ on $C_h\setminus C_h^\delta$ for every $\delta\in(0,\frac12]$, with $C$ independent of $\delta$ ($C_h^\delta=[-(1-\delta)\pi/h,(1-\delta)\pi/h]^d$).
\end{enumerate}
By (e4), $\Delta_{aa}^2\int_{C_h\setminus C_h^\delta}(M^h_a)^2\le Ch^d|C_h\setminus C_h^\delta|\le Cd\delta$, with $C$ independent of $\delta$.

\begin{lemma}[Envelopes for known smoothness]\label{S-lem:pc-env}
Under Assumption~\ref{S-ass:B} and the first part of Assumption~\ref{S-ass:C}, $(m_j,\Delta_{h,jj})_j$ is an envelope system.
\end{lemma}
\noindent\emph{Proof.} In Section~F10.2.1 of the complete supplement.

\begin{lemma}[Grid facts]\label{S-lem:pc-facts}
Let $F>0$ be even and periodic with $F(\omega+\xi)\le C(1+|\xi|)^{2\beta}F(\omega)$ and $|\nabla\log F|\le Cm_1$ ($2\beta>d$); for instance $F=f_{\theta,h}$, $\theta\in\Theta'$, under
Assumptions~\ref{S-ass:A}--\ref{S-ass:B}, or $F=f_h$ for a single density with $c(1+|\omega|)^{-2b}\le f\le C(1+|\omega|)^{-2b}$, $2b>d$, and $|\nabla_\omega\log f|\le Cw_1$ (Lemma~\ref{S-lem:fold}). Then, with constants
depending only on those of $F$, on $\beta$ and on $D$:
(i) (F3): for $g$ real, bounded and periodic, $\|G\Pi\|_\HS^2=\int g^2\,d\mu$ and $\tr(\Pi|G|\Pi)=\int|g|\,d\mu$;
(ii) (F5): $\Pi(\omega,\omega)\le C_0$, so $\int_{|\omega|\le A}|g|\,d\mu\le C_0|B_1|A^d\sup_{|\omega|\le A}|g|$ and $\int_{|\omega|>A}g^2\,d\mu\le C_0\int_{C_h\cap\{|\omega|>A\}}g^2\,d\omega$; and for every
$\varepsilon>0$ there are $\rho_0,h_0$ with $\Pi(\omega,\omega)\le(1+\varepsilon)|D|(2\pi)^{-d}$ for $\omega\in C_h$, $|\omega|\ge\rho_0$, $h\le h_0$;
(iii) (F1): if $c'\le1+r\le C'$ pointwise, the spectrum of $I+\Pi R\Pi$ on $V$ lies in $[c',C']$, and $\sigma(R)\le\sup|r|$.
\end{lemma}
\noindent\emph{Proof.} In Section~F10.2.1 of the complete supplement.

\begin{lemma}[Symbol bounds]\label{S-lem:pc-symb}
\begin{enumerate}[label=(\alph*)]
\item \emph{Known smoothness.} Under Assumptions~\ref{S-ass:A}--\ref{S-ass:B}, uniformly in $\theta,\theta'\in\Theta'$, $h\le1$ and $\omega\in\R^d$: $f_{\theta,h}/f_{\theta',h}\in[c,C]$, $|(\partial_jf_\theta)_h|\le Cm_jf_{\theta',h}$,
$|(\partial_j\partial_kf_\theta)_h|\le Cm_jm_kf_{\theta',h}$, $|\nabla(\partial_jf_\theta)_h|\le Cm_jm_1f_{\theta',h}$ and $|\nabla f_{\theta,h}|\le Cm_1f_{\theta',h}$.
\item \emph{Unknown smoothness} (notation of Section~\ref{S-sec:unknown}). Under Assumptions~\ref{S-ass:E}--\ref{S-ass:F}, let $N_h$ be a set of centred parameters as in Lemma~\ref{S-lem:foldS}, and
$M^h_\tau=1$, $M^h_j=m_{\gamma_j}$, $M^h_\beta=\Lh$. Uniformly in $\tjetc\in N_h$, with $F^{\mathrm c}=F^{\mathrm c}(\cdot;\tjetc)$ and $f=f_{\tjetz}$: $F^{\mathrm c}_h/f_h\in[c,C]$,
$|(\partial_aF^{\mathrm c})_h|\le CM^h_af_h$ and $|(\partial_a\partial_bF^{\mathrm c})_h|\le CM^h_aM^h_bf_h$. If moreover Assumption~\ref{S-ass:F}(iii) holds at the raw point of $\tjetc$ with uniform
constants, $|\nabla(\partial_aF^{\mathrm c})_h|\le CM^h_am_1f_h$ and $|\nabla F^{\mathrm c}_h|\le Cm_1f_h$.
\item \emph{Nuisance.} Let $f_{\tjet,\trem}$ satisfy Assumption~\ref{S-ass:H}(i) on $U\times H'$, let $H_c=\mathrm{conv}(H)\subset H'$, and let $\tjet$ range over a set on which (a) (resp.\ (b)) holds
for the model $\tjet\mapsto f_{\tjet,\tremz}$, with $f_{0,h}=f_{\tjetz,\tremz,h}$. Then, uniformly in $\trem\in H_c$: $f_{\tjet,\trem,h}/f_{\tjet,\tremz,h}\in[c,C]$,
$|f_{\tjet,\trem,h}-f_{\tjet,\tremz,h}|\le Cm_{\gamma'}f_{0,h}$, $|(\partial_{\trem} f_{\tjet,\trem})_h|\le Cm_{\gamma'}f_{0,h}$, $|(\partial_a\partial_{\trem} f_{\tjet,\trem})_h|\le CM^h_am_{\gamma'}f_{0,h}$ and
$|(\partial_af_{\tjet,\trem})_h-(\partial_af_{\tjet,\tremz})_h|\le CM^h_am_{\gamma'}f_{0,h}$ (derivatives in centred coordinates if the smoothness is unknown); if also
$|\partial^2_{\trem}\log f|\le Cw_{\gamma'}$, then $|(\partial_{\trem}^2f_{\tjet,\trem})_h|\le Cm_{\gamma'}f_{0,h}$.
\end{enumerate}
\end{lemma}
\noindent\emph{Proof.} In Section~F10.2.1 of the complete supplement.

\begin{lemma}[Lower bound on grids]\label{S-lem:pc-lower}
Let $F$ satisfy (i)--(iv) of Section~\ref{S-sec:taper}, let $(M^h_a,\Delta_{aa})_{a\le q}$ be an envelope system, $v\in\R^q$, $\bar m_v=\sum_a|v_a|\Delta_{aa}M^h_a$, and let $s$ be real, periodic, bounded and $C^1$ on
$\{\omega\in C_h:|\omega|\ge1\}$, with $|s|\le C_2\bar m_v$ on $\R^d$ and $|\nabla s|\le C_2\bar m_vm_1$ there. Fix $\chi$, $\eta\in(0,1]$, $\delta\in(0,\frac14]$, $R\ge1$, and let $\rho\ge\max\{2R,2r_L\}$, with $r_L$ the
diameter of the lattice cells. Then, with $c_\chi=|D|\eff(\chi)/(2\pi)^d$ and $E_\rho=\int_{C_h\cap B(0,\rho+r_L)}(s^2+\bar m_v^2)$,
\[
\tr(S\Pi S\Pi)\ge c_\chi\{1+o(1)\}\Big\{(1-\eta)\int_{C_h}s^2-C\big(\delta+C_\delta\eta^{-1}\tau'^2_{R,A}+\varepsilon_h\big)|v|^2-CE_\rho-C_M\eta^{-1}h^{2M-d}\|s\|_\infty^2\Big\},
\]
where $o(1)$ is as in Lemma~\ref{S-lem:taper} (uniform in $v$ and $s$), $C$ depends only on the constants of the envelope system, on $q$ and $C_2$, $C_\delta$ also on $\delta$, $\chi$ and $F$, and
$\varepsilon_h\to0$ for fixed $\chi,\delta,R,\rho$.
\end{lemma}
\noindent\emph{Proof.} In Section~F10.2.1 of the complete supplement.

\begin{lemma}[Identifiability on grids]\label{S-lem:pc-K}
In the setting of Lemma~\ref{S-lem:pc-lower} with $F=f_{0,h}$, let $U_h\subset\R^q$ and, for $u\in U_h$, let $r_u$ be the symbol of the parameter with local coordinate $u$, with: $1+r_u\in[c,C]$; $r_u$ satisfies
the hypotheses of Lemma~\ref{S-lem:pc-lower} with $v=u$; $\int_{C_h\cap B(0,A)}(r_u^2+\bar m_u^2)\le C_A$ for every $A$; and $\int_{C_h}r_u^2\ge c|u|^2-C$. Then (K) of Section~\ref{S-sec:lk-hyp} holds on $U_h$: both
Kullback--Leibler divergences between $P_u$ and $P_0$ are at least $c'|u|^2-C'$.
\end{lemma}
\noindent\emph{Proof.} In Section~F10.2.1 of the complete supplement.

\begin{lemma}[Local hypotheses]\label{S-lem:pc-local}
Assume Assumptions~\ref{S-ass:A}--\ref{S-ass:C}, or Assumptions~\ref{S-ass:E}--\ref{S-ass:G} in centred coordinates, with the envelope system of Lemma~\ref{S-lem:pc-env} (resp.\ Section~F10.3.1).
Let $T_h=\min\{(\max_a\Delta_{aa})^{-1/2},\log(1/h)\}\to\infty$, $\mathcal U_h=\{|u|\le T_h\}$, and base point the truth, with no nuisance. Then, for a suitable $C_1$, (P), (F1)--(F5) and (E) of
Section~\ref{S-sec:lk-hyp} hold with $\Delta=\Delta_h$, $\mathcal U_n=\mathcal U_h$, $U_n=\{|u|\le T_h-\sqrt q\}$ and $M_a=C_1\Delta_{aa}M^h_a$, provided $\Gamma_n=\Delta_hI_h\Delta_h\to\Gamma$ (Theorems~\ref{S-thm:info} and~\ref{S-thm:infoS}).
\end{lemma}
\noindent\emph{Proof.} In Section~F10.2.1 of the complete supplement.

\noindent\emph{Proof of Theorem~\ref{S-thm:info}.} In Section~F10.2.2 of the complete supplement.

\noindent\emph{Proofs of Theorems~\ref{S-thm:lan} and~\ref{S-thm:mle}.} In Section~F10.2.3 of the complete supplement.

\subsubsection{The examples}\label{S-sec:examples}
\emph{Example~F3.} Assumption~\ref{S-ass:A} holds on $\Theta'$ by hypothesis (shrinking $\Theta'$). Since $\partial_jf_\mu=b_j$, $|b_j|\le C(1+|\omega|)^{-2\beta-\gamma_j}\le Cw_jf_\mu$, second derivatives
vanish, and (B2) follows from the bounds on $\nabla b_j$ and $f_\mu\ge c(1+|\omega|)^{-2\beta}$. For Assumption~\ref{S-ass:C}, let $\mu^*$ be the true parameter. For
$\omega=w/h\in C_h$, $w\in[-\pi,\pi)^d$, $|\omega|\ge1$, the expansions of the $b_j$ give
\[
s_j(w/h)=\frac{(b_j)_h}{f_{\mu^*,h}}(w/h)=\frac{h^{\gamma_j}}{\mu^*_0}\,\frac{\Psi_{\gamma_j}(w)}{\Psi_0(w)}\{1+O(|\omega|^{-\delta'})\},\qquad\delta'=\min(\delta,\gamma_1)\ (\delta'=\delta\text{ if }J=0),
\]
the relative error being small where the mass of the integrals below sits ($|\omega|\asymp1/h$), since $f_\mu=\mu_0b_0\{1+O(|\omega|^{-\gamma_1})\}$ and the aliases have
$|\omega+2\pi q/h|\ge|\omega|/\sqrt d$. The functions $\sigma_j=\Psi_{\gamma_j}/\Psi_0$ satisfy $\sigma_j(w)\asymp|w|^{-\gamma_j}$ on $[-\pi,\pi)^d$. Hence, for $\gamma_j+\gamma_k<d$,
$\int_{C_h}s_js_k=h^{\gamma_j+\gamma_k-d}(\mu^*_0)^{-2}\{\int_{[-\pi,\pi)^d}\sigma_j\sigma_k+o(1)\}$ by dominated convergence in $w=h\omega$ (the integrand is dominated by $C|w|^{-\gamma_j-\gamma_k}$, by
Lemma~\ref{S-lem:fold}(3), and $|\omega|<\rho$ contributes $O(\rho^d)$); for $\gamma_j=\gamma_k=d/2$, $\int_{C_h}s_J^2\sim(\mu^*_0)^{-2}|S^{d-1}|\log(1/h)$; and for $\gamma_j<d/2=\gamma_J$,
$\int_{C_h}|s_js_J|=O(h^{\gamma_j-d/2})=o((\tilde I_{jj}\tilde I_{JJ})^{1/2})$. So $\tilde I_{h,jj}\to\infty$, $\int m_j^2\le C\tilde I_{h,jj}$, and $\Delta_h\tilde I_h\Delta_h$ converges to the stated matrix, positive definite because the
$\sigma_j$, $\gamma_j<d/2$, are linearly independent (their orders of singularity at $w=0$ differ). For Assumption~\ref{S-ass:D}, $r_\mu=\sum_j(\mu_j-\mu^*_j)s_j$ exactly, so
$\int r_\mu^2=\frac{2(2\pi)^d}{|D|}(\mu-\mu^*)^\top \tilde I_h(\mu-\mu^*)\ge c|\Delta_h^{-1}(\mu-\mu^*)|^2$ by positive definiteness of $\Gamma$.

\emph{Example~F4.} Write $a=\alpha^2$ and $\theta_0=(\mu_0^*,a_0)$. Assumption~\ref{S-ass:A} is clear. With $x=a+|\omega|^2$: $\partial_{\mu_0}f=f/\mu_0$, $\partial_af=-\beta f/x$,
$\partial_a^2f=\beta(\beta+1)f/x^2$, $\partial_{\mu_0}\partial_af=-\beta f/(\mu_0x)$, $\partial_{\mu_0}^2f=0$, so (B1) holds with $\gamma_1=0$, $\gamma_2=2\le d/2$, and (B2) is clear. The folded score
$s_2=-\beta\sum_q\varpi_q/(a_0+|\omega_q|^2)$, with $\omega_q=\omega+2\pi q/h$ and weights $\varpi_q=f_{\theta_0}(\omega_q)/f_{\theta_0,h}(\omega)$ summing to one, satisfies $|s_2|\ge cm_2$ on $C_h$, since all terms have
the same sign and $\varpi_0\ge c$; so $\int m_2^2\le C\tilde I_{h,22}$. In $d=4$, $s_2(\omega)=-\beta|\omega|^{-2}\{1+o(1)\}$ for $\rho\le|\omega|\le\epsilon/h$ with $\epsilon\to0$ slowly ($\log(1/\epsilon)=o(\log(1/h))$),
$|s_2|\le C$ on $B(0,\rho)$ and $|s_2|\le C|\omega|^{-2}$ on $C_h$, so $\int_{C_h}s_2^2=2\pi^2\beta^2\log(1/h)\{1+o(1)\}$ ($|S^3|=2\pi^2$) and $\tilde I_{h,22}\sim|D|\beta^2\log(1/h)/(16\pi^2)$;
$\tilde I_{h,11}=\frac{|D|}{2(2\pi)^d}|C_h|(\mu_0^*)^{-2}=\frac12|D|h^{-d}(\mu_0^*)^{-2}$; and $|\tilde I_{h,12}|\le C\int_{C_h}m_2=O(h^{-2})=o((\tilde I_{h,11}\tilde I_{h,22})^{1/2})$, so $\Gamma=I$. For $d\ge5$ the scaling
argument of Example~F3 gives $\tilde I_{h,22}\asymp h^{4-d}$ and a positive definite limit, since $\sigma_2$ is not constant. For Assumption~\ref{S-ass:D}, let $\varsigma=\mu_0/\mu_0^*$, $A=\varsigma-1$ and
$B=\varsigma\beta(a-a_0)$. Since $((a_0+y)/(a+y))^\beta=1-\beta(a-a_0)/y+O(|a-a_0|y^{-2})$ uniformly for $y\ge1$, folding gives, on $C_h\setminus B(0,\rho)$, $r_\theta=A-B\varphi_h+O(|a-a_0|m_4)$ with
$\varphi_h=\sum_q\varpi_q|\omega_q|^{-2}\asymp m_2$. The normalised correlation of $1$ and $\varphi_h$ on $C_h\setminus B(0,\rho)$ tends to $0$ ($d=4$: $\int\varphi_h\asymp h^{-2}$, $|C_h|\asymp h^{-4}$,
$\int\varphi_h^2\asymp\log(1/h)$) or to a number of modulus less than one ($d\ge5$: the scaling limit $\int\sigma_2/(|[-\pi,\pi]^d|\int\sigma_2^2)^{1/2}$, by strict Cauchy--Schwarz); so
$\int_{C_h\setminus B(0,\rho)}(A-B\varphi_h)^2\ge c(A^2|C_h|+B^2\int_{C_h\setminus B(0,\rho)}\varphi_h^2)$; and $\int_{C_h}m_4^2=o(\int_{C_h}m_2^2)$, so by $(x+y)^2\ge\frac12x^2-y^2$ the remainder costs a factor $\frac12$
and an $o((a-a_0)^2\tilde I_{h,22})$ term. Since $A^2|C_h|\asymp(\mu_0-\mu_0^*)^2\tilde I_{h,11}$ and $B^2\int_{C_h\setminus B(0,\rho)}\varphi_h^2\ge c(a-a_0)^2\tilde I_{h,22}-C$, Assumption~\ref{S-ass:D} follows.

\subsection{Unknown smoothness}\label{S-sec:unknown}
When the smoothness is estimated, its score symbol is $-2\log|\omega|$ up to bounded terms and Assumption~\ref{S-ass:B} fails. After the leading coefficient is centred at the frequency $1/h$, it becomes
$-2\log(h|\omega|)$ up to bounded terms: unbounded only near the origin, with normalised supremum $O(h^{d/2}\log(1/h))$. With this logarithmic envelope, Sections~\ref{S-sec:pc-verify}--F10.2.3 go through.

\paragraph{Model} The parameter is $\tjet=(\tau,\theta,\beta)\in\R\times\R^p\times\R$ and $f_{\tjet}(\omega)=e^{\tau}g_{\theta,\beta}(\omega)$, so $\tau$ is a free log-scale. For the Mat\'ern family,
$f=C_\nu\phi(\alpha^2+|\omega|^2)^{-\beta}$ with $\beta=\nu+d/2$, we take $\tau=\log(C_\nu\phi)$, $\theta=a=\alpha^2$; the map $(\phi,\alpha^2,\nu)\mapsto\tjet$ is a smooth bijection. $\tjetz$ is the truth,
$U$ a convex open neighbourhood of $\tjetz$, and $\Lambda(\omega)=1+\log(1+|\omega|)$.

\begin{assumption}[Power-law decay at the truth]\label{S-ass:E}
$\beta_0>d/2$; $f_{\tjet}$ is even and continuous for $\tjet\in U$; and $c(1+|\omega|)^{-2\beta_0}\le f_{\tjetz}(\omega)\le C(1+|\omega|)^{-2\beta_0}$.
\end{assumption}

\begin{assumption}[Log-score bounds]\label{S-ass:F}
There are $\gamma_1,\dots,\gamma_p\in[0,d/2]$, with $w_j=w_{\gamma_j}$, such that $\tjet\mapsto\log f_{\tjet}(\omega)$ is $C^2$ on $U$ and, for all $\tjet\in U$ and $\omega\in\R^d$,
\begin{enumerate}[label=(\roman*)]
\item $|\partial_{\theta_j}\log f_{\tjet}|\le Cw_j$ and $|\partial_\beta\log f_{\tjet}+\log(1+|\omega|^2)|\le C$;
\item $|\partial_{\theta_j}\partial_{\theta_k}\log f_{\tjet}|\le Cw_jw_k$, $|\partial_{\theta_j}\partial_\beta\log f_{\tjet}|\le Cw_j$ and $|\partial_\beta^2\log f_{\tjet}|\le C$;
\item at $\tjetz$, $\log f$ and its first $\tjet$-derivatives are $C^1$ in $\omega$, with $|\nabla_\omega\log f_{\tjetz}|\le Cw_1$, $|\nabla_\omega\partial_{\theta_j}\log f_{\tjetz}|\le Cw_jw_1$ and
$|\nabla_\omega\{\partial_\beta\log f_{\tjetz}+\log(1+|\omega|^2)\}|\le Cw_1$.
\end{enumerate}
\end{assumption}
\noindent The second half of (i) says that the smoothness enters as $|\omega|^{-2\beta}$ times a factor with bounded $\beta$-derivative; a bounded direction-dependent term $\ell(\omega/|\omega|)$ is allowed, so
anisotropic models are covered. For Mat\'ern, $\log f=\tau-\beta\log(a+|\omega|^2)$: $\partial_a\log f=-\beta/(a+|\omega|^2)$ (order $\gamma=2$),
$\partial_\beta\log f+\log(1+|\omega|^2)=-\log\{(a+|\omega|^2)/(1+|\omega|^2)\}$, $\partial_a^2\log f=\beta/(a+|\omega|^2)^2$, $\partial_a\partial_\beta\log f=-1/(a+|\omega|^2)$, $\partial_\beta^2\log f=0$; so Assumption~\ref{S-ass:F}
holds near any $(\tau_0,a_0,\beta_0)$ with $a_0>0$, $\beta_0>d/2$, and $\gamma_1=2\le d/2$ when $d\ge4$.

\paragraph{Centred coordinates} For $h\in(0,1)$ put $\tjetc=(\tau^{\mathrm c},\theta,\beta)$ with $\tau=\tau^{\mathrm c}+2(\beta-\beta_0)\log(1/h)$, and $F^{\mathrm c}(\omega;\tjetc)=f_{\tjet}(\omega)$ (the
centred density, which depends on $h$). Since $\partial_\tau\log f=1$ and $\partial_\beta\log f$ does not depend on $\tau$,
\[
\partial_{\tau^{\mathrm c}}\log F^{\mathrm c}=1,\quad\partial_{\theta_j}\log F^{\mathrm c}=\partial_{\theta_j}\log f,\quad\partial_\beta\log F^{\mathrm c}=\kappa_h:=\partial_\beta\log f+2\log(1/h),
\]
the second derivatives in $(\theta,\beta)$ are those of $\log f$, and those involving $\tau^{\mathrm c}$ vanish. By Assumption~\ref{S-ass:F}(i), $|\kappa_h|\le C\Lambda_h$ with $\Lambda_h(\omega)=1+|\log\{h(1+|\omega|)\}|$,
whose periodic counterpart is $\Lh(\omega)=1+|\log\{h(1+\dist(\omega,\Lambda_h^*))\}|$; $\Lh=\Lambda_h$ on $C_h$ and $1\le\Lh\le C\log(1/h)$ for $h\le\frac12$. At $\tjetz$ the folded score symbols in centred coordinates are
\[
s_\tau\equiv1,\qquad s_j=\frac{(\partial_{\theta_j}f)_h}{f_h},\qquad s_\beta=\frac{(\partial_\beta f)_h}{f_h}+2\log(1/h)=\frac{(\kappa_hf)_h}{f_h},
\]
with $f=f_{\tjetz}$. The Whittle information is $\tilde I_h=\frac{|D|}{2(2\pi)^d}\int_{C_h}ss^\top d\omega$, $s=(s_\tau,s_1,\dots,s_p,s_\beta)$, $\Delta_h=\diag(\tilde I_h)^{-1/2}$, and the envelopes are $M^h_\tau=1$,
$M^h_j=m_{\gamma_j}$, $M^h_\beta=\Lh$.

\begin{assumption}[Growth and nondegeneracy]\label{S-ass:G}
$\int_{C_h}(M^h_a)^2\le C\tilde I_{h,aa}$ for each coordinate $a$, and $\Delta_h\tilde I_h\Delta_h\to\Gamma$, positive definite.
\end{assumption}
\noindent Since $\int_{C_h}\Lh^2\ge|C_h|$, the first part gives $\Delta_{h,\beta\beta}^2\le Ch^d$, as for $\tau^{\mathrm c}$. $I_h$ is the Fisher information of $(Y(t))_{t\in G_h}$ at $\tjetcz$ in the centred
parametrisation, $I_h=A_h^\top I_h^{\mathrm{raw}}A_h$ with $A_h=\partial\tjet/\partial\tjetc$.

\begin{theorem}[Information]\label{S-thm:infoS}
Under Assumptions~\ref{S-ass:E}--\ref{S-ass:F} and the first part of Assumption~\ref{S-ass:G}, $\Delta_h(I_h-\tilde I_h)\Delta_h\to0$.
\end{theorem}

\begin{theorem}[Local asymptotic normality in centred coordinates]\label{S-thm:lanS}
Under Assumptions~\ref{S-ass:E}--\ref{S-ass:G}, for every $u\in\R^{p+2}$, with $P_{\tjetc}$ the law of the grid data,
\[
\log\frac{dP_{\tjetcz+\Delta_hu}}{dP_{\tjetcz}}=u^\top Z_h-\tfrac12u^\top\Gamma u+o_P(1),\qquad Z_h\Rightarrow\mathcal N(0,\Gamma),
\]
where $Z_h$ is the normalised score in centred coordinates.
\end{theorem}

\begin{theorem}[The limit $\Gamma$]\label{S-thm:gammaS}
Part~(a) assumes the hypotheses of Theorem~\ref{S-thm:lanS}; part~(b) is self-contained.
\begin{enumerate}[label=(\alph*)]
\item \emph{Boundary decoupling.} If $\gamma_J=d/2$ (so that $|s_J|\le Cm_{d/2}$, by Lemma~\ref{S-lem:symS}), then $(\Delta_h\tilde I_h\Delta_h)_{J\beta}$ and $(\Delta_h\tilde I_h\Delta_h)_{J\tau}$ are $O((\log(1/h))^{-1/2})$, so
$\Gamma_{J\beta}=\Gamma_{J\tau}=0$.
\item \emph{Mat\'ern, $d\ge4$, $\nu$ unknown.} Assumptions~\ref{S-ass:E}--\ref{S-ass:G} hold for $\tjet=(\tau,a,\beta)$. With
\[
\Lambda_0(w)=\frac{\sum_{q\in\Z^d}(-2\log|w+2\pi q|)\,|w+2\pi q|^{-2\beta_0}}{\sum_{q\in\Z^d}|w+2\pi q|^{-2\beta_0}},\qquad\sigma(w)=\frac{\sum_q|w+2\pi q|^{-2\beta_0-2}}{\sum_q|w+2\pi q|^{-2\beta_0}},
\]
$w\in[-\pi,\pi)^d$, $\Gamma$ is the normalised Gram matrix in $L^2([-\pi,\pi)^d)$ of $(1,-\beta_0\sigma,\Lambda_0)$ (for $\tau^{\mathrm c},a,\beta$) when $d\ge5$, and for $d=4$
\[
\Gamma=\begin{pmatrix}1&0&\rho_0\\0&1&0\\\rho_0&0&1\end{pmatrix},\qquad\rho_0=\frac{\int\Lambda_0}{\{(2\pi)^d\int\Lambda_0^2\}^{1/2}},\qquad \tilde I_{h,aa}\sim\frac{|D|\beta_0^2\log(1/h)}{16\pi^2}.
\]
\end{enumerate}
\end{theorem}

\begin{corollary}[Efficiency bounds]\label{S-cor:boundsS}
Under the hypotheses of Theorem~\ref{S-thm:lanS}, the convolution and local asymptotic minimax bound \citep{Hajek1970,LeCamYang2000} for $\Delta_h^{-1}(T_h-\tjetcz)$ is $\mathcal N(0,\Gamma^{-1})$. In particular:
\begin{enumerate}[label=(\alph*)]
\item \emph{Mat\'ern range in $d=4$.} The bound for $\alpha^2$ with $\nu$ unknown is $16\pi^2/\{|D|\beta_0^2\log(1/h)\}$, as with $\nu$ known (Example~F4). By Corollary~4 of
\citet{Castruccio2026} in its grid version (their Theorem~5, last paragraph), the spectral moment estimator with unknown smoothness has variance $16\pi^2/\{|D|\beta_0^2\eff(\chi)\log(1/h)\}$: its
efficiency is exactly $\eff(\chi)$, arbitrarily close to $1$.
\item \emph{Raw coordinates} (comparison with \citealp{SimasWallin2026}). For any estimator attaining the bound, $\hat\tau-\tau_0=(\hat\tau^{\mathrm c}-\tau^{\mathrm c}_0)+2(\hat\beta-\beta_0)\log(1/h)$
is of exact order $h^{d/2}\log(1/h)\asymp n^{-1/2}\log n$, dominated by the second term, so the normalised raw errors of $\tau$ and $\beta$ are asymptotically perfectly correlated.
If $\beta$ is known, $\tau$ is learned at rate $n^{-1/2}$, with variance bound $2/n\,\{1+o(1)\}$ when $\tau$ is asymptotically orthogonal to the other coordinates (e.g.\ Mat\'ern in $d=4$) and
$2/n$ times the corresponding diagonal entry of the inverse of the reduced $\Gamma$ in general. If the raw $\tau$ is known, $\beta$ is learned at rate $n^{-1/2}/\log n$. These are the rates and limit
structure stated by Simas and Wallin for the leading coefficient and the smoothness.
\end{enumerate}
\end{corollary}

\noindent\emph{Proofs for unknown smoothness.} In Section~F10.3.1 of the complete supplement.

\subsection{Nuisance parameters}\label{S-sec:nuisance}
Parameters that change the spectral density only beyond the $d$-jet, such as the Mat\'ern range in $d\le3$, cannot be learned from the data. This subsection shows that they affect neither what can be
learned about the jet nor how well: the information, $\Gamma$ and the efficiency bound are the same for every nuisance value, an estimator efficient with the nuisance held at a fixed, possibly wrong, value is
efficient whatever its true value, and the jet score is asymptotically independent of every fixed functional of the field. The proofs verify on grids the hypotheses of
Theorem~\ref{S-thm:lk-main}(c)--(d) and apply Theorem~\ref{S-thm:lk-field}.

The parameter is $(\tjet,\trem)$, with $\tjet$ the jet coordinates of Section~\ref{S-sec:known} (smoothness known) or of Section~\ref{S-sec:unknown} (smoothness unknown, centred coordinates), and the
nuisance $\trem$ in an open convex set $H'\subset\R^r$ containing a compact set $H\ni\tremz$. $P_{\tjet,\trem}$ is the law of the grid data, $P_0=P_{\tjetz,\tremz}$, and
$w_a=w_{\gamma_j}$ for $a=\theta_j$, $w_a=1$ for $a\in\{\tau,\beta\}$.

\begin{assumption}[Nuisance]\label{S-ass:H}
There is $\gamma'>d/2$ such that, on $U\times H'$ ($U=\Theta'$ when the smoothness is known) and for all $\omega$:
\begin{enumerate}[label=(\roman*)]
\item $\log f_{\tjet,\trem}(\omega)$ is $C^2$ in $(\tjet,\trem)$, with $|\partial_{\trem}\log f_{\tjet,\trem}|\le Cw_{\gamma'}$ and $|\partial_{\trem}\partial_{\tjets{a}}\log f_{\tjet,\trem}|\le Cw_{\gamma'}w_a$ for every jet coordinate $a$;
\item for every $\trem\in H$, the model $\tjet\mapsto f_{\tjet,\trem}$ satisfies Assumptions~\ref{S-ass:A}--\ref{S-ass:B} (smoothness known) or Assumptions~\ref{S-ass:E}--\ref{S-ass:F} (smoothness unknown), with
constants that do not depend on $\trem$; and at $\tremz$ it also satisfies Assumption~\ref{S-ass:C}, resp.\ \ref{S-ass:G}, with norming $\Delta_h=\Delta_h(\tremz)$ and limit $\Gamma$.
\end{enumerate}
\end{assumption}
\noindent Part~(i) says that $\trem$ changes $f$ only at relative order $|\omega|^{-\gamma'}$, beyond the jet. Under Assumption~2 of \citet{Castruccio2026}, coordinates with $\partial_{\trem} M_d\equiv0$ typically satisfy
it with $\gamma'=\gamma_{J+1}$, the order of the remainder. Assumption~\ref{S-ass:C} (resp.\ \ref{S-ass:G}) is required only at $\tremz$: by Theorem~\ref{S-thm:nuislan}(a) it then holds at every $\trem\in H$, with the
same norming and $\Gamma$.

The first result needs neither a grid nor a jet structure. Let $\mathcal I_\infty(\theta)[v]$ be the Fisher information of the field observed on $D$ in the direction $v$, defined through the operator
$\mathcal C_\theta^{-1/2}(\partial_v\mathcal C_\theta)\mathcal C_\theta^{-1/2}$ as in Theorem~2 of \citet{Castruccio2026}.

\begin{proposition}[Information of finite designs]\label{S-prop:infolimit}
Let $f_\theta$ satisfy Assumption~\ref{S-ass:A} near $\theta$, with $\theta\mapsto f_\theta(\omega)$ differentiable and $|\partial_vf_\theta|\le Cf_\theta$. Let $I_h(\theta)[v]$ be the Fisher information in direction $v$ of
$(Y(t))_{t\in T_h}$, where $T_h\subset D$ are finite sets such that every $t\in D$ is a limit of points $t_h\in T_h$ (for example the grids $G_h$). Then $I_h(\theta)[v]\to\mathcal I_\infty(\theta)[v]\in[0,\infty]$ as
$h\to0$. Consequently, under the hypotheses of Theorem~2 of \citet{Castruccio2026}, the information of finite designs tends to infinity exactly along directions that move the $d$-jet, and to the finite limit
$\mathcal I_\infty(\theta)[v]$ along the others.
\end{proposition}
\noindent This settles the point left open at the end of Section~2.3 of \citet{Castruccio2026}. The \emph{rate} of growth along jet directions is given by Theorems~\ref{S-thm:info} and~\ref{S-thm:infoS} for grids,
and by Theorem~\ref{thm:designs} for general designs.

Let $Z_h(\trem)$ be the normalised score for $\tjet$ at $(\tjetz,\trem)$, with the common norming $\Delta_h$, and $L_h(\trem)=\log\{dP_{\tjetz,\trem}/dP_0\}((Y(t))_{t\in G_h})$.

\begin{theorem}[Local asymptotic normality at every nuisance value]\label{S-thm:nuislan}
Under Assumption~\ref{S-ass:H}, for every $\trem\in H$:
\begin{enumerate}[label=(\alph*)]
\item $\Delta_h\{\tilde I_h(\trem)-\tilde I_h(\tremz)\}\Delta_h\to0$ and $\Delta_h\{I_h(\trem)-\tilde I_h(\tremz)\}\Delta_h\to0$, where $I_h(\trem)$ and $\tilde I_h(\trem)$ are the exact and Whittle information for $\tjet$ at $(\tjetz,\trem)$;
\item $\log\frac{dP_{\tjetz+\Delta_hu,\trem}}{dP_{\tjetz,\trem}}=u^\top Z_h(\trem)-\frac12u^\top\Gamma u+o_{P_{\tjetz,\trem}}(1)$ and $Z_h(\trem)\Rightarrow\mathcal N(0,\Gamma)$ under $P_{\tjetz,\trem}$, with the same
$\Gamma$ for every $\trem$;
\item $Z_h(\trem)-Z_h(\tremz)\to0$ in $P_0$-probability.
\end{enumerate}
\end{theorem}

\begin{theorem}[Asymptotic independence and the limit experiment]\label{S-thm:indep}
Under Assumption~\ref{S-ass:H}:
\begin{enumerate}[label=(\alph*)]
\item For $\trem\in H$ the laws of the field on $D$ at $(\tjetz,\trem)$ and $(\tjetz,\tremz)$ are equivalent, and $L_h(\trem)\to L(\trem)$ in $P_0$-probability, where $L(\trem)$ is the log-likelihood ratio of
the whole field on $D$. In particular $P_{\tjetz,\trem}$ and $P_0$ are mutually contiguous.
\item For $\trems{1},\dots,\trems{k}\in H$, under $P_0$, $\big(Z_h(\tremz),L_h(\trems{1}),\dots,L_h(\trems{k})\big)\Rightarrow\big(Z,L(\trems{1}),\dots,L(\trems{k})\big)$, where $Z\sim\mathcal N(0,\Gamma)$ is independent of the field on
$D$, and hence of $(L(\trems{1}),\dots,L(\trems{k}))$.
\item The experiments $\big(P_{\tjetz+\Delta_hu,\trem}:u\in\R^q,\trem\in H\big)$ converge to the product experiment $\big(\mathcal N(u,\Gamma^{-1})\otimes P_{\tjetz,\trem}|_D:u\in\R^q,\trem\in H\big)$.
\end{enumerate}
\end{theorem}
\noindent In the limit experiment the local jet parameter is observed through a Gaussian variable independent of a copy of the whole field, whose law depends on the nuisance but not on the jet: the
nuisance is no better known than from the whole path, and knowing it would not help with the jet.

\begin{corollary}[Adaptive estimation of the jet]\label{S-cor:adaptive}
Under Assumption~\ref{S-ass:H}:
\begin{enumerate}[label=(\alph*)]
\item For every $\trem\in H$, the convolution and local asymptotic minimax bounds for estimating $\tjet$ at $(\tjetz,\trem)$ are given by $\mathcal N(0,\Gamma^{-1})$ on the scale $\Delta_h$, whatever $\trem$.
\item Let $\tremu{*}\in H$. If $\Delta_h^{-1}(T_h-\tjetz)=\Gamma^{-1}Z_h(\tremu{*})+o_{P_{\tjetz,\tremu{*}}}(1)$ ($T_h$ is efficient in the model with the nuisance fixed at $\tremu{*}$), then
$\Delta_h^{-1}(T_h-\tjetz)=\Gamma^{-1}Z_h(\trem)+o_{P_{\tjetz,\trem}}(1)$ for every $\trem\in H$; in particular $T_h$ is regular and efficient at every $(\tjetz,\trem)$, $\trem\in H$.
\item With the smoothness known, under Assumption~\ref{S-ass:J}, the maximum likelihood estimator of $\tjet$ with the nuisance fixed at any $\tremu{*}\in H$ has the conclusion of~(b): it is regular and
efficient at every $(\tjetz,\trem)$, $\trem\in H$.
\end{enumerate}
\end{corollary}

\begin{proposition}[The score at a wrong nuisance]\label{S-prop:nuisbias}
Under Assumption~\ref{S-ass:H} with the smoothness known, let $\tremu{*}\in H$, and let $r^*_h=f_{\tjetz,\tremz,h}/f_{\tjetz,\tremu{*},h}-1$. Under $P_{\tjetz,\tremz}$:
\begin{enumerate}[label=(\alph*)]
\item $\E\,u^\top Z_h(\tremu{*})=\frac12\tr(S^*_v\Pi^*R^*\Pi^*)$ exactly, with $v=\Delta_hu$ and $S^*_v$, $\Pi^*$ the operators of Section~\ref{S-sec:operator} at $(\tjetz,\tremu{*})$, and $R^*$ multiplication by $r^*_h$;
\item for the leading coefficient, if $f_{\tjet,\trem}=e^\tau g_{\theta,\trem}$ with $\tau$ a coordinate of $\tjet$ (a free log-scale, so that $\partial_\tau\log f\equiv1$),
\[
\E\,Z_{h,\tau}(\tremu{*})=\tfrac12\Delta_{h,\tau\tau}\Big\{\frac{|D|}{(2\pi)^d}\int_{C_h}r^*_h\,d\omega+o\Big(\int_{C_h}m_{\gamma'}\Big)+O(1)\Big\};
\]
\item $\E\,Z_h(\tremu{*})\to0$ for every jet coordinate.
\end{enumerate}
\end{proposition}
\noindent If $r^*=f_{\tjetz,\tremz}/f_{\tjetz,\tremu{*}}-1$ has a constant sign and $|r^*|\asymp w_{\gamma'}$ at high frequencies, as for the Mat\'ern range, then $\int_{C_h}r^*_h\asymp\int_{C_h}m_{\gamma'}$, and the mean
of the normalised score of $\tau$ is of exact order $h^{\gamma'-d/2}$ if $\gamma'<d$ and $h^{d/2}\log(1/h)$ if $\gamma'=d$, and is $O(h^{d/2})$ if $\gamma'>d$. For the Mat\'ern range in $d=2$ ($\gamma'=2=d$,
$\beta=\nu+1$), $r^*\sim\beta(\alpha_*^2-\alpha_0^2)|\omega|^{-2}$, so the mean is $\frac{(2|D|)^{1/2}}{4\pi}\beta(\alpha_*^2-\alpha_0^2)\,h\log(1/h)\{1+o(1)\}$.

\noindent\emph{Proofs for nuisance parameters.} In Section~F10.4.1 of the complete supplement.

\subsubsection{Joint maximum likelihood}\label{S-sec:jointmle}
Corollary~\ref{S-cor:adaptive}(c) holds the nuisance fixed; in practice the likelihood is maximised over all parameters, including those that cannot be estimated consistently. The next result, from
Theorem~\ref{S-thm:lk-main}(d) with $H_1=H$ and Theorem~\ref{S-thm:lk-field}(iv), shows that this is harmless when the smoothness is known: the jet coordinates of every maximiser have the efficient limit,
while the nuisance coordinates converge to the set of maximisers of the likelihood of the whole field on $D$.

\begin{assumption}[Joint maximisation]\label{S-ass:J}
The smoothness is known. $\Theta$ is a compact box containing $\tjetz$ in its interior, $\Theta'$ an open convex neighbourhood of $\Theta$, and $H\subset H'$ are as in Assumption~\ref{S-ass:H}, with $H$ convex
with nonempty interior. Moreover:
\begin{enumerate}[label=(\roman*)]
\item $c(1+|\omega|)^{-2\beta}\le f_{\tjet,\trem}(\omega)\le C(1+|\omega|)^{-2\beta}$ for $(\tjet,\trem)\in\Theta'\times H'$;
\item Assumption~\ref{S-ass:H} holds with $U$ replaced by $\Theta'$, and $|\partial_{\trem}^2\log f_{\tjet,\trem}|\le Cw_{\gamma'}$ on $\Theta'\times H'$;
\item Assumption~\ref{S-ass:D} holds for the model $\tjet\mapsto f_{\tjet,\tremz}$.
\end{enumerate}
\end{assumption}
\noindent Global identifiability is assumed only at $\tremz$: a change of the nuisance changes the spectral density by a square integrable relative amount, so it then holds jointly, with a larger constant
(Step~1 of the proof of Theorem~\ref{S-thm:lk-main}(d)). $L(\trem)$ is the log-likelihood ratio of the whole field on $D$ between $(\tjetz,\trem)$ and $(\tjetz,\tremz)$, as in Theorem~\ref{S-thm:indep}(a), in its
version continuous in $\trem$ (Theorem~\ref{S-thm:lk-field}(iv)).

\begin{theorem}[Joint maximum likelihood]\label{S-thm:jointmle}
Under Assumption~\ref{S-ass:J}, let $H_1=H$ or any closed nonempty $H_1\subseteq H$ (possibly not containing $\tremz$), and let $(\htjet,\htrem)$ be any maximiser of the likelihood of the grid data over $\Theta\times H_1$. Under $P_0$:
\begin{enumerate}[label=(\alph*)]
\item $\Delta_h^{-1}(\htjet-\tjetz)=\Gamma^{-1}Z_h(\tremz)+o_P(1)\Rightarrow\mathcal N(0,\Gamma^{-1})$, and the limit is independent of the field on $D$;
\item $\sup_{\trem\in H}|L_h(\trem)-L(\trem)|\to0$ in probability, and $L(\htrem)\ge\sup_{\trem\in H_1}L(\trem)-o_P(1)$. Consequently, with $M=\{\trem\in H_1:L(\trem)=\sup_{H_1}L\}$ the (random, nonempty, compact) set of
maximisers of $L$ on $H_1$, $\mathrm{dist}(\htrem,M)\to0$ in probability; in particular, if $L$ has almost surely a unique maximiser $\htrems{\infty}$ on $H_1$, then $\htrem\to\htrems{\infty}$ in probability.
\end{enumerate}
\end{theorem}
\noindent When unique, $\htrems{\infty}$ is the maximum likelihood estimator of the nuisance from the whole field with the jet known (the jet is known exactly from the field, Theorem~1
of \citealp{Castruccio2026}): the grid data eventually carry the same information about the nuisance as the whole field, and no more. For Mat\'ern in $d\le3$ with $\nu$ known and $(\tau,a)$ in a box
(in Section~\ref{S-sec:numerics}, $\alpha\in[1,30]$), the first coordinate has the efficient limit, with variance $2/n$ for $\tau=\log\phi$, that is $2\phi^2/n$ for $\phi=\sigma^2\alpha^{2\nu}$, independent of the field, and the range converges to the set
of maximum likelihood estimates from the whole field. \citet{QaqishBanerjeeLi2026b} prove the corresponding efficiency result with measurement error.

\noindent\emph{Proof of Theorem~\ref{S-thm:jointmle}.} In Section~F10.4.2 of the complete supplement.

\subsection{Maximum likelihood with unknown smoothness}\label{S-sec:globalmle}
Theorems~\ref{S-thm:mle} and~\ref{S-thm:jointmle} need $f_{\tjet}/f_{\tjetz}$ bounded on the whole parameter set; with unknown smoothness it behaves like $|h\omega|^{-2(\beta-\beta_0)}$ on the frequency cell.
The parameter set is therefore split by the distance of the smoothness from the truth: far from it, Corollary~\ref{S-cor:far}(a) shows that the likelihood is exponentially smaller than at the truth; within
$O(1/\log(1/h))$ of it the spectral ratio is bounded on the cell, and Corollary~\ref{S-cor:lk-near} applies in centred coordinates.

A nuisance, if any, is held fixed and suppressed from the notation; $\tjet=(\tau,\theta,\beta)$, with centred version $\tjetc$ as in Section~\ref{S-sec:unknown}. Let $\Lsc =\log(1/h)$ and
$B_h=\{\omega:\pi/(4h)\le|\omega|\le\pi/(2h)\}$, an annulus well inside $C_h$.

\begin{assumption}[Global conditions with unknown smoothness]\label{S-ass:K}
$\Theta$ is a compact box containing $\tjetz$ in its interior, $\Theta'$ an open convex neighbourhood of $\Theta$, and the smoothness coordinate ranges over $[\beta_-,\beta_+]$ with $\beta_->d/2$ on $\Theta'$.
Assumptions~\ref{S-ass:E}--\ref{S-ass:G} hold at $\tjetz$, and:
\begin{enumerate}[label=(\roman*)]
\item for $\tjet\in\Theta'$, $f_{\tjet}$ is even and continuous and $c(1+|\omega|)^{-2\beta}\le f_{\tjet}(\omega)\le C(1+|\omega|)^{-2\beta}$, with $\beta$ the smoothness coordinate of $\tjet$; and Assumption~\ref{S-ass:F} holds on $\Theta'$, part~(iii)
at every $\tjet\in\Theta'$ with constants not depending on $\tjet$;
\item (separation on the band) there are $c>0$ and $h_0>0$ such that, for all $h\le h_0$ and all $\tjet\in\Theta$ with $|\beta-\beta_0|\ge1/\Lsc $,
\[
\mathcal D_h(\tjet):=\inf_{a\in\R}h^d\int_{B_h}\min\Big\{\Big(\log\frac{f_{\tjet,h}}{f_{\tjetz,h}}-a\Big)^2,1\Big\}\,d\omega\ \ge\ c\min\{(\beta-\beta_0)^2,1\};
\]
\item (identifiability near the truth) for every $C_0$ there are $c,C_1>0$ such that $\int_{C_h}(f_{\tjet,h}/f_{\tjetz,h}-1)^2\ge c|\Delta_h^{-1}(\tjetc-\tjetcz)|^2-C_1$ for $\tjet\in\Theta$ with
$|\beta-\beta_0|\le C_0/\Lsc $.
\end{enumerate}
\end{assumption}
\noindent Part~(ii) says that at frequencies of order $1/h$ a change of the smoothness changes the shape of the spectral density, not only its level (the infimum over $a$ removes the level). Part~(iii) is
Assumption~\ref{S-ass:D} in centred coordinates, required only where the spectral ratio is bounded.

\begin{theorem}[Maximum likelihood with unknown smoothness]\label{S-thm:globalmle}
Under Assumption~\ref{S-ass:K}, every maximiser $\htjet$ of the likelihood of the grid data over $\Theta$ satisfies $\Delta_h^{-1}(\htjetc-\tjetcz)=\Gamma^{-1}Z_h+o_P(1)\Rightarrow\mathcal N(0,\Gamma^{-1})$.
If a nuisance is held at $\tremu{*}\in H$, Assumption~\ref{S-ass:H} holds, and Assumption~\ref{S-ass:K} holds for the model $\tjet\mapsto f_{\tjet,\tremu{*}}$ (with $\tjetz$ as the reference point, at which
Assumptions~\ref{S-ass:E}--\ref{S-ass:G} are then required for $f_{\tjetz,\tremu{*}}$), the same expansion, with the norming $\Delta_h=\Delta_h(\tremz)$ and the matrix $\Gamma$ of the truth, holds under
$P_{\tjetz,\trem}$ for every $\trem\in H$, with $Z_h(\trem)$ in place of $Z_h$.
\end{theorem}

\begin{lemma}[Band condition for the Mat\'ern family]\label{S-lem:bandmatern}
Let $d\ge1$, $[\beta_-,\beta_+]\subset(d/2,\infty)$, $\beta_0\in[\beta_-,\beta_+]$, $A=\{w\in\R^d:\pi/4\le|w|\le\pi/2\}$, $\Psi_b(w)=\sum_{q\in\Z^d}|w+2\pi q|^{-2b}$ and $\phi_\beta=\log(\Psi_\beta/\Psi_{\beta_0})$. There is $c>0$ such that
\[
G(\beta):=\inf_{a\in\R}\int_A\min\{(\phi_\beta(w)-a)^2,1\}\,dw\ \ge\ c\min\{(\beta-\beta_0)^2,1\}\qquad\text{for all }\beta\in[\beta_-,\beta_+].
\]
\end{lemma}
\noindent\emph{Proof.} In Section~F10.5 of the complete supplement.

\subsubsection{Joint maximisation with unknown smoothness}\label{S-sec:jointbeta}
\begin{theorem}[Joint maximum likelihood with unknown smoothness]\label{S-thm:jointbeta}
Let Assumption~\ref{S-ass:K} hold for the model $\tjet\mapsto f_{\tjet,\tremz}$, let Assumption~\ref{S-ass:H} hold with $U$ replaced by $\Theta'$ and with $|\partial^2_{\trem}\log f_{\tjet,\trem}|\le Cw_{\gamma'}$ on
$\Theta'\times H'$, where $H$ is convex with nonempty interior and contained in the interior of $H'$, and let each $f_{\tjet,\trem}$, $(\tjet,\trem)\in\Theta'\times H'$, satisfy Assumption~\ref{S-ass:K}(i). Then, for $H_1=H$ or any closed nonempty $H_1\subset H$ (in particular $H_1=\{\tremu{*}\}$), every
maximiser $(\htjet,\htrem)$ of the likelihood over $\Theta\times H_1$ satisfies, under $P_0$, $\Delta_h^{-1}(\htjetc-\tjetcz)=\Gamma^{-1}Z_h(\tremz)+o_P(1)$, and, for $H_1=H$, the conclusion of
Theorem~\ref{S-thm:jointmle}(b) holds for $\htrem$. (Corollary~\ref{S-cor:lk-near} allows any closed $H_1$, and Corollary~\ref{S-cor:far}(a) bounds the far region over all of $\Theta\times H$; when $\tremz\notin H_1$ the comparison point is $(\tjetz,\tremu{*})$, with $L_h(\tjetz,\tremu{*})=O_P(1)$ by Theorem~\ref{S-thm:lk-main}(c3).)
\end{theorem}
\noindent For the Mat\'ern family in $d\le3$ with $\nu$ unknown and the range estimated jointly, the hypotheses hold by Examples~F6 and~F5, with $\trem=\alpha^2$ and $\gamma'=2$.

\noindent\emph{Proofs.} In Section~F10.5.2 of the complete supplement.

\subsection{One-step estimation}\label{S-sec:onestep}
A single Fisher-scoring step from the spectral moment estimator of \citet{Castruccio2026}, which has the rate of the bound but loses a constant factor (Remark~F4), attains the efficiency bound in
all three settings above, without a search over the parameter set. The proof is Theorem~\ref{S-thm:lk-main}(b); the one grid-specific ingredient is the uniformity of the Whittle information near the truth
(Proposition~\ref{S-prop:uniform}).

Let $\ttjet$ be an initial estimator of the jet coordinates (the pilot), and $\tremu{*}\in H$ a fixed nuisance value (ignore $\tremu{*}$ if there is no nuisance). With $\ell_h$ the log-likelihood of
the grid data, let
\[
\htjet=\ttjet+\hat I^{-1}\,\nabla_{\tjet}\ell_h(\ttjet,\tremu{*}),\qquad\hat I\in\{I_h(\ttjet,\tremu{*}),\,\tilde I_h(\ttjet,\tremu{*})\},
\]
with $I_h$, $\tilde I_h$ the exact and Whittle information for $\tjet$ at the pilot, and $\htjet=\ttjet$ if $\ttjet\notin\Theta'$ (known smoothness; resp.\ $U$ of Assumption~\ref{S-ass:F} with the smoothness unknown), if $\ell_h$, $I_h$ or $\tilde I_h$ is undefined at the pilot, or if
$\hat I$ is singular; under the pilot condition below this has probability tending to zero. With unknown smoothness the step is written in the centred coordinates of Section~\ref{S-sec:unknown}; as a
Fisher-scoring step is invariant under affine reparametrisations, it may be computed in the raw coordinates $(\tau,\theta,\beta)$, and the centring, which involves the unknown $\beta_0$, enters only the analysis.

\begin{theorem}[One-step estimator]\label{S-thm:onestep}
Assume Assumptions~\ref{S-ass:A}--\ref{S-ass:C} (smoothness known) or Assumptions~\ref{S-ass:E}--\ref{S-ass:G} (smoothness unknown) for the model $\tjet\mapsto f_{\tjet,\tremu{*}}$, and, if there is a nuisance,
Assumption~\ref{S-ass:H}. If $\Delta_h^{-1}(\ttjet-\tjetz)=O_P(1)$ under $P_0$, then for every $\trem\in H$, under $P_{\tjetz,\trem}$,
\[
\Delta_h^{-1}(\htjet-\tjetz)=\Gamma^{-1}Z_h(\trem)+o_P(1)\Rightarrow\mathcal N(0,\Gamma^{-1}),
\]
for either choice of $\hat I$. In particular $\htjet$ is regular and efficient at every $(\tjetz,\trem)$, $\trem\in H$.
\end{theorem}
\noindent Here $\Delta_h$ and $\Gamma$ are computed at $\tremu{*}$, while Assumption~\ref{S-ass:H} uses $\Delta_h(\tremz)$; the two are asymptotically equivalent (Lemma~F61).

\begin{proposition}[Uniform local expansion]\label{S-prop:uniform}
Under the assumptions of Theorem~\ref{S-thm:onestep}, let $\theta_u=(\tjetz+\Delta_hu,\tremu{*})$. For every $T>0$, under $P_{\tjetz,\tremu{*}}$,
\begin{gather*}
\sup_{|u|\le T}\big|\Delta_h\nabla_{\tjet}\ell_h(\theta_u)-Z_h(\tremu{*})+\Gamma u\big|\to0\ \text{in probability},\\ \sup_{|u|\le T}\big\{\|\Delta_hI_h(\theta_u)\Delta_h-\Gamma\|+\|\Delta_h\tilde I_h(\theta_u)\Delta_h-\Gamma\|\big\}\to0 .
\end{gather*}
\end{proposition}

\paragraph{The pilot} For the linear jet model of Example~F3 with basis functions satisfying Assumption~C of \citet{Castruccio2026} (remainders of relative order larger than $d/2$, two
derivatives), the spectral moment estimator of \citet[Theorem~5(a)]{Castruccio2026} is a pilot, its normalisation $D_N^{1/2}$ being of order $\Delta_h^{-1}$ coordinatewise. Otherwise the pilot is
obtained from the spectral moment estimate $\tilde\mu$ of the basis coordinates $\mu$ by the delta method, which preserves the coordinatewise rates if $\tjet$ is a $C^1$ function of $\mu$ on a
convex neighbourhood $\mathcal O$ of the truth and
$\sup_{\mu'\in\mathcal O}\sum_k|\partial\tjets{a}/\partial\mu_k(\mu')|\,D_{N,kk}^{-1/2}=O(\Delta_{h,aa})$ for every jet coordinate $a$ (no coordinate learned at a fast rate depends on a basis coefficient learned at a slower one):
on the event $\tilde\mu\in\mathcal O$, of probability tending to one, the mean value theorem gives $|\ttjets{a}-\tjets{a}|\le\sup_{\mu'\in\mathcal O}\sum_k|\partial\tjets{a}/\partial\mu_k(\mu')|\,|\tilde\mu_k-\mu_k|=O_P(\Delta_{h,aa})$,
as $\tilde\mu_k-\mu_k=O_P(D_{N,kk}^{-1/2})$.
This holds for Mat\'ern, where $\tilde\alpha^2=\alpha_b^2-\tilde\mu_1/(\tilde\beta\tilde\mu_0)$, with $\tilde\beta=\beta$ when the smoothness is known. With unknown smoothness, under the conditions of
\citet[Theorem~5(b)]{Castruccio2026} (a rate condition on the gridded ratio pilot of the smoothness, which requires $d/(8\beta_0)<\min\{1/2,1-d/(4\min(\gamma_1,2))\}$, and three derivatives in $\beta$),
$\tilde\beta-\beta_0=O_P(h^{d/2})$ and $\tilde\mu_0^{\mathrm c}-\mu_0=O_P(h^{d/2})$ for the leading coefficient re-centred at the frequency $N\asymp1/h$; as $\log N-\log(1/h)$ is bounded, the two
centrings differ by $O_P(h^{d/2})$, and the pilot condition holds for $(\tau^{\mathrm c},\beta)$. For Mat\'ern with $\nu$ unknown and $d\ge4$, the range $a=\alpha^2$ is also a jet coordinate, and
$\tilde\alpha^2=\alpha_b^2-\tilde\mu_1/(\tilde\beta\tilde\mu_0)$ involves $\tilde\beta$ through the formula and through the basis used for $\tilde\mu_1$. On
the event, of probability tending to one, that $\tilde\beta$ and the raw leading coefficient $\tilde\mu_0$ lie in a compact neighbourhood of $(\beta_0,\mu_0)$ with $\mu_0>0$, the mean value theorem gives
$|\tilde\alpha^2-\alpha^2|\le C\{|\tilde\mu_1-\mu_1|+|\bar\mu_1|(|\tilde\mu_0-\mu_0|+|\tilde\beta-\beta_0|)\}$ with $\bar\mu_1$ between $\tilde\mu_1$ and $\mu_1$ (so $|\bar\mu_1|\le|\mu_1|+|\tilde\mu_1-\mu_1|$). Here
$\tilde\beta-\beta_0=O_P(h^{d/2})$, and the raw leading coefficient, which differs from the re-centred one by a factor $\exp\{O(|\tilde\beta-\beta_0|\log N)\}$, has error $O_P(h^{d/2}\log(1/h))$; both are
$o(\Delta_{h,aa})$, since $\Delta_{h,aa}\asymp(\log(1/h))^{-1/2}$ for $d=4$ and $\asymp h^{d/2-2}$ for $d\ge5$ (Theorem~\ref{S-thm:gammaS}(b)). It therefore suffices that $\tilde\mu_1-\mu_1=O_P(\Delta_{h,aa})$,
i.e.\ $O_P(D_{N,11}^{-1/2})$ for the coefficient computed with the plug-in basis at $\tilde\beta$; we take this rate from \citet[Theorem~5(b)]{Castruccio2026} (for $d=4$ it is the rate of the spectral moment estimate of the range
estimator used in Corollary~\ref{S-cor:boundsS}(a)), and under it the pilot condition holds for $(\tau^{\mathrm c},a,\beta)$. For Mat\'ern ($\gamma_1=2$, $\beta_0=\nu+d/2$) the conditions hold for $d\le6$, and for
$d=7$ if $\nu>7/2$; outside this range, and for jets with $\gamma_1\le d/4$, the spectral moment estimator with unknown smoothness is not known to be a valid pilot.

\begin{corollary}[Mat\'ern range in $d=4$]\label{S-cor:onestepmatern}
Let $d=4$ and let $\hat\alpha^2$ be the one-step estimator from the spectral moment estimator, with $\nu$ known, or with $\nu$ unknown and the gridded ratio pilot of \citet[Theorem~5(b)]{Castruccio2026}. Then
$\sqrt{\log(1/h)}\,(\hat\alpha^2-\alpha^2)\Rightarrow\mathcal N(0,16\pi^2/(|D|\beta^2))$. The asymptotic variance of the spectral moment estimator is larger by the factor $1/\eff(\chi)$.
\end{corollary}

\begin{corollary}[Mat\'ern, $d\le3$, fixed range]\label{S-cor:onestepdle3}
Let $d\le3$, let the range be held at any value $\alpha_b^2$, and let $\nu$ be unknown. The one-step estimator of $(\tau^{\mathrm c},\beta)$ from the spectral moment estimator, with the gridded ratio pilot of
\citet[Theorem~5(b)]{Castruccio2026}, is efficient whatever the true range, with limit $\mathcal N(0,\Gamma^{-1})$ and $\Gamma$ the normalised Gram matrix of $(1,\Lambda_0)$ (Example~F5).
\end{corollary}
\noindent Both are Theorem~\ref{S-thm:onestep} with the pilot of the preceding paragraph; the constants are those of Example~F4, Theorem~\ref{S-thm:gammaS}(b) and
Corollary~\ref{S-cor:boundsS}(a), resp.\ Example~F5.

\noindent\emph{Proof of Proposition~\ref{S-prop:uniform}.} In Section~F10.6 of the complete supplement.

\noindent\emph{Proof of Theorem~\ref{S-thm:onestep}.} In Section~F10.6 of the complete supplement.

\noindent\emph{Proof of Theorem~\ref{thm:main2}.} In Section~F10.7 of the complete supplement.

\noindent\emph{Proofs of the main-text corollaries.} In Section~F10.8 of the complete supplement.

\section{Measurement error}\label{S-sec:nugget}
This section proves Theorem~\ref{thm:part2}(a)--(c) and its grid version, Theorem~\ref{S-thm:nugget} (Theorem~\ref{thm:gridnoise} of the main text), from the tools with the noisy spectral measure $\mu^\epsilon_T$, Constructions~1, 2 and~4 with noise
components, Proposition~\ref{S-prop:kl-ID}, Theorem~\ref{S-thm:lk-main} and Corollary~\ref{S-cor:far}(c). The new scale is $N_n$, defined by $nN_n^{-2\beta}=1$ (Section~\ref{S-sec:christoffel}), above which $nf$ is below the
noise level; it is $\asymp$ the $N_n$ of Section~\ref{sec:part2}, and may replace it in every statement about orders or about $\log N_n\{1+o(1)\}=\frac1{2\beta}\log n\{1+o(1)\}$.

\subsection{Grids with measurement error}\label{S-sec:pb-grid}
Let the grid data be $Y(t)+\epsilon_t$, $t\in G_h$, with $\epsilon_t$ independent $\mathcal N(0,\sigma_\epsilon^2)$, independent of $Y$, $\sigma_\epsilon^2>0$ unknown. Since
$\Sigma[f]+\sigma_\epsilon^2I=\Sigma[f+\sigma_\epsilon^2(h/2\pi)^d1_{C_h}]$ by~\eqref{S-eq:form}, the data have the folded density $g_h=f_h+\sigma_\epsilon^2(h/2\pi)^d$ on $C_h$. Let $N_h\asymp h^{-d/(2\beta)}$ be the
frequency at which $f_h$ falls to the noise level, and $\phi_h(\omega)=\min\{1,(N_h/(1+\dist(\omega,\Lambda_h^*)))^{2\beta}\}$, periodic and comparable to $f_h/g_h$. The score symbols are
$s_a=(\partial_af)_h/g_h$ and $s_\epsilon=(h/2\pi)^d/g_h$, and $\tilde I^\epsilon_h=\frac{|D|}{2(2\pi)^d}\int_{C_h}ss^\top$ is the Whittle information of Section~\ref{S-sec:known} with $g_h$ in place of $f_h$.

\begin{theorem}[Measurement error on grids]\label{S-thm:nugget}
Let Assumptions~\ref{S-ass:A}--\ref{S-ass:B} hold, and let Assumption~\ref{S-ass:C} hold for $\tilde I^\epsilon_h$, with $\sigma_\epsilon^2$ in a compact subset of $(0,\infty)$, the envelopes $m_a\phi_h$ in place of
$m_a$ for the jet coordinates and the constant envelope for the noise variance. Then, with $\Delta_h=\diag(\tilde I^\epsilon_h)^{-1/2}$, $\Delta_h(I_h-\tilde I^\epsilon_h)\Delta_h\to0$ and the model for
$(\tjet,\sigma_\epsilon^2)$ is locally asymptotically normal with the limit of $\Delta_h\tilde I^\epsilon_h\Delta_h$. Moreover:
\begin{enumerate}[label=(\alph*)]
\item a jet coordinate of order $\gamma_j<d/2$ has $\tilde I^\epsilon_{h,jj}\asymp N_h^{d-2\gamma_j}$, the leading coefficient $\tilde I^\epsilon_{h,\tau\tau}\asymp N_h^d\asymp n^{d/(2\beta)}$, a coordinate of order $d/2$
$\tilde I^\epsilon_{h,jj}\sim\frac{|D|}{2(2\pi)^d}\int_{1\le|\omega|\le N_h}s_j^2\asymp\log N_h$, and $\tilde I^\epsilon_{h,\epsilon\epsilon}\sim n/(2\sigma_\epsilon^4)$;
\item the noise variance decouples from the jet: $(\Delta_h\tilde I^\epsilon_h\Delta_h)_{\epsilon a}\to0$ for every jet coordinate $a$.
\end{enumerate}
\end{theorem}
\noindent For Mat\'ern, the rate $n^{-d/(4\beta)}$ for the leading coefficient is that of \citet{ChenSimpsonYing2000,TangZhangBanerjee2021}; for the range in $d=4$, $\tilde I^\epsilon_{h,aa}\sim|D|\beta^2\log N_h/(16\pi^2)$, so
the best variance is $32\pi^2/\{|D|\beta\log n\}$, $\beta/2$ times that without noise (rates as in \citet{QaqishBanerjeeLi2026b}).

\noindent\emph{Proof.} In Section~F11.1 of the complete supplement.

\subsection{General designs: information bounds}\label{S-sec:nuggetgeneral}
The representation is that of Section~\ref{S-sec:tr-rep} with noise: $\mathcal H=L^2(f)\oplus\ell^2(T_n)$, $v_k=(e^{i\langle t_k,\cdot\rangle},\sigma_\epsilon e_k)$ (locations may repeat), and
$I_{n,ab}=\frac12\tr(\Pi S_a\Pi S_b)$ with $S_a=s_a\oplus0$, $S_\epsilon=0\oplus\sigma_\epsilon^{-2}I$ (Lemma~\ref{S-lem:tr-rep}).

\noindent\emph{Proof of Theorem~\ref{thm:part2}(a)(i).} In Section~F11.2 of the complete supplement.

\subsection{General designs: likelihood theory}\label{S-sec:nuggetlan}
This subsection proves Theorem~\ref{thm:part2}(b) by verifying the hypotheses of Theorem~\ref{S-thm:lk-main} (Section~\ref{S-sec:lk-hyp}). The smoothness is known;
$\tjetu{\epsilon}=(\tjet,\sigma_\epsilon^2)$; a nuisance $\trem$ satisfies the bounds of Assumption~\ref{S-ass:scorebounds} (used on $U\times H$, $U$ a bounded convex neighbourhood of $\tjetz$, $H$ compact convex)
and does not act on the noise; $\Delta_n=\diag(I_n)^{-1/2}$; $R_p=r_p\oplus r_{\mathrm n}$ with $r_p=f_{\tjet,\trem}/f_{\tjetz,\tremz}-1$, $r_{\mathrm n}=\sigma_\epsilon^2/\sigma_{\epsilon,0}^2-1$; $\mu=\mu^\epsilon_T$.

\noindent\emph{Verification of the hypotheses of Theorem~\ref{S-thm:lk-main}.} In Section~F11.3 of the complete supplement.

\noindent\emph{Proof of Theorem~\ref{thm:part2}(b).} In Section~F11.3 of the complete supplement.

\emph{What is not claimed.} The statements of Corollary~\ref{S-cor:field} about the field on $D$ use Lemmas~\ref{S-lem:proj} and~\ref{S-lem:condexp} (the data become as
informative as the field about every fixed functional). With noise this should remain true, but is not proved, and Theorem~\ref{thm:part2}(b) does not include them; everything else, contiguity
included, is obtained without them (Section~\ref{S-sec:lk-scope}).

\subsection{Lower bounds, identifiability and the noise variance}\label{S-sec:nuggetlower}
This subsection proves Theorem~\ref{thm:part2}(a)(ii)--(iii). The noise variance is learned from the $n-O(N_n^d)$ directions of $V$ with almost no signal (Lemma~\ref{S-lem:nlmass}); the jet is bounded below by
Construction~2 with noise components up to $K'\asymp N_n/M$, where they are smaller than the signal by the factor $M^{-\beta}$ (Lemma~\ref{S-lem:tv-noise}); identifiability is Proposition~\ref{S-prop:kl-ID}. The
smoothness is known and $f=f_{\tjetz}$.

\begin{assumption}[Nondegeneracy with noise]\label{S-ass:nlnondeg}
$c(1+|\omega|)^{-2\beta}\le f\le C(1+|\omega|)^{-2\beta}$ with $2\beta>d$, and Assumption~\ref{S-ass:tr-density} holds. Each jet coordinate $a$ has an unfolded score symbol $s_a$ with
$|s_a|\le C(1+|\omega|)^{-\gamma_a}$ and $|\nabla s_a|\le C(1+|\omega|)^{-\gamma_a-1}$, $\gamma_a\in[0,d/2]$; with $b_a(K)^2=\int_{1\le|\omega|\le K}s_a^2$, $b_a(K)^2\ge c\int_{1\le|\omega|\le K}(1+|\omega|)^{-2\gamma_a}$, and the
Gram matrix of $(s_a/b_a(K))_a$ in $L^2(\{1\le|\omega|\le K\})$ has eigenvalues bounded away from zero as $K\to\infty$.
\end{assumption}

\begin{proposition}[Noise variance and decoupling, every design]\label{S-prop:nlnoise}
Let $c(1+|\omega|)^{-2\beta}\le f\le C(1+|\omega|)^{-2\beta}$ with $2\beta>d$, and let each jet coordinate have a score symbol with $|s_a|\le C(1+|\omega|)^{-\gamma_a}$, $\gamma_a\in[0,d/2]$ (known smoothness).
For every set of $n$ locations in $D$, $I_{n,\epsilon\epsilon}=\frac n{2\sigma_\epsilon^4}\{1+O(N_n^d/n)\}$ and $|I_{n,a\epsilon}|\le C\int_{|\omega|\le N_n}(1+|\omega|)^{-\gamma_a}d\omega$ for every jet coordinate $a$. Consequently,
if $I_{n,aa}\ge c\int_{|\omega|\le N_n}(1+|\omega|)^{-2\gamma_a}$, then $I_{n,a\epsilon}/(I_{n,aa}I_{n,\epsilon\epsilon})^{1/2}=O\{(N_n^d/n)^{1/2}\}\to0$ if $\gamma_a<d/2$, and $O[\{N_n^d/(n\log N_n)\}^{1/2}]$ if $\gamma_a=d/2$. (With
unknown smoothness, $\int|s_\beta|\,d\mu^\epsilon_T\le CN_n^d\log N_n$ gives the same conclusion with an extra factor $\log N_n$.)
\end{proposition}
\noindent\emph{Proof.} In Section~F11.4 of the complete supplement.

\begin{proposition}[Exact orders on designs with fill distance $O(n^{-1/d})$]\label{S-prop:nlorders}
Let Assumption~\ref{S-ass:nlnondeg} hold, and suppose that for some compact $K_2\subset D^\circ$ with nonempty interior the fill distance of $T_n$ on $K_2$ is at most $C_0n^{-1/d}$ (locations may
repeat). Then there is $c>0$ such that, for all large $n$ and all $v$ in the span of the jet coordinates, $v^\top I_nv\ge c\sum_av_a^2\int_{|\omega|\le N_n}(1+|\omega|)^{-2\gamma_a}d\omega$.
Together with the upper bounds of Lemma~\ref{S-gd-lem:bessel}(c) and~\eqref{S-eq:tr-noisyk} (the proof of Theorem~\ref{thm:part2}(a)(i), which uses only Assumption~\ref{S-ass:tr-density}) and Proposition~\ref{S-prop:nlnoise}, Assumption~\ref{S-ass:infoeps} holds.
\end{proposition}

\begin{proposition}[Boundary coefficients on designs without large gaps]\label{S-prop:nlboundary}
Let Assumption~\ref{S-ass:nlnondeg} hold with a coordinate $J$ of order $\gamma_J=d/2$ such that $|\omega|^ds_J^2\to A$, all other jet coordinates of order $\gamma_a<d/2$, and let
$T_n$ satisfy Assumption~\ref{S-ass:design}. Then $I_{n,JJ}$ and the efficient information about $\theta_J$, with the other jet coordinates and $\sigma_\epsilon^2$ unknown, are both
$\frac{|D|A|S^{d-1}|}{2(2\pi)^d}\log N_n\{1+o(1)\}=\kappa_J\frac d{2\beta}\log n\{1+o(1)\}$.
\end{proposition}

\noindent\emph{Proof of Propositions~\ref{S-prop:nlorders} and~\ref{S-prop:nlboundary}.} In Section~F11.4 of the complete supplement.

\begin{assumption}[Global identifiability at high frequencies]\label{S-ass:nlglobal}
The smoothness is known; the parameter set is $\Theta\times H$ as in Assumption~\ref{S-ass:ident}, and $\sigma_\epsilon^2$ ranges over a compact subset of $(0,\infty)$ containing $\sigma_{\epsilon,0}^2$ in its interior.
On a convex neighbourhood of $\Theta\times H$, Assumption~\ref{S-ass:ellip} holds with constants not depending on the parameter, and Assumption~\ref{S-ass:scorebounds} holds with the bounds on gradients in $\omega$ at
every point, with envelopes $m_a=(1+|\omega|)^{-\gamma_a}$. With the nuisance at $\tremz$, $r_{\tjet}=f_{\tjet,\tremz}/f_{\tjetz,\tremz}-1$ and $Q_K(\tjet)=\sum_a(\tjets{a}-\tjets{0a})^2\int_{|\omega|\le K}m_a^2$,
\[
\int_{|\omega|\le K}r_{\tjet}^2\,d\omega\ge cQ_K(\tjet)-C\qquad\text{for all }\tjet\in\Theta\text{ and all large }K.
\]
\end{assumption}
\noindent This is Assumption~\ref{S-ass:global} with the folded integral over $C_h$ replaced by the unfolded integral up to $K$. It holds for the Mat\'ern family with $\nu$ known and the range in a compact
subset of $(0,\infty)$ in $d\le4$: in $d\le3$ the jet is $\tau$ alone and $r_{\tjet}$ is constant; in $d=4$, by Example~F1 the non-constant part of $r_{\tjet}$ is at least $c|a-a_0||\omega|^{-2}$ for
$|\omega|\ge\rho_0$, and its cross term with $c_\tau$ is at most $\epsilon c_\tau^2K^4+C\epsilon^{-1}(a-a_0)^2$.

\begin{proposition}[Kullback--Leibler divergence with measurement error]\label{S-prop:nlkl}
Under the hypotheses of Proposition~\ref{S-prop:nlorders} and Assumption~\ref{S-ass:nlglobal}, there are $c,C$ such that for large $n$ the Kullback--Leibler divergence of the law of the noisy
data at $(\tjet,\tremz,\sigma_\epsilon^2)$ from that at $(\tjetz,\tremz,\sigma_{\epsilon,0}^2)$ is at least $c|\Delta_n^{-1}(\tjetu{\epsilon}-\tjetus{\epsilon}{0})|^2-C$ on the parameter set. Hence Assumption~\ref{S-ass:identeps} holds.
\end{proposition}
\noindent\emph{Proof.} In Section~F11.4 of the complete supplement.

\subsubsection*{Random and locally regular designs}
For independent uniform points the fill distance is of order $(\log n/n)^{1/d}$, and a separated subset averages the noise over too few observations; Construction~4 (Section~\ref{S-sec:tv-small})
uses, near each point, all the observations in a ball containing many of them.

\begin{assumption}[Locally regular design]\label{S-ass:nlregular}
Let $m$ be an integer with $m\ge\max\{d,1\}$, $2m+2+d>2\beta_0$ and $2d/(m+1+d)<1-d/(2\beta_0)$, with $\beta_0$ the true smoothness. For a compact $K_1\subset D^\circ$ with nonempty interior there are radii $r_n\to0$ with
$r_n\le n^{-1/d+o(1)}$ and constants $0<c_1\le C_1$, such that for all large $n$ and every $x\in K_1$:
\begin{enumerate}[label=(\roman*)]
\item every ball $B(y,\varrho)$ with $y$ in the $r_n$-neighbourhood of $K_1$ and $\varrho\ge r_n$ contains at most $C_1n\varrho^d$ locations of $T_n$, counted with multiplicity;
\item $B(x,r_n)$ contains at least $c_1nr_n^d$ locations, and the matrix $G_x=\frac1{N_x}\sum_{t\in T_n\cap B(x,r_n)}P(\frac{t-x}{r_n})P(\frac{t-x}{r_n})^\top$, where $N_x$ is the number of these locations and $P$ is
the vector of monomials of degree at most $m$, has smallest eigenvalue at least $c_1$.
\end{enumerate}
\end{assumption}
\noindent Quasi-uniform designs with separation satisfy it with $r_n=Ln^{-1/d}$, $L$ large (the norming-set argument of Lemma~\ref{S-gd-lem:lpr} on a maximal separated subset, $N_x\le CL^d$); designs
violating~(i) are covered by Proposition~\ref{S-prop:nlorders}; random designs by Lemma~\ref{S-lem:nliid}.

\begin{proposition}[Locally regular designs]\label{S-prop:nlregular}
Propositions~\ref{S-prop:nlorders} and~\ref{S-prop:nlkl} hold for every design satisfying Assumption~\ref{S-ass:nlregular}, and in particular, almost surely, for independent points
with a density bounded above and below on $D$ (for which the assumption holds for all large $n$).
\end{proposition}
\noindent\emph{Proof.} In Section~F11.4 of the complete supplement.

\subsubsection*{Designs with a density}
For a level $\varrho>0$ let $\varphi_\varrho=f/\{f+\sigma_\epsilon^2/((2\pi)^dn\varrho)\}$, the signal fraction when the observations have $n\varrho$ points per unit volume, and, for $v$ in the span of the jet
coordinates and a continuous density $\rho$ on $\bar D$,
\begin{equation}\label{S-eq:Jrho}
v^\top \tilde I^{(\varrho)}_nv=\frac{|D|}{2(2\pi)^d}\int_{\R^d}s_v^2\varphi_\varrho^2\,d\omega,\qquad
v^\top \tilde I^\rho_nv=\frac1{2(2\pi)^d}\int_D\int_{\R^d}s_v^2\varphi_{\rho(x)}^2\,d\omega\,dx ,
\end{equation}
with $s_v=\sum_av_as_a$. Since $\partial_ag_x/g_x=s_a\varphi_{\rho(x)}$ for $g_x=f+\sigma_\epsilon^2/((2\pi)^dn\rho(x))$, $\tilde I^\rho_n$ is the noisy Whittle information with the local noise level of the density $\rho$;
$\tilde I^{(\varrho)}_n=\tilde I^\rho_n$ for $\rho\equiv\varrho=1/|D|$. Convergence of the empirical measure of $T_n$ to $\rho$ does not make $\tilde I^\rho_n$ the information: observations can be stacked at a scale above $1/N_n$
without changing the limit of the empirical measure, and averaging a stack removes its noise but not the field.

\begin{proposition}[Weak convergence of the design is not enough]\label{S-prop:densitycounter}
Let $D=(0,1)^d$, let Assumption~\ref{S-ass:nlnondeg} hold, and let $\tau$ be the leading coefficient (order $\gamma_\tau=0$). For $\theta\in[0,1)$ let $T_n$ consist of the points of
$n^{-1/d}(\Z^d+\frac12)$ in $D_1=(0,\theta)\times(0,1)^{d-1}$, $n_1$ in number, and of $n-n_1$ observations placed on the $m_n$ points of $s_n(\Z^d+\frac12)$ in $D_2=(\theta,1)\times(0,1)^{d-1}$, $s_n=n^{-1/(4\beta)}$,
each carrying $\lfloor(n-n_1)/m_n\rfloor$ or $\lceil(n-n_1)/m_n\rceil$ of them. The empirical measure of $T_n$ converges weakly to the uniform density $\rho\equiv1$ on $D$, and there is $C_*$, depending only on $d$, $\sigma_\epsilon^2$ and the
constants of Assumption~\ref{S-ass:nlnondeg}, with
\[
\limsup_{n\to\infty}I_{n,\tau\tau}/\tilde I^\rho_{n,\tau\tau}\le C_*\theta;\qquad\text{for }\theta=0,\quad I_{n,\tau\tau}=O(n^{d/(4\beta)})=o(\tilde I^\rho_{n,\tau\tau}).
\]
Hence for $\theta<1/(2C_*)$ the $(\tau,\tau)$ entry of $\Delta_n(I_n-\tilde I^\rho_n)\Delta_n$ is at most $-1$ for large $n$ with $\Delta_n=\diag(I_n)^{-1/2}$, and that of $\Delta(I_n-\tilde I^\rho_n)\Delta$ is at most $-\frac12$ with
$\Delta=\diag(\tilde I^\rho_n)^{-1/2}$; for $\theta>0$ the design has fill distance $O(n^{-1/d})$ on a compact subset of $D_1$ with nonempty interior, so Assumption~\ref{S-ass:infoeps} holds
(Proposition~\ref{S-prop:nlorders}) and Theorem~\ref{thm:part2}(b) applies. The same holds with distinct locations.
\end{proposition}
\noindent\emph{Proof.} In Section~F11.4 of the complete supplement.

\noindent What the information needs is that the observations be spread at the scale $1/N_n$ at which the field is resolved, and with that the bounds below hold.

\begin{assumption}[Mesoscopic equidistribution]\label{S-ass:nlequi}
Let $m$, $P$ and $G_x$ be as in Assumption~\ref{S-ass:nlregular}, $G_o=|B_1|^{-1}\int_{B_1}PP^\top$, $\nu_n$ the counting measure of $T_n$ with multiplicity, $N_x=\nu_n(B(x,r_n))$ with closed balls, and $\rho$ a continuous
density on $\bar D$ with $\rho\ge c_\rho>0$, $\rho_+=\max\rho$. There are radii $r_n\to0$ with $nr_n^d\to\infty$ and $r_n\le n^{-1/d+o(1)}$ such that
\begin{enumerate}[label=(E\arabic*)]
\item for every compact $K\subset D^\circ$, $\sup_{x\in K}|N_x/(n\rho(x)|B_{r_n}|)-1|\to0$ and $\sup_{x\in K}\|G_x-G_o\|\to0$;
\item $\limsup_n\sup_{x\in\R^d}N_x/(n|B_{r_n}|)\le\rho_+$.
\end{enumerate}
\end{assumption}
\noindent Every ball of radius $\varrho$ satisfies $\nu_n(B(x,\varrho))|B_{r_n}|\le\int_{B(x,\varrho+r_n)}N_y\,dy$, since each location $t\in B(x,\varrho)$ lies in $B(y,r_n)$ for all $y\in B(t,r_n)$, and $B(t,r_n)\subset B(x,\varrho+r_n)$; so (E2) gives
\begin{equation}\label{S-eq:pd-balls}
\nu_n(B(x,\varrho))\le(\rho_++o(1))\,n|B_{\varrho+r_n}|\qquad\text{for all }x\in\R^d,\ \varrho>0,
\end{equation}
and (E1)--(E2) imply Assumption~\ref{S-ass:nlregular} on every compact $K_1\subset D^\circ$ ($c_1=\frac12\min\{c_\rho|B_1|,\lambda_{\min}(G_o)\}$, $C_1=2^{d+1}\rho_+|B_1|$, using~\eqref{S-eq:pd-balls} with $\varrho\ge r_n$). As $N_n\asymp n^{1/(2\beta)}$ and
$2\beta>d$, $N_nr_n\to0$.

\begin{proposition}[Designs with a density]\label{S-prop:density}
Let Assumption~\ref{S-ass:nlnondeg} hold (smoothness known, $f=f_{\tjetz}$, $\sigma_\epsilon^2>0$), with $|\nabla_\omega\log f|\le C(1+|\omega|)^{-1}$, and let $|\partial D|=0$. All statements concern the jet block and hold
uniformly in $v\ne0$ in the span of the jet coordinates.
\begin{enumerate}[label=(\alph*)]
\item \emph{Upper bound.} If $N_nr_n\to0$ and $\limsup_n\sup_{x\in\R^d}\nu_n(B(x,r_n))/(n|B_{r_n}|)\le\varrho_+<\infty$, then for every $\theta>0$, $v^\top I_nv\le(1+\theta)v^\top \tilde I^{(\varrho_+)}_nv$ for all large $n$.
\item \emph{Lower bound.} Under Assumption~\ref{S-ass:nlequi}, for every $\theta>0$, $v^\top I_nv\ge(1-\theta)v^\top \tilde I^\rho_nv$ for all large $n$.
\item \emph{Consequences.} Under Assumption~\ref{S-ass:nlequi}, $(1-\theta)\tilde I^\rho_n\le I_n\le(1+\theta)\tilde I^{(\rho_+)}_n$ on the jet block for large $n$. If $\rho\equiv1/|D|$, then
$\Delta_n(I_n-\bar{\tilde I}_n)\Delta_n\to0$ for $(\tjet,\sigma_\epsilon^2)$, where $\bar{\tilde I}_n$ has jet block $\tilde I^\rho_n$, noise entry $n/(2\sigma_\epsilon^4)$ and zero cross entries, and $\Delta_n=\diag(I_n)^{-1/2}$.
\item \emph{Examples.} Assumption~\ref{S-ass:nlequi} holds with $\rho\equiv1/|D|$ for jittered grids (one location in each cell $h(j+[0,1)^d)\subset D$, $j\in\Z^d$, anywhere in the cell, and no others), with
$r_n=h\log(1/h)$; and, almost surely, for $n$ independent points with a continuous density $\rho\ge c_\rho>0$ on $\bar D$, with $r_n=(\log^2n/n)^{1/d}$.
\end{enumerate}
\end{proposition}

\noindent For $\rho\equiv1/|D|$, (c) and the regular grid (a jittered grid with every location at a cell corner) give, with Theorem~\ref{thm:gridnoise}, that the jet blocks of $\tilde I^{(1/|D|)}_n$ and of the grid's
noisy Whittle information $\tilde I^\epsilon_h$ agree to first order. For non-uniform $\rho$, (c) brackets the information between the local-density value and the value at the largest density; for a coordinate of
the boundary order both are $\kappa_J\frac d{2\beta}\log n\{1+o(1)\}$, as in Proposition~\ref{S-prop:nlboundary}.

\begin{lemma}[Monotonicity of the trace]\label{S-lem:pd-mono}
If $\Sigma\ge\Sigma'>0$ and $B$ is symmetric, then $\tr(\Sigma^{-1}B\Sigma^{-1}B)\le\tr(\Sigma'^{-1}B\Sigma'^{-1}B)$.
\end{lemma}
\noindent\emph{Proof.} In Section~F11.4 of the complete supplement.

\begin{lemma}[Weights with the local density]\label{S-lem:pd-weights}
Under Assumption~\ref{S-ass:nlequi}, let $K_0\subset K_1^\circ$, $K_1\subset D^\circ$ compact, and $u_t(x)$ the weights of Lemma~\ref{S-lem:nllpr} on $K_1$, $a_t(g)=\int u_t(x)g(x)\,dx$. Then
$\varepsilon_n=\sup_{x\in K_0}|n\rho(x)\sum_tu_t(x)\int u_t(y)\,dy-1|\to0$, and for $g,g'\in C^1_c(K_0)$,
\begin{equation}\label{S-eq:pd-AA}
\Big|\sum_ta_t(g)\overline{a_t(g')}-\int\frac{g\,\overline{g'}}{n\rho}\Big|\le\frac{\varepsilon_n}{c_\rho n}\|g\|_2\|g'\|_2+\frac{Cr_n}n\|g\|_2\|\nabla g'\|_2 .
\end{equation}
\end{lemma}
\noindent\emph{Proof.} In Section~F11.4 of the complete supplement.

\begin{lemma}[Gram matrix of several tapers]\label{S-lem:pd-gram}
Let $f$ satisfy Assumption~\ref{S-ass:tr-density}(i)--(ii), $\chi$ be as in Section~\ref{S-sec:tv-taper} (supported in the interior of $Q_L=[0,L]^d$), $\chi_i=\chi(\cdot-x_i)$, $i=1,\dots,I_0$, with the cubes
$x_i+Q_L$ of disjoint interiors, $q_{ik}=\mathcal F(\chi_ie^{-i\langle k,\cdot\rangle})$ and $\tilde u_{ik}=q_{ik}/\|q_{ik}\|$. For $\mathcal K\subset\Lambda\cap\{|k|\ge\rho_0\}$ the Gram matrix $\tilde G$ of
$(\tilde u_{ik})_{i\le I_0,k\in\mathcal K}$ has $\|\tilde G\|_{\mathrm{op}}\le L^d\sup\chi^2/\int\chi^2+o(1)$, $o(1)$ as $\rho_0\to\infty$ uniformly in $\mathcal K$.
\end{lemma}
\noindent\emph{Proof.} In Section~F11.4 of the complete supplement.

\noindent\emph{Proof of Proposition~\ref{S-prop:density}(a).} In Section~F11.4 of the complete supplement.

\noindent\emph{Proof of Proposition~\ref{S-prop:density}(b).} In Section~F11.4 of the complete supplement.

\noindent\emph{Proof of Proposition~\ref{S-prop:density}(c).} In Section~F11.4 of the complete supplement.

\noindent\emph{Proof of Proposition~\ref{S-prop:density}(d).} In Section~F11.4 of the complete supplement.

\subsection{Second-order accuracy in the boundary coordinate}\label{S-sec:pb-second}
On grids $I_{h,JJ}=\tilde I_{h,JJ}\{1+o(1)\}$ for a boundary coordinate (Theorem~\ref{S-thm:info}), the difference is bounded above (Proposition~\ref{S-prop:secondorder}, a taper adapted to the frequency in Lemma~\ref{S-gd-lem:christ}) and converges to a limit determined by the continuous domain (Proposition~\ref{S-prop:secondlimit}).

\begin{proposition}[Second-order upper bound]\label{S-prop:secondorder}
Let Assumptions~\ref{S-ass:A}--\ref{S-ass:B} hold, let $D$ have a Lipschitz boundary, and let $\theta_J$ have order $d/2$. Then $I_{h,JJ}\le \tilde I_{h,JJ}+O(1)$.
\end{proposition}
\noindent\emph{Proof.} In Section~F11.5 of the complete supplement.

\begin{proposition}[Second-order limit]\label{S-prop:secondlimit}\label{S-conj:secondorder}
Under the assumptions of Proposition~\ref{S-prop:secondorder}, let $f=f_\theta$, $s=\partial_J\log f$, $c_D=|D|(2\pi)^{-d}$, $e_t(\omega)=e^{-i\langle t,\omega\rangle}$ (the sign convention of
$\hat a$ in \eqref{S-eq:form}), $H_D$ the closed span of $\{e_t:t\in D\}$ in $L^2(\R^d,f\,d\omega)$, $K_D$ its reproducing kernel, and $\Pi_D(\omega,\eta)=f(\omega)^{1/2}f(\eta)^{1/2}K_D(\omega,\eta)$.
Then $|\Pi_D(\omega,\omega)-c_D|\le C|\omega|^{-1/4}$ for $|\omega|\ge\rho_0$, and, as $h\to0$ along any sequence,
\[
I_{h,JJ}-\tilde I_{h,JJ}\to L_D:=\tfrac12\int_{\R^d}s^2(\omega)\{\Pi_D(\omega,\omega)-c_D\}\,d\omega-\tfrac14\iint_{\R^{2d}}\{s(\omega)-s(\eta)\}^2|\Pi_D(\omega,\eta)|^2\,d\omega\,d\eta ,
\]
both integrals being finite.
\end{proposition}
\noindent\emph{Proof.} In Section~F11.5 of the complete supplement.

\noindent The proof uses a taper whose transition width shrinks with the frequency for the lower Christoffel bound, and the localisation of the reproducing kernel for the commutator term $B_h$. Numerically ($d=1$, $f=(1+\omega^2)^{-1}+\mu_1(1+\omega^2)^{-5/4}$, $n=250$--$4000$) the difference is $0.089$--$0.091$ at
$\mu_1=1$ and $0.278$--$0.282$ at $\mu_1=0$, (Sections~F18.1, F18.9), consistent with the limit $L_D$; with noise $\sigma_\epsilon^2=0.1$ it is $0.27$--$0.28$, numerically close to $L_D$, although the proposition does not cover that case; $\tilde I_h$ understates the information by a roughly constant amount, which matters as $\tilde I_{h,JJ}$ grows only logarithmically.

\subsection{Unknown smoothness with measurement error}\label{S-sec:nuggetbeta}
This subsection proves Theorem~\ref{thm:part2}(c): the conclusions of Theorem~\ref{thm:part2}(b) and~(a)(iii) with the smoothness unknown, Assumption~\ref{S-ass:identeps} being replaced by a direct
far-region bound. The constructions of Section~\ref{S-sec:nuggetlower} apply with a logarithmic envelope for the smoothness; near $\beta_0$, Corollary~\ref{S-cor:lk-near} applies in centred coordinates, far
from it Corollary~\ref{S-cor:far}(c). The sharp boundary constant is Proposition~\ref{S-prop:qucommute}.

Let $N_n=n^{1/(2\beta_0)}$ and $\Lsc =\log N_n$. The centred coordinates are $\tjetc=(\tau^{\mathrm c},\theta,\beta)$, $\tau^{\mathrm c}=\tau-2(\beta-\beta_0)\Lsc $, with $\sigma_\epsilon^2$; $p=(\tjet,\trem,\sigma_\epsilon^2)$
ranges over $\Theta\times H\times S$, $S$ a compact subset of $(0,\infty)$ with $\sigma_{\epsilon,0}^2$ in its interior, $H$ a compact convex set containing $\tremz$ and $\tremu{*}$, with the nuisance bounds of Section~\ref{S-sec:nuggetlan}; the likelihood is maximised over $\Theta\times H_1\times S$ with $H_1=H$ or $H_1=\{\tremu{*}\}$. The centred
score of $\beta$ is $s_\beta^{\mathrm c}=\partial_\beta\log f_{\tjetz}+2\Lsc $, with envelope $m_\beta=1+|\log\{(1+|\omega|)/N_n\}|$; for $K\ge1$, $s_\beta^{(K)}=\partial_\beta\log f_{\tjetz}+2\log K$.

\begin{assumption}[Unknown smoothness with noise]\label{S-ass:nlbeta}
$\Theta$ is a compact box containing $\tjetz$ in its interior and $\Theta'$ a bounded open convex neighbourhood, on which the smoothness ranges over $[\beta_-,\beta_+]$, $\beta_->d/2$.
\begin{enumerate}[label=(\roman*)]
\item For $(\tjet,\trem)\in\Theta'\times H'$, $c(1+|\omega|)^{-2\beta}\le f_{\tjet,\trem}\le C(1+|\omega|)^{-2\beta}$, with $\beta$ the smoothness coordinate of $\tjet$; Assumption~\ref{S-ass:F} holds on $\Theta'$, part~(iii)
at every point with constants not depending on it; the nuisance satisfies the bounds of Section~\ref{S-sec:nuggetlan} uniformly; and $|\nabla_\omega\log f_{\tjet,\trem}(\omega)|\le C(1+|\omega|)^{-1}$
for all $(\tjet,\trem)\in\Theta'\times H'$, nuisance included.
\item (Nondegeneracy) The coordinates other than $\tau$ and $\beta$ satisfy Assumption~\ref{S-ass:nlnondeg}, and the normalised Gram matrix of $1$, $s_\beta^{(K)}$ and the $s_a$ in
$L^2(\{1\le|\omega|\le K\})$ has eigenvalues bounded away from zero as $K\to\infty$.
\item (Separation on bands) For $\tjet\in\Theta$, $\trem\in H$, large $K$ and $|\beta-\beta_0|\ge1/\log K$,
$\inf_{a\in\R}K^{-d}\int_{K/2\le|\omega|\le K}\min\{(\log f_{\tjet,\trem}/f_{\tjetz,\tremz}-a)^2,1\}\,d\omega\ge c\min\{(\beta-\beta_0)^2,1\}$.
\item (Identifiability near the truth) For every $C_0$ there are $c,C_1>0$ such that, for large $K$ and $\tjet\in\Theta$ with $|\beta-\beta_0|\le C_0/\log K$, with the nuisance at $\tremz$,
$\int_{|\omega|\le K}(f_{\tjet}/f_{\tjetz}-1)^2\ge cQ^{(K)}(\tjet)-C_1$, where $Q^{(K)}$ is defined as $Q_K$ in Assumption~\ref{S-ass:nlglobal}, but in the coordinates centred at $K$ and with the envelope
$1+|\log\{(1+|\omega|)/K\}|$ for $\beta$.
\end{enumerate}
\end{assumption}
\noindent Parts~(ii)--(iv) are Assumptions~\ref{S-ass:G} and~\ref{S-ass:K}(ii)--(iii) at an arbitrary frequency $K$ instead of $1/h$. Parts~(ii)--(iv) hold for Mat\'ern in every dimension, with $\nu$ in a compact subset of $(0,\infty)$:
$\log(f_{\tjet}/f_{\tjetz})=(\tau-\tau_0)-2(\beta-\beta_0)\log|\omega|+O(|\omega|^{-2})$ varies on the band by $2|\beta-\beta_0|\log2$ along each ray, giving~(iii); after $\omega=K\xi$, $1$ and $\log(K/|\omega|)$ are fixed
linearly independent functions on the unit ball, giving~(ii) for $d\le3$; in $d=4$ the score of the range has normalised correlation $O((\log K)^{-1/2})$ with them, giving~(ii). For~(iv) with $d\le3$, where the range is a nuisance held at $\tremz$, the decomposition below with $a=a_0$ gives $\ell=(\tau^{\mathrm c}-\tau^{\mathrm c}_0)+(\beta-\beta_0)L_{a_0}$ exactly, and the part of the argument below concerning $1$ and $L_{a_0}$ gives~(iv). For $d\ge5$, (ii) needs the linear independence of $1$, $\log(1/|\xi|)$ and $|\xi|^{-2}$ on the unit ball, which holds since their orders of singularity at $\xi=0$ differ (as in the proof of Theorem~\ref{S-thm:gammaS}(b)); $|\xi|^{-2}$ is square integrable there exactly when $d\ge5$. For~(iv) with $d\ge4$, the range $a=\alpha^2$ is a jet coordinate. Since $\log f_{\tjet}=\tau-\beta\log(a+|\omega|^2)$, exactly
$\ell:=\log(f_{\tjet}/f_{\tjetz})=(\tau^{\mathrm c}-\tau^{\mathrm c}_0)+(\beta-\beta_0)L_a-\beta_0(a-a_0)\bar B$, with $L_a(\omega)=-\log\{(a+|\omega|^2)/K^2\}$, $\bar B=\int_0^1(a_t+|\omega|^2)^{-1}dt$ and
$a_t=a_0+t(a-a_0)$. On $\{|\omega|\le K\}$, $|L_a|\le C\log K$, so on the near region $\ell$ is bounded and $(f_{\tjet}/f_{\tjetz}-1)^2\ge c\ell^2$. In $L^2(\{|\omega|\le K\})$,
uniformly in $a$ in its compact set, $\|1\|^2\asymp\|L_a\|^2\asymp K^d$ and $\|\bar B\|^2\asymp\int_{|\omega|\le K}(1+|\omega|)^{-4}$, of order $\log K$ for $d=4$ and $K^{d-4}$ for $d\ge5$.
For $d=4$, $\langle\bar B,1\rangle$ and $\langle\bar B,L_a\rangle$ are $O(K^2)$, so the normalised correlations of $\bar B$ with $1$ and $L_a$ are $O((\log K)^{-1/2})$, while after $\omega=K\xi$ the
normalised $1$ and $L_a$ converge to $1$ and $2\log(1/|\xi|)$, linearly independent on the unit ball. For $d\ge5$, after $\omega=K\xi$ the normalised $1$, $L_a$ and $\bar B$ converge, uniformly in $a$, to $1$, $2\log(1/|\xi|)$ and a multiple of $|\xi|^{-2}$, linearly independent as above. In both cases the normalised Gram matrix of $1$, $L_a$ and $\bar B$ has eigenvalues bounded away from zero for
large $K$, so $\int_{|\omega|\le K}\ell^2\ge c\{K^d(\tau^{\mathrm c}-\tau^{\mathrm c}_0)^2+K^d(\beta-\beta_0)^2+\beta_0^2\|\bar B\|^2(a-a_0)^2\}\ge cQ^{(K)}(\tjet)$, which gives~(iv).

\begin{proposition}[Unknown smoothness with noise]\label{S-prop:nlbeta}
Let Assumption~\ref{S-ass:nlbeta} hold, and let $T_n$ satisfy the hypothesis of Proposition~\ref{S-prop:nlorders} or Assumption~\ref{S-ass:nlregular} (in the latter case with $2m+2+d>2(\beta_++1)$ for its degree $m$, as Lemma~\ref{S-lem:nlsparse}(a) requires). Then, in centred coordinates:
\begin{enumerate}[label=(\alph*)]
\item Assumption~\ref{S-ass:infoeps} holds, with $\Delta_{n,\tau^{\mathrm c}\tau^{\mathrm c}}^{-2}$ and $\Delta_{n,\beta\beta}^{-2}$ both of order $N_n^d$;
\item the conclusions of Theorem~\ref{thm:efficiency}(a), and of its part~(b) on the one-step estimator, hold, with the local asymptotic normality for $\tjetc$ and $\sigma_\epsilon^2$ with $\Gamma_n$ and the stability in the nuisance on which they rest (Theorem~\ref{S-thm:lk-main}(a), (c1)--(c3)); in particular the
one-step estimator is efficient;
\item every maximiser of the likelihood over $\Theta\times H_1\times S$ satisfies $\Delta_n^{-1}(\htjetu{\mathrm c,\epsilon}-\tjetus{\mathrm c,\epsilon}{0})=\Gamma_n^{-1}Z_n(\tremz)+o_P(1)$; moreover, with probability tending to one,
for every $C_0\ge2$ the log-likelihood ratio is at most $-cN_n^d(\log n)^{-C}$ at every parameter with $|\beta-\beta_0|\ge C_0/\Lsc $.
\end{enumerate}
\end{proposition}

\noindent\emph{Proof of (a).} In Section~F11.6 of the complete supplement.

\noindent\emph{Proof of (b) and of the near region in (c).} In Section~F11.6 of the complete supplement.

\noindent\emph{Proof of the far region in (c).} In Section~F11.6 of the complete supplement.

\section{Unknown mean and Bayesian inference}\label{S-sec:remlbvm}
This section proves the known-smoothness parts of Corollary~\ref{S-cor:reml} and Corollary~\ref{S-thm:bvm} and, in the closing remark, Corollary~\ref{S-thm:bvm} with unknown smoothness on grids,
quasi-uniform designs and with measurement error. Both results are parts~(e) and~(f) of the likelihood theorem (Theorem~\ref{S-thm:lk-main}), which hold as soon as its hypotheses do; the work done
here is to point to the verification of those hypotheses (Lemma~\ref{S-pa-lem:verify} without noise, Section~\ref{S-sec:nuggetlan} with noise) and, for unknown smoothness, to Theorem~\ref{S-thm:far-U}. The unknown-smoothness part of Corollary~\ref{S-cor:reml} is Proposition~\ref{S-prop:qureml}.

\emph{Setting.} The data are $X=M\xi+Y$ (plus measurement error), with $M$ a known $n\times r_0$ matrix of rank $r_0$, $r_0$ fixed, and $\xi\in\R^{r_0}$ unknown. Let $A$ be an $n\times(n-r_0)$ matrix of rank $n-r_0$
with $A^\top M=0$. The REML log-likelihood is that of $A^\top X=A^\top Y$, and the profile log-likelihood is the supremum over $\xi$ of the log-likelihood of $X$. We write $u=\Delta_n^{-1}(\tjet-\tjetz)$ (with
$\sigma_\epsilon^2$ included when there is noise), $\Delta_n=\diag(I_n)^{-1/2}$, and $L_n(u,\trem)$ for the log-likelihood ratio of $(\tjetz+\Delta_nu,\trem)$ against the truth.

\paragraph{The corollaries} The main text summarises the following two corollaries in words (Section~\ref{sec:part1cons}).
The mean is usually modelled by regressors with unknown coefficients, and the model is often
fitted in a Bayesian way, with a prior on the parameters, including those, like the Mat\'ern range in $d\le3$, that the data cannot determine.
Neither changes the conclusions. Suppose the data are $M\xi+Y$, with $M$ a known $n\times r_0$ matrix of fixed rank $r_0$ and $\xi$ unknown.

\begin{corollary}[Unknown mean]\label{S-cor:reml}
Under the hypotheses of Theorem~\ref{thm:main1}(b) with Assumption~\ref{S-ass:ident}, the restricted maximum likelihood (REML) estimator, based on the contrasts that annihilate $M$, and the profile maximum likelihood
estimator, which maximises over $\xi$ as well, satisfy $\Delta_n^{-1}(\htjet-\tjetz)=\Gamma_n^{-1}Z_n(\tremz)+o_P(1)$, with the nuisance fixed or maximised jointly, under every value of $\xi$. Hence, along every subsequence on which $\Gamma_n\to\Gamma$, their rescaled error has the limit $\mathcal N(0,\Gamma^{-1})$ whatever $\xi$, the
efficiency bound of the model with known mean; regularity, as required by the definition of efficiency in Section~\ref{sec:efficiency}, is not claimed. The same holds with measurement error under the hypotheses of Theorem~\ref{thm:part2}(b) and Assumption~\ref{S-ass:identeps}, and with unknown smoothness on grids, on quasi-uniform designs and with measurement error, under the
conditions of Theorem~\ref{S-thm:globalmle}, Theorem~\ref{thm:main1}(c) and Theorem~\ref{thm:part2}(c) (Proposition~\ref{S-prop:qureml}).
\end{corollary}

\begin{corollary}[Bernstein--von Mises]\label{S-thm:bvm}
Under the hypotheses of Theorem~\ref{thm:main1}(b) with Assumption~\ref{S-ass:ident}, let the prior on $\tjet$ have a bounded density that is continuous and positive at $\tjetz$, and let the
prior on the nuisance be any probability measure on $H$. Then the posterior distribution of $\Delta_n^{-1}(\tjet-\tjetz)$ is, in total variation and in probability,
asymptotically $\mathcal N(\Gamma_n^{-1}Z_n(\tremz),\Gamma_n^{-1})$. The same holds with an unknown mean, for the restricted likelihood or a flat prior on $\xi$. It also holds with measurement error under
the hypotheses of Theorem~\ref{thm:part2}(b) and Assumption~\ref{S-ass:identeps}, with a prior on $\sigma_\epsilon^2$ as well and $\sigma_\epsilon^2$ included in the local parameter.
\end{corollary}
\noindent\emph{Proofs.} Propositions~\ref{S-prop:reml} and~\ref{S-prop:bvm} below, and Proposition~\ref{S-prop:qureml}.

\noindent Credible sets for the jet are therefore asymptotically confidence sets with the nominal coverage, although the
posterior of the range in $d\le3$ need not concentrate. With unknown smoothness and known mean, the same argument applies in centred coordinates under the conditions of
Theorem~\ref{S-thm:globalmle}, Theorem~\ref{thm:main1}(c) and Theorem~\ref{thm:part2}(c); this extension is given only at the level of a remark (Remark~F10).

\begin{proposition}\label{S-prop:reml}
Let the smoothness be known, and let the hypotheses of Theorem~\ref{thm:main1}(b) with Assumption~\ref{S-ass:ident} hold, or those of Theorem~\ref{thm:part2}(b) together with Assumption~\ref{S-ass:identeps}. Then the REML estimator and
the profile maximum likelihood estimator of $\tjet$ (with any nuisance fixed or maximised jointly) satisfy $\Delta_n^{-1}(\htjet-\tjetz)=\Gamma_n^{-1}Z_n(\tremz)+o_P(1)$, where $Z_n(\tremz)$ is the normalised
score of the model with known mean (which is not a statistic, but has the same law under every value of $\xi$).
\end{proposition}
\noindent\emph{Proof.} In Section~F12 of the complete supplement.

\begin{proposition}\label{S-prop:bvm}
Let the hypotheses of Theorem~\ref{thm:main1}(b) with Assumption~\ref{S-ass:ident} hold, or those of Theorem~\ref{thm:part2}(b) with Assumption~\ref{S-ass:identeps}. Let the prior be $\pi(d\tjet)\,\pi_H(d\trem)$, where $\pi$ has a density on $\Theta$ that is
bounded and continuous and positive at $\tjetz$, and $\pi_H$ is any probability measure on $H$ (a point mass if the nuisance is fixed). Then, in $P_{\tjetz,\tremz}$-probability,
\[
\big\|\Pi_n(u\in\cdot\mid\text{data})-\mathcal N\big(\Gamma_n^{-1}Z_n(\tremz),\Gamma_n^{-1}\big)\big\|_{\mathrm{TV}}\to0 .
\]
The same holds for the posterior based on the restricted likelihood, which is also the marginal posterior under a flat prior on the mean coefficients, under the hypotheses of Proposition~\ref{S-prop:reml}. Moreover,
the posterior mean of $u$ is $\Gamma_n^{-1}Z_n(\tremz)+o_P(1)$ (no moment condition on the prior is needed).
\end{proposition}
\noindent\emph{Proof.} In Section~F12 of the complete supplement.

\section{Only the jet needs to be modelled}\label{S-sec:semipar}
This section proves Corollary~\ref{S-thm:semipar}. The true spectral density and the working family are embedded in one parametric family in which the deviation of the truth from the family is a
nuisance parameter of order $\gamma'>d/2$ (Lemma~\ref{S-lem:semiaug}). Parts~(c) and~(d) of the likelihood theorem (Theorem~\ref{S-thm:lk-main}) then apply with the nuisance maximised over a set $H_1$ (the
working family) that does not contain the true nuisance value, which is why they are stated for a general $H_1$; part~(f) gives the posterior.

\paragraph{Setting} Let $\{f_{\tjet,\trem}\}$ be the working family, with jet coordinates $\tjet$ and nuisance $\trem\in H$, and let the data have spectral density
\[
f_\star=f_{\tjetz,\tremz}(1+h_\star),\qquad |h_\star|\le Cw_{\gamma'},\quad|\nabla_\omega h_\star|\le Cw_{\gamma'}w_1,\quad1+h_\star\ge c,\qquad\gamma'>d/2,
\]
for some $\tjetz$ in the interior of $\Theta$ and $\tremz\in H$. ($\tjetz$ is then unique: if $f_{\tjets{1},\trems{1}}(1+h_1)=f_\star$ with $h_1$ of the same kind, the laws of the data under $f_{\tjets{1},\tremz}(1+h_\star)$ and
$f_\star$ have bounded Kullback--Leibler divergence, since their spectral ratio is $1+O(w_{\gamma'})$ and $\int w_{\gamma'}^2<\infty$ (Lemmas~\ref{S-lem:tr-kl} and~\ref{S-lem:gdhs}), while identifiability of the model
$\tjet\mapsto f_{\tjet,\tremz}(1+h_\star)$ makes this divergence at least $c|\Delta_n^{-1}(\tjets{1}-\tjetz)|^2-C\to\infty$ unless $\tjets{1}=\tjetz$. The identifiability used is, in each branch of
Corollary~\ref{S-thm:semipar}: Assumption~\ref{S-ass:ident} for this model in the conditional setting of Section~\ref{sec:part1}, Assumption~\ref{S-ass:identeps} for this model with measurement error, and on grids the spectral-ratio
conditions, which transfer from the working family as shown in~(c) below.) For $t\in[0,1]$ put $f_{\tjet,\trem,t}=f_{\tjet,\trem}(1+th_\star)$, a parametric family with jet coordinates $\tjet$ and nuisance
$(\trem,t)\in H\times[0,1]$; the truth is $(\tjetz,\tremz,1)$, and the working family is the slice $t=0$.

\paragraph{The corollary} The main text summarises it in words (Section~\ref{sec:part1cons}).
\begin{corollary}[Only the jet needs to be modelled]\label{S-thm:semipar}
Suppose that the working family satisfies the hypotheses of Theorem~\ref{thm:main1}(b), with Assumption~\ref{S-ass:info} for the model $\tjet\mapsto f_{\tjet,\tremz}(1+h_\star)$ at the truth (its other nuisance values then follow) and Assumption~\ref{S-ass:ident}
for that model; or those of Theorem~\ref{thm:part2}(b), with Assumption~\ref{S-ass:identeps} for the model $\tjet\mapsto f_{\tjet,\tremz}(1+h_\star)$; or those of the first part of Theorem~\ref{thm:part2}(a)(iii), of Theorem~\ref{thm:part2}(c), or of
Theorem~\ref{thm:main1}(b) on grids or Theorem~\ref{S-thm:globalmle}, which transfer automatically. Then, under $f_\star$:
\begin{enumerate}[label=(\alph*)]
\item the model is locally asymptotically normal in $\tjet$ with the same $\Delta_n$ and, to first order, the same $\Gamma_n$ as the working family at $(\tjetz,\tremz)$;
\item the local asymptotic minimax bound for $\tjet$ in the model with $h_\star$ known is $\Gamma_n^{-1}$ on the scale $\Delta_n$ (in the sense of Theorem~\ref{thm:efficiency}(a)), and it is attained by estimators that do not use $h_\star$ (part~(c)), so
knowing the spectral density beyond the jet does not help;
\item the maximum likelihood estimator of the working family, with the nuisance fixed at any $\tremu{*}\in H$ or maximised over $H$, the one-step estimator, and, with the smoothness known and under the conditions of
Corollary~\ref{S-thm:bvm}, the posterior distribution of the working family, all behave as if the working family were correct. For example,
$\Delta_n^{-1}(\htjet-\tjetz)\Rightarrow\mathcal N(0,\Gamma^{-1})$ along every subsequence on which $\Gamma_n\to\Gamma$.
\end{enumerate}
\end{corollary}
\noindent\emph{Proof.} Below: the deviation $h_\star$ is treated as a nuisance parameter of relative order $\gamma'>d/2$, which by Theorem~\ref{thm:efficiency}(a) does not matter.

\noindent For the Mat\'ern family with $\nu$ known and $d\le3$, the jet is the microergodic parameter alone, and Corollary~\ref{S-thm:semipar} says that its Mat\'ern maximum likelihood
estimate is efficient for every stationary field whose spectral density is $C_\nu\phi(1+|\omega|^2)^{-\beta}(1+h_\star)$ with $h_\star$ as above, Mat\'ern or not. The condition $\gamma'>d/2$ cannot be
weakened: a deviation of relative order $\gamma\le d/2$ changes the jet, and then, for some such deviations, the score of the working family has a mean that does not vanish on the scale
$\Delta_n$ (Proposition~\ref{S-prop:nuisbias}(b)).

\begin{lemma}\label{S-lem:semiaug}
If the working family satisfies Assumptions~\ref{S-ass:ellip} and~\ref{S-ass:scorebounds} with nuisance order $\gamma'$, so does the augmented family, with nuisance $(\trem,t)$ and the same jet coordinates, uniformly on
$\Theta'\times H'\times(-\delta,1+\delta)$ for small $\delta$. Its jet score symbols do not depend on $t$, and the log-likelihood ratio of two parameters with the same $t$ has the same spectral ratio
$f_{\tjet,\trem}/f_{\tjet',\tremp}$ as in the working family.
\end{lemma}
\noindent\emph{Proof.} In Section~F13 of the complete supplement.

\noindent\emph{Verification of the hypotheses of Theorem~\ref{S-thm:lk-main}.} In Section~F13 of the complete supplement.

\noindent\emph{Proof of Corollary~\ref{S-thm:semipar}.} In Section~F13 of the complete supplement.

\noindent\emph{Remarks.} In Section~F13 of the complete supplement.

\section{Earlier results}\label{S-sec:coverage}
Table~\ref{S-tab:coverage} compares the results of this paper with earlier fixed-domain results, in five groups. Results \emph{contained} in this paper are special cases for jet models; for these the table gives
the theorem that contains them and the computation that specialises it. Results contained \emph{in part or under a condition} are covered on part of their range, or once a stated condition is checked. Results
\emph{complemented} by this paper are not contained in it, because they hold for more general models, are used here as inputs, or concern other estimators or questions; this paper adds lower bounds, efficiency
or estimation theory for jet models. For the results outside the hypotheses the table gives the hypothesis that fails, and the last group is not explained by this paper. \citet{Ying1991}, \citet{Zhang2004}, \citet{KaufmanShaby2013} and
\citet[Theorems~8--9]{BevilacquaFaouziFurrerPorcu2019} prove almost sure consistency and maximise the variance over $(0,\infty)$, whereas our consistency is in probability and the parameters are maximised over a compact box
(Assumption~\ref{S-ass:ident}); these rows are contained up to these two differences. Notation: $\phi=\sigma^2\alpha^{2\nu}$ and $\beta=\nu+d/2$ for the Mat\'ern model,
and $N_n\asymp n^{1/(2\beta)}$ is the frequency at which signal and measurement error balance (Section~\ref{sec:part2}).

{\footnotesize
\begin{longtable}{>{\raggedright\arraybackslash}p{2.6cm}>{\raggedright\arraybackslash}p{4.4cm}>{\raggedright\arraybackslash}p{8.2cm}}
\caption{Earlier results: contained in this paper, contained in part, complemented by it, outside its hypotheses, or not explained.}\label{S-tab:coverage}\\
\hline
Earlier result & What it proves & Relation to this paper\\\hline\endfirsthead
\hline
Earlier result & What it proves & Relation to this paper\\\hline\endhead
\hline\endfoot
\multicolumn{3}{l}{\emph{Contained in the results of this paper}}\\
\citet{Ying1991} & Ornstein--Uhlenbeck process, $d=1$: the maximum likelihood estimator of $\sigma^2\alpha$ is consistent and $n^{1/2}(\hat\phi-\phi)\Rightarrow\mathcal N(0,2\phi^2)$. &
Corollary~\ref{S-cor:verify}(a) with $d=1$, $\nu=1/2$, $\beta=1$: the jet is $\tau=\log\phi+{}$const, and the range changes $\log f$ at relative order $2>d/2$, so it is a nuisance; $\mathrm{Var}(\log\hat\phi)=2/n$, and the
delta method gives $2\phi^2$. The differences in mode of consistency and parameter set are noted above the table.\\
\citet{Zhang2004} & Mat\'ern, $d\le3$: only $\phi$ can be estimated consistently, and $\hat\phi$ with the range fixed at any $\alpha^*$ is consistent. & Identification: \citet[Theorems~1--2]{Castruccio2026} (the jet is $\log\phi$ for
$d\le3$). Estimation: Theorem~\ref{thm:main1}(b) with the nuisance held at $\alpha^*$, and mutual contiguity of nuisance changes (Theorem~\ref{thm:efficiency}(a), through Theorem~\ref{S-thm:lk-main}(c3)); this adds efficiency for every $\alpha^*$.\\
\citet{DuZhangMandrekar2009} ($d=1$), \citet{WangLoh2011} ($d\le3$) & Mat\'ern with the range fixed: $n^{1/2}(\hat\phi-\phi)\Rightarrow\mathcal N(0,2\phi^2)$. & As for \citet{Zhang2004}; Corollary~\ref{S-cor:verify}(a) gives $\mathrm{Var}(\log\hat\phi)=2/n$ for every design, with the range fixed or estimated.\\
\citet{KaufmanShaby2013} & Mat\'ern, $d\le3$, range maximised over $[\alpha_L,\alpha_U]$: the same limit $\mathcal N(0,2\phi^2)$. & Theorem~\ref{thm:main1}(b), joint case, with $H=[\alpha_L,\alpha_U]$; it adds that the estimated range converges to the set of
maximisers of the likelihood ratio of the field on $D$, and that the score of the jet is asymptotically independent of the field (Corollary~\ref{S-cor:field}).\\
\citet{Anderes2010} & Mat\'ern, $d>4$: the range can be estimated consistently. & Corollary~\ref{cor:matern}(c): $\alpha^2$ is a jet coordinate of order $2<d/2$, with information of order $n^{1-4/d}$ (Theorem~\ref{thm:designs}(ii)), so its rate is
$n^{-1/2+2/d}$, attained by maximum likelihood on grids, efficiently.\\
\citet{Pillai2026} & Mat\'ern, $d=4$: fields with different ranges are mutually singular on bounded domains. & $\alpha^2$ has the boundary order $d/2=2$, with $A=\beta^2$ and $|S^3|=2\pi^2$, so its information is $|D|\beta^2\log n/(64\pi^2)\to\infty$ for every design without large gaps (Theorem~\ref{thm:designs}(ii),
Corollary~\ref{S-cor:verify}(a)); maximum likelihood is consistent, which implies singularity. This adds the rate $(\log n)^{-1/2}$ and the variance $64\pi^2/\{|D|\beta^2\log n\}$.\\
\citet{SimasWallin2026} & Local asymptotic normality on grids for the amplitude and the smoothness, at rates $n^{-1/2}\log n$ and $n^{-1/2}$, with perfectly correlated normalised errors. & Theorem~\ref{thm:grid}(c) (parts~(a)--(b) in centred coordinates) and Section~\ref{S-rem:raw}: $\hat\tau-\tau_0=(\hat\tau^{\mathrm c}-\tau^{\mathrm c}_0)+2(\hat\beta-\beta_0)\log(1/h)$. This adds the higher jet coefficients and the nuisance.\\
\citet{TangZhangBanerjee2021} & Mat\'ern with measurement error on grids, $d\le3$, range fixed: rate $n^{-1/(2+4\nu/d)}$, under an assumption on eigenvalues. & Theorem~\ref{thm:part2}(a)(i),(iii): $N_n^{-d/2}=n^{-d/(4\beta)}=n^{-1/(2+4\nu/d)}$, for every design with fill distance $O(n^{-1/d})$, without the assumption on eigenvalues; with the range fixed at its true value, the constants on grids are those of Theorem~\ref{thm:gridnoise}, which has no nuisance parameter.\\[2pt]
\multicolumn{3}{l}{\emph{Contained in part or under a condition}}\\
\citet{ChenSimpsonYing2000} & Ornstein--Uhlenbeck process with measurement error, $d=1$, observed at $i/n$ in $[0,1]$: $\sigma^2\alpha$ is estimated at rate $n^{-1/4}$, with $n^{1/4}(\hat\phi-\phi)\Rightarrow\mathcal N(0,2^{5/2}\sigma_\epsilon\phi^{3/2})$ for the range known or estimated (Theorems~2--3), the error variance at rate $n^{-1/2}$. &
Theorem~\ref{thm:part2}(a)(i),(iii): $\beta=1$, so $N_n\asymp n^{1/2}$, the information about $\tau$ is of order $N_n^d=n^{1/2}$, and the rate is $n^{-1/4}$; the error variance has information $n/(2\sigma_\epsilon^4)$ (Theorem~\ref{thm:part2}(a)(ii)). On the grid with the range known (fixed at its true value), Theorem~\ref{thm:gridnoise}, which has no nuisance parameter, gives the constant: with $h=1/n$, $f(\omega)=\phi/\{\pi(\alpha^2+\omega^2)\}\approx\phi/(\pi\omega^2)$ at the frequencies that carry the information, and $a=\sigma_\epsilon^2/(2n\phi)$,
$\tilde I_{\tau\tau}=(4\pi)^{-1}\int(1+a\omega^2)^{-2}d\omega\,\{1+o(1)\}=1/(8\sqrt a)\,\{1+o(1)\}$, so the asymptotic variance of $n^{1/4}(\hat\phi-\phi)$ is $2^{5/2}\sigma_\epsilon\phi^{3/2}$ (here $|D|=1$; on an interval of length $|D|$ the constant carries the factor $|D|^{-1/2}$), attained by maximum likelihood (Theorem~\ref{thm:part2}(b), which applies on grids by Theorem~\ref{thm:gridnoise}). This is their constant, and the same constant appears for the joint maximum likelihood estimator in \citet[Theorem~2.1 with $\delta=0$]{ChangHuangIng2017}, a cross-check. With the range estimated, the rate follows from Theorem~\ref{thm:part2}, but the constant is not derived here.\\
\citet{QaqishBanerjeeLi2026b}, Gaussian errors & Mat\'ern with measurement error, designs with fill distance $O(n^{-1/d})$ and random designs: the joint maximum likelihood estimator is asymptotically normal at minimax rates. & Theorem~\ref{thm:part2}(a)(iii),(b)--(c), with the smoothness known or unknown, in every dimension; in $d=4$ the bound for $\alpha^2$ is $32\pi^2/\{|D|\beta\log n\}$.\\
\citet{BevilacquaFaouziFurrerPorcu2019}, $d\le3$ & Generalised Wendland: with the support fixed at any value (Theorem~8, $\mu>\lambda+d/2$) or maximised over a compact interval (Theorem~9, $\mu\ge\lambda+3$), $n^{1/2}(\hat m-m)\Rightarrow\mathcal N(0,2m^2)$, $m=\sigma^2b^{-(1+2\kappa)}$. &
Example~F2: Corollary~\ref{S-thm:semipar} for $\mu>\lambda+1+d/2$ (support fixed) and Theorem~\ref{S-thm:gdmle}(b) for $\mu>\lambda+2+d/2$ (support estimated), with $\mathrm{Var}(\log\hat m)=2/n$. On the rest of their range our bounds fail because each derivative of the oscillating factor of the spectral density, in $\omega$ or in the support, costs one order: with the support fixed at $b^*\ne b_0$ the bound on
$\nabla_\omega h_\star$, and with it estimated the bounds on the score of the support, $\partial_b\log f=O(|\omega|^{1-\delta})$ and $\partial_b^2\log f=O(|\omega|^{2-\delta})$, $\delta=\mu-\lambda$. With $b^*=b_0$, $\mu\ge\lambda+1$ suffices. The example assumes that the spectral density is positive, which holds numerically. Their equivalence result (Theorem~4) is not derived here.\\
\citet{BevilacquaFaouzi2019}, $d\le3$ & Generalised Cauchy $\sigma^2(1+(|x|/a)^\delta)^{-\lambda/\delta}$ with $\delta\in(d/2,2)$: the measures are equivalent if and only if $m=\sigma^2\lambda a^{-\delta}$ is the same (Theorem~4); with $\delta$ and $\lambda>d$ known, $n^{1/2}(\hat m-m)\Rightarrow\mathcal N(0,2m^2)$ with the range fixed at any value (Theorem~8) and, for $d=1$, $\delta\le1$ and for $d=2$, $\delta=1$, with the range maximised over a compact interval (Theorem~9). &
Here $\beta=(d+\delta)/2$, the jet is $\tau=\log m+{}$const, and the range changes $\log f$ at relative order $\delta>d/2$, so it is a nuisance \citep[Proposition~S3]{Castruccio2026}. If the bounds of Assumption~\ref{S-ass:scorebounds} hold for the range (Proposition~S3 there gives the expansion of $f$ and its $\omega$-derivatives, not the derivatives in $a$), Corollary~\ref{S-cor:verify}(a) and Theorem~\ref{thm:main1}(b) give $\mathrm{Var}(\log\hat m)=2/n$, that is $2m^2$, with the range fixed or maximised over a compact interval, for every $\delta\in(d/2,2)$.\\[2pt]
\multicolumn{3}{l}{\emph{Complemented (lower bounds, efficiency or estimation theory only)}}\\
\citet{SkorokhodYadrenko1973}, \citet{IbragimovRozanov1978}, \citet{Krasnitskii1989}, \citet[Chapter~4]{Stein1999} & Equivalence of Gaussian measures whose spectral densities agree at high frequencies to a sufficient relative order. & Not contained: these theorems hold for general spectral densities, not only for jet expansions. For jet models, on the field: the dichotomy of \citet{Castruccio2026}. For the data: Theorem~\ref{thm:efficiency}(a), mutual contiguity of changes of relative order more than $d/2$, for every design.\\
\citet{Castruccio2026} & Spectral moment estimator of every jet coefficient, asymptotically normal at the rate of its order. & Not contained: its central limit theorem is an input here, as the pilot of the one-step estimator (Theorem~\ref{thm:grid}(b)). Theorem~\ref{thm:designs} shows the rates are optimal for every design; Corollary~\ref{cor:closedform} gives the efficiency of the estimator on grids, for the coefficient of the boundary order of a linear jet model and for the leading coefficient when it is the only jet coordinate; and Theorem~\ref{thm:grid}(b) gives the one-step correction that restores efficiency.\\
\citet{ChenMuLiLi2023} & Additive mixtures of Mat\'ern covariances: the field behaves like its least smooth component, and the mixing weights and the parameters of the components are not identifiable. &
Not contained: the identification is that of \citet{Castruccio2026}, and this paper adds the estimation theory. Identification: the microergodic parameters are the functions of the jet coefficients, of relative orders $2(\nu_l-\nu_1)+2j$ \citep[Corollary~3]{Castruccio2026}; in the unit-gap setting with $d=4$, the coefficient of order $2=d/2$, which merges the second component and the range term of the first, is microergodic. Estimation, with the smoothness parameters known: maximum likelihood estimates each coefficient efficiently at the rate of its order on grids (Theorem~\ref{thm:main1}(b), with the information of Theorem~\ref{thm:grid}(a)) and on quasi-uniform designs (Corollary~\ref{S-cor:verify}(d)), under the nondegeneracy and identifiability conditions stated there; for the merged coefficient in $d=4$, Corollary~\ref{S-cor:verify}(a) gives the information $\kappa\log n$ for every design without large gaps.\\
\citet{Stein1995}, \citet{WuLimXiao2013}, \citet{WuLim2016} & Periodogram-based estimators of the amplitude and the smoothness on grids. & Lower bounds: by Theorem~\ref{thm:grid}(a), in centred coordinates the information about both is of order $n$, so no estimator does better than $n^{-1/2}$; with the smoothness unknown the raw amplitude loses a factor $\log n$ (Section~\ref{S-rem:raw}).\\
\citet{KentWood1997}, \citet{IstasLang1997}, \citet{ChanWood2000}, \citet{Loh2015} & Estimators of the smoothness from increments or quadratic variations of the data: on equispaced line transects \citep{KentWood1997,IstasLang1997}, on regular planar grids \citep{ChanWood2000}, and, strongly consistent, on irregularly spaced data in $d\le2$ \citep{Loh2015}. &
Lower bounds: in centred coordinates the information about the smoothness is of order $n$ on grids (Theorem~\ref{thm:grid}(a)) and on quasi-uniform designs under the conditions of Corollary~\ref{S-cor:verify}(d), so no estimator does better than $n^{-1/2}$. The efficiency of these estimators is not computed here.\\
\citet{LohSunWen2021}, \citet{LohSun2023} & Estimators from higher-order quadratic variations of the microergodic parameters of isotropic Mat\'ern fields, the smoothness included, on stratified, randomised and deformed-lattice designs \citep{LohSunWen2021}, and, with measurement error and irregularly spaced data, of the nugget, the smoothness and the coefficient of the principal irregular term \citep{LohSun2023}: consistency, with upper bounds on the rates. &
Lower bounds for the Mat\'ern model: Theorem~\ref{thm:designs}(i)--(ii) bounds the information about each jet coordinate for every design (with the smoothness known; not knowing it can only lower the information), by $n/2$, by order $n^{1-2\gamma_j/d}$ and by $\kappa_J\log n$, and Theorem~\ref{thm:part2}(a)(i) bounds it with measurement error, by orders $N_n^d$, $N_n^{d-2\gamma_j}$ and $\log n$. The best possible rates are therefore $n^{-1/2+\gamma_j/d}$ for $\gamma_j<d/2$ and $(\log n)^{-1/2}$ at the boundary order, and $N_n^{-d/2+\gamma_j}$ with measurement error; we have not compared their rate bounds with these.\\
\citet{QaqishBanerjeeLi2026b}, sub-Gaussian errors & The same conclusions with sub-Gaussian measurement errors. & The lower bounds (rates and efficiency bound) of Theorem~\ref{thm:part2}(a)(i),(b) apply, since the Gaussian law is sub-Gaussian. Attainment by the Gaussian quasi-likelihood under non-Gaussian errors is not derived: our arguments (the trace representation and the central limit theorem for the score) use Gaussian errors.\\[2pt]
\multicolumn{3}{l}{\emph{Outside the hypotheses}}\\
\citet{Ying1993} & Separable (product) Ornstein--Uhlenbeck process on a lattice in $[0,1]^2$: all parameters can be estimated consistently, the ranges at rate $n^{-1/4}$ and $\sigma^2\theta_1\theta_2$ at rate $n^{-1/2}$. & Assumption~\ref{S-ass:ellip} fails: the spectral density decays like $|\omega|^{-2}$ along the axes and like $|\omega|^{-4}$ on the diagonals. Heuristically, the score of $\theta_i$ does not decay on the slab $\{|\omega_i|\le K\}$, which on a grid carries mass of order $n^{1-1/d}$ of $\mu_T$, so the information is of order $n^{1-1/d}=n^{1/2}$, which gives the rate $n^{-1/4}$; the bound on $\mu_T$ is proved only under power-law decay.\\
\citet{vanderVaart1996} & Local asymptotic normality and efficiency of maximum likelihood in the setting of \citet{Ying1993}. & Assumption~\ref{S-ass:ellip} fails, as for \citet{Ying1993}.\\
\citet{LohLam2000}, \citet{Loh2005}, \citet{LiuFengXiao2026} & Separable (product) covariances: the Gaussian product $\prod_t\exp\{-\theta_t(x_t-y_t)^2\}$, whose correlation parameters are estimated consistently by sieve maximum likelihood on regular grids \citep{LohLam2000}; once mean-square differentiable products of Mat\'ern-type covariances, whose covariance parameters are all estimated consistently by sieve maximum likelihood \citep{Loh2005}; and the Ornstein--Uhlenbeck field $\sigma^2\exp(-\lambda|u-v|-\mu|t-s|)$ on $\R^2$, whose parameters have consistent and asymptotically normal closed-form estimators \citep{LiuFengXiao2026}. &
Assumption~\ref{S-ass:ellip} fails, as for \citet{Ying1993}: the spectral density is a product of one-dimensional spectral densities, so its decay depends on the direction, and for the Gaussian product it is faster than any power.\\
\citet{QaqishLi2025}, \citet{QaqishBanerjeeLi2026} & Kernels holomorphic near zero, the Gaussian (squared exponential) kernel among them: a criterion for which parameters are identifiable \citep{QaqishLi2025}. Gaussian kernel with measurement error: the joint maximum likelihood estimator of the variance, the length scale and the nugget is consistent and asymptotically normal at minimax rates \citep{QaqishBanerjeeLi2026}. &
Assumption~\ref{S-ass:ellip} fails: the spectral density decays faster than any power, so there is no $\beta$. Heuristically, the score symbol of the length scale grows like $|\omega|^2$ instead of decaying, so the counting argument of Section~\ref{sec:setting} gives no order beyond which parameters stop being learnable.\\
\citet{BrousteFukasawa2018} & Local asymptotic normality for fractional Gaussian noise under high-frequency sampling, with a non-diagonal rate matrix. & Assumption~\ref{S-ass:ellip} fails at low frequencies only: the spectral density is not integrable at $0$ (stationary increments). The information comes from high frequencies, and the joint rates of the scale and the Hurst index have the structure of Section~\ref{S-rem:raw}.\\[2pt]
\multicolumn{3}{l}{\emph{Not explained}}\\
\citet{Stein1999} & Asymptotically efficient prediction under a misspecified model with $f_1/f_0\to c\in(0,\infty)$, and asymptotically correct assessment of the mean squared error when $c=1$. & Prediction is not treated here. For estimation the requirement is stronger: deviations of relative order more than $d/2$ (Corollary~\ref{S-thm:semipar}), which is sharp (Proposition~\ref{S-prop:nuisbias}).\\
\end{longtable}}
\section{Simulation study}\label{S-sec:numerics}\label{S-sec:comp-numerics}
This section asks how the asymptotic statements behave at practical sample sizes, in controlled simulations without measurement error; the application of Section~\ref{sec:application}
of the main text is a simulation study with known truth on real station layouts, with measurement error. It draws three practical conclusions: one or two Fisher-scoring steps from the
spectral moment estimator are enough on a grid (Section~\ref{S-sec:num:onestep}); in finite samples the range in $d\le3$ is better estimated jointly than fixed at a guess, which biases the leading coefficient, although its
estimate does not concentrate (Section~\ref{S-sec:num:joint}); and off the grid the quadrature version of the spectral moment estimator should not be used as a final estimate
(Section~\ref{S-sec:num:quad}). Section~\ref{S-sec:guidance} gives the practical guidance that the closing paragraph of Section~\ref{sec:application} shortens.

\subsection{One-step estimation with unknown smoothness}\label{S-sec:num:onestep}
We illustrate Theorems~\ref{thm:main1} and~\ref{thm:main2} with the Mat\'ern model in $d=2$, where the range cannot be estimated consistently. The field has
$\nu=1/2$ (so $\beta_0=3/2$), inverse range $\alpha=4$ and $\phi=\sigma^2\alpha^{2\nu}=1$, and is observed on $m\times m$ grids of $[0,1)^2$ ($n=m^2$, $h=1/m$), $m=16,24,32,40$; it is
simulated exactly by a Cholesky factorisation. The full results are in Section~F18.
The fitted model holds the inverse range at $\alpha_b=6$ and estimates $(\tau,\beta)$. We compare, on the same replicates, the spectral moment estimator of
\citet{Castruccio2026} with unknown smoothness (a Whittle profile over a grid of values of $\nu$ followed by Gauss--Newton steps, with one
Laplacian prewhitening step, a smooth taper and the frequencies $|k|\le0.8\pi/h$), one Fisher-scoring step on the exact likelihood from it, and
the maximum likelihood estimator. The bound is the inverse of the exact Fisher information at the truth, a finite-$m$ version of $\Gamma^{-1}$.

\begin{figure}[htbp]
\centering\includegraphics[width=\textwidth]{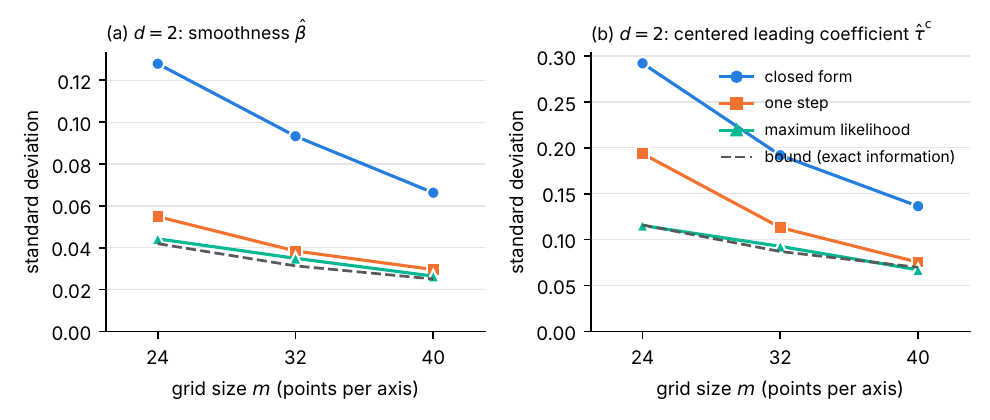}
\caption{Mat\'ern, $d=2$, $\nu=1/2$ unknown, inverse range held at a wrong value: standard deviation of (a) $\hat\beta$ and (b) the centred leading
coefficient, for the spectral moment estimator, one Fisher-scoring step from it, and maximum likelihood (connected markers), and the bound given
by the exact information (dashed); from $m=24$.}\label{S-fig:onestep}
\end{figure}

Figure~\ref{S-fig:onestep} shows the standard deviations of $\hat\beta$ and of the centred leading coefficient $\hat\tau^{\mathrm c}=\hat\tau-2(\hat\beta-\beta_0)\log m$. The spectral moment
estimator is less precise than maximum likelihood by a factor between $2.5$ and $3$ in the standard deviation of $\hat\beta$. One scoring step
removes most of this gap, and, from $m=32$ on, a second step makes the estimator agree with maximum likelihood to within $2\%$, with correlation above $0.99$. Maximum likelihood is within about $10\%$ of the bound. On the $16\times16$ grid the scoring steps fail: after one step the standard deviation of $\hat\beta$ is $0.21$,
against $0.07$ for maximum likelihood, presumably because the quadratic approximation of the log-likelihood is not yet accurate over the
spread of the spectral moment estimator; the figure therefore starts at $m=24$.
The efficient estimators of $\beta$ have a positive bias of about one standard deviation at $m=24$ and $0.8$ at $m=40$, which comes from the
wrong range and decreases slowly. In this simulation the spectral moment pilot uses smoothness parameters in $[0.2,0.8]$ (at $m=16$ a quarter of the replicates sit at the
boundary of this range), and maximum likelihood is computed with $\beta$ within $0.4$ of $\beta_0$.

\subsection{Maximum likelihood with the range estimated}\label{S-sec:num:joint}
With $\nu=1/2$ known, we maximise the likelihood jointly over $\tau$ and the inverse range $\alpha\in[1,30]$, and compare with maximum likelihood with
$\alpha$ fixed at $\alpha_b=6$ (Table~F7). As Theorem~\ref{thm:efficiency}(c) predicts, the standard deviation of $\hat\tau$ from joint
maximisation is within $3$--$8\%$ of the bound $(2/n)^{1/2}$ on every grid, and the estimate of the range does not concentrate: its interquartile
range is about $[3.3,5.2]$ for every $m$. Fixing the range at the wrong value gives a slightly smaller standard deviation, but a bias in $\hat\tau$ of
$0.8$, $0.5$, $0.4$ and $0.4$ standard deviations at $m=16,24,32,40$, while the joint estimator is nearly unbiased. The same finite-sample
effect keeps $\hat\tau$ and $\hat\alpha$ correlated: the correlation of $\hat\tau$ and $\log\hat\alpha$ is between $0.26$ and $0.41$ at all four grid sizes, with no clear trend. The
asymptotic independence of Corollary~\ref{S-cor:field} is not yet visible here; the dependence of $\hat\tau$ on the range is of relative order
$h\log(1/h)$ in $d=2$, which decreases slowly.

\paragraph{Further studies} Off the grid, in $d=1$ on four designs, maximum likelihood is within $4\%$ of the bound $(2/n)^{1/2}$ for $n\ge400$, whereas the quadrature version of the spectral moment estimator loses a
factor that grows like $n^{(1-a)/2}$, with $a$ the band exponent of Section~\ref{sec:closedformgrid}, up to $26$ in standard deviation at $n=1600$ (Section~\ref{S-sec:num:quad}). For scattered designs, unknown smoothness, REML and misspecification beyond the jet, the
information has the predicted orders and the normalised maximum likelihood error is close to standard normal (Section~\ref{S-sec:num:general}).

\subsection{Practical guidance}\label{S-sec:guidance}
This subsection completes the closing paragraph of Section~\ref{sec:application}. Wald intervals with the information at the estimate and the nuisance fixed at any value have asymptotic coverage $1-\alpha$ and are as short as possible
(Theorem~\ref{thm:efficiency}(b)); with the nuisance estimated jointly this plug-in is covered only when $\tau$ is the only jet coordinate. For the Mat\'ern model in $d=4$ the standard error of $\hat\alpha^2$ is of order $(\log n)^{-1/2}$, so quadrupling $n$ barely helps. On a grid every asymptotic variance is explicit, from $\tilde I_h$, before the data are collected. With
measurement error the standard error of the leading coefficient, of order $n^{-d/(4\beta)}$, is $n^{-1/4}$ for the Ornstein--Uhlenbeck process, whose $n^{1/4}(\hat\phi-\phi)$ has asymptotic variance
$2^{5/2}\sigma_\epsilon\phi^{3/2}$ at equally spaced points of $[0,1]$ with the range known, and $n^{-1/3}$ for the Mat\'ern model with $\nu=1/2$ in $d=2$; the rougher the field, the smaller the loss.
On a grid the spectral moment estimator of \citet{Castruccio2026} is a good pilot, and one or two Fisher-scoring steps from it suffice (Section~\ref{S-sec:num:onestep}). In finite samples the range in $d\le3$ is better
estimated jointly than fixed at a guess (Section~\ref{S-sec:num:joint}).
\section{Further numerical results}\label{S-sec:num:more}
This section contains two numerical studies that the simulation study summarises in one sentence each (Section~\ref{S-sec:num:joint}): maximum likelihood against the quadrature version of the spectral moment estimator
off the grid, and checks under scattered designs, unknown smoothness and misspecification. The tables behind them are in Section~F18.

\subsection{Maximum likelihood and the quadrature estimator off the grid}\label{S-sec:num:quad}
\begin{figure}[htbp]
\centering\includegraphics[width=\textwidth]{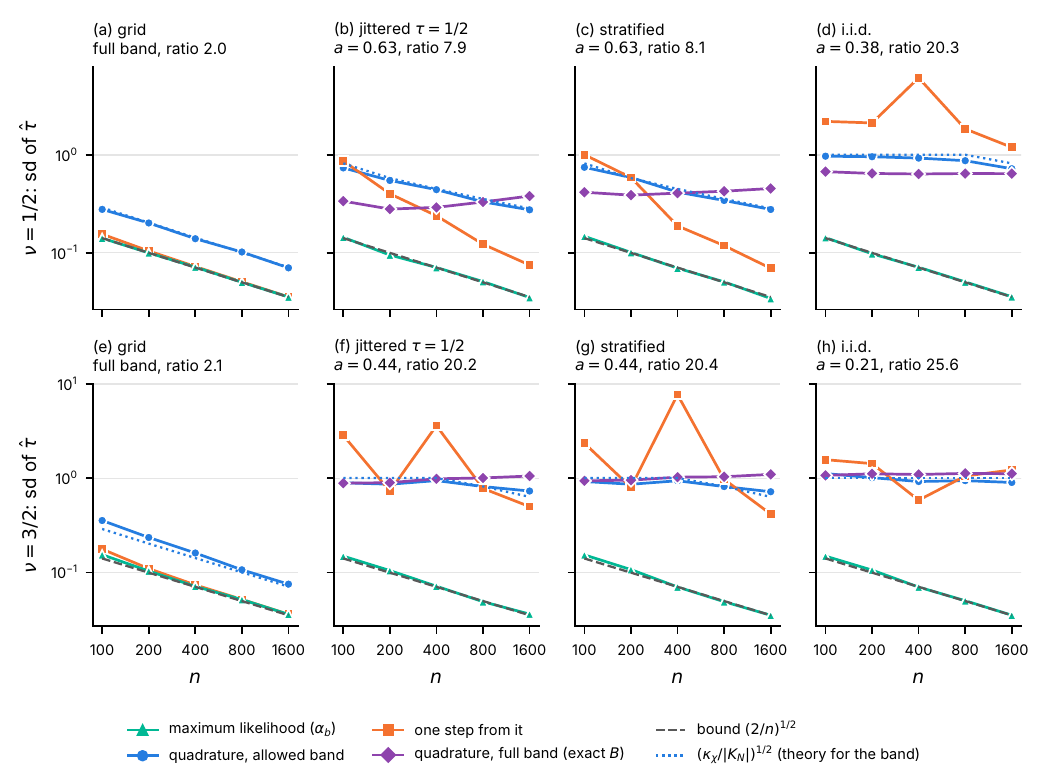}
\caption{Mat\'ern on $[0,1]$, $\nu=1/2$ (top) and $3/2$ (bottom) known: standard deviation of the estimators of $\tau=\log\phi$ against $n$ on four designs,
for maximum likelihood, the quadrature estimator on its admissible band, and one Fisher-scoring step from it, with the bound $(2/n)^{1/2}$.}\label{S-fig:quad}
\end{figure}

We illustrate Corollary~\ref{S-cor:quad} with the Mat\'ern model on $[0,1]$, $\nu=1/2$ and $3/2$ known, inverse range $\alpha=4$ and $\phi=1$, on a grid, a
jittered grid (jitter $1/2$), a stratified design and independent uniform points, $n=100,\dots,1600$, $1000$ replicates with a new design each time. Maximum
likelihood for $\tau=\log\phi$ holds the range at the truth or at the wrong value $\alpha_b=6$. The quadrature estimator is that of
\citet{Castruccio2026} with weights $1/n$, fitted on the band $N=h^{-a}$ with $a$ at $95\%$ of the threshold of Corollary~\ref{S-cor:quad} (for the
jittered grid, which the corollary does not cover, the stratified threshold). Figure~\ref{S-fig:quad} shows the standard deviations. Maximum likelihood is
within $4\%$ of the bound $(2/n)^{1/2}$ on every design for $n\ge400$, with either range. On the grid the quadrature estimator loses a constant
factor of about $2$ in standard deviation, and one Fisher-scoring step removes it. Off the grid the loss grows with $n$, like $n^{(1-a)/2}$:
at $n=1600$ the quadrature estimator is $8$, $8$ and $20$ times less precise than maximum likelihood on the jittered, stratified and uniform designs for
$\nu=1/2$, and $20$, $20$ and $26$ times for $\nu=3/2$. For $\nu=1/2$ on the jittered and stratified designs ($a=0.633$), one Fisher-scoring step
from it reduces the gap to a factor of about $2$ at $n=1600$ ($2.1$ and $2.0$, from $3.4$ and $2.7$ at $n=400$), and the factor is still decreasing. For
$\nu=3/2$ ($a=0.439$ on these designs) and for independent points ($a=0.380$ and $0.211$) the step does not close the gap: at $n=1600$ the one-step
estimator is $12$ to $35$ times less precise than maximum likelihood. This failure is specific to the step in $\tau$. With the range fixed the model is a scale
family, so a scoring step in $\phi$ returns the maximum likelihood estimate exactly from any pilot, whereas the step in $\tau$ differs from it by $e^\delta-1-\delta\approx\delta^2/2$,
$\delta=\hat\tau_{\mathrm{ML}}-\tilde\tau$; this is $o(n^{-1/2})$ only if the pilot error is $o(n^{-1/4})$, as that of the quadrature estimator, of order $n^{-a/2}$, is when $a>1/2$. On the full band $N\asymp1/h$ the
quadrature estimator is biased, by the low-frequency leakage of Proposition~\ref{S-prop:quad}(d). Details are in Section~F18.11 and Table~F11.

\subsection{Scattered designs, unknown smoothness and misspecification}\label{S-sec:num:general}
Section~F18.10 checks the newer results numerically in $d=1$. The exact information about the smoothness has the predicted order, $n$ without noise and $n^{1/(2\beta)}$ with
noise, on grids, jittered grids and independent uniform points, with a design-dependent constant without noise and nearly the same constant for all three designs with noise; and
REML loses nothing asymptotically. When the truth is a mixture of exponential covariances, which has the same jet as the exponential working model but is not in it, the normalised
maximum likelihood error of the microergodic parameter is close to standard normal, whether the range is fixed at $1$ or $5$ or estimated: its standard deviation is within $6\%$ of
one throughout, and its mean, $0.2$ at $n=1000$ with the range fixed at $5$ (about six Monte Carlo standard errors), decreases to within Monte Carlo error by $n=10^5$. When the truth has an extra term of relative order $\frac14<d/2$, which the working model cannot represent, the normalised error drifts upward, at the rate $n^{1/4}$ asymptotically, as
Corollary~\ref{S-thm:semipar} says it must.
\section{Complements to the main text}\label{S-sec:complements}
The main text is kept short; this section gives, in full, the passages that it states in shortened form or in words: explanations of the conditions, comments on the theorems and their
practical meaning, and the discussion of the scope of the theory. It states no new results; the results moved from the main text are stated with their proofs (Corollaries~\ref{S-cor:verify},
\ref{S-cor:field}, \ref{S-cor:reml}, \ref{S-thm:bvm}, \ref{S-thm:semipar} and~\ref{S-cor:quad}, and Assumptions~\ref{S-ass:global} and~\ref{S-ass:globalbeta}).

\subsection{Introduction: unknown smoothness and earlier work}\label{S-sec:comp-intro}
Complements to Section~\ref{sec:intro}.
\paragraph{Unknown smoothness} The smoothness, $\nu$ for the Mat\'ern model, can be estimated jointly with the other jet coefficients,
such as $\phi=\sigma^2\alpha^{2\nu}$, in Theorems~\ref{thm:main1}--\ref{thm:main3}; the explicit constants of Theorem~\ref{thm:main4} assume it known. With $\nu$ unknown, which parameters are consistently estimable was settled by \citet{Castruccio2026}; maximum likelihood for $(\tau^{\mathrm c},\beta)$
extends the results cited in the introduction of the main text, which assume $\nu$ known, on grids and on quasi-uniform designs. The leading coefficient is then centred at the sampling frequency; in these coordinates it and the smoothness are both learned
at rate $n^{-1/2}$ ($N_n^{-d/2}$ with measurement error), local asymptotic normality and the efficiency of the one-step estimator hold whenever the information
has the right order, and maximum likelihood is efficient on grids, on quasi-uniform designs and with measurement error, under a condition on how a change of the
smoothness changes the shape of the spectral density, which for the Mat\'ern family is proved in every dimension, on grids (Lemma~\ref{S-lem:bandmatern}) and off the grid (Assumption~\ref{S-ass:nlbeta}).

\paragraph{Relation to earlier work} See \citet{Bachoc2021} for a survey of fixed-domain asymptotics for covariance parameters. \citet{SimasWallin2026}
prove local asymptotic normality for the leading coefficient and the smoothness jointly on regular grids, using generalised locally Toeplitz
sequences \citep{GaroniSerra2017}; their trace limits have errors $o(n)$, which suffice for the leading coefficient but not for the higher jet
coefficients, whose information is itself $o(n)$. \citet{QaqishBanerjeeLi2026b} treat the isotropic Mat\'ern model with a nugget, on scattered and random
designs and with sub-Gaussian errors; our theory covers every family with a jet expansion, gives the constants on grids and, for every design, the constant of the boundary order, and identifies the limit experiment. Our
information results belong to the theory of traces of truncated Toeplitz operators \citep{KacMurdockSzego1953,Widom1964,FoxTaqqu1987,Dahlhaus1989,GinovyanSahakyanTaqqu2014},
here with a symbol that depends on the design and may decay as fast as $|\omega|^{-d/2}$.

\subsection{The conditions}\label{S-sec:comp-setting}
Complements to Section~\ref{sec:setting}.
\paragraph{The information as a trace} Let $s_\theta=\nabla_\theta\log f_\theta$, the vector of \emph{score symbols}. The Fisher information of the data is
$I_n=\frac12\tr(\Pi S\Pi S)$ in each direction, where $\Pi$ is the orthogonal projection, in $L^2(f_\theta)$, onto the span of the functions $e^{i\omega\cdot t}$, $t\in T_n$, and $S$
multiplies by the score symbol (Section~\ref{S-sec:tooltrace}). The diagonal of $\Pi$ defines a measure $\mu_T$ on frequencies, of total mass $n$, and the
information is at most $\frac12\int s_\theta s_\theta^\top d\mu_T$. Everything that follows comes from bounding $\mu_T$ above, for every design, and from below, for designs
without large gaps. The size of the information is governed by how fast each score symbol decays: a component of order $|\omega|^{-\gamma}$, integrated
over frequencies up to the sampling rate $n^{1/d}$, gives about $n^{1-2\gamma/d}$ for $\gamma<d/2$, $\log n$ for $\gamma=d/2$, and a bounded amount for $\gamma>d/2$. This is the
counting argument behind the $d$-jet: the directions whose score decays no faster than $|\omega|^{-d/2}$ are those that move the jet, and they carry
unbounded information \citep[Theorems~1--2]{Castruccio2026}.

\noindent Assumption~\ref{S-ass:info} says that the information about each coordinate has the order allowed by the upper bound of Theorem~\ref{thm:designs} (for $\beta$, order $n$; Corollary~\ref{S-cor:verify}(d)), and
that no coordinate is asymptotically a combination of the others. The moment condition prevents the design from carrying much information at frequencies far above
its sampling rate, where the score of the smoothness is large; it holds on grids, where the information at the aliases of a frequency decays like a power of their order while the score of the smoothness
grows only logarithmically.
Assumption~\ref{S-ass:ident} is the condition under which the likelihood has no distant near-maximisers.

\paragraph{Further conditions} Some parts of the theorems use four further conditions, stated exactly in this supplement. \emph{Quasi-uniformity}
(Assumption~\ref{S-ass:quasi}): on a compact subset of the interior of $D$ with nonempty interior, every point is within $Cn^{-1/d}$ of $T_n$, and, in statements involving
the smoothness, any two points of $T_n$ are at least $cn^{-1/d}$ apart. \emph{Nondegeneracy} (Assumption~\ref{S-ass:nlnondeg}): the score symbols have the decay of
their orders, with gradients smaller by the factor $w_1$, each carries information of the full order up to every large frequency $K$, and the normalised
Gram matrix of the score symbols on $\{1\le|\omega|\le K\}$ stays nonsingular as $K\to\infty$. \emph{High-frequency identifiability} (Assumption~\ref{S-ass:nlglobal}): with
the smoothness known, distant parameter values have visibly different spectral densities below every large frequency $K$, in the sense that
$\int_{|\omega|\le K}(f_{\tjet}/f_{\tjetz}-1)^2\,d\omega$ is at least a constant times $\sum_a(\tjets{a}-\tjets{0a})^2\int_{|\omega|\le K}m_a^2\,d\omega$, minus a constant.
\emph{Separation in the smoothness} (Assumption~\ref{S-ass:nlbeta}): with the smoothness unknown, the bounds above hold uniformly on the parameter set, the nondegeneracy
condition holds with the smoothness included, a change of the smoothness changes the shape of the spectral density, not only its level, on every band
$\{K/2\le|\omega|\le K\}$, and high-frequency identifiability holds near the true smoothness in centred coordinates.

\subsection{Part I}\label{S-sec:comp-part1}
Complements to Section~\ref{sec:partI}.
The first question a practitioner faces is what the data at hand can say: for a given set of locations, which parameters can be estimated, how precisely,
with which intervals, and by which estimator. Theorem~\ref{thm:main1} answers it for any design: part~(a) says how much information the design carries about each jet
coordinate, part~(b) that the conditions of Theorem~\ref{thm:efficiency} hold, so that the inverse information is the smallest achievable variance and the one-step and maximum likelihood estimators attain it, and part~(c) what changes when the
smoothness is estimated too.

\paragraph{What this means in practice (Theorem~\ref{thm:main1})} Fit the model by maximum likelihood, or by one Fisher-scoring step from any pilot at the right rate, and report the jet coordinates: $\log\phi$ for the Mat\'ern model in $d\le3$, $(\log\phi,\alpha^2)$ in $d=4$, and, if the smoothness is estimated, $\tau-2\beta\Lsc$, whose error is that of the centred coefficient $\tau^{\mathrm c}$, and $\beta=\nu+d/2$. By~(b) and Theorem~\ref{thm:efficiency}, the Wald intervals $\htjets{a}\pm z_{1-\alpha/2}\{(I_n^{-1})_{aa}\}^{1/2}$ have asymptotic coverage $1-\alpha$, and no regular estimator gives shorter ones, both with the Fisher information at the true value and, by Theorem~\ref{thm:efficiency}(b), with the information at the estimate and the nuisance fixed at any $\tremu{*}\in H$. With the nuisance estimated jointly, the information at $(\htjet,\htrem)$ is what one computes in practice; this plug-in is covered only when $\tau$ is the only jet coordinate, where it is $n/2$. For the Mat\'ern model in $d\le3$ with $\nu$ known the asymptotic standard error of $\log\hat\phi$ is $(2/n)^{1/2}$, whatever the range, with the range fixed at a wrong value or estimated, on any design (Corollary~\ref{S-cor:verify}(a)); the range itself should not be reported with an interval, because it is not learned. In $d=4$ the asymptotic standard error of $\hat\alpha^2$ is $8\pi/\{\beta(|D|\log n)^{1/2}\}$ on every design without large gaps, so quadrupling $n$ barely helps.

\noindent For the leading coefficient and the boundary coefficients the information therefore depends, to first order and for designs without
large gaps, only on $n$ and $|D|$, and to first order no design does better. For the Mat\'ern range in $d=4$, $A_J=\beta^2$ and $|S^3|=2\pi^2$, so every such
design has information $|D|\beta^2\log n\{1+o(1)\}/(64\pi^2)$ about $\alpha^2$, and no design and estimator has local asymptotic minimax risk below $64\pi^2/\{|D|\beta^2\log n\}$.
For coefficients of intermediate order the constant depends on the design: on a grid it is the folded Whittle constant of Theorem~\ref{thm:main2}; periodic
designs, random designs and the choice of design are treated in Sections~\ref{S-sec:gdperiodic} and~F18.8, where it is found numerically that the grid is not the best design for such
coefficients once the other coordinates are estimated. The efficiency bound of~(b) is $\Gamma_n^{-1}$ on the scale $\Delta_n$; it does not depend on the
nuisance, because in the limit the data consist of a Gaussian observation of the local jet parameter and an independent copy of
the whole field, whose law depends on the nuisance but not on the jet: knowing the nuisance would not help with the jet.

\paragraph{What this means in practice (Theorem~\ref{thm:main2})} The asymptotic variance of every jet coordinate on a grid is the inverse of the explicit Whittle matrix $\tilde I_h$, which can be computed by numerical integration for a planned design. For the Mat\'ern range in $d=4$ it is $16\pi^2/\{|D|\beta^2\log(1/h)\}$ (Corollary~\ref{cor:matern}). The spectral moment estimator of \citet{Castruccio2026} is a good pilot but not a good final answer: it loses a constant factor, about $0.18$ in efficiency, or $2.4$ in standard deviation, for the leading coefficient in the simulation of \citet{Castruccio2026}, and one Fisher-scoring step from it is efficient (part~(b)), at the cost of one evaluation of the score and the information. With the smoothness estimated, report $\tau-2\beta\Lsc$, whose error is that of $\tau^{\mathrm c}$, and $\beta$, rather than $\tau$ and $\beta$: the raw leading coefficient is learned only at rate $n^{-1/2}\log n$, and its error is almost perfectly correlated with that of $\hat\beta$ (paragraph on raw coordinates below).

\noindent The theorem makes Theorem~\ref{thm:main1} explicit. For example, for the Mat\'ern range in $d=4$ the folded score symbol of $\alpha^2$ is about $-\beta|\omega|^{-2}$,
and $\tilde I_h=\frac{|D|}{2(2\pi)^4}\int_{C_h,|\omega|\ge1}\beta^2|\omega|^{-4}d\omega\{1+o(1)\}=|D|\beta^2\log(1/h)/(16\pi^2)\{1+o(1)\}$, which is $|D|\beta^2\log n/(64\pi^2)$, as for every design without large gaps. The matrix $\Gamma$ is
the normalised Gram matrix of the limits of the folded score symbols, written in the variable $h\omega\in[-\pi,\pi)^d$ (Theorem~\ref{S-thm:gammaS} and
Example~F3). A coordinate of the boundary order is asymptotically uncorrelated with the coordinates of lower order, including $\tau^{\mathrm c}$ and $\beta$, but only
at the rate $(\log(1/h))^{-1/2}$. Part~(a), and with it the application of Theorems~\ref{thm:efficiency} and~\ref{thm:main1}, extends to other lattices $hA\Z^d\cap D$, with the folding over the dual lattice (Section~\ref{S-sec:gdlattice}), and, with the smoothness known, to
periodic designs, with the multivariate Whittle information (Theorem~\ref{S-thm:gdperiodic}).

\paragraph{Raw coordinates (Theorem~\ref{thm:main2}(c))}\label{S-rem:raw}
In the raw coordinates $(\tau,\beta)$, the error of an efficient estimator of $\tau$ is $(\hat\tau^{\mathrm c}-\tau^{\mathrm c}_0)+2(\hat\beta-\beta_0)\log(1/h)$, which is of
order $n^{-1/2}\log n$ and dominated by the second term. After normalisation, the errors of $\hat\tau$ and $\hat\beta$ are therefore perfectly
correlated in the limit, and knowing either parameter speeds up the estimation of the other by a logarithmic factor. These are the rates and
the limit found by \citet{SimasWallin2026} for the leading coefficient and the smoothness; Theorem~\ref{thm:main2} adds the higher jet coefficients
and the nuisance parameters.

\noindent\emph{Corollary~\ref{cor:matern}.} The first-order limits are approached slowly in a boundary coordinate, so the numerical checks use the exact information rather than its limit (Remark~F11). At the
estimate with the nuisance fixed this is covered by Theorem~\ref{thm:efficiency}(b); with the range estimated jointly, as in Corollary~\ref{cor:matern}(a), it is exact for $\log\phi$ with $\nu$ known ($I_n=n/2$) and otherwise not covered by a theorem.

\noindent\emph{Corollary~\ref{cor:closedform}.} The taper factor $\eff(\chi)$ can be taken arbitrarily close to one \citep[Remark~4]{Castruccio2026}; for the Mat\'ern range in $d=4$ the efficiency is again $\eff(\chi)$. For the leading coefficient both the
taper and the band matter: the simulation of \citet[Section~4.3]{Castruccio2026}, in $d=2$ with $\eff(\chi)=0.36$ and $c=0.8$, has efficiency
$0.36\times\pi(0.8\pi)^2/(2\pi)^2\approx0.18$, a ratio of standard deviations $1/\sqrt{0.18}\approx2.35$, close to the observed $2.4$; since $c<1$, the efficiency in Corollary~\ref{cor:closedform}(b) is below its supremum $\eff(\chi)|B_1|/2^d$ over $c<1$, which is less than one for
$d\ge2$ even with an ideal taper; in $d=1$, $|B_1|/2=1$, and as $c\to1$ only the taper loses. One Fisher-scoring step from the spectral moment estimator recovers the loss, with known or unknown smoothness (Theorem~\ref{thm:main2}(b));
Section~\ref{S-sec:num:onestep} illustrates this (Figure~\ref{S-fig:onestep}).

\subsection{Part II}\label{S-sec:comp-part2}
Complements to Section~\ref{sec:part2}.
The practical question is how much a nugget costs: which rates survive, whether the nugget itself can be estimated, and whether maximum likelihood is still the
right estimator. Theorem~\ref{thm:main3} answers it for any design, with the same structure as Theorem~\ref{thm:main1}.

\paragraph{What this means in practice (Theorem~\ref{thm:main3})} Measurement error slows the rates, by an amount set by the smoothness. For the leading coefficient the standard error is of order $N_n^{-d/2}=n^{-d/(4\beta)}$ instead of $n^{-1/2}$: $n^{-1/4}$ for the Ornstein--Uhlenbeck process, $n^{-1/3}$ for the Mat\'ern model with $\nu=1/2$ in $d=2$, and $n^{-1/(2+4\nu/d)}$ in general, so the rougher the field, the smaller the loss. The noise variance is learned at the rate $n^{-1/2}$, and, with the smoothness known, its estimate is asymptotically uncorrelated with that of the jet. In $d=4$ the variance of the Mat\'ern range is $\beta/2$ times larger than without noise. The nugget, the jet coordinates and, where (c) applies, the smoothness should be estimated jointly by maximum likelihood, and reported with Wald intervals as in Part~I; with the smoothness known, the information may be evaluated at the
estimate with the nuisance fixed (part~(b)), whereas with the nuisance estimated jointly this plug-in is not covered by a theorem.

\noindent For the isotropic Mat\'ern model with a nugget, the jet consists of $\log\phi$ for $d\le3$ and
of $(\log\phi,\alpha^2)$ for $d\ge4$, together with the centred smoothness if $\nu$ is unknown. By~(a)(i) and~(a)(iii), $\log\phi$ is learned at
rate $n^{-d/(4\beta)}=n^{-1/(2+4\nu/d)}$, the rate found for the microergodic parameter with a nugget by \citet{ChenSimpsonYing2000} for the Ornstein--Uhlenbeck process and by \citet{TangZhangBanerjee2021} on grids in $d\le3$, under an assumption on eigenvalues, and in $d=4$
no design and estimator has local asymptotic minimax risk for $\alpha^2$ below $32\pi^2/\{|D|\beta\log n\}$, larger by the factor $\beta/2$ than without noise. On the deterministic designs of \citet{QaqishBanerjeeLi2026b} and, almost surely, on their
independent random designs, with Gaussian errors and known smoothness, (a)(iii) and~(b) give local asymptotic normality at these rates, an efficient one-step estimator and, when the likelihood has no distant near-maximisers (part~(b)),
efficient maximum likelihood with the range fixed or estimated jointly; by~(c) the same holds with the smoothness unknown and estimated jointly, in every dimension (Section~\ref{S-sec:coverage}). Their results for sub-Gaussian errors are outside the scope of this
paper, whose arguments use Gaussianity of the noise.

On a regular grid the constants with measurement error are explicit, with the smoothness known and no nuisance, so the cost of the nugget can be computed before the data are collected.

\paragraph{What this means in practice (Theorem~\ref{thm:main4})} The asymptotic variance with a nugget on a grid is the inverse of the Whittle information computed from the noisy folded density, which only the frequencies below $N_n$ contribute to. For the Ornstein--Uhlenbeck process with the range known, observed at $n$ equally spaced points of $[0,1]$ ($|D|=1$; in general the constant carries the factor $|D|^{-1/2}$), it gives the asymptotic variance $2^{5/2}\sigma_\epsilon\phi^{3/2}$ of $n^{1/4}(\hat\phi-\phi)$, attained by maximum likelihood (Theorem~\ref{thm:main3}(b), which applies on grids by Theorem~\ref{thm:main4}; Section~\ref{S-sec:coverage}), and for the Mat\'ern range in $d=4$ the variance $32\pi^2/\{|D|\beta\log n\}$. No closed-form competitor covers noise, so maximum likelihood, or one scoring step from a consistent pilot at the right rate, is the estimator to use.

\paragraph{What is proved}\label{S-rem:part2status}
Theorems~\ref{thm:main3} and~\ref{thm:main4} are proved in Section~\ref{S-sec:nugget}; part~(b) of Theorem~\ref{thm:main3} by verifying, with measurement error, the hypotheses of the abstract likelihood
theorem. The statements of Part~I about the field on $D$ (independence of the score from the field, and the limit of the estimated
nuisance) are not included. Off the grid, the constants for the leading coefficient and coefficients of intermediate order are bracketed by Proposition~\ref{S-prop:density}: for designs with a local density, the information lies between the noisy Whittle information with the local noise level and that with the largest density, and equals the former for a uniform density (on grids, Theorem~\ref{thm:main4}). Weak convergence of the design alone does not suffice (Proposition~\ref{S-prop:densitycounter}).
Without measurement error, by contrast, the constants for intermediate orders depend on the fine structure of the design, not
only on its density. With measurement error there is no competitor: the spectral moment estimator of \citet{Castruccio2026} does not cover noise,
so maximum likelihood is compared only with the efficiency bound.

\subsection{Daily temperature: numerical summary}\label{S-sec:comp-application}
Table~\ref{S-tab:temp} gives the numerical summary of the application to daily maximum temperature in Section~\ref{sec:application}, and Table~\ref{S-tab:tempmodels} the comparison with other models.

\paragraph{Check on the real data: details} Write $T_s$ for $\log\hat\phi$ on the design with a fraction $1/s$ of the stations. If maximum likelihood is efficient, $\operatorname{Var}(T_s-T_1)=V_s-V_1$, with $V_s$ the variance of $T_s$, whatever the day's parameters. With $V_s$ from the exact information with
the range estimated, the simulation is calibrated (ratios of observed to predicted standard deviation $1.03$--$1.05$, coverage of nominal $95\%$ intervals $0.94$--$0.96$). The real
contrasts are over-dispersed by $1.2$ to $1.7$ relative to the simulation, with coverage about $0.87$ for $n_s\ge73$, although their means are close to zero. Heavy tails explain little: a variance that allows
for the excess kurtosis of the innovations (about $1.5$) lowers the ratios by only $4$--$5\%$. The diagnostics point to non-stationarity across the $1{,}720$~km of the domain: $\log\hat\phi$ fitted on the same day
to the west and east halves, or to the south and north halves, differs by $1.85$ and $2.45$ standard errors in standard deviation, against $0.99$ and $0.98$ in the simulation. The freely estimated
smoothness is also slightly below $1$ ($0.89$ at full density, against $1.06$ in the simulation), without biasing the contrasts. Thus the relative predictions (the split between jet and nuisance, the advantage of maximum
likelihood over the spectral moment estimator growing with $n$, the finite-sample rate) are reproduced by the data, but the absolute precision is not: on this domain, intervals from the exact
information are too short by a factor of about $1.3$, and a model for the spatial variation of $\phi$, or a smaller, more homogeneous region, is needed before they can be taken at face value.

\paragraph{Spectral moment estimator with measurement error} With the nugget, outside Corollary~\ref{S-cor:quad}, maximum likelihood is better than the spectral moment estimator by a factor in standard deviation that
grows with $n$, from $1.0$ to $3.3$ on the narrow band and from $0.96$ to $2.3$ on the wide band (Table~\ref{S-tab:temp}); the spectral moment estimates are biased, by up to $0.85$ and $1.0$ on the log scale. The real data
reproduce this comparison: the differences between each spectral moment estimate and the maximum likelihood estimate have standard deviations within $15\%$, and means within $0.14$, of those in the simulation.

\paragraph{Standard errors and rate} A standard error of $\log\hat\phi$ can be computed from the asymptotic variance of Theorem~\ref{thm:main3}, or from the exact Fisher information at the estimate, with the
range either fixed, which Theorem~\ref{thm:efficiency}(b) justifies asymptotically, or estimated. The three agree as $n$ grows, because the range then no longer affects the estimate of $\phi$. At these sample sizes only
the last matches the standard deviation observed in the simulation (Table~\ref{S-tab:temp}); the other two are too small, by factors of $1.4$ and $2.4$ with all the stations. For the same reason the asymptotic rate is not
yet visible: on both the real and the simulated data the variance of $\log\hat\phi$ falls about as fast as $n^{-1.2}$, faster than the asymptotic $n^{-1/2}$, with a local slope that decreases towards it.

\begin{table}[htbp]
\centering
\caption{Daily maximum temperature, 2024: $\log\hat\phi$ on the nested designs. Simulation (truth known): standard deviation of the error of maximum likelihood (ML) and of the quadrature
estimator on the band of Corollary~\ref{S-cor:quad}, here its minimal version (QV$_a$), and of the station spacing (QV$_s$), and their ratios. Real data: standard errors at the full-density fits (medians over days), exact
with the range estimated and with the range fixed, and asymptotic (Theorem~\ref{thm:main3}(a)(i)), and the standard deviation of the nested contrasts $T_s-T_1$ over its prediction, relative to the same ratio in the simulation.}\label{S-tab:temp}
\small
\begin{tabular}{rccccccccc}
\toprule
 & \multicolumn{3}{c}{SD of the error} & \multicolumn{2}{c}{ratio to ML} & \multicolumn{3}{c}{SE of $\log\hat\phi$} & calibration\\
$n$ & ML & QV$_a$ & QV$_s$ & QV$_a$ & QV$_s$ & range est. & range fixed & asymptotic & real/simulated\\\midrule
37 & 0.95 & 0.97 & 0.91 & 1.02 & 0.96 & 0.79 & 0.43 & 0.19 & 1.19\\
73 & 0.61 & 0.89 & 0.85 & 1.46 & 1.39 & 0.51 & 0.32 & 0.16 & 1.68\\
147 & 0.42 & 0.81 & 0.72 & 1.93 & 1.72 & 0.36 & 0.25 & 0.13 & 1.33\\
293 & 0.30 & 0.77 & 0.59 & 2.59 & 1.99 & 0.27 & 0.20 & 0.11 & 1.30\\
586 & 0.22 & 0.73 & 0.51 & 3.26 & 2.30 & 0.20 & 0.16 & 0.09 & --\\
\bottomrule
\end{tabular}
\end{table}

\begin{table}[htbp]
\centering
\caption{Daily maximum temperature, 2024: other models with $\nu=1$, compared with the Mat\'ern model on the nested designs (medians over $366$ days). SE: exact standard error of $\log\hat\phi$
(Mat\'ern, range estimated). Difference: jet coordinate of the model minus $\log\hat\phi$, median and quartiles, and the fraction of days on which it exceeds two standard errors. Log-likelihood gain over the
Mat\'ern model (REML), fraction of days on which AIC prefers the model (two more parameters), and quartiles of the ratio of the range of its dominant component to the Mat\'ern range. With the smoothness
unknown, the generalised Cauchy model gives a smoothness $\delta/2$ within $0.02$ of the Mat\'ern $\hat\nu$ (median; quartiles $-0.07$ and $0.00$, correlation $0.79$, on the $57\%$ of days with $\hat\nu<0.95$), a median
log-likelihood gain of $0.14$, and is preferred by AIC on $6\%$ of days. Leave-one-out log scores of all models agree to the fourth decimal.}\label{S-tab:tempmodels}
\small
\begin{tabular}{rlcccccccc}
\toprule
 & & & \multicolumn{3}{c}{difference} & \multicolumn{2}{c}{fit} & \\
$n$ & mixture & SE & median & quartiles & $>2$\,SE & log-lik.\ gain & AIC & range ratio\\\midrule
147 & two ranges & 0.35 & $+0.23$ & $[+0.00,+1.82]$ & 0.38 & 0.15 & 0.11 & 1.00--3.93\\
147 & $\nu=1$ and $\nu=2$ & 0.35 & $+0.00$ & $[-0.45,+0.61]$ & 0.43 & 0.45 & 0.16 & 0.31--0.90\\
294 & two ranges & 0.26 & $+0.27$ & $[+0.00,+1.41]$ & 0.41 & 0.25 & 0.14 & 1.00--4.06\\
294 & $\nu=1$ and $\nu=2$ & 0.26 & $+0.07$ & $[-0.12,+0.58]$ & 0.39 & 0.48 & 0.14 & 0.27--0.83\\
587 & two ranges & 0.20 & $+0.24$ & $[+0.00,+1.13]$ & 0.41 & 0.43 & 0.22 & 1.01--3.90\\
587 & $\nu=1$ and $\nu=2$ & 0.20 & $+0.12$ & $[-0.06,+0.54]$ & 0.43 & 0.68 & 0.23 & 0.26--0.75\\
\bottomrule
\end{tabular}
\end{table}

\subsection{Discussion}\label{S-sec:comp-discussion}
This subsection gives in full the discussion that Section~\ref{sec:discussion} shortens.
\citet{Castruccio2026} showed that the $d$-jet decides which parameters of a stationary Gaussian field can be estimated from dense
observations in a fixed domain, and gave a spectral moment estimator of the jet. This paper shows that the jet also organises the likelihood
theory, for any design. The information about each jet coordinate is bounded by the same design-free constants for every design; whenever it
has that order, the model is locally asymptotically normal in jet coordinates and one-step estimators, and under global identifiability maximum likelihood, are efficient;
parameters that leave the jet unchanged affect neither the bound nor the estimators; and on grids the conditions are explicit integrals of the folded spectral density and the
exact information is the Whittle information. The limits in a large part of the earlier results on fixed-domain maximum likelihood for Gaussian models with a jet expansion
follow, with consistency in probability and compact parameter sets; some others are contained in part, and the rest violate a stated hypothesis.

\paragraph{Where the theory breaks} Each class of models excluded in Section~\ref{sec:intro} violates a stated hypothesis; Section~\ref{S-sec:coverage} lists, for earlier
results, the theorem that contains or complements them, or the hypothesis that fails. For separable models, such as the product of Ornstein--Uhlenbeck processes of \citet{Ying1993}, power-law decay
(Assumption~\ref{S-ass:ellip}) fails, because the spectral density decays like $|\omega|^{-2}$ along the axes and faster elsewhere; heuristically, the score of each range parameter does not decay on a
slab around a coordinate hyperplane, which on a grid carries mass of order $n^{1-1/d}$ of $\mu_T$, so the information about each range parameter is of order $n^{1-1/d}$, consistent with the rate $n^{-1/4}$
that \citet{Ying1993} found in $d=2$. The same assumption fails for spectral densities that decay faster than any power, such as that of the Gaussian covariance, whose score for the range grows with the
frequency, and for smoothness that depends on the direction, for which the counting argument of Section~\ref{sec:setting} would need anisotropic regions of frequencies instead of balls. With
non-Gaussian errors, such as the sub-Gaussian errors of \citet{QaqishBanerjeeLi2026b}, our lower bounds (rates and efficiency bound) still apply, because the Gaussian law is sub-Gaussian, but whether the Gaussian
quasi-likelihood attains them is not derived. Oscillating spectral terms, as in the generalised Wendland family, meet the size bounds of Assumption~\ref{S-ass:scorebounds}, but each derivative of the oscillating factor, in $\omega$ or in the support, costs one order of decay,
so our gradient conditions shift the smoothness threshold (Example~F2). Below the threshold the theory does not apply, although for $\mu>\lambda+d/2$ the measures with different supports and the same microergodic parameter
are equivalent \citep[Theorem~4]{BevilacquaFaouziFurrerPorcu2019}, so that on all of their range the support is a nuisance that cannot be estimated consistently, as on ours. The $\omega$-gradient bounds enter our proofs mainly through the trace and
Hilbert--Schmidt estimates (Assumption~\ref{S-ass:tr-density} and Lemma~\ref{S-lem:gdhs}); covering the full range of \citet{BevilacquaFaouziFurrerPorcu2019} needs a different argument, with bounds averaged over windows of frequencies in place of pointwise ones.

Within the models covered, the results have the following scope.
\begin{enumerate}
\item \emph{Irregular designs.} Theorem~\ref{thm:main1}(a) settles the information about the leading coefficient and the boundary coefficients
for every design without large gaps. For coefficients of intermediate order and for the smoothness, which are informed by frequencies near the sampling rate,
the exact orders, and with them the likelihood theory including maximum likelihood with unknown smoothness, are proved for quasi-uniform designs
(Corollary~\ref{S-cor:verify}(d)); for independent random points without noise the orders of the information are proved up to logarithmic factors, which is not enough for our
likelihood conditions, so the likelihood theory for these coordinates covers quasi-uniform designs only. The constants depend on the design: they are
explicit for periodic designs (Theorem~\ref{S-thm:gdperiodic}) and, for random designs, reduced to the convergence of their mean (Proposition~\ref{S-prop:random}), and the grid is not optimal once the leading
coefficient is estimated. Off lattices the one-step estimator needs a pilot at the rate of the bound, which the quadrature version of the spectral moment estimator provides only on the bands where
its limit is known (Corollary~\ref{S-cor:quad}, Remark~F3); for coordinates of order below $d/2$ off lattices, maximum likelihood is the efficient estimator the theory covers.
\item \emph{Second-order accuracy.} In the boundary coordinate the exact information exceeds the Whittle information by at most a bounded amount
(Proposition~\ref{S-prop:secondorder}), and numerically the difference is nearly constant in $n$, which matters because the information itself grows only
logarithmically. The difference converges to a constant determined by the continuous domain (Proposition~\ref{S-prop:secondlimit}); the decoupling from the
smoothness and from the leading coefficient is also only logarithmic; for inference, the finite-sample information $I_h$ should be used.
\item \emph{Measurement error off the grid.} Theorem~\ref{thm:main3} gives the upper bounds for every design, and the exact orders and local asymptotic
normality and the efficiency of maximum likelihood on quasi-uniform and random designs. The constants for the leading coefficient and coefficients of intermediate order off the grid are bracketed by Proposition~\ref{S-prop:density}, and exact for a uniform design density; the unknown smoothness, which with noise is informed only by frequencies far below the sampling rate, is covered. The statements about the whole field (the limit of the estimated nuisance and the independence of the score from the field) use that the
observations lie in the span of the field, which fails with measurement error, so they are stated without noise only. Non-Gaussian errors need a different central limit theorem for the score, outside this theory.
\end{enumerate}

\end{document}